%% file: global_obstacle_structure.tex
\documentclass[10pt,a4paper]{article}

\usepackage[margin=1in]{geometry}
\usepackage[utf8]{inputenc}
\usepackage[english]{babel}
\usepackage{amsmath,amsthm,amssymb,mathtools,mathrsfs,esint}
\usepackage{bbm}
\usepackage{nicefrac}
\usepackage{microtype,enumitem,xcolor,booktabs}
\usepackage[skins,breakable]{tcolorbox}
\usepackage{xr-hyper}
\usepackage[colorlinks=true,linkcolor=blue!80!black,citecolor=green,urlcolor=blue!80!black]{hyperref}
\usepackage{footnotehyper}
\usepackage[nameinlink,noabbrev,capitalise]{cleveref}
\usepackage{mleftright}
\mleftright

\input{commands}

\crefname{enumi}{item}{items}
\Crefname{enumi}{Item}{Items}
\crefformat{equation}{#2(#1)#3}
\Crefformat{equation}{#2(#1)#3}
\crefrangeformat{equation}{#3(#1)#4--#5(#2)#6}
\crefmultiformat{equation}{#2(#1)#3}{ and~#2(#1)#3}{, #2(#1)#3}{, and~#2(#1)#3}
\Crefmultiformat{equation}{#2(#1)#3}{ and~#2(#1)#3}{, #2(#1)#3}{, and~#2(#1)#3}

\allowdisplaybreaks
\numberwithin{equation}{section}
\newtheorem{theorem}{Theorem}[section]

\theoremstyle{plain}
\newtheorem{definition}[theorem]{Definition}
\theoremstyle{remark}

\newtcolorbox{introresult}{
  colback=white!95!gray,
  colframe=black,
  boxrule=0.5pt,
  sharp corners,
  enhanced,
  unbreakable,
  before upper={\csname @minipagerestore\endcsname\setlist[enumerate]{nosep}},
  boxsep=2pt,
  left=5pt,right=5pt,top=3pt,bottom=3pt,
  before skip=10pt plus 2pt minus 2pt,
  after skip=10pt plus 2pt minus 2pt
}
\makesavenoteenv{introresult}
\AddToHook{env/theorem/begin}{\cfclear\crefalias{theorem}{theorem}}
\AddToHook{env/proposition/begin}{\cfclear\crefalias{theorem}{proposition}}
\AddToHook{env/lemma/begin}{\cfclear\crefalias{theorem}{lemma}}
\AddToHook{env/corollary/begin}{\cfclear\crefalias{theorem}{corollary}}
\AddToHook{env/definition/begin}{\cfclear\crefalias{theorem}{definition}}
\AddToHook{env/remark/begin}{\cfclear\crefalias{theorem}{remark}}
\AddToHook{env/aproof/begin}{\setlength{\emergencystretch}{3em}}
\newcommand{\N}{\mathbb N}

\newcommand{\R}{\mathbb R}
\newcommand{\C}{\mathfrak{C}}
\newcommand{\Sn}[1]{\cfadd{cv:def-symmetric}\mathbb{S}_{#1}}
\newcommand{\matge}{\succeq}
\newcommand{\matgt}{\succ}
\newcommand{\tr}{\operatorname{tr}}
\newcommand{\rec}{\operatorname{rec}}

\newcommand{\mathloc}{\mathrm{loc}}

\newcommand{\Span}{\operatorname{span}}

\newcommand{\viscsub}{\cfadd{cv:def-viscosity}viscosity subsolution}
\newcommand{\viscsuper}{\cfadd{cv:def-viscosity}viscosity supersolution}
\newcommand{\viscsol}{\cfadd{cv:def-viscosity}viscosity solution}

\newcommand{\Cloc}[2]{\cfadd{cv:def-holder-loc}C^{#1}_{\mathloc}(#2,\R)}
\newcommand{\Ccinfty}[2]{\cfadd{geo:def-compact-support}C_c^\infty(#1,#2)}
\newcommand{\supp}{\cfadd{geo:def-compact-support}\operatorname{supp}}
\newcommand{\polar}{\cfadd{cl:def-polar}polar}
\newcommand{\unifell}[2]{\cfadd{cv:def-unif-elliptic}\((#1,#2)\)-uniformly elliptic}
\newcommand{\ball}[3][n]{\cfadd{cv:def-ball}\mathbb{B}_{#2}^{#1}(#3)}
\newcommand{\diag}{\cfadd{cv:def-diag}\operatorname{diag}}
\newcommand{\cC}{\mathcal C}
\newcommand{\one}{\mathbf 1}
\DeclarePairedDelimiter{\norm}{\lVert}{\rVert}
\newcommand{\opnorm}{\norm}
\DeclarePairedDelimiter{\abs}{\lvert}{\rvert}
\DeclarePairedDelimiter{\ip}{\langle}{\rangle}
\NewDocumentCommand{\grad}{m d()}{\IfValueTF{#2}{(\nabla#1)(#2)}{\nabla#1}}
\NewDocumentCommand{\Hess}{m d()}%
 {\IfValueTF{#2}{(\operatorname{Hess}#1)(#2)}{\operatorname{Hess}#1}}

\newcommand{\PucciP}{\cfadd{cv:def-pucci}\mathcal M^{1}_{\lambda,\Lambda}}
\newcommand{\PucciM}{\cfadd{cv:def-pucci}\mathcal M^{-1}_{\lambda,\Lambda}}

\newcommand{\midcup}{\mathop{\mathchoice
  {\vcenter{\hbox{\scalebox{1.1}{$\textstyle\bigcup$}}}}%
  {\bigcup}%
  {\bigcup}%
  {\bigcup}%
}\nolimits}
\newcommand{\midcap}{\mathop{\mathchoice
  {\vcenter{\hbox{\scalebox{1.1}{$\textstyle\bigcap$}}}}%
  {\bigcap}%
  {\bigcap}%
  {\bigcap}%
}\nolimits}

\title{Global solutions of fully nonlinear obstacle problems:\\
Convexity, blow-downs, and irreducible reduction}
\author{Thomas Beretti$^{1}$, Thang Do$^{2}$, Arnulf Jentzen$^{3,4}$, and Benno Kuckuck$^{5}$
	\bigskip
	\\
	\small{$^1$ e-mail: \texttt{thomasberetti@outlook.com}}
	\smallskip
	\\
	\small{$^2$ School of Data Science, The Chinese University of Hong Kong, Shenzhen}
	\vspace{-0.1cm}\\
	\small{(CUHK-Shenzhen), China, e-mail: \texttt{minhthangdo@link.cuhk.edu.cn}}
	\smallskip
	\\
	\small{$^3$ School of Data Science, The Chinese University of Hong Kong, Shenzhen}
	\vspace{-0.1cm}\\
	\small{(CUHK-Shenzhen), China, e-mail: \texttt{ajentzen@cuhk.edu.cn}}
	\smallskip
	\\
	\small{$^4$ Applied Mathematics: Institute for Analysis and Numerics, Faculty of Mathematics and}
	\vspace{-0.1cm}\\
	\small{Computer Science, University of M{\"u}nster, Germany, e-mail: \texttt{ajentzen@uni-muenster.de}}
	\smallskip
	\\
	\small{$^5$ Applied Mathematics: Institute for Analysis and Numerics, Faculty of Mathematics and}
	\vspace{-0.1cm}\\
	\small{Computer Science, University of M{\"u}nster, Germany, e-mail: \texttt{bkuckuck@uni-muenster.de}}
	\smallskip
	\\
}
\date{\today}
\hypersetup{pdfsubject={2020 Mathematics Subject Classification: 35R35, 35J60, 35B40, 35B53},
 pdftitle={Global solutions of fully nonlinear obstacle problems: Convexity, blow-downs, and irreducible reduction},
 pdfkeywords={fully nonlinear obstacle problem, global solution, convexity,
recession cone, unique blow-down, kernel monotonicity, irreducible reduction}
}

\begin{document}
\maketitle

\begin{abstract}
In a free boundary problem, the region in which a partial differential equation holds is a
priori unknown and has to be determined together with the solution. The obstacle problem
is arguably the most extensively studied free boundary problem. In 2022, Eberle, Figalli,
and Weiss completed the classification of its global solutions for the Laplacian: if the
solution is nonzero and the contact set has nonempty interior, then the contact set is a
half-space, an ellipsoid, a paraboloid, or a cylinder over an ellipsoid or a paraboloid.
In this work we study the fully nonlinear obstacle problem for convex, uniformly elliptic,
and continuously differentiable operators. We prove that every nonzero global solution
with nonempty contact set is convex and invariant under translations in the directions of
the lineality space of the contact set and that, after restricting the solution to the
orthogonal complement of this space, one of three cases occurs: the solution is a
half-space solution, the contact set is compact, or the contact set has a single recession
direction. In the last two cases, the blow-down is unique and the rescalings converge to
it at an algebraic rate.
\end{abstract}

\clearpage
\tableofcontents
\clearpage

\section{Introduction}

In a free boundary problem, the region in which a partial differential equation
holds is a priori unknown and has to be determined together with the solution.
The obstacle problem is arguably the most extensively studied free boundary problem
(see \cite[Section~1]{ESW}) and, in the case of the Laplacian on the whole space
$\R^n$, $n\in\N=\{1,2,3,\dots\}$, it asks for functions $u\in C(\R^n,\R)$ which solve
\begin{equation}
\label{eq:laplace-obstacle}
\max\{-u,\Delta u-1\}=0\quad\text{in }\R^n.
\end{equation}
We refer to such a function $u$ as a global solution and to the set $u^{-1}(\{0\})$ as
its contact set. Outside the contact set the function $u$ solves $\Delta u=1$ and the
boundary of the contact set is the free boundary.

The obstacle problem models an elastic membrane laid over a concave obstacle (such as
a dome), $u$ being the height of the membrane above the obstacle and the contact set
the region where the membrane touches the obstacle
(cf.\ \cite[Section~1]{ESW} and \cite[Chapter~5]{FRRO}).
It also arises in optimal stopping, the contact set being the region in which it is
optimal to stop a random walk (Brownian motion), and optimal stopping problems appear,
for instance, in finance in the pricing of American options
(cf.\ \cite[Section~5.1 and Appendices~C and~D]{FRRO}).

The study of bounded contact sets goes back to Newton's \emph{no gravity in the cavity}
theorem, which, together with its extension by Laplace and Ivory, implies that every
solid ellipsoid is a contact set
(cf.\ \cite[Section~1.1]{EFW} and \cite[Section~1.1 and Appendix~A.1]{ESW}).
In the case $n\geq 2$, Eberle, Figalli, and Weiss~\cite[Theorem~1.1]{EFW} completed the
classification of the global solutions: if $u\neq0$ and the contact set has nonempty
interior, then the contact set is a half-space, an ellipsoid, a paraboloid, or a cylinder
over an ellipsoid or a paraboloid.

In this work we study the fully nonlinear obstacle problem obtained by replacing the
Laplacian $\Delta u=\tr(\Hess{u})$ in \eqref{eq:laplace-obstacle} with
$F(\Hess{u})$ for a convex, uniformly elliptic, and continuously differentiable
operator $F$ on the symmetric $n\times n$ matrices with $F(0)=0$
(see \cref{def:operator} below).
Obstacle problems with convex fully nonlinear operators arise in optimal stopping when,
in addition, the volatility of the random walk is controlled
(cf.\ \cite[Section~1]{DS} and \cite[Appendix~C]{FRRO}).
Such obstacle problems appear, for instance, in finance in the pricing of American
options under volatility uncertainty (cf.\ \cite[Sections~6 and~7]{LPS}) and in
economics in models of optimal experimentation (cf.\ \cite[Sections~2 and~3.1]{MS}).

\subsection{Main results: Global solutions of the fully nonlinear obstacle problem}
\label{subsec:main-result}

Global solutions arise as limits of magnifying rescalings of solutions of obstacle
problems around free boundary points (called blow-ups when the free boundary point is
fixed; cf.\ \cite[Section~5.4]{FRRO} and \cite[Chapter~5]{PSU}) and play a
vital role in the study of the regular part of the free boundary close to singularities
(cf.\ \cite[Section~1.1]{ESW} and \cite[Main Theorem]{ESW2}).
In this work we assume that the operator $F$ is merely continuously differentiable and
show that this already suffices for the description of the contact set in \cref{thm:structure}
below.
Since global solutions are, in general, not twice continuously differentiable and $F$
is fully nonlinear, we work with viscosity solutions (see \cref{cv:def-viscosity} below).
More precisely, for every operator $F$ as in \cref{def:operator} below we study the
viscosity solutions $u\in C(\R^n,\R)$ of
\begin{equation}
\label{eq:fn-obstacle}
\max\{-u,F(\Hess{u})-1\}=0\quad\text{in }\R^n.
\end{equation}
We also refer to such viscosity solutions as global solutions.

To describe the behavior of a solution $u$ at infinity, we employ blow-downs of $u$, that is, the
limits of the rescalings $x\mapsto R^{-2}u(Rx)$ along sequences of radii $R$ tending to
$\infty$. To describe the contact set $K=u^{-1}(\{0\})$ of such a solution we use its recession cone
$\rec(K)=\midcap_{t\in[0,\infty)}\{v\in\R^n\colon K+tv\subseteq K\}$, that is, the set of directions
in which $K$ extends to infinity, and its lineality space $L=\rec(K)\cap(-\rec(K))$, that is,
the set of directions in which $K$ is invariant under translations (cf., \eg,
\cite[Section~1.4]{Bertsekas}).

In the main result of this work, \cref{thm:structure} below (cf.\ \cite[Theorem~1.2]{CaoLi}), we prove that every nonzero
global solution $u$ with nonempty contact set $K$ is convex and invariant under
translations in the directions of the lineality space $L$ of $K$ and that, after restricting
$u$ to the orthogonal complement of $L$, exactly
one of the following three cases occurs: $u$ is a half-space solution (that is, $u$ is of
the form $x\mapsto(\max\{\ip{x-z,\eta},0\})^2$ for some $\eta,z\in\R^n$), $K$ is compact, or the orthogonal complement of $L$ has dimension at least two and
$K$ has a single recession direction. In the last two cases,
the blow-down is unique and the rescalings $x\mapsto R^{-2}u(Rx)$ converge to it at an
algebraic rate as $R\to\infty$. Moreover, the blow-down is a quadratic polynomial whose
Hessian is positive definite in the compact case and has the line spanned by the recession
direction as its kernel in the other case.

\begin{introresult}
\begin{athm}{theorem}{thm:structure}
  Let $n\in\N$,
  $\lambda\in(0,\infty)$, $\Lambda\in[\lambda,\infty)$
  and\footnote{Note that for all $n\in\N$ it holds that
    $\{A\in\R^{n\times n}\colon A^{\top}=A\}$ is an
    $\R$-Banach space.} let $\mathbb S=\{A\in\R^{n\times n}\colon A^{\top}=A\}$\dott \cfload[.]
  Then there exists $\delta\in(0,1)$ such that for all\footnote{Note that for all normed
    $\R$-vector spaces $V$ and $W$, all open $A\subseteq V$, and all
    $B\subseteq W$ it holds that $C^1(A,B)$ is the set of all
    continuously differentiable functions $f\colon A\to B$ from $A$ to $B$.} convex
  $F\in C^1(\mathbb S,\R)$, all $u\in C(\R^n,\R)\backslash\{0\}$,
  all $K\subseteq\R^n$, all $L\subseteq\R^n$,
  and all $\mathcal H\subseteq\R^n\times\R^n$
  with the property that for all $M,N\in\mathbb S$
  it holds\footnote{Note that for all
    \(n\in\mathbb N\) and all \(K\subseteq\R^n\) it holds that
    \(\rec(K)=(\midcap_{t\in[0,\infty)}\{v\in\R^n\colon K+tv\subseteq K\})\)
    (recession cone).} that $F(0)=0$,
  $K=u^{-1}(\{0\})\ne\emptyset$,
  $L=\rec(K)\cap(-{\rec(K)})$,
  \(\mathcal H=\{(\eta,z)\in\R^n\times\R^n\colon
  (\forall\,x\in\R^n\colon
  u(x)=(\max\{\ip{x-z,\eta},0\})^2)\}\), and
  \begin{eqn}[d]
    \llabel{ellipticity}
    \lambda\tr(N^2)\le F(M+N^2)-F(M)\le\Lambda\tr(N^2)
  \end{eqn}
  and with the property that $u$ is a \viscsol{} of
  $\max\{-u,F(\Hess{u})-1\}=0$ in $\R^n$
 the following statements hold \cfload:
  \begin{enumerate}[label=(\roman*),leftmargin=2.4em]
    \item \llabel{item1} It holds that $u$ is convex,
    that $u\in C^1(\R^n,\R)$,
    that $\nabla u$ is locally Lipschitz continuous,
    and that $\rec(K)=\{v\in\R^n\colon
      (\forall\,x\in\R^n\colon\ip{\grad{u}(x),v}\le0)\}$ \cfout.
    \item \llabel{item2} It holds for every $m\in\N$, $v\in C(\R^m,\R)$ and every linear\footnote{Note that for all $n\in\N$ and all $L\subseteq\R^n$ it holds that
      $L^\perp=\{x\in\R^n\colon(\forall\, y\in L\colon\ip{x,y}=0)\}$
      and note that for all $n\in\N$, $v\in\R^n$
      it holds that $v^\perp=\{v\}^\perp$ (orthogonal complements).} isometry
    $J\colon\R^m\to\R^n$ with $J(\R^m)=L^\perp$ and $v=u\circ J$
    that $v$ is a \viscsol{} of
    $\max\{-v,F(J\Hess{v}J^{\top})-1\}=0$ in $\R^m$ \cfout.
    \item \llabel{item4} Exactly one of the following statements holds:
    \begin{enumerate}[label=(\alph*),ref=\roman{enumi}(\alph*),leftmargin=2.4em]
      \item \llabel{item4a} It holds that \(\mathcal H\ne\emptyset\) \cfout.
      \item \llabel{item4b} There\footnote{Note that for all $n\in\N$,
      $A\in\R^{n\times n}$ it holds that $A\matge0$
      if and only if it holds for all $x\in\R^n$ that
      $x^{\top}Ax\ge0$.} exists $A\in F^{-1}(\{1\})$ with
    $A\matge0$ and $\ker(A)=\{v-w\colon v,w\in\rec(K)\}$
    such that for all $z\in K$ it holds that
    \(\sup_{x\in\R^n}((1+\abs{x})^{\delta-2}
    \abs{u(z+x)-\tfrac12x^{\top}Ax})<\infty\) \cfout.
    \end{enumerate}
    \item \llabel{item3} Exactly one of the following statements holds:
    \begin{enumerate}[label=(\alph*),ref=\roman{enumi}(\alph*),leftmargin=2.4em]
      \item \llabel{item3a} It holds that \(\mathcal H\ne\emptyset\) \cfout.
      \item \llabel{item3b} It holds that $\rec(K)=L$ and that $K\cap(L^\perp)$ is compact\cfout.
      \item \llabel{item3c} It holds\footnote{Note that for every
 \(\R\)-vector space \(V\) and every nonempty \(A\subseteq V\) it holds that
 \(\Span(A)=\{\sum_{i=1}^m\alpha_ix_i\colon m\in\mathbb N,
 \ \alpha_1,\alpha_2,\dots,\alpha_m\in\R,
 \ x_1,x_2,\dots,x_m\in A\}\).} that $n>1+\dim(\Span(L))$,
      that $u^{-1}((0,\infty))$ is connected, and that there exists $\nu\in L^\perp$
      such\footnote{Note that for all
        \(n\in\mathbb N\), \(v=(v_1,\dots,v_n)\in\R^n\) it holds that
        \(\abs{v}=(\sum_{i=1}^n\abs{v_i}^2)^{1/2}\) (standard norm).} that $\abs{\nu}=1$, \(\rec(K)=L\oplus[0,\infty)\nu\), and
      \(\forall\,x\in u^{-1}((0,\infty))\colon
      \ip{\grad{u}(x),\nu}<0\) \cfout.
    \end{enumerate}
  \end{enumerate}
\end{athm}
\end{introresult}

\Cref{thm:structure} is proved as \cref{thm:structure-restated} in \cref{sec:completion}
below. In the classification of Eberle, Figalli, and Weiss~\cite[Theorem~1.1]{EFW} for the
Laplacian and contact sets with nonempty interior, the three cases in \cref{thm:structure.item3} in \cref{thm:structure} above correspond
to the half-spaces, the ellipsoids, and the paraboloids; the directions of $L$ correspond
to the cylinders.

\Cref{thm:structure} above implies \cref{cor:sections} below, which describes the contact set
$K$ of every global solution $u$ which is irreducible, that is, not invariant under
translations in any nonzero direction, and whose contact set is not compact. In the case
$n\geq2$, \cref{cor:sections} is the counterpart of the paraboloids in
\cite[Theorem~1.1]{EFW}.

\begin{introresult}
\begin{athm}{corollary}{cor:sections}
  Let $n\in\N$,
  $\lambda\in(0,\infty)$, $\Lambda\in[\lambda,\infty)$,
  let $\mathbb S=\{A\in\R^{n\times n}\colon A^{\top}=A\}$,
  let $F\in C^1(\mathbb S,\R)$ be convex,
  assume for all $M,N\in\mathbb S$ that
  \begin{eqn}[d]
    \llabel{ellipticity}
    \lambda\tr(N^2)\le F(M+N^2)-F(M)\le\Lambda\tr(N^2),
  \end{eqn}
  assume $F(0)=0$, let $u\in C(\R^n,\R)$,
  let 
  $K=u^{-1}(\{0\})$, assume that $K$ is not compact,
  assume that $u$ is a \viscsol{} of
  $\max\{-u,F(\Hess{u})-1\}=0$ in $\R^n$,
  and assume 
  \begin{eqn}[d]
    \llabel{ass1}
    (\midcap_{x\in\R^n,\,t\in\R}
    \{v\in\R^n\colon u(x+tv)=u(x)\})
    =\{0\}\dott
  \end{eqn}
  \cfload[.]
  Then there exist $\nu\in\R^n$, $z\in K$ such that
  \begin{enumerate}[label=(\roman*),leftmargin=2.4em]
    \item \llabel{item1} it holds that
    $\rec(K)=[0,\infty)\nu$,
    \item \llabel{item2} it holds that
    $\ip{z,\nu}=\min_{x\in K}\ip{x,\nu}$,
    \item \llabel{item3} it holds for all $t\in\R$ that
    $\{x\in K\colon\ip{x,\nu}\le t\}$ and
    $\{y\in\nu^\perp\colon z+y+t\nu\in K\}$ are compact,
    \item \llabel{item4} it holds that
    $
      [0,\infty)\nu\subseteq(K-z)
      \subseteq\{x\in\R^n\colon\ip{x,\nu}\ge0\}$, and
    \item \llabel{item5} it holds for all $t\in(0,\infty)$ that there exist
    $y\in\nu^\perp$,
    $\varepsilon\in(0,\infty)$ such that
    $\{z+w+t\nu\colon w\in\nu^\perp,\ \abs{w-y}<\varepsilon\}
      \subseteq K$\dott
  \end{enumerate}
  \cfout[.]
\end{athm}
\end{introresult}

\Cref{cor:sections} is proved as \cref{cor:sections-restated} in \cref{sec:completion}
below. In \cref{sec:completion} we also show that, in dimensions $n\geq2$, the global
solutions whose contact sets are empty or have empty interior are quadratic polynomials
(see \cref{cor:null-contact,prop:positive} below).

\subsection{Literature review}
\label{subsec:literature}

In this subsection we review selected articles in the scientific literature that are
related to the findings of this work.

For the Laplacian, the regularity theory of the free boundary in the obstacle problem was
developed by Caffarelli, who showed that every blow-up at a free boundary point is either a
half-space solution, in which case the point is called regular, or a quadratic polynomial,
in which case the point is called singular (cf.\ \cite{Caffarelli1977},
\cite{Caffarelli1998}, and \cite[Section~5.4]{FRRO}). The classification of
global solutions with compact contact sets begins with Dive~\cite{Dive}, who showed in the
case $n=3$ that every compact contact set with nonempty interior is an ellipsoid. DiBenedetto and Friedman~\cite{DiBF} extended this result to higher dimensions
under a symmetry assumption. In the same year, Friedman and Sakai~\cite{FSa} removed this
assumption (cf.\ also \cite{EW} for a short proof). In the case $n=2$, Sakai~\cite{Sakai}
classified all global solutions by means of methods from complex analysis (cf.\ also
\cite{SW} for a proof without complex analysis). The classification of
Eberle, Figalli, and Weiss mentioned above was first conjectured by
Shahgholian~\cite[p.~70]{Sh92} (cf.\ also \cite[Conjecture~4.5]{KM96}). Eberle, Figalli,
and Weiss~\cite[Theorem~1.1]{EFW} proved this conjecture in all dimensions $n\geq2$ (cf.\
also \cite[Main Theorem]{ESW} for an earlier result under a codimension bound on the
zero set of the blow-down).
We refer to \cite[Section~1.2]{EFW} for a more detailed review of these classification
results.

For fully nonlinear operators, two crucial ingredients of these results, monotonicity
formulas and the Newtonian potential of the contact set, are not available (cf., \eg,
\cite[Section~1]{EY}). The regularity theory of
the free boundary in the fully nonlinear obstacle problem was initiated by Lee~\cite{Lee},
who obtained the optimal $C^{1,1}$ regularity of solutions and the $C^{1,\alpha}$ regularity,
for some $\alpha\in(0,1)$, of the free boundary near regular points (cf.\ \cite[Section~1]{AK} and \cite[Section~2.2]{SY}). Figalli and
Shahgholian~\cite[Theorem~1.2]{FS} obtained the optimal regularity for a general class of
free boundary problems and showed that a global solution is a half-space solution if its
contact set is uniformly thick in the sense of \cite[Proposition~3.2]{FS}. We refer, \eg, to \cite{AK}, \cite{IM},
\cite{RTL}, and \cite{SY} for further results on the fully nonlinear obstacle problem.

The classification of global solutions of the fully nonlinear obstacle problem has been
studied only recently. For convex operators of class $C^1$ and dimensions $n\geq3$, Eberle
and Yu~\cite[Theorem~1.1]{EY} parametrized the global solutions with nonempty compact
contact sets by a class of quadratic polynomials. Cao and
Li~\cite{CaoLi} showed, for convex operators of class $C^{1,\alpha}$ for some $\alpha\in(0,1]$,
that, unless a global solution with nonempty free boundary is invariant under translations in some direction, its contact set is either a
point, a compact convex set with nonempty interior, a half-line (in the case $n=1$), or an
unbounded set with a single recession direction (cf.\ \cite[Theorem~1.2]{CaoLi}). They also
extended the parametrization of Eberle and Yu to the case $n=2$, in which a logarithmic
term is added to the quadratic polynomials (cf.\ \cite[Theorem~1.3 and
Remark~1.4]{CaoLi}). To the best of our knowledge, \cref{thm:structure} is the first result
in the scientific literature that describes the structure of all nonzero global solutions
with nonempty contact sets for operators of class $C^1$ (cf.\ \cite[Theorem~1.2]{CaoLi}). It is also the first result that establishes, for
nonlinear operators, an algebraic rate for the convergence of the rescalings
$x\mapsto R^{-2}u(Rx)$ to the blow-down in the case of a single recession direction (cf.\
\cite[Lemma~3.3 and Proposition~3.4]{EFW} and \cite[Proposition~7.3]{SW} for the Laplacian).

\subsection{Structure of this article}
\label{subsec:structure}

The remainder of this article is organized as follows. In \cref{cv:sec-regularity} we
recall the concepts and results on uniformly elliptic operators and viscosity
solutions on which our analysis is based and establish the regularity of global solutions with nonempty contact sets that we use
throughout this work. We show that the gradient of such a solution is Lipschitz
continuous, that the solution grows at most quadratically away from its contact set, and
that it has locally H\"older continuous second derivatives where it is positive (see
\cref{cv:global-bound} below); thereby, we essentially prove the regularity statements in
\cref{thm:structure.item1} in \cref{thm:structure} above. These facts are essentially known
(cf., \eg, \cite{Lee}, \cite[Proposition~2.3]{EY}, and \cite[Sections~2.1 and~2.2]{SY}).

In \cref{cv:sec-convexity} we prove that global solutions with nonempty contact sets are
convex (see \cref{thm:convexity} below); thereby, we prove the convexity statement in
\cref{thm:structure.item1} in \cref{thm:structure} above. This result is essentially due to
Lee and Shahgholian~\cite[Theorem~1.4]{LS}, who assume, in addition, that the operator is
homogeneous of degree one (cf.\ \cite[Section~5]{CKS} and \cite[Theorem~5.1]{PSU} for the Laplacian). Our proof follows their argument, whose key step is that second directional derivatives of the solution are supersolutions of the linearized equation; we prove this step by means of second difference quotients (see \cref{cv:curvature} below).

In \cref{geo:section} we show, for every nonzero global solution with nonempty contact set, that the recession cone of the
contact set consists of the directions in which the solution is nonincreasing (see
\cref{geo:monotonicity} below; cf.\ \cite[Lemma~4.3 and Lemma~4.4]{CaoLi}). Moreover, we show that the
restriction of the solution to the orthogonal complement of the lineality space is a
global solution, in possibly fewer variables, of an obstacle problem of the same kind and has a
contact set whose recession cone contains no lines (see
\cref{geo:splitting} below); thereby, we essentially prove \cref{thm:structure.item2} and
the description of the recession cone in \cref{thm:structure.item1} in \cref{thm:structure}
above. Finally, we deduce from a result of Figalli and
Shahgholian~\cite[Proposition~3.2]{FS} that every nonzero global solution with nonempty contact set is a half-space solution if the
recession cone has nonempty interior (see \cref{geo:halfspace} below) and show that otherwise every blow-down is a quadratic polynomial (see \cref{geo:blowdowns} below).

Sections~\labelcref{geo:derivative-section}, \labelcref{cl:recession-reduction},
and~\labelcref{cl:selection} contain the main new arguments of this work. In
\cref{geo:derivative-section} we prove a sign criterion: if the recession cone of the
contact set spans a subspace of dimension at most $n-2$, $z$ is a point of the contact set,
and the derivative $\partial_eu$ of the solution $u$ in a direction $e\in\R^n$ satisfies
$\sup_{x\in\R^n,\,\abs{x-z}<R}\abs{\partial_eu(x)}\le CR^{\beta}$ for some $C\in(0,\infty)$,
$\beta\in(-\infty,1)$, and arbitrarily large $R$, then $\partial_eu$ does not change sign
(see \cref{geo:subcritical} below). For the Laplacian, this role is played by the
monotonicity formula of Alt, Caffarelli, and Friedman~\cite[Lemma~5.1]{ACF} (cf.\
\cite[Lemma~2.12]{EFW}).

In
\cref{cl:recession-reduction} we prove that if the recession cone of the contact set is
nonzero, contains no lines, and has empty interior, then it is a single ray, that is, the
contact set has a single recession direction (see \cref{cl:ray-cone} below); thereby,
together with \cref{geo:halfspace} below, we essentially prove the three cases in
\cref{thm:structure.item3} in \cref{thm:structure} above. This result has essentially been
established by Cao and Li~\cite[Theorem~4.8]{CaoLi} for operators of class $C^{1,\alpha}$
(cf.\ \cite[Section~3]{ESW} for the Laplacian). We provide a different proof based on the
uniqueness of positive harmonic functions outside a convex cone under a boundary condition on the cone (cf.\ \cite[Theorem~1.1]{AnconaCones}); this uniqueness implies that, after zooming out, the
directional derivatives of the solution in the directions of the span of the recession cone
become multiples of a single positive one, and convexity forces these multiples to vanish
unless the cone is a ray.

In \cref{cl:selection}, which contains the main contribution of this work, we prove, in dimensions
$n\geq2$, for global solutions whose contact sets have a single recession direction, that the blow-down is unique, that
the rescalings converge to it at an algebraic rate, and that the kernel of its Hessian is
the line spanned by the recession direction (see \cref{cl:ray-rate} and \cref{cl:kernel-line}
below). For the Laplacian, the uniqueness of the blow-down and the one-dimensional kernel of its
Hessian are known (cf.\ \cite[Proposition~3.1 and Lemma~B.1]{ESW}). The proof we provide proceeds in three steps. First, we show that the derivative of the solution
along the recession direction grows at most like $\abs{x}^{3/4}$ (see \cref{cl:ray-growth}
below). Second, we consider the restriction $f$ of the solution to a hyperplane which is
orthogonal to the recession direction and passes through a point of the contact set. Since the derivative along
the recession direction grows slowly, $f$ almost solves the equation in the remaining $n-1$
variables: it holds that $\abs{F(\Hess{f}(y))-1}\le C(1+\abs{y})^{-\gamma}$ for some
$C\in(0,\infty)$, $\gamma\in(0,1)$, and almost every $y$, where $\Hess{f}(y)$ is extended to an
$n\times n$ matrix by zeros in the row and the column of the recession direction (see
\cref{cl:slice} below). An approximation lemma shows that convex
functions which have Lipschitz continuous gradients and satisfy such an estimate approach a quadratic polynomial at an algebraic rate
(see \cref{cl:approximate-Liouville} below); this yields the uniqueness of the blow-down and
the convergence rate. Third, in dimensions $n\geq3$, the sign criterion of
\cref{geo:derivative-section} shows that the kernel of the Hessian of the blow-down is
the line spanned by the recession direction.

In \cref{sec:completion} we show, again by means of the
approximation lemma and the sign criterion, that for global solutions with nonempty compact contact
sets the blow-down is unique, its Hessian is positive definite, and the rescalings
converge to it at an algebraic rate (see \cref{prop:compact-limit} below; cf.\
\cite[Theorem~1.3]{CaoLi}, \cite[Theorem~1.1]{EY}, and \cite[Theorem~1.16]{LZ}). Moreover, we
prove \cref{thm:structure,cor:sections} above (see \cref{thm:structure-restated} and
\cref{cor:sections-restated} below), give a more detailed version of \cref{thm:structure}
(see \cref{thm:structure-full} below), and determine the global solutions whose contact
sets are empty or have empty interior (see \cref{cor:null-contact,prop:positive} below).

\section{Regularity of global solutions}\label{cv:sec-regularity}

In this section we establish the regularity of global solutions which we use throughout
this work. In \cref{cv:sub-operators,cv:sub-viscosity} we recall the concepts and results
on uniformly elliptic operators and viscosity solutions on which our analysis is based. In
the main result of this section, \cref{cv:global-bound} below, we show that, in dimensions
$n\geq2$, every global solution with nonempty contact set has a Lipschitz continuous
gradient, grows at most quadratically away from its contact set, and has locally H\"older
continuous second derivatives where it is positive; thereby, we essentially prove the regularity
statements in \cref{thm:structure.item1} in \cref{thm:structure} above.

\subsection{Uniformly elliptic operators and Pucci operators}\label{cv:sub-operators}

In this subsection we fix the notation for symmetric and diagonal matrices (cf., \eg,
\cite[Definition~8.2.1]{JKW} for the latter), recall the properties of uniformly elliptic operators which
we use, and introduce the class of operators considered in this work (see \cref{def:operator}
below).

\begin{athm}{definition}{cv:def-symmetric}[Symmetric matrices]
  Let $n\in\N$\dott \cfload[.]
  \cfconsiderloaded{cv:def-symmetric}
  Then we denote by $\Sn{n}$ the set given by
  \begin{eqn}[d]
    \llabel{eq1}
    \Sn{n}=\{A\in\R^{n\times n}\colon A^{\top}=A\}\dott
  \end{eqn}
  \cfout[.]
\end{athm}

\begin{athm}{definition}{cv:def-diag}[Diagonal matrices]
\cfconsiderloaded{cv:def-diag}
We denote by
\(\diag\colon\bigcup_{n\in\mathbb N}\R^n\to\bigcup_{n\in\mathbb N}\Sn{n}\)
the function which satisfies for all \(n\in\mathbb N\),
\(x=(x_1,\dots,x_n)\in\R^n\) that
\begin{equation}\llabel{entries}
 \diag(x)=
 \begin{pmatrix}
  x_1&0&\cdots&0\\
  0&x_2&\cdots&0\\
  \vdots&\vdots&\ddots&\vdots\\
  0&0&\cdots&x_n
 \end{pmatrix}
 \in\Sn{n}\ifnocf.
\end{equation}
\cfout[.]
\end{athm}

\begin{athm}{lemma}{cv:pucci-existence}[Existence and uniqueness of the Pucci operators]
Let \(\lambda,\mu\in(0,\infty)\).
Then there exists a unique
\(\Phi\colon\bigcup_{n\in\mathbb N}\Sn{n}\to\R\)
such that for all \(n\in\mathbb N\), \(e=(e_1,\dots,e_n)\in\R^n\) and
all orthogonal \(O\in\R^{n\times n}\) it holds that
\begin{equation}\llabel{spectral}
 \Phi(O\diag(e)O^{\top})
 =\textstyle\sum_{i=1}^n
 (\lambda\max\{e_i,0\}-\mu\max\{-e_i,0\})\ifnocf.
\end{equation}
\cfout[.]
\end{athm}

\begin{aproof}
\argument{
 the spectral theorem for real symmetric matrices;
}{
 that for all \(n\in\mathbb N\), \(M\in\Sn{n}\) there exist
 \(e_M=(e_{M,1},\dots,e_{M,n})\in\R^n\) and an orthogonal
 \(O_M\in\R^{n\times n}\) which satisfies that
 \begin{equation}\llabel{diagonalization}
  M=O_M\diag(e_M)(O_M)^{\top}\dott
 \end{equation}
}
\startnewargseq
\argument{
 \lref{diagonalization};
}{
 that for all \(n\in\mathbb N\), \(M\in\Sn{n}\),
 \(f=(f_1,\dots,f_n)\in\R^n\), \(t\in\R\)
 and all orthogonal \(P\in\R^{n\times n}\) with
 \(M=P\diag(f)P^{\top}\) it holds\footnote{Note that for all
 \(n\in\mathbb N\) it holds that \(\mathbb I_n\in\R^{n\times n}\)
 is the identity matrix.} that
 \begin{equation}\llabel{characteristic}
  \begin{aligned}
   \textstyle\prod_{i=1}^n(t-e_{M,i})
   &=\det(O_M(t\mathbb I_n-\diag(e_M))(O_M)^{\top})\\
   &=\det(t\mathbb I_n-M)
   =\det(P(t\mathbb I_n-\diag(f))P^{\top})
   =\textstyle\prod_{i=1}^n(t-f_i)\dott
  \end{aligned}
 \end{equation}
}
\argument{
 \lref{characteristic};
}{
 that \llabel{matching}for all \(n\in\mathbb N\), \(M\in\Sn{n}\),
 \(f=(f_1,\dots,f_n)\in\R^n\)
 and all orthogonal \(P\in\R^{n\times n}\) with
 \(M=P\diag(f)P^{\top}\) there exists a bijection
 \(\sigma\colon\{1,\dots,n\}\to\{1,\dots,n\}\) such that for all
 \(i\in\{1,\dots,n\}\) it holds that \(e_{M,i}=f_{\sigma(i)}\)\dott
}
\argument{
 \lref{matching};
}{
 that for all \(n\in\mathbb N\), \(M\in\Sn{n}\),
 \(f=(f_1,\dots,f_n)\in\R^n\)
 and all orthogonal \(P\in\R^{n\times n}\) with
 \(M=P\diag(f)P^{\top}\) it holds that
 \begin{equation}\llabel{independence}
  \textstyle\sum_{i=1}^n
  (\lambda\max\{e_{M,i},0\}-\mu\max\{-e_{M,i},0\})
  =\textstyle\sum_{i=1}^n
  (\lambda\max\{f_i,0\}-\mu\max\{-f_i,0\})\dott
 \end{equation}
}
\argument{
 \lref{diagonalization};
 \lref{independence};
}{\lref{spectral}\dott
}
\end{aproof}

In the next \cref{cv:def-pucci} we recall the concept of the Pucci operators
using \cref{cv:pucci-existence} above; cf., \eg, \cite[Section~2.2]{CC}.
\begin{athm}{definition}{cv:def-pucci}[Pucci operators]
\cfconsiderloaded{cv:def-pucci}
Let \(\lambda_{-1},\lambda_1\in(0,\infty)\), \(s\in\{-1,1\}\).
Then we denote by
\(\mathcal M^s_{\lambda_{-1},\lambda_1}\colon\bigcup_{n\in\mathbb N}\Sn{n}\to\R\)
the function which satisfies for all \(n\in\mathbb N\), \(e=(e_1,\dots,e_n)\in\R^n\) and
all orthogonal \(O\in\R^{n\times n}\) that
\begin{equation}\llabel{formula}
 \mathcal M^s_{\lambda_{-1},\lambda_1}(O\diag(e)O^{\top})
 =\textstyle\sum_{i=1}^n
 (\lambda_s\max\{e_i,0\}-\lambda_{-s}\max\{-e_i,0\})\ifnocf.
\end{equation}
\cfout[.]
\end{athm}

\begin{athm}{lemma}{cv:pucci-infsup}
Let \(n\in\mathbb N\), \(\lambda_{-1},\lambda_1\in(0,\infty)\),
\(s\in\{-1,1\}\), \(M\in\Sn{n}\) satisfy
\(\lambda_{-1}\le\lambda_1\)\dott \cfload[.]
Then\footnote{Note that for all \(n\in\N\),
\(A,B\in\R^{n\times n}\) it holds that \(A\matge B\) if and only if
\((\forall\,x\in\R^n\colon x^{\top}(A-B)x\ge0)\), and that
\(A\matgt B\) if and only if
\((\forall\,x\in\R^n\backslash\{0\}\colon x^{\top}(A-B)x>0)\).}
\cfadd{cv:def-pucci}
\begin{equation}\llabel{formula}
 \mathcal M^s_{\lambda_{-1},\lambda_1}(M)
 =s\sup\{s\tr(AM)\colon A\in\Sn{n},\
 \lambda_1\mathbb I_n\matge A\matge\lambda_{-1}\mathbb I_n\}\ifnocf.
\end{equation}
\cfout[.]
\end{athm}

\begin{aproof}
\argument{
 \cite[(2.4) and (2.5)]{CC};
}{
 \lref{formula}\dott
}
\end{aproof}

In the next \cref{cv:def-unif-elliptic} we recall the concept of uniform ellipticity
(cf., \eg, \cite[Definition~4.4]{FRRO}).

\begin{athm}{definition}{cv:def-unif-elliptic}[Uniform ellipticity]
\cfconsiderloaded{cv:def-unif-elliptic}
Let \(n\in\mathbb N\), \(\lambda,\Lambda\in(0,\infty)\) and let
\(F\colon\Sn{n}\to\R\) be a function \cfload.
Then we say that \(F\) is \unifell{\lambda}{\Lambda} if and only if it holds
for all \(M,N\in\Sn{n}\) that
\begin{equation}\llabel{condition}
 \lambda\tr(N^2)\le F(M+N^2)-F(M)\le\Lambda\tr(N^2)\ifnocf.
\end{equation}
\cfout[.]
\end{athm}

\begin{athm}{definition}{def:operator}[The operator class]
Let $n\in\N$, $\lambda,\Lambda\in(0,\infty)$.
Then we say that
$F\in C^1(\Sn{n},\R)$ is a normalized convex uniformly elliptic operator
with constants $\lambda,\Lambda$ if and only if
\begin{enumerate}[label=(\roman*)]
 \item it holds that $F$ is convex,
 \item it holds that $F(0)=0$, and
 \item it holds that $F$ is \unifell{\lambda}{\Lambda}.
\end{enumerate}
\cfout
\end{athm}

\begin{athm}{lemma}{cv:pucci-bounds}
Let \(n\in\mathbb N\), \(\lambda,\Lambda\in(0,\infty)\),
\(M,N\in\Sn{n}\) and let \(F\colon\Sn{n}\to\R\) be
\unifell{\lambda}{\Lambda}\dott \cfload[.]
Then
\begin{enumerate}[label=(\roman*)]
 \item\llabel{item-difference} it holds that
 \(\PucciM(M-N)\le F(M)-F(N)\le\PucciP(M-N)\) and
 \item\llabel{item-gradient} if \(F\in C^1(\Sn{n},\R)\), then
 \(\Lambda\mathbb I_n\matge\grad{F}(M)\matge\lambda\mathbb I_n\)
\end{enumerate}
\cfout[.]
\end{athm}

\begin{aproof}
\argument{
 the spectral theorem for real symmetric matrices;
}{
 that there exist \(e=(e_1,\dots,e_n)\in\R^n\),
 \(O\in\R^{n\times n}\), \(P,Q\in\Sn{n}\) which satisfy that
 \begin{equation}\llabel{decomp}
  O^{\top}O=\mathbb I_n,\quad M-N=O\diag(e)O^{\top},\quad
  P=O\diag\bigl(\sqrt{\max\{e_1,0\}},\dots,
                 \sqrt{\max\{e_n,0\}}\bigr)O^{\top},
 \end{equation}
 \begin{equation}\llabel{negative-root}
  \text{and}\qquad Q=O\diag\bigl(\sqrt{\max\{-e_1,0\}},\dots,
                 \sqrt{\max\{-e_n,0\}}\bigr)O^{\top}\dott
 \end{equation}
}
\startnewargseq
\argument{
 \lref{decomp};
 \lref{negative-root};
}{
 that
 \begin{equation}\llabel{common-base}
  M=(N-Q^2)+P^2,\quad
  \PucciM(M-N)=\lambda\tr(P^2)-\Lambda\tr(Q^2),
 \end{equation}
 \begin{equation}\llabel{pucci-upper}
  \text{and}\qquad\PucciP(M-N)=\Lambda\tr(P^2)-\lambda\tr(Q^2)\dott
 \end{equation}
}
\argument{
 the assumption that \(F\) is \unifell{\lambda}{\Lambda};
 \lref{common-base};
 the fact that \(P,Q,N-Q^2\in\Sn{n}\);
}{
 that
 \begin{equation}\llabel{positive-increment}
  \lambda\tr(P^2)\le F(M)-F(N-Q^2)\le\Lambda\tr(P^2)
 \end{equation}
 \begin{equation}\llabel{negative-increment}
  \text{and}\qquad\lambda\tr(Q^2)\le F(N)-F(N-Q^2)\le\Lambda\tr(Q^2)\dott
 \end{equation}
}
\argument{
 \lref{common-base};
 \lref{pucci-upper};
 \lref{positive-increment};
 \lref{negative-increment};
}{
 that
 \begin{equation}\llabel{diff}
  \begin{aligned}
   \PucciM(M-N)
   &\le \bigl(F(M)-F(N-Q^2)\bigr)-\bigl(F(N)-F(N-Q^2)\bigr)\\
   &=F(M)-F(N)\le\PucciP(M-N)\dott
  \end{aligned}
 \end{equation}
}
To prove \lref{item-gradient}, assume \(F\in C^1(\Sn{n},\R)\) \cfload.
\startnewargseq
\argument{
 the assumption that \(F\) is \unifell{\lambda}{\Lambda};
 the assumption that \(F\in C^1(\Sn{n},\R)\);
}{
 that for all \(\xi\in\R^n\) it holds that
 \begin{equation}\llabel{rank-one}
  \lambda\abs{\xi}^2
  \le\lim_{t\searrow0}\frac{F(M+t\xi\xi^{\top})-F(M)}{t}
  =\ip{\grad{F}(M)\xi,\xi}\le\Lambda\abs{\xi}^2\dott
 \end{equation}
}
\argument{
 \lref{rank-one};
}{
 \lref{item-gradient}\dott
}
\end{aproof}

\subsection{Viscosity solutions and interior estimates}\label{cv:sub-viscosity}

In the next \cref{cv:def-viscosity} we recall the concept of viscosity solutions
(cf.\ \cite{CL83} and \cite[Definition~2.2]{CIL}), which allows merely continuous
functions to be solutions of fully nonlinear equations of second order such as
\eqref{eq:fn-obstacle} above and which is stable under locally uniform convergence, that is, the
convergence in which blow-ups and blow-downs are taken (cf.\ \cite[Section~6]{CIL}).

\begin{athm}{definition}{cv:def-viscosity}[Viscosity solutions]
 Let $d\in\N$,
  let $U\subseteq\R^d$ be open,
  let $B\subseteq\R$,
  let $\mathcal A\subseteq\R^{d\times d}$ satisfy
  $\{M\in\R^{d\times d}\colon M^{\top}=M\}\subseteq\mathcal A$,
  let $F\colon U\times B\times\mathcal A\to\R$ be a function,
  and let $u\in C(U,B)$\dott \cfload[.]
  \cfconsiderloaded{cv:def-viscosity}
  Then
  \begin{enumerate}[label=(\roman*)]
    \item we say that $u$ is a \viscsuper{} of
    $F(x,u,\Hess{u})=0$ in $U$
    if and only if for all
    $x\in U$, $\phi\in C^2(U,\R)$ with the property that
    $u-\phi$ has a local minimum at $x$ we have that
    \begin{eqn}[d]
      \llabel{super}
      F(x,u(x),\Hess{\phi}(x))\le0,
    \end{eqn}
    \item we say that $u$ is a \viscsub{} of
    $F(x,u,\Hess{u})=0$ in $U$
    if and only if for all
    $x\in U$, $\phi\in C^2(U,\R)$ with the property that
    $u-\phi$ has a local maximum at $x$ we have that
    \begin{eqn}[d]
      \llabel{sub}
      F(x,u(x),\Hess{\phi}(x))\ge0,
    \end{eqn}
    and
    \item we say that $u$ is a \viscsol{} of
    $F(x,u,\Hess{u})=0$ in $U$ if and only if $u$ is
    a \viscsuper{} and a \viscsub{} of
    $F(x,u,\Hess{u})=0$ in $U$\dott
  \end{enumerate}
  \cfout[.]
\end{athm}

In the next \cref{cv:harnack} we recall the Harnack inequality for the Pucci
operators (cf.\ \cite[Theorem~4.3]{CC}).
\begin{athm}{lemma}{cv:harnack}[Harnack inequality]
Let \(n\in\mathbb N\backslash\{1\}\), \(\lambda,\Lambda\in(0,\infty)\).
Then there exists \(\mathfrak{C}\in(0,\infty)\) such that for all
\(v\in C((-\frac12,\frac12)^n,[0,\infty))\) with the property that \(v\) is a
\viscsuper{} of \(\PucciM(\Hess{v})-1=0\) in \((-\frac12,\frac12)^n\) and a
\viscsub{} of \(\PucciP(\Hess{v})+1=0\) in \((-\frac12,\frac12)^n\) we have that
\begin{equation}\llabel{harnack}
 \textstyle
 \sup_{x\in(-\frac14,\frac14)^n}v(x)
 \le\mathfrak{C}\Bigl(1+\inf_{x\in(-\frac14,\frac14)^n}v(x)\Bigr)\ifnocf.
\end{equation}
\cfout[.]
\end{athm}

\begin{aproof}
In the following let \(\lambda_0,\Lambda_0\in(0,\infty)\) satisfy
\(\lambda_0=\min\{\lambda,\Lambda\}\) and
\(\Lambda_0=\max\{\lambda,\Lambda\}\) \cfload.
\startnewargseq
\argument{
 the fact that \(\lambda_0\le\lambda\le\Lambda_0\) and
 \(\lambda_0\le\Lambda\le\Lambda_0\);
}{
 that for all \(M\in\Sn{n}\) it holds that
 \begin{equation}\llabel{ordered-pucci}
  \mathcal M^{-1}_{\lambda_0,\Lambda_0}(M)\le\PucciM(M)
  \qquad\text{and}\qquad
  \PucciP(M)\le\mathcal M^{1}_{\lambda_0,\Lambda_0}(M)\dott
 \end{equation}
}
\argument{
 \lref{ordered-pucci};
 \cite[Theorem~4.3]{CC} (applied with
 \(\lambda\curvearrowleft\lambda_0\), \(\Lambda\curvearrowleft\Lambda_0\)
 in the notation of \cite[Theorem~4.3]{CC});
}{
 \lref{harnack}\dott
}
\end{aproof}

\begin{athm}{definition}{cv:def-ball}[Open balls]
\cfconsiderloaded{cv:def-ball}
Let \(n\in\mathbb N\), \(r\in(0,\infty)\), \(x\in\R^n\) \cfload.
Then we denote by \(\ball{r}{x}\) the set given by
\(\{y\in\R^n\colon\abs{y-x}<r\}\) \cfout.
\end{athm}

\begin{athm}{lemma}{cv:visc-transform}
Let \(n\in\mathbb N\), \(a,b\in(0,\infty)\), \(z\in\R^n\), let
\(U\subseteq\R^n\) and \(V\subseteq\R^n\) be open,
assume \(\{z+by\colon y\in V\}\subseteq U\),
let \(F\colon U\times\R\times\Sn{n}\to\R\) and
\(\mathbf{F}\colon V\times\R\times\Sn{n}\to\R\) be functions, and let \(u\in C(U,\R)\),
\(v\in C(V,\R)\) satisfy for all \(y\in V\) that \(v(y)=au(z+by)\) \cfload.
Then
\begin{enumerate}[label=(\roman*),leftmargin=2.4em]
 \item\llabel{item-sub} if \(u\) is a \viscsub{} of \(F(x,u,\Hess{u})=0\) in
 \(U\) and it holds for all \(y\in V\), \(X\in\Sn{n}\) with
 \(F(z+by,u(z+by),X)\ge0\) that \(\mathbf{F}(y,v(y),ab^2X)\ge0\), then \(v\) is
 a \viscsub{} of \(\mathbf{F}(y,v,\Hess{v})=0\) in \(V\) and
 \item\llabel{item-super} if \(u\) is a \viscsuper{} of \(F(x,u,\Hess{u})=0\)
 in \(U\) and it holds for all \(y\in V\), \(X\in\Sn{n}\) with
 \(F(z+by,u(z+by),X)\le0\) that \(\mathbf{F}(y,v(y),ab^2X)\le0\), then \(v\) is
 a \viscsuper{} of \(\mathbf{F}(y,v,\Hess{v})=0\) in \(V\)
\end{enumerate}
\cfout[.]
\end{athm}

\begin{aproof}
\argument{
 the assumption that \(V\) is open;
 the assumption that \(\{z+by\colon y\in V\}\subseteq U\);
 the fact that for all \(x\in\R^n\),
 \(r\in(0,\infty)\) there exists
 \(\chi\in C^2(\R^n,\R)\) such that for all \(y\in\ball{r}{x}\) it holds that
 \(\chi(y)=1\) and that for all \(y\in\R^n\backslash\ball{2r}{x}\) it holds that
 \(\chi(y)=0\);
}{
 that for all \(y\in V\), \(\psi\in C^2(V,\R)\) there exist
 \(r\in(0,\infty)\), \(\phi\in C^2(U,\R)\) such that
 \(\ball{r}{z+by}\subseteq\{z+bw\colon w\in V\}\) and that for all
 \(x\in\ball{r}{z+by}\) it holds that
 \begin{equation}\llabel{cutoff}
  \phi(x)=a^{-1}\psi(b^{-1}(x-z))\dott
 \end{equation}
}
\argument{
 \lref{cutoff};
 the assumption that for all \(y\in V\) it holds that \(v(y)=au(z+by)\);
}{
 that for all \(y\in V\), \(\psi\in C^2(V,\R)\) there exists
 \(\phi\in C^2(U,\R)\) such that
 \begin{enumerate}[label=(\Roman*)]
  \item\llabel{contact-max} if \(v-\psi\) has a local maximum at \(y\),
  then \(u-\phi\) has a local maximum at \(z+by\),
  \item\llabel{contact-min} if \(v-\psi\) has a local minimum at \(y\),
  then \(u-\phi\) has a local minimum at \(z+by\), and
  \item\llabel{hessian} it holds that
  \(ab^2\Hess{\phi}(z+by)=\Hess{\psi}(y)\)\dott
 \end{enumerate}
}

In the following we prove \lref{item-sub}.
To prove \lref{item-sub}, let \(y\in V\) and \(\psi\in C^2(V,\R)\),
assume that \(v-\psi\) has a local maximum at \(y\), assume that
\(u\) is a \viscsub{} of \(F(x,u,\Hess{u})=0\) in \(U\), and assume
for all \(w\in V\), \(X\in\Sn{n}\) with
\(F(z+bw,u(z+bw),X)\ge0\) that
\begin{equation}\llabel{sub-transfer}
 \mathbf{F}(w,v(w),ab^2X)\ge0\ifnocf.
\end{equation}
\cfload[.]
\startnewargseq
\argument{
 \lref{contact-max};
 \lref{hessian};
 the assumption that \(v-\psi\) has a local maximum at \(y\);
}{
 that there exists \(\phi\in C^2(U,\R)\) such that
 \(u-\phi\) has a local maximum at \(z+by\) and that
 \begin{equation}\llabel{sub-test}
  ab^2\Hess{\phi}(z+by)=\Hess{\psi}(y)\dott
 \end{equation}
}
\argument{
 \lref{sub-test};
 the assumption that \(u\) is a \viscsub{} of
 \(F(x,u,\Hess{u})=0\) in \(U\);
 the assumption that for all \(w\in V\), \(X\in\Sn{n}\) with
 \(F(z+bw,u(z+bw),X)\ge0\) it holds that
 \(\mathbf{F}(w,v(w),ab^2X)\ge0\);
}{
 that
 \begin{equation}\llabel{sub-inequalities}
  F(z+by,u(z+by),\Hess{\phi}(z+by))\ge0
  \qquad\text{and}\qquad
  \mathbf{F}(y,v(y),\Hess{\psi}(y))\ge0\dott
 \end{equation}
}
\argument{
 \lref{sub-inequalities};
 the fact that \(y\in V\), \(\psi\in C^2(V,\R)\) were arbitrary;
}{
 \lref{item-sub}\dott
}

In the following we prove \lref{item-super}.
To prove \lref{item-super}, let \(y\in V\) and \(\psi\in C^2(V,\R)\),
assume that \(v-\psi\) has a local minimum at \(y\), assume that
\(u\) is a \viscsuper{} of \(F(x,u,\Hess{u})=0\) in \(U\), and assume
for all \(w\in V\), \(X\in\Sn{n}\) with
\(F(z+bw,u(z+bw),X)\le0\) that
\begin{equation}\llabel{super-transfer}
 \mathbf{F}(w,v(w),ab^2X)\le0\ifnocf.
\end{equation}
\cfload[.]
\startnewargseq
\argument{
 \lref{contact-min};
 \lref{hessian};
 the assumption that \(v-\psi\) has a local minimum at \(y\);
}{
 that there exists \(\phi\in C^2(U,\R)\) such that
 \(u-\phi\) has a local minimum at \(z+by\) and that
 \begin{equation}\llabel{super-test}
  ab^2\Hess{\phi}(z+by)=\Hess{\psi}(y)\dott
 \end{equation}
}
\argument{
 \lref{super-test};
 the assumption that \(u\) is a \viscsuper{} of
 \(F(x,u,\Hess{u})=0\) in \(U\);
 the assumption that for all \(w\in V\), \(X\in\Sn{n}\) with
 \(F(z+bw,u(z+bw),X)\le0\) it holds that
 \(\mathbf{F}(w,v(w),ab^2X)\le0\);
}{
 that
 \begin{equation}\llabel{super-inequalities}
  F(z+by,u(z+by),\Hess{\phi}(z+by))\le0
  \qquad\text{and}\qquad
  \mathbf{F}(y,v(y),\Hess{\psi}(y))\le0\dott
 \end{equation}
}
\argument{
 \lref{super-inequalities};
 the fact that \(y\in V\) and \(\psi\in C^2(V,\R)\) were arbitrary;
}{
 \lref{item-super}\dott
}
\end{aproof}

In the next \cref{cv:interior-EK} we recall the interior Evans--Krylov estimate for
viscosity solutions of convex uniformly elliptic equations (cf.\ \cite[Theorem~6.6]{CC}).
\begin{athm}{lemma}{cv:interior-EK}[Interior Evans--Krylov estimate]
Let \(n\in\mathbb N\backslash\{1\}\), \(\lambda,\Lambda\in(0,\infty)\).
Then there exist \(\alpha\in(0,1)\), \(\mathfrak{C}\in(0,\infty)\) such that for every
convex \(G\colon\Sn{n}\to\R\) and every bounded
\(u\in C(\ball{1}{0},\R)\) with the property that \(G\) is
\unifell{\lambda}{\Lambda} and with the property that \(u\) is a \viscsol{}
of \(G(\Hess{u})=0\) in \(\ball{1}{0}\) we have\footnote{Note that
for all \(n\in\mathbb N\), \(A\in\R^{n\times n}\) it holds that
\(\norm{A}=\sup\{\abs{Av}\colon v\in\R^n,\ \abs{v}\le1\}\).} that
\begin{enumerate}[label=(\roman*),leftmargin=2.4em]
 \item\llabel{regularity} it holds that \(u|_{\ball{1/2}{0}}\in C^2(\ball{1/2}{0},\R)\) and
 \item\llabel{bounds} it holds for all \(x,y\in \ball{1/2}{0}\) that
 \begin{align}
  \textstyle\max\{\abs{\grad{u}(x)},\opnorm{\Hess{u}(x)}\}
  &\textstyle\le\mathfrak{C}\bigl(\abs{G(0)}+\sup_{z\in \ball{1}{0}}\abs{u(z)}\bigr)
  \llabel{hessian}\\
  \text{and}\qquad\textstyle\opnorm{\Hess{u}(x)-\Hess{u}(y)}
  &\textstyle\le\mathfrak{C}\bigl(\abs{G(0)}+\sup_{z\in \ball{1}{0}}\abs{u(z)}\bigr)
  \abs{x-y}^\alpha\ifnocf.
  \llabel{hoelder}
 \end{align}
\end{enumerate}
\cfout[.]
\end{athm}

\begin{aproof}
In our proof of \lref{regularity,bounds} we distinguish between the case \(\lambda>\Lambda\) and the case
\(\lambda\le\Lambda\).
We first prove \lref{regularity,bounds} in the case
\begin{equation}\llabel{case-reversed}
 \lambda>\Lambda\ifnocf.
\end{equation}
\cfload[.]
\startnewargseq
\argument{
 \lref{case-reversed};
}{
 that \llabel{empty-operator-class}there exists no \(G\colon\Sn{n}\to\R\) such that
 \(G\) is \unifell{\lambda}{\Lambda}\dott
}
 This completes our proof of \lref{regularity,bounds} in the case \(\lambda>\Lambda\)\dott

We now prove \lref{regularity,bounds} in the case
\begin{equation}\llabel{case-ordered}
 \lambda\le\Lambda\ifnocf.
\end{equation}
\cfload[.]
In the following for every \(G\colon\Sn{n}\to\R\) let
\(H_G\colon\Sn{n}\to\R\) satisfy for all \(M\in\Sn{n}\) that
\begin{equation}\llabel{H}
 H_G(M)=-G(-M)\ifnocf.
\end{equation}
\cfload[.]
\startnewargseq
\argument{
 \lref{H};
 the fact that for all \(N\in\Sn{n}\) it holds that
 \(\opnorm{N^2}\le\tr(N^2)\le n\opnorm{N^2}\);
}{
 that for every \(G\colon\Sn{n}\to\R\) and all \(M,N\in\Sn{n}\)
 with the property that \(G\) is \unifell{\lambda}{\Lambda} it holds that
 \begin{equation}\llabel{ellipticity}
  \lambda\opnorm{N^2}\le H_G(M+N^2)-H_G(M)\le n\Lambda\opnorm{N^2}\dott
 \end{equation}
}
\argument{
 \lref{H};
}{
 that for every \(G\colon\Sn{n}\to\R\) and every
 \(u\in C(\ball{1}{0},\R)\) with the property that \(u\) is a \viscsol{}
 of \(G(\Hess{u})=0\) in \(\ball{1}{0}\) we have that \(-u\) is a \viscsol{} of
 \begin{equation}\llabel{visc}
  H_G(\Hess{(-u)})=0
 \end{equation}
 in $\ball{1}{0}$\dott
}
\argument{
 \lref{H};
}{
 that \llabel{concave}for every convex \(G\colon\Sn{n}\to\R\) it holds that
 \(H_G\) is concave\dott
}
\argument{
 \lref{concave};
 \lref{case-ordered};
 \lref{H};
 \lref{ellipticity};
 \lref{visc};
 \cite[Theorem~6.6]{CC};
}{
 \lref{regularity,bounds}\dott
 }
  This completes our proof of \lref{regularity,bounds} in the case \(\lambda\le\Lambda\)\dott
\end{aproof}

\subsection{Quadratic growth and Lipschitz continuity of the gradient}\label{cv:sub-regularity}

In this subsection we prove the main result of this section, \cref{cv:global-bound} below.
The idea of its proof is the following: for every point $z$ of the contact set and every $\rho\in(0,\infty)$, the rescaled function $y\mapsto\rho^{-2}u(z+\rho y)$ is again a nonnegative solution of the obstacle problem, satisfies inequalities involving the Pucci operators (see \cref{cv:obstacle-pucci} below), and vanishes at $0$. Hence, the Harnack inequality bounds it near $0$ by a constant which does not depend on $\rho$; this yields the quadratic growth, and the Evans--Krylov estimate, applied on balls in the set where the solution is positive, then bounds the second derivatives.
\begin{athm}{definition}{cv:def-holder-loc}[Locally H\"older continuous derivatives]
\cfconsiderloaded{cv:def-holder-loc}
Let \(n,k\in\mathbb N\), \(\alpha\in(0,1]\) and let \(U\subseteq\R^n\) be open.
Then we denote by \(\Cloc{k,\alpha}{U}\) the set which satisfies
\begin{equation}\llabel{set}
 \begin{split}
  \Cloc{k,\alpha}{U}&=\Bigl\{v\in C^k(U,\R)\colon
   \Bigl(\forall\,x\in U,\,i_1,i_2,\dots,i_k\in\{1,2,\dots,n\}\colon
   \Bigl(\exists\,r,c\in(0,\infty)\colon\\
  &\quad\bigl[(\ball{r}{x}\subseteq U)\land\bigl(\forall\,y=(y_1,y_2,\dots,y_n),\,
   z=(z_1,z_2,\dots,z_n)\in\ball{r}{x}\colon\\
  &\quad\abs{(\partial_{y_{i_1}}\partial_{y_{i_2}}\ldots\partial_{y_{i_k}}v)(y)
   -(\partial_{z_{i_1}}\partial_{z_{i_2}}\ldots\partial_{z_{i_k}}v)(z)}
   \le c\abs{y-z}^\alpha\bigr)\bigr]\Bigr)\Bigr)\Bigr\}\ifnocf.
 \end{split}
\end{equation}
\cfout[.]
\end{athm}

\begin{athm}{lemma}{cv:obstacle-pucci}
Let \(n\in\mathbb N\), \(\lambda,\Lambda\in(0,\infty)\), let \(U\subseteq\R^n\)
be open, let \(F\colon\Sn{n}\to\R\) be \unifell{\lambda}{\Lambda}, assume
\(F(0)=0\), and let \(u\in C(U,\R)\) be a \viscsol{} of
\(\max\{-u,F(\Hess{u})-1\}=0\) in \(U\) \cfload.
Then
\begin{enumerate}[label=(\roman*),leftmargin=2.4em]
 \item\llabel{item-nonneg} it holds for all \(x\in U\) that \(u(x)\ge0\),
 \item\llabel{item-super} it holds that \(u\) is a \viscsuper{} of
 \(\PucciM(\Hess{u})-1=0\) in \(U\), and
 \item\llabel{item-sub} it holds that \(u\) is a \viscsub{} of
 \(\PucciP(\Hess{u})=0\) in \(U\).
\end{enumerate}
\cfout[.]
\end{athm}

\begin{aproof}
\argument{
 the assumption that \(u\) is continuous;
}{
 that \llabel{test}for all \(x\in U\), \(r\in(0,\infty)\) there exist
 \(y\in U\cap\ball{r}{x}\), \(\phi\in C^2(U,\R)\) such that \(u-\phi\) has a
 local minimum at \(y\)\dott
}
\argument{
 \lref{test};
 the assumption that \(u\) is a \viscsol{} of \(\max\{-u,F(\Hess{u})-1\}=0\) in \(U\);
 the fact that \(u\) is continuous;
}{
 \lref{item-nonneg}\dott
}
\startnewargseq
\argument{
 \cref{cv:pucci-bounds};
 the assumption that \(F(0)=0\);
}{
 that for all \(M\in\Sn{n}\) it holds that
 \begin{equation}\llabel{pucci-F}
  \PucciM(M)\le F(M)\le\PucciP(M)\dott
 \end{equation}
}

In the following we prove \lref{item-super}.
To prove \lref{item-super}, let \(x\in U\), \(\phi\in C^2(U,\R)\)
and assume that \(u-\phi\) has a local minimum at \(x\) \cfload.
\startnewargseq
\argument{
 the assumption that \(u\) is a \viscsol{} of \(\max\{-u,F(\Hess{u})-1\}=0\) in \(U\);
 the assumption that \(u-\phi\) has a local minimum at \(x\);
}{
 that
 \begin{equation}\llabel{super-obstacle}
  \max\{-u(x),F(\Hess{\phi}(x))-1\}\le0\dott
 \end{equation}
}
\argument{
 \lref{pucci-F};
 \lref{super-obstacle};
}{
 that
 \begin{equation}\llabel{super-bound}
  \PucciM(\Hess{\phi}(x))\le F(\Hess{\phi}(x))\le1\dott
 \end{equation}
}
\argument{
 \lref{super-bound};
 the fact that \(x\in U\), \(\phi\in C^2(U,\R)\) were arbitrary;
}{
 \lref{item-super}\dott
}

In the following we prove \lref{item-sub}.
To prove \lref{item-sub}, let \(x\in U\), \(\phi\in C^2(U,\R)\)
and assume that \(u-\phi\) has a local maximum at \(x\) \cfload.
\startnewargseq
\argument{
 the assumption that \(u\) is a \viscsol{} of \(\max\{-u,F(\Hess{u})-1\}=0\) in \(U\);
 the assumption that \(u-\phi\) has a local maximum at \(x\);
}{
 that
 \begin{equation}\llabel{sub-obstacle}
  \max\{-u(x),F(\Hess{\phi}(x))-1\}\ge0\dott
 \end{equation}
}
\argument{
 \lref{pucci-F};
 \lref{sub-obstacle};
}{
 that if \(u(x)>0\), then
 \begin{equation}\llabel{sub-positive}
  1\le F(\Hess{\phi}(x))\le\PucciP(\Hess{\phi}(x))\dott
 \end{equation}
}
\argument{
 \lref{item-nonneg};
 the assumption that \(U\) is open;
 the assumption that \(u-\phi\) has a local maximum at \(x\);
}{
 that if \(u(x)=0\), then there exists \(r\in(0,\infty)\) such that
 \(\ball{r}{x}\subseteq U\) and that for all \(y\in\ball{r}{x}\) it holds that
 \begin{equation}\llabel{sub-contact}
  \phi(y)-\phi(x)\ge u(y)-u(x)=u(y)\ge0\dott
 \end{equation}
}
\argument{
 \lref{sub-contact};
}{
 that \llabel{sub-minimum}if \(u(x)=0\), then \(\phi\) has a local minimum
 at \(x\)\dott
}
\argument{
 \lref{sub-minimum};
 the fact that for all \(x\in U\), \(\phi\in C^2(U,\R)\) with the property that
 \(\phi\) has a local minimum at \(x\) we have that \(\Hess{\phi}(x)\matge0\);
}{
 that if \(u(x)=0\), then it holds that \(\Hess{\phi}(x)\matge0\) and
 \begin{equation}\llabel{sub-zero}
  \PucciP(\Hess{\phi}(x))=\Lambda\tr(\Hess{\phi}(x))\ge0\dott
 \end{equation}
}
\argument{
 \lref{item-nonneg};
 \lref{sub-positive};
 \lref{sub-zero};
}{
 that \llabel{sub-bound}\(\PucciP(\Hess{\phi}(x))\ge0\)\dott
}
\argument{
 \lref{sub-bound};
 the fact that \(x\in U\), \(\phi\in C^2(U,\R)\) were arbitrary;
}{
 \lref{item-sub}\dott
}
\end{aproof}

\begin{athm}{lemma}{cv:gradient-lipschitz}
Let \(n\in\mathbb N\), \(L\in[0,\infty)\), let \(K\subseteq\R^n\) be closed, let
\(u\in C^1(\R^n,\R)\) satisfy \(u|_{\R^n\backslash K}\in C^2(\R^n\backslash K,\R)\),
assume for all \(x\in\R^n\backslash K\) that \(\opnorm{\Hess{u}(x)}\le L\), and assume
for all \(x\in K\) that \(\grad{u}(x)=0\) \cfload.
Then it holds for all \(x,y\in\R^n\) that
\begin{equation}\llabel{lipschitz}
 \abs{\grad{u}(x)-\grad{u}(y)}\le L\abs{x-y}.
\end{equation}
\end{athm}

\begin{aproof}
\argument{
 the assumption that \(u\in C^1(\R^n,\R)\);
 the assumption that \(u|_{\R^n\backslash K}\in C^2(\R^n\backslash K,\R)\);
 the assumption that for all \(x\in\R^n\backslash K\) it holds that \(\opnorm{\Hess{u}(x)}\le L\);
 the fundamental theorem of calculus;
}{
 that for all \(x,y\in\R^n\) with
 \(\{x+s(y-x)\colon s\in[0,1)\}\subseteq\R^n\backslash K\) it holds that
 \begin{equation}\llabel{off-K}
  \abs{\grad{u}(x)-\grad{u}(y)}\le L\abs{x-y}\dott
 \end{equation}
}
\argument{
 \lref{off-K};
 the assumption that \(K\) is closed;
 the assumption that for all \(x\in K\) it holds that \(\grad{u}(x)=0\);
}{
 that for all \(x\in\R^n\), \(y\in K\) it holds that
 \begin{equation}\llabel{grad}
  \abs{\grad{u}(x)}\le L\abs{x-y}\dott
 \end{equation}
}
\argument{
 \lref{grad};
}{
 that for all \(x,y\in\R^n\), \(s\in[0,1]\) with \(x+s(y-x)\in K\) it holds that
 \begin{equation}\llabel{through-K}
  \abs{\grad{u}(x)-\grad{u}(y)}\le\abs{\grad{u}(x)}+\abs{\grad{u}(y)}\le Ls\abs{x-y}+L(1-s)\abs{x-y}
  =L\abs{x-y}\dott
 \end{equation}
}
\argument{
 \lref{through-K};
 \lref{off-K};
}{
 \lref{lipschitz}\dott
}
\end{aproof}

\begin{athm}{lemma}{cv:global-bound}
Let \(n\in\mathbb N\backslash\{1\}\), \(\lambda,\Lambda\in(0,\infty)\).
Then there exist \(\alpha\in(0,1)\), \(\mathfrak{C}\in(0,\infty)\) such that
for every convex \(F\colon\Sn{n}\to\R\) and every \(u\in C(\R^n,\R)\)
with \(F(0)=0\) and \(u^{-1}(\{0\})\ne\emptyset\),
with the property that \(F\) is \unifell{\lambda}{\Lambda}, and with the
property that \(u\) is a \viscsol{} of \(\max\{-u,F(\Hess{u})-1\}=0\) in
\(\R^n\) we have that
\begin{enumerate}[label=(\roman*),leftmargin=2.4em]
 \item\llabel{item-lip} it holds for all \(x,y\in\R^n\) that
 \(u\in C^1(\R^n,\R)\) and \(\abs{\grad{u}(x)-\grad{u}(y)}\le\mathfrak{C}\abs{x-y}\),
 \item\llabel{item-hess} there exists a Lebesgue-measurable \(N\subseteq\R^n\)
 with Lebesgue measure zero such that for all \(x\in\R^n\backslash N\) it holds
 that \(\grad{u}\) is differentiable at \(x\) and that \(\opnorm{\Hess{u}(x)}\le\mathfrak{C}\),
 \item\llabel{item-growth} it holds for all \(x,z\in\R^n\) with \(u(z)=0\) that
 \(\grad{u}(z)=0\), \(\abs{\grad{u}(x)}\le\mathfrak{C}\abs{x-z}\), and
 \(0\le u(x)\le2^{-1}\mathfrak{C}\abs{x-z}^2\), and
 \item\llabel{item-holder} it holds that
 \(u|_{u^{-1}((0,\infty))}\in\Cloc{2,\alpha}{u^{-1}((0,\infty))}\).
\end{enumerate}
\cfout[.]
\end{athm}

\begin{aproof}
In our proof of items~\labelcref{\loc.item-lip}, \labelcref{\loc.item-hess},
\labelcref{\loc.item-growth}, and~\labelcref{\loc.item-holder} we distinguish
between the case \(\lambda>\Lambda\) and the case \(\lambda\le\Lambda\).
We first prove items~\labelcref{\loc.item-lip}, \labelcref{\loc.item-hess},
\labelcref{\loc.item-growth}, and~\labelcref{\loc.item-holder} in the case
\begin{equation}\llabel{case-reversed}
 \lambda>\Lambda\ifnocf.
\end{equation}
\cfload[.]
\startnewargseq
\argument{
 \lref{case-reversed};
}{
 that \llabel{empty-operator-class}there exists no \(F\colon\Sn{n}\to\R\) such that
 \(F\) is \unifell{\lambda}{\Lambda}\dott
}
This completes our proof of items~\labelcref{\loc.item-lip},
\labelcref{\loc.item-hess}, \labelcref{\loc.item-growth},
and~\labelcref{\loc.item-holder} in the case \(\lambda>\Lambda\)\dott
We now prove items~\labelcref{\loc.item-lip}, \labelcref{\loc.item-hess},
\labelcref{\loc.item-growth}, and~\labelcref{\loc.item-holder} in the case
\begin{equation}\llabel{case-ordered}
 \lambda\le\Lambda\ifnocf.
\end{equation}
\cfload[.]
In the following let \(\mathcal S\) satisfy
\begin{equation}\llabel{S}
 \mathcal S=\left\{(F,u)\in C(\Sn{n},\R)\times C(\R^n,\R)\colon
 \left[
 \begin{array}{l}
  (F\text{ is convex})\wedge(F(0)=0)
  \wedge(u^{-1}(\{0\})\ne\emptyset)\\
  {}\wedge(F\text{ is \unifell{\lambda}{\Lambda}})\\
  {}\wedge(u\text{ is a \viscsol{} of}\\
  \quad\max\{-u,F(\Hess{u})-1\}=0\text{ in }\R^n)
 \end{array}
 \right]
 \right\},
\end{equation}
for every \(u\in C(\R^n,\R)\) let \(\Omega_u=\{x\in\R^n\colon u(x)>0\}\),
for every \(u\in C(\R^n,\R)\), \(z\in\R^n\), \(\rho\in(0,\infty)\) let
\(v_{u,z,\rho}\colon(-\frac12,\frac12)^n\to\R\) satisfy for all
\(y\in(-\frac12,\frac12)^n\) that
\begin{equation}\llabel{v}
 v_{u,z,\rho}(y)=(4\rho)^{-2}u(z+4\rho y),
\end{equation}
and for every \(u\in C(\R^n,\R)\), \(x\in\Omega_u\) with
\(u^{-1}(\{0\})\ne\emptyset\) let \(d_{u,x}\in(0,\infty)\) satisfy
\(d_{u,x}=\inf\{\abs{x-z}\colon z\in\R^n,\ u(z)=0\}\) and let
\(w_{u,x}\colon\ball{1}{0}\to\R\) satisfy for all
\(y\in\ball{1}{0}\) that
\begin{equation}\llabel{w}
 w_{u,x}(y)=(d_{u,x})^{-2}u(x+d_{u,x}y)\ifnocf.
\end{equation}
\cfload[.]
\startnewargseq
\argument{
 \lref{S};
 \cref{cv:obstacle-pucci};
}{
 that for all \((F,u)\in\mathcal S\), \(x\in\R^n\) it holds that
 \begin{equation}\llabel{nonneg}
  u(x)\ge0\dott
 \end{equation}
}
\argument{
 \lref{S};
 \lref{v};
 \lref{nonneg};
}{
 that for all \((F,u)\in\mathcal S\), \(z\in\R^n\), \(\rho\in(0,\infty)\)
 with \(u(z)=0\) it holds that
 \(\bigl((-\frac12,\frac12)^n\ni y\mapsto v_{u,z,\rho}(y)\in[0,\infty)\bigr)
 \in C((-\frac12,\frac12)^n,[0,\infty))\) and 
 \begin{equation}\llabel{v-basic}
  v_{u,z,\rho}(0)=(4\rho)^{-2}u(z)=0\dott
 \end{equation}
}
\argument{
 \lref{S};
 \cref{cv:obstacle-pucci};
}{
 that \llabel{u-pucci}for all \((F,u)\in\mathcal S\) it holds that \(u\) is a \viscsuper{} of
 \(\PucciM(\Hess{u})-1=0\) in \(\R^n\) and a \viscsub{} of
 \(\PucciP(\Hess{u})=0\) in \(\R^n\)\dott
}
\argument{
 \lref{u-pucci};
 \lref{v};
 \cref{cv:visc-transform} (applied for every \((F,u)\in\mathcal S\),
 \(z\in\R^n\), \(\rho\in(0,\infty)\) with \(a\curvearrowleft(4\rho)^{-2}\),
 \(b\curvearrowleft4\rho\), \(U\curvearrowleft\R^n\),
 \(V\curvearrowleft(-\frac12,\frac12)^n\), \(v\curvearrowleft v_{u,z,\rho}\) in the notation of \cref{cv:visc-transform});
}{
 that for all \((F,u)\in\mathcal S\), \(z\in\R^n\), \(\rho\in(0,\infty)\)
 it holds that \(v_{u,z,\rho}\) is a \viscsuper{} of
 \(\PucciM(\Hess{v_{u,z,\rho}})-1=0\) in \((-\frac12,\frac12)^n\) and a
 \viscsub{} of
 \begin{equation}\llabel{v-pucci}
  \PucciP(\Hess{v_{u,z,\rho}})=0
 \end{equation}
 in \((-\tfrac12,\tfrac12)^n\)\dott
}
\argument{
 \lref{v-pucci};
}{
 that for all \((F,u)\in\mathcal S\), \(z\in\R^n\), \(\rho\in(0,\infty)\)
 it holds that \(v_{u,z,\rho}\) is a \viscsub{} of
 \begin{equation}\llabel{v-visc}
  \PucciP(\Hess{v_{u,z,\rho}})+1=0
 \end{equation}
 in \((-\tfrac12,\tfrac12)^n\)\dott
}
\argument{
 \lref{v};
 \lref{v-basic};
 \lref{v-pucci};
 \lref{v-visc};
 \cref{cv:harnack} (applied for every \((F,u)\in\mathcal S\),
 \(z\in\{x\in\R^n\colon u(x)=0\}\), \(\rho\in(0,\infty)\) with
 \(v\curvearrowleft((-\frac12,\frac12)^n\ni y\mapsto
 v_{u,z,\rho}(y)\in[0,\infty))\) in the notation of \cref{cv:harnack});
}{
 that there exists \(\mathbf{C}\in(0,\infty)\) which satisfies for all
 \((F,u)\in\mathcal S\), \(z\in\R^n\), \(\rho\in(0,\infty)\),
 \(x\in\ball{\rho}{z}\) with \(u(z)=0\) that
 \begin{equation}\llabel{growth}
  \begin{aligned}
   u(x)&\textstyle=(4\rho)^2v_{u,z,\rho}\bigl(\frac{x-z}{4\rho}\bigr)
   \le16\rho^2\sup_{y\in(-\frac14,\frac14)^n}v_{u,z,\rho}(y)\\
   &\textstyle\le\mathbf{C}\rho^2\bigl(1+\inf_{y\in(-\frac14,\frac14)^n}v_{u,z,\rho}(y)\bigr)
   =\mathbf{C}\rho^2\dott
  \end{aligned}
 \end{equation}
}
\startnewargseq
\argument{ 
 \lref{nonneg};
 \lref{growth};
}{
 that for all \((F,u)\in\mathcal S\), \(z\in\R^n\) with \(u(z)=0\) it holds
 that \(u\) is differentiable at \(z\) and that
 \begin{equation}\llabel{D-zero}
  \grad{u}(z)=0\dott
 \end{equation}
}
\argument{
 \lref{S};
 \lref{w};
 \lref{nonneg};
 \lref{growth};
 the fact that for all \(u\in C(\R^n,\R)\) it holds that \(u^{-1}(\{0\})\)
 is closed;
}{
 that for all \((F,u)\in\mathcal S\), \(x\in\Omega_u\), \(y\in\ball{1}{0}\) it
 holds that
 \begin{equation}\llabel{w-bound}
  0\le w_{u,x}(y)\le4\mathbf{C}\dott
 \end{equation}
}
\argument{
 \lref{S};
 \lref{w};
 \lref{nonneg};
 \cref{cv:visc-transform};
 the fact that for all \((F,u)\in\mathcal S\), \(x\in\Omega_u\) it holds that
 \(\ball{d_{u,x}}{x}\subseteq\Omega_u\);
}{
 that \llabel{w-visc}for all \((F,u)\in\mathcal S\), \(x\in\Omega_u\) it holds that
 \(w_{u,x}\) is a \viscsol{} of \(F(\Hess{w_{u,x}})-1=0\) in
 \(\ball{1}{0}\)\dott
}
\argument{
 \lref{w-visc};
 \lref{w-bound};
 \cref{cv:interior-EK};
 the fact that for all \((F,u)\in\mathcal S\) it holds that
 \(\Sn{n}\ni M\mapsto F(M)-1\in\R\) is convex and \unifell{\lambda}{\Lambda}
 and that \(F(0)-1=-1\);
}{
 that there exist \(\alpha\in(0,1)\), \(\mathfrak{C}\in(0,\infty)\) which satisfy for
 all \((F,u)\in\mathcal S\), \(x\in\Omega_u\), \(y,z\in\ball{1/2}{0}\) that
 \begin{gather}
  w_{u,x}|_{\ball{1/2}{0}}\in C^2(\ball{1/2}{0},\R),\qquad
  \abs{\grad{w_{u,x}}(y)}\le\mathfrak{C},\qquad
  \opnorm{\Hess{w_{u,x}}(y)}\le\mathfrak{C},\llabel{w-reg}\\
  \text{and}\qquad\opnorm{\Hess{w_{u,x}}(y)-\Hess{w_{u,x}}(z)}
  \le\mathfrak{C}\abs{y-z}^\alpha\dott\llabel{w-holder}
 \end{gather}
}
\startnewargseq
\argument{
 \lref{w};
 \lref{w-reg};
 \lref{w-holder};
}{
 that for all \((F,u)\in\mathcal S\), \(x\in\Omega_u\),
 \(y,z\in\ball{d_{u,x}/2}{x}\) it holds that
 \begin{gather}
  u|_{\Omega_u}\in C^2(\Omega_u,\R),\qquad
  \abs{\grad{u}(x)}\le\mathfrak{C}d_{u,x},\qquad
  \opnorm{\Hess{u}(x)}\le\mathfrak{C},\llabel{u-reg}\\
  \text{and}\qquad\opnorm{\Hess{u}(y)-\Hess{u}(z)}
  \le\mathfrak{C}(d_{u,x})^{-\alpha}\abs{y-z}^\alpha\dott\llabel{u-holder}
 \end{gather}
}
\argument{
 \lref{u-reg};
 \lref{u-holder};
 the fact that for all \((F,u)\in\mathcal S\), \(x\in\Omega_u\) it holds
 that \(\ball{d_{u,x}/2}{x}\subseteq\Omega_u\);
}{
 that for all \((F,u)\in\mathcal S\) it holds that
 \begin{equation}\llabel{u-loc}
  u|_{\Omega_u}\in\Cloc{2,\alpha}{\Omega_u}\dott
 \end{equation}
}
\argument{
 \lref{D-zero};
 \lref{u-reg};
}{
 that for all \((F,u)\in\mathcal S\), \(x,z\in\R^n\) with \(u(z)=0\) it
 holds that \(u\) is differentiable at \(x\) and
 \begin{equation}\llabel{grad-bound}
  \abs{\grad{u}(x)}\le\mathfrak{C}\abs{x-z}\dott
 \end{equation}
}
\argument{
 \lref{nonneg};
 \lref{D-zero};
 \lref{u-reg};
 \lref{grad-bound};
}{
 that for all \((F,u)\in\mathcal S\) it holds that
 \begin{equation}\llabel{C1}
  u\in C^1(\R^n,\R)\dott
 \end{equation}
}
\argument{
 \lref{nonneg};
 \lref{D-zero};
 \lref{u-reg};
 \lref{C1};
 \cref{cv:gradient-lipschitz};
 the fact that for all \(u\in C(\R^n,\R)\) it holds that \(u^{-1}(\{0\})\)
 is closed;
}{
 that for all \((F,u)\in\mathcal S\), \(x,y\in\R^n\) it holds that
 \begin{equation}\llabel{lip}
  \abs{\grad{u}(x)-\grad{u}(y)}\le\mathfrak{C}\abs{x-y}\dott
 \end{equation}
}
\argument{
 \lref{grad-bound};
 \lref{C1};
 the fundamental theorem of calculus;
}{
 that for all \((F,u)\in\mathcal S\), \(x,z\in\R^n\) with \(u(z)=0\) it
 holds that
 \begin{equation}\llabel{quadratic}
  u(x)=\int_0^1 \ip{\grad{u}(z+s(x-z)),x-z}\,\mathrm{d}s
  \le\int_0^1 \mathfrak{C}s\abs{x-z}^2\,\mathrm{d}s
  =\frac{\mathfrak{C}\abs{x-z}^2}{2}\dott
 \end{equation}
}
\argument{
 \lref{case-ordered};
 \lref{S};
 \lref{nonneg};
 \lref{D-zero};
 \lref{u-loc};
 \lref{grad-bound};
 \lref{C1};
 \lref{lip};
 \lref{quadratic};
 Rademacher's theorem (cf., \eg, \cite[Theorem~3.2]{EG});
}{ items~\labelcref{\loc.item-lip}, \labelcref{\loc.item-hess},
 \labelcref{\loc.item-growth}, and~\labelcref{\loc.item-holder}\dott
}
This completes our proof of items~\labelcref{\loc.item-lip},
\labelcref{\loc.item-hess}, \labelcref{\loc.item-growth},
and~\labelcref{\loc.item-holder} in the case \(\lambda\le\Lambda\)\dott
\end{aproof}

\subsection{Satisfying the equation almost everywhere}\label{cv:sub-ae}

In this subsection we show that global solutions satisfy the equation almost everywhere and
that their Hessians vanish almost everywhere on the contact set (see
\cref{cv:strong-equation} below). Conversely, we show that functions with locally Lipschitz
continuous gradients which satisfy an equation almost everywhere are viscosity solutions
(see \cref{cv:strong-viscosity} below).

\begin{athm}{lemma}{cv:zero-Hessian}
Let \(n\in\mathbb N\), \(u\in C^1(\R^n,[0,\infty))\).
Then
\begin{enumerate}[label=(\roman*),leftmargin=2.4em]
 \item\llabel{item-grad} it holds for all \(z\in\R^n\) with \(u(z)=0\) that
 \(\grad{u}(z)=0\) and
 \item\llabel{item-hess} there exists a Lebesgue-measurable \(N\subseteq\R^n\)
 with Lebesgue measure zero such that for all \(z\in u^{-1}(\{0\})\cap(\R^n\backslash N)\)
 with the property that \(\grad{u}\) is differentiable at \(z\) we have that \(\Hess{u}(z)=0\).
\end{enumerate}
\end{athm}

\begin{aproof}
Throughout this proof let \(\mathcal L\) be the Lebesgue \(\sigma\)-algebra
on \(\R^n\), let \(\mu\colon\mathcal L\to[0,\infty]\) be the Lebesgue measure
on \(\R^n\), let \(E\subseteq\R^n\) satisfy
\begin{equation}\llabel{E}
 E=\{z\in\R^n\colon (u(z)=0)\wedge(\grad{u}\text{ is differentiable at }z)
 \wedge(\Hess{u}(z)\ne0)\},
\end{equation}
and for every \(z\in E\) let \(\Gamma_z\subseteq\R^n\) satisfy
\begin{equation}\llabel{Gamma}
 \Gamma_z=\{h\in\R^n\backslash\{0\}\colon
 \abs{\Hess{u}(z)h}>\tfrac12\opnorm{\Hess{u}(z)}\abs{h}\}\ifnocf.
\end{equation}
\cfload[.]
\startnewargseq
\argument{
 the assumption that \(u\in C^1(\R^n,[0,\infty))\);
}{
 that for all \(z\in\R^n\) with \(u(z)=0\) it holds that
 \begin{equation}\llabel{grad-zero}
  \grad{u}(z)=0\dott
 \end{equation}
}
\argument{
 \lref{E};
 \lref{Gamma};
 the fact that for all \(A\in\R^{n\times n}\) it holds that
 \(\opnorm{A}=\sup_{h\in\ball{1}{0}}\abs{Ah}\);
}{
 that for all \(z\in E\), \(s\in(0,\infty)\) it holds that
 \(\Gamma_z\cap\ball{1}{0}\) is nonempty and open and that
 \begin{equation}\llabel{cone}
  \Gamma_z\cap\ball{s}{0}=\{sh\colon h\in\Gamma_z\cap\ball{1}{0}\}\dott
 \end{equation}
}
\argument{
 \lref{cone};
}{
 that for all \(z\in E\), \(s\in(0,\infty)\) it holds that
 \begin{equation}\llabel{scaling}
  \mu\bigl(\{z+h\colon h\in\Gamma_z\cap\ball{s}{0}\}\bigr)
  =s^n\mu(\Gamma_z\cap\ball{1}{0})>0
  \qquad\text{and}\qquad
  \mu(\ball{s}{z})=s^n\mu(\ball{1}{0})\dott
 \end{equation}
}
\argument{
 \lref{E};
 \lref{grad-zero};
}{
 that for all \(z\in E\) there exists \(r\in(0,\infty)\) such that for
 all \(h\in\ball{r}{0}\) it holds that
 \begin{equation}\llabel{taylor}
  \abs{\grad{u}(z+h)-\Hess{u}(z)h}\le\tfrac14\opnorm{\Hess{u}(z)}\abs{h}\dott
 \end{equation}
}
\argument{
 \lref{E};
 \lref{Gamma};
 \lref{grad-zero};
 \lref{taylor};
}{
 that for all \(z\in E\) there exists \(r\in(0,\infty)\) such that for all
 \(h\in\Gamma_z\cap\ball{r}{0}\) it holds that
 \begin{equation}\llabel{off-zero}
  \begin{aligned}
   \textstyle\abs{\grad{u}(z+h)}
   \ge\abs{\Hess{u}(z)h}-\frac 14\opnorm{\Hess{u}(z)}\abs{h}
   >\frac 14\opnorm{\Hess{u}(z)}\abs{h}>0
   \quad\text{and}\quad u(z+h)\ne0\dott
  \end{aligned}
 \end{equation}
}
\argument{
 \lref{off-zero};
 \lref{scaling};
}{
 that for all \(z\in E\) there exists \(r\in(0,\infty)\) such that for all
 \(s\in(0,r)\) it holds that
 \begin{equation}\llabel{density-bound}
  \begin{split}
   \mu\bigl(\ball{s}{z}\cap u^{-1}(\{0\})\bigr)
   &\le\mu(\ball{s}{z})
   -\mu\bigl(\{z+h\colon h\in\Gamma_z\cap\ball{s}{0}\}\bigr)\\
   &=\biggl(1-\frac{\mu(\Gamma_z\cap\ball{1}{0})}{\mu(\ball{1}{0})}\biggr)
   \mu(\ball{s}{z})\dott
  \end{split}
 \end{equation}
}
\argument{
 \lref{density-bound};
 \lref{scaling};
}{
 that for all \(z\in E\) it holds that
 \begin{equation}\llabel{no-density}
  \limsup_{s\searrow0}
  \frac{\mu(\ball{s}{z}\cap u^{-1}(\{0\}))}{\mu(\ball{s}{z})}
  \le1-\frac{\mu(\Gamma_z\cap\ball{1}{0})}{\mu(\ball{1}{0})}<1\dott
 \end{equation}
}
\argument{
 \lref{no-density};
 \lref{E};
 the fact that \(u^{-1}(\{0\})\) is closed;
 Lebesgue's density theorem (cf., \eg, \cite[Theorem~1.35]{EG});
}{
 that there exists \(N\in\mathcal L\) such that \(\mu(N)=0\) and
 \begin{equation}\llabel{null}
  E\subseteq N\dott
 \end{equation}
}
\argument{\lref{E};
 \lref{grad-zero};
 \lref{null};
}{
 \cref{\loc.item-grad,\loc.item-hess}\dott
}
\end{aproof}

\begin{athm}{corollary}{cv:strong-equation}
Let \(n\in\mathbb N\backslash\{1\}\), \(\lambda,\Lambda\in(0,\infty)\), let \(F\in C^1(\Sn{n},\R)\) be convex and
\unifell{\lambda}{\Lambda}, assume \(F(0)=0\), let
\(u\in C(\R^n,\R)\) be a \viscsol{} of
\(\max\{-u,F(\Hess{u})-1\}=0\) in \(\R^n\), and assume
\(u^{-1}(\{0\})\ne\emptyset\)\dott \cfload[.]
Then it holds that \(u\in C^1(\R^n,\R)\) and that there exists a
Lebesgue-measurable \(N\subseteq\R^n\) with Lebesgue measure zero such that
\begin{enumerate}[label=(\roman*),leftmargin=2.4em]
 \item\llabel{item-equation} for all \(x\in\R^n\backslash N\)
 it holds that \(\grad{u}\) is differentiable at
 \(x\) and that
 \(F(\Hess{u}(x))=\one_{u^{-1}((0,\infty))}(x)\) and
 \item\llabel{item-zero-hessian} for all
 \(x\in u^{-1}(\{0\})\backslash N\) it holds that \(\Hess{u}(x)=0\).
\end{enumerate}
\cfout
\end{athm}

\begin{aproof}
\argument{
 the assumption that \(F\) is \unifell{\lambda}{\Lambda};
 \cref{cv:global-bound};
}{
 that \(u\in C^1(\R^n,\R)\), that \(\grad{u}\) is locally Lipschitz continuous,
 that for all \(x\in\R^n\) it holds that \(u(x)\ge0\), and that
 \begin{equation}\llabel{regularity}
  u|_{u^{-1}((0,\infty))}\in C^2(u^{-1}((0,\infty)),\R)\dott
 \end{equation}
}
\argument{
 \lref{regularity};
 the assumption that \(u\) is a \viscsol{} of
 \(\max\{-u,F(\Hess{u})-1\}=0\) in \(\R^n\);
}{
 that for all \(x\in u^{-1}((0,\infty))\) it holds that
 \begin{equation}\llabel{positive-phase}
  F(\Hess{u}(x))=1\dott
 \end{equation}
}
\argument{
 \lref{regularity};
 \cref{cv:global-bound.item-hess} in \cref{cv:global-bound};
 \cref{cv:zero-Hessian} (applied with
 \(u\curvearrowleft(\R^n\ni x\mapsto u(x)\in[0,\infty))\)
 in the notation of \cref{cv:zero-Hessian});
}{
 that there exists a Lebesgue-measurable \(N\subseteq\R^n\) with Lebesgue
 measure zero such that for all \(x\in\R^n\backslash N\) it holds that
 \(\grad{u}\) is differentiable at \(x\) and that for all
 \(x\in u^{-1}(\{0\})\backslash N\) it holds that
 \begin{equation}\llabel{zero-phase}
  \Hess{u}(x)=0\dott
 \end{equation}
}
\argument{
 \lref{regularity};
 \lref{positive-phase};
 \lref{zero-phase};
 the assumption that \(F(0)=0\);
}{
 \lref{item-equation,item-zero-hessian}\dott
}
\end{aproof}

\begin{athm}{lemma}{cv:strong-viscosity}
Let \(n\in\mathbb N\), \(\lambda,\Lambda\in(0,\infty)\), let \(U\subseteq\R^n\) be open, let
\(F\in C(\Sn{n},\R)\) be \unifell{\lambda}{\Lambda},
let \(v\in C^1(U,\R)\) have a locally Lipschitz continuous gradient, 
let \(N\subseteq U\) have Lebesgue measure zero,
and assume for all \(x\in U\backslash N\) that
\(\grad{v}\) is differentiable at \(x\)\dott \cfload[.]
Then
\begin{enumerate}[label=(\roman*),leftmargin=2.4em]
 \item\llabel{item-super} for all \(f\in C(U,\R)\) with the property
 that for all \(x\in U\backslash N\) it holds that
 \(F(\Hess{v}(x))\le f(x)\) we have that \(v\) is a \viscsuper{} of
 \(F(\Hess{v})-f=0\) in \(U\),
 \item\llabel{item-sub} for all \(f\in C(U,\R)\) with the property
 that for all \(x\in U\backslash N\) it holds that
 \(F(\Hess{v}(x))\ge f(x)\) we have that \(v\) is a \viscsub{} of
 \(F(\Hess{v})-f=0\) in \(U\), and
 \item\llabel{item-sol} for all \(f\in C(U,\R)\) with the property
 that for all \(x\in U\backslash N\) it holds that
 \(F(\Hess{v}(x))=f(x)\) we have that \(v\) is a \viscsol{} of
 \(F(\Hess{v})-f=0\) in \(U\).
\end{enumerate}
\cfout
\end{athm}

\begin{aproof}
To prove \lref{item-super}, let \(f\in C(U,\R)\) satisfy for all
\(x\in U\backslash N\) that \(F(\Hess{v}(x))\le f(x)\), let \(\mathbf{x}\in U\),
let \(\phi\in C^2(U,\R)\), let \(\rho\in(0,\infty)\) satisfy
\(\overline{\ball{\rho}{\mathbf{x}}}\subseteq U\), and assume for all
\(x\in\overline{\ball{\rho}{\mathbf{x}}}\) that
\begin{equation}\llabel{contact}
 v(x)-\phi(x)\ge v(\mathbf{x})-\phi(\mathbf{x})\ifnocf.
\end{equation}
\cfload[.]
\startnewargseq
In the following we prove that
\begin{equation}\llabel{test}
 F(\Hess{\phi}(\mathbf{x}))\le f(\mathbf{x})\ifnocf.
\end{equation}
\cfload[.]
To prove \lref{test}, let \(\varepsilon\in(0,\infty)\) and let \(w\colon U\to\R\)
satisfy for all \(x\in U\) that
\begin{equation}\llabel{w}
 w(x)=v(x)-\phi(x)-v(\mathbf{x})+\phi(\mathbf{x})+\varepsilon\abs{x-\mathbf{x}}^2\ifnocf.
\end{equation}
\cfload[.]
\startnewargseq
\argument{
 \lref{contact};
 \lref{w};
 the fact that \(\overline{\ball{\rho}{\mathbf{x}}}\subseteq U\);
 the assumption that \(\grad{v}\) is locally Lipschitz continuous;
 the fact that \(\phi\in C^2(U,\R)\);
}{
 that for all \(r\in(0,\rho)\) it holds that
 \(\grad{w}|_{\overline{\ball{r}{\mathbf{x}}}}\) is Lipschitz continuous and
 that for all \(q,x\in\R^n\) with \(\abs{q}\le\varepsilon r/2\) and
 \(\abs{x-\mathbf{x}}=r\) it holds that
 \begin{equation}\llabel{boundary}
  w(x)-q^{\top}(x-\mathbf{x})
  \ge\varepsilon r^2-\abs{q}r
  \ge\frac{\varepsilon r^2}{2}>0=w(\mathbf{x})\dott
 \end{equation}
}
\argument{
 \lref{boundary};
 the assumption that \(N\) has Lebesgue measure zero;
}{
 that for all \(r\in(0,\rho)\) there exists \(p\in\R^n\) such that
 \begin{equation}\llabel{tilt}
  p\in\ball{\varepsilon r/2}{0}\backslash
  \{\grad{w}(x)\colon x\in N\cap\overline{\ball{r}{\mathbf{x}}}\}\dott
 \end{equation}
}
\argument{
 \lref{boundary};
 \lref{tilt};
 the extreme value theorem;
}{
 that for all \(r\in(0,\rho)\) there exist
 \(p\in\ball{\varepsilon r/2}{0}\backslash
 \{\grad{w}(x)\colon x\in N\cap\overline{\ball{r}{\mathbf{x}}}\}\),
 \(y\in\ball{r}{\mathbf{x}}\) such that for all
 \(x\in\overline{\ball{r}{\mathbf{x}}}\) it holds that
 \begin{equation}\llabel{minimum}
  w(y)-p^{\top}(y-\mathbf{x})\le w(x)-p^{\top}(x-\mathbf{x})\dott
 \end{equation}
}
\argument{
 \lref{w};
 \lref{minimum};
 the fact that for all \(x\in U\backslash N\) it holds that
 \(\grad{v}\) is differentiable at \(x\);
}{
 that for all \(r\in(0,\rho)\) there exists
 \(y\in\ball{r}{\mathbf{x}}\backslash N\) such that \(\grad{w}\) is
 differentiable at \(y\) and that
 \begin{equation}\llabel{hessian}
  \Hess{v}(y)-\Hess{\phi}(y)+2\varepsilon\mathbb I_n
  =\Hess{w}(y)\matge0\dott
 \end{equation}
}
\argument{
 \lref{hessian};
 the assumption that \(F\) is \unifell{\lambda}{\Lambda};
 the fact that for all \(x\in U\backslash N\) it holds that
 \(F(\Hess{v}(x))\le f(x)\);
}{
 that for all \(r\in(0,\rho)\) there exists
 \(y\in\ball{r}{\mathbf{x}}\backslash N\) such that
 \begin{equation}\llabel{comparison}
  F(\Hess{\phi}(y)-2\varepsilon\mathbb I_n)
  \le F(\Hess{v}(y))\le f(y)\dott
 \end{equation}
}
\argument{
 \lref{comparison};
 the fact that \(F\), \(\Hess{\phi}\), and \(f\) are continuous;
}{
 that
 \begin{equation}\llabel{perturbed-test}
  F(\Hess{\phi}(\mathbf{x})-2\varepsilon\mathbb I_n)\le f(\mathbf{x})\dott
 \end{equation}
}
\argument{
 \lref{perturbed-test};
 the fact that \(\varepsilon\in(0,\infty)\) was arbitrary;
 the fact that \(F\) is continuous;
}{
 \lref{test}\dott
}

\startnewargseq
\argument{
 \lref{test};
 the arbitrariness of \(f\), \(\mathbf{x}\), and \(\phi\);
}{
 \lref{item-super}\dott
}
In the following let \(J\colon\Sn{n}\to\R\) satisfy for all \(M\in\Sn{n}\) that
\begin{equation}\llabel{J}
 J(M)=-F(-M)\ifnocf.
\end{equation}
\cfload[.]
\startnewargseq
\argument{
 \lref{J};
 the assumption that \(F\) is \unifell{\lambda}{\Lambda};
 the fact that \(F\) is continuous;
}{
 that \(J\in C(\Sn{n},\R)\) and that for all \(M,P\in\Sn{n}\) it holds that
 \begin{equation}\llabel{reflected}
  \lambda\tr(P^2)\le J(M+P^2)-J(M)
  =F(-M)-F(-M-P^2)\le\Lambda\tr(P^2)\dott
 \end{equation}
}
\argument{
 \lref{reflected};
 \lref{item-super};
}{
 \lref{item-sub}\dott
}
\startnewargseq
\argument{
 \lref{item-super};
 \lref{item-sub};
}{
 \lref{item-sol}\dott
}
\end{aproof}

\section{Convexity of global solutions}\label{cv:sec-convexity}

In this section we establish in \cref{thm:convexity} below that every global solution
with nonempty contact set is convex (cf.\ \cite[Theorem~1.4]{LS}).

\subsection{Second directional derivatives and the strong minimum principle}\label{cv:sub-curvature}

In this subsection we show that, where a global solution $u$ is positive, its second
directional derivatives $w=e^{\top}\Hess{u}\,e$, $e\in\R^n$, are viscosity supersolutions of
the linearized equation $\tr(\grad{F}(\Hess{u}(x))\Hess{w})=0$, that is, of the linear
equation obtained by replacing $F$ with its first-order Taylor approximation at the Hessian
of the solution (see \cref{cv:curvature} below). If $F$ were twice continuously
differentiable, then differentiating the equation $F(\Hess{u})=1$ twice in a direction $e$
and using the convexity of $F$ would show that $\tr(\grad{F}(\Hess{u})\Hess{w})\le0$;
since $F$ is merely continuously differentiable, we use second difference quotients instead.
Moreover, we recall that such supersolutions satisfy the strong minimum principle (see
\cref{cv:strong-min} below; cf.\ \cite[Proposition~4.9]{CC}).

\begin{athm}{lemma}{cv:curvature}
Let \(n\in\mathbb N\), \(\lambda,\Lambda\in(0,\infty)\), \(e\in\R^n\) satisfy \(\abs{e}=1\),
let \(U\subseteq\R^n\) be open,
let \(F\in C^1(\Sn{n},\R)\) be convex and \unifell{\lambda}{\Lambda},
let \(v\in C^2(U,\R)\) satisfy for all \(x\in U\) that
\(F(\Hess{v}(x))=1\), and let \(a\colon U\to\Sn{n}\) and \(w\colon U\to\R\)
satisfy for all \(x\in U\) that
\begin{equation}\llabel{coefficients}
 a(x)=\grad{F}(\Hess{v}(x))
 \qquad\text{and}\qquad w(x)=e^{\top}\Hess{v}(x)e\ifnocf.
\end{equation}
\cfload[.]
Then
\begin{enumerate}[label=(\roman*)]
 \item\llabel{item-coefficient-continuity} it holds that \(a\in C(U,\Sn{n})\),
 \item\llabel{item-directional-continuity} it holds that \(w\in C(U,\R)\),
 \item\llabel{item-coefficients} it holds for all \(x\in U\) that
 \(\Lambda\mathbb I_n\matge a(x)\matge\lambda\mathbb I_n\), and
 \item\llabel{item-super} it holds that \(w\) is a \viscsuper{} of
 \(\tr(a(x)\Hess{w})=0\) in \(U\)
\end{enumerate}
\cfout[.]
\end{athm}

\begin{aproof}
\argument{
 \lref{coefficients};
 the fact that \(\grad{F}\) and \(\Hess{v}\) are continuous;
}{
 \lref{item-coefficient-continuity}\dott
}
\startnewargseq
\argument{
 \lref{coefficients};
 the fact that \(\Hess{v}\) is continuous;
}{
 \lref{item-directional-continuity}\dott
}
\startnewargseq
\argument{
 \lref{coefficients};
 \cref{cv:pucci-bounds.item-gradient} in \cref{cv:pucci-bounds};
}{
 \lref{item-coefficients}\dott
}
To prove \lref{item-super}, let \(\mathbf{x}\in U\),
\(\phi\in C^2(U,\R)\), let \(r\in(0,\infty)\) satisfy
\(\overline{\ball{3r}{\mathbf{x}}}\subseteq U\), assume for all
\(x\in\overline{\ball{r}{\mathbf{x}}}\) that
\begin{equation}\llabel{contact}
 w(x)-\phi(x)\ge w(\mathbf{x})-\phi(\mathbf{x}),
\end{equation}
let \(\psi\in C^2(U,\R)\) satisfy for all \(x\in U\) that
\begin{equation}\llabel{strict-test}
  \psi(x)=\phi(x)-\abs{x-\mathbf{x}}^4,
\end{equation}
and 
for every \(h\in(-r,r)\backslash\{0\}\) let
\(q_h\colon\ball{2r}{\mathbf{x}}\to\R\) satisfy for all
\(x\in\ball{2r}{\mathbf{x}}\) that
\begin{equation}\llabel{second-difference}
 q_h(x)=\frac{v(x+he)+v(x-he)-2v(x)}{h^2}\ifnocf.
\end{equation}
\cfload[.]
\startnewargseq
\argument{
 \lref{coefficients};
 the assumption that \(F\) is convex;
 the fact that for all \(y\in U\) it holds that \(F(\Hess{v}(y))=1\);
}{
 that for all \(h\in(-r,r)\backslash\{0\}\),
 \(x\in\ball{2r}{\mathbf{x}}\), \(s\in\{-1,1\}\) it holds that
 \begin{equation}\llabel{convexity}
  \tr(a(x)(\Hess{v}(x+she)-\Hess{v}(x)))
  \le F(\Hess{v}(x+she))-F(\Hess{v}(x))=0\dott
 \end{equation}
}
\argument{
 \lref{second-difference};
 \lref{convexity};
 the fact that \(v\in C^2(U,\R)\);
}{
 that for all \(h\in(-r,r)\backslash\{0\}\) it holds that
 \(q_h\in C^2(\ball{2r}{\mathbf{x}},\R)\) and that for all
 \(x\in\ball{2r}{\mathbf{x}}\) it holds that
 \begin{equation}\llabel{difference-super}
  \tr(a(x)\Hess{q_h}(x))
  =h^{-2}\sum_{s\in\{-1,1\}}
  \tr(a(x)(\Hess{v}(x+she)-\Hess{v}(x)))\le0\dott
 \end{equation}
}
\argument{
 \lref{coefficients};
 \lref{second-difference};
 the fundamental theorem of calculus;
}{
 that for all \(h\in(-r,r)\backslash\{0\}\),
 \(x\in\overline{\ball{r}{\mathbf{x}}}\) it holds that
 \begin{equation}\llabel{integral}
  q_h(x)=\int_{-1}^1(1-\abs{s})w(x+she)\,\mathrm{d}s\dott
 \end{equation}
}
\argument{
 \lref{item-directional-continuity};
 \lref{integral};
}{
 that
 \begin{equation}\llabel{convergence}
  \lim_{h\to0}\sup_{x\in\overline{\ball{r}{\mathbf{x}}}}
  \abs{q_h(x)-w(x)}=0\dott
 \end{equation}
}
\argument{
 \lref{contact};
 \lref{strict-test};
}{
 that for all \(x\in\overline{\ball{r}{\mathbf{x}}}\) it holds that
 \begin{equation}\llabel{strict-contact}
  w(x)-\psi(x)\ge w(\mathbf{x})-\psi(\mathbf{x})
  +\abs{x-\mathbf{x}}^4\dott
 \end{equation}
}
\argument{
 \lref{convergence};
 \lref{strict-contact};
}{
 that there exists \(\delta\in(0,r)\) which satisfies for all
 \(h\in(-\delta,\delta)\backslash\{0\}\),
 \(x\in\R^n\) with \(\abs{x-\mathbf{x}}=r\) that
 \begin{equation}\llabel{boundary-gap}
  q_h(x)-\psi(x)
  \ge q_h(\mathbf{x})-\psi(\mathbf{x})+\frac{r^4}{2}
  >q_h(\mathbf{x})-\psi(\mathbf{x})\dott
 \end{equation}
}
\startnewargseq
\argument{
 \lref{difference-super};
 \lref{boundary-gap};
 the fact that \(\psi\in C^2(U,\R)\);
 the extreme value theorem;
}{
 that there exists
 \(y\colon(-\delta,\delta)\backslash\{0\}\to\ball{r}{\mathbf{x}}\)
 which satisfies for all \(h\in(-\delta,\delta)\backslash\{0\}\),
 \(x\in\overline{\ball{r}{\mathbf{x}}}\) that
 \begin{equation}\llabel{minimum}
  q_h(y(h))-\psi(y(h))\le q_h(x)-\psi(x)\dott
 \end{equation}
}
\startnewargseq
\argument{
 \lref{convergence};
 \lref{strict-contact};
 \lref{minimum};
}{
 that
 \begin{equation}\llabel{minimum-limit}
  \lim_{h\to0}y(h)=\mathbf{x}\dott
 \end{equation}
}
\argument{
 \lref{item-coefficients};
 \lref{difference-super};
 \lref{minimum};
 the fact that for every open \(V\subseteq\R^n\) and all
 \(f\in C^2(V,\R)\), \(x\in V\) with the property that
 \(f\) has a local minimum at \(x\) we have that \(\Hess{f}(x)\matge0\);
}{
 that for all \(h\in(-\delta,\delta)\backslash\{0\}\) it holds that
 \begin{equation}\llabel{test-bound}
  \tr(a(y(h))\Hess{\psi}(y(h)))
  \le\tr(a(y(h))\Hess{q_h}(y(h)))\le0\dott
 \end{equation}
}
\argument{
 \lref{item-coefficient-continuity};
 \lref{strict-test};
 \lref{minimum-limit};
 \lref{test-bound};
 the fact that \(\Hess{\psi}\) is continuous;
}{
 that
 \begin{equation}\llabel{test}
  \tr(a(\mathbf{x})\Hess{\phi}(\mathbf{x}))
  =\tr(a(\mathbf{x})\Hess{\psi}(\mathbf{x}))\le0\dott
 \end{equation}
}
\argument{
 \lref{item-directional-continuity};
 \lref{test};
 the fact that \(\mathbf{x}\in U\), \(\phi\in C^2(U,\R)\) were arbitrary;
}{
 \lref{item-super}\dott
}
\end{aproof}

\begin{athm}{lemma}{cv:strong-min}
Let \(n\in\mathbb N\), \(\lambda,\Lambda\in(0,\infty)\),
let \(U\subseteq\R^n\) be open and connected,
let \(a\in C(U,\Sn{n})\) satisfy for all \(x\in U\) that
\(\Lambda\mathbb I_n\matge a(x)\matge\lambda\mathbb I_n\),
let \(w\in C(U,\R)\) be a \viscsuper{} of
\(\tr(a(x)\Hess{w})=0\) in \(U\), and let \(\mathbf{x}\in U\)
satisfy for all \(x\in U\) that \(w(x)\ge w(\mathbf{x})\)\dott
\cfload[.]
Then it holds for all \(x\in U\) that \(w(x)=w(\mathbf{x})\)\dott \cfout[.]
\end{athm}

\begin{aproof}
Throughout this proof let \(z\colon U\to[0,\infty)\) satisfy for all \(x\in U\) that
\begin{equation}\llabel{shift}
 z(x)=w(x)-w(\mathbf{x})\ifnocf.
\end{equation}
\cfload[.]
\startnewargseq
\argument{
 \lref{shift};
 the assumption that \(w\) is a \viscsuper{} of
 \(\tr(a(x)\Hess{w})=0\) in \(U\);
 the fact that for all \(\phi\in C^2(U,\R)\) it holds that
 \(\Hess{(\phi+w(\mathbf{x}))}=\Hess{\phi}\);
}{
 that for all \(x\in U\), \(\phi\in C^2(U,\R)\) with the property that
 \(z-\phi\) has a local minimum at \(x\) we have that
 \begin{equation}\llabel{linear-test}
  \tr(a(x)\Hess{\phi}(x))\le0\dott
 \end{equation}
}
\argument{
 \lref{linear-test};
 \cref{cv:pucci-infsup};
 the fact that for all \(x\in U\) it holds that
 \(\Lambda\mathbb I_n\matge a(x)\matge\lambda\mathbb I_n\);
}{
 that for all \(x\in U\), \(\phi\in C^2(U,\R)\) with the property that
 \(z-\phi\) has a local minimum at \(x\) we have that
 \begin{equation}\llabel{pucci-test}
  \PucciM(\Hess{\phi}(x))
  \le\tr(a(x)\Hess{\phi}(x))\le0\dott
 \end{equation}
}
\argument{
 \lref{shift};
 \lref{pucci-test};
 the fact that \(w\in C(U,\R)\);
}{
 that \(z\in C(U,[0,\infty))\) and that \(z\) is a \viscsuper{} of
 \begin{equation}\llabel{pucci}
  \PucciM(\Hess{z})=0
 \end{equation}
 in \(U\)\dott
}
\argument{
 \lref{pucci};
 item~\labelcref{cv:visc-transform.item-super} in \cref{cv:visc-transform}
 (applied with \(a\curvearrowleft1\), \(b\curvearrowleft1\), \(z\curvearrowleft0\)
 in the notation of \cref{cv:visc-transform});
 \cite[Proposition~4.9]{CC} (applied for every \(x\in z^{-1}(\{0\})\),
 \(r\in(0,\infty)\)
 with \(\Omega\curvearrowleft\ball{r}{x}\), \(u\curvearrowleft z|_{\ball{r}{x}}\),
 \(x_0\curvearrowleft x\) in the notation of \cite[Proposition~4.9]{CC});
}{
 that for all \(x\in z^{-1}(\{0\})\), \(r\in(0,\infty)\) with
 \(\overline{\ball{r}{x}}\subseteq U\) it holds that
 \begin{equation}\llabel{zero-neighborhood}
  \ball{r}{x}\subseteq z^{-1}(\{0\})\dott
 \end{equation}
}
\argument{
 \lref{shift};
 \lref{zero-neighborhood};
 the fact that \(z\in C(U,[0,\infty))\);
 the assumption that \(\mathbf{x}\in U\);
 the assumption that \(U\) is open;
}{
 that \llabel{zero-clopen}\(z^{-1}(\{0\})\) is nonempty, open in \(U\),
 and closed in \(U\)\dott
}
\argument{
 \lref{zero-clopen};
 the assumption that \(U\) is connected;
}{
 that
 \begin{equation}\llabel{zero-set}
  z^{-1}(\{0\})=U\dott
 \end{equation}
}
\argument{
 \lref{shift};
 \lref{zero-set};
}{
 that for all \(x\in U\) it holds that \(w(x)=w(\mathbf{x})\)\dott
}
\end{aproof}

\subsection{Global solutions in dimension one}\label{cv:sub-dim-one}

In \cref{prop:dimension-one} below we determine all global solutions with nonempty
contact sets in dimension one.
\begin{athm}{proposition}{prop:dimension-one}
Let \(\lambda,\Lambda\in(0,\infty)\),
let \(F\colon\R\to\R\) satisfy for all \(s,t\in\R\) with \(s<t\) that
\begin{equation}\llabel{scalar-ellipticity}
 \lambda(t-s)\le F(t)-F(s)\le\Lambda(t-s),
\end{equation}
assume \(F(0)=0\), let \(u\in C(\R,\R)\) be a \viscsol{} of
\(\max\{-u,F(u'')-1\}=0\) in \(\R\), and assume
\(u^{-1}(\{0\})\ne\emptyset\)\dott \cfload[.]
Then there exists \(a\in(0,\infty)\) such that
\begin{enumerate}[label=(\roman*)]
 \item\llabel{item-normalization} it holds that \(F^{-1}(\{1\})=\{a\}\),
 \item\llabel{item-interval} it holds that \(u^{-1}(\{0\})\) is a closed interval,
 \item\llabel{item-classification} it holds for all \(s\in\R\) that
 \(u(s)=\frac a2\inf_{t\in u^{-1}(\{0\})}\abs{s-t}^2\), and
 \item\llabel{item-realization} for every nonempty closed interval
 \(I\subseteq\R\) there exists \(w\in C(\R,\R)\) such that \(w\) is a
 \viscsol{} of \(\max\{-w,F(w'')-1\}=0\) in \(\R\) and that for all
 \(s\in\R\) it holds that \(w(s)=\frac a2\inf_{t\in I}\abs{s-t}^2\).
\end{enumerate}
\cfout
\end{athm}

\begin{aproof}
\argument{
 \lref{scalar-ellipticity};
 the assumption that \(F(0)=0\);
 the intermediate value theorem;
}{
 that there exists \(a\in(0,\infty)\) which satisfies that
 \begin{equation}\llabel{normalization}
  F^{-1}(\{1\})=\{a\}\qquad\text{and}\qquad 0<\Lambda^{-1}\le a\le\lambda^{-1}\dott
 \end{equation}
}
\startnewargseq
In the following let \(\Omega=u^{-1}((0,\infty))\)
and let \(v\colon\R\to\R\) satisfy for all \(s\in\R\) that
\begin{equation}\llabel{v}
 v(s)=u(s)-\frac{as^2}{2}\ifnocf.
\end{equation}
\cfload[.]
\startnewargseq
\argument{
 \lref{scalar-ellipticity};
 the assumption that \(F(0)=0\);
 the assumption that \(u\) is a \viscsol{} of
 \(\max\{-u,F(u'')-1\}=0\) in \(\R\);
 \cref{cv:obstacle-pucci};
}{
 that for all \(s\in\R\) it holds that
 \begin{equation}\llabel{nonnegative}
  u(s)\ge0\dott
 \end{equation}
}
\argument{
 \lref{scalar-ellipticity};
 \lref{normalization};
 \lref{v};
 the assumption that \(u\) is a \viscsol{} of
 \(\max\{-u,F(u'')-1\}=0\) in \(\R\);
}{
 that \llabel{linear-equation}\(v\) is a \viscsuper{} of \(v''=0\)
 in \(\R\) and that \(v|_\Omega\) is a \viscsol{} of
 \((v|_\Omega)''=0\) in \(\Omega\)\dott
}
\argument{
 \lref{linear-equation};
 the fact that for all \(f\in C(\R,\R)\) with the property that \(f\) is a
 \viscsuper{} of \(f''=0\) in \(\R\) we have that \(f\) is concave;
}{
 that for all \(s,t\in\R\), \(\theta\in[0,1]\) it holds that
 \begin{equation}\llabel{concavity}
  v((1-\theta)s+\theta t)\ge(1-\theta)v(s)+\theta v(t)\dott
 \end{equation}
}
\argument{
 \lref{v};
 the fact that \(v|_\Omega\) is a \viscsol{} of
 \((v|_\Omega)''=0\) in \(\Omega\);
}{
 that for every connected component \(J\) of \(\Omega\)
 there exist \(b,c\in\R\) such that for all \(s\in J\) it holds that
 \begin{equation}\llabel{component}
  u(s)=\frac{as^2}{2}+bs+c\dott
 \end{equation}
}
\argument{
 \lref{nonnegative};
 \lref{component};
 the fact that \(u\in C(\R,\R)\);
}{
 that \llabel{no-bounded-component}for every connected component \(J\)
 of \(\Omega\) we have that \(J\) is unbounded\dott
}
\argument{
 \lref{no-bounded-component};
 \lref{nonnegative};
 the fact that \(u\in C(\R,\R)\);
 the assumption that \(u^{-1}(\{0\})\ne\emptyset\);
}{
 \lref{item-interval}\dott
}
\startnewargseq
\argument{
 \lref{v};
 \lref{nonnegative};
 \lref{concavity};
}{
 that for all \(s\in u^{-1}(\{0\})\) it holds that
 \begin{equation}\llabel{one-sided}
  0\le\lim_{h\searrow0}\frac{u(s+h)-u(s)}{h}
  \le\lim_{h\searrow0}\frac{u(s)-u(s-h)}{h}\le0\dott
 \end{equation}
}
\argument{
 \lref{one-sided};
}{
 that \llabel{zero-derivative}for all \(s\in u^{-1}(\{0\})\) it holds that
 \(u\) is differentiable at \(s\) and that \(u'(s)=0\)\dott
}
\argument{
 \lref{zero-derivative};
 \lref{component};
 the fact that \(u^{-1}(\{0\})\) is a nonempty closed interval;
 the fact that \(u\in C(\R,\R)\);
}{
 \lref{item-classification}\dott
}
To prove \lref{item-realization}, let \(I\subseteq\R\) be a nonempty
closed interval and let \(w\colon\R\to\R\) satisfy for all \(s\in\R\) that
\begin{equation}\llabel{w}
 w(s)=\frac a2\inf_{t\in I}\abs{s-t}^2\ifnocf.
\end{equation}
\cfload[.]
\startnewargseq
\argument{
 \lref{w};
 the assumption that \(I\) is a nonempty closed interval;
}{
 that \(w\in C^1(\R,\R)\), that for all \(s,t\in\R\) it holds\footnote{Note that for all
 \(d\in\mathbb N\), \(A\subseteq\R^d\) it holds that
 \(\partial A=\overline A\backslash\operatorname{int}(A)\) (boundary of \(A\))
 and that \(\operatorname{int}(A)=\{x\in A\colon
 (\exists\,r\in(0,\infty)\colon
 \{y\in\R^d\colon\abs{y-x}<r\}\subseteq A)\}\) (interior of \(A\)).} that
 \(\abs{w'(s)-w'(t)}\le a\abs{s-t}\), that
 \(w^{-1}(\{0\})=I\), that \(w|_{\R\backslash\partial I}\in
 C^2(\R\backslash\partial I,\R)\), and that for all
 \(s\in\R\backslash\partial I\) it holds that
 \begin{equation}\llabel{profile-hessian}
  w''(s)=a\one_{\R\backslash I}(s)\dott
 \end{equation}
}
\argument{
 \lref{scalar-ellipticity};
 \lref{normalization};
 \lref{profile-hessian};
 the assumption that \(F(0)=0\);
 the fact that \(\#(\partial I)\le2\);
 \cref{cv:strong-viscosity} (applied with
 \(n\curvearrowleft1\), \(U\curvearrowleft\R\),
 \(F\curvearrowleft(\Sn{1}\ni M\mapsto F(\tr(M))\in\R)\),
 \(v\curvearrowleft w\), \(N\curvearrowleft\partial I\),
 \(f\curvearrowleft(\R\ni s\mapsto1\in\R)\)
 in the notation of \cref{cv:strong-viscosity});
}{
 that \(w\) is a \viscsuper{} of
 \begin{equation}\llabel{profile-super}
  F(w'')-1=0
 \end{equation}
 in \(\R\)\dott
}
\argument{
 \lref{normalization};
 \lref{w};
 \lref{profile-hessian};
 \lref{profile-super};
}{
 that \llabel{realized}\(w\) is a \viscsol{} of
 \(\max\{-w,F(w'')-1\}=0\) in \(\R\)\dott
}
\argument{
 \lref{realized};
 the fact that the nonempty closed interval \(I\subseteq\R\) was arbitrary;
}{
 \lref{item-realization}\dott
}
\end{aproof}

\subsection{Convexity and Hessian bounds}\label{cv:sub-convexity}

In this subsection we prove the main result of this section, \cref{thm:convexity} below,
and infer bounds for the Hessians of global solutions (see \cref{cv:sharp} below). The idea of the proof of \cref{thm:convexity} is the following. Assume that, for some direction $e$, the second directional derivative $e^{\top}\Hess{u}\,e$ has a negative infimum $-m$ on the set where $u$ is positive. Rescaling $u$ around points where this derivative is close to $-m$ (at the scale of their distance to the contact set), we obtain in the limit a global solution whose second directional derivative attains its minimum $-m$ at a point where the solution is positive. By \cref{cv:curvature} and \cref{cv:strong-min} above, this derivative then equals $-m$ on the whole connected component of the positive set containing this point. Hence, along the line through this point in direction $e$, the solution is a parabola with second derivative $-m$ until it reaches the contact set, where, being nonnegative and continuously differentiable, it would have to vanish together with its derivative, which such a parabola can not do.

\begin{athm}{theorem}{thm:convexity}
  Let $n\in\N$,
  $\lambda,\Lambda\in(0,\infty)$,
  let $\mathbb{S}_n=\{A\in\R^{n\times n}\colon A^{\top}=A\}$,
  let $F\in C^1(\mathbb{S}_n,\R)$ be convex,
  assume for all $M,N\in\mathbb{S}_n$ that
  \begin{eqn}[d]
    \llabel{ellipticity}
    \lambda\tr(N^2)\le F(M+N^2)-F(M)\le\Lambda\tr(N^2),
  \end{eqn}
  assume $F(0)=0$,
  let $u\in C(\R^n,\R)$ satisfy
  $u^{-1}(\{0\})\neq\emptyset$,
  and assume that $u$ is a \viscsol{} of
  $\max\{-u,F(\Hess{u})-1\}=0$ in $\R^n$\dott \cfload[.]
  Then $u$ is convex\dott \cfout[.]
\end{athm}

\begin{aproof}
We distinguish between the case \(n=1\) and the case
\(n>1\).
We first prove that \(u\) is convex in the case
\begin{equation}\llabel{case-one}
 n=1\ifnocf.
\end{equation}
\cfload[.]
\startnewargseq
\argument{
 \lref{case-one};
 \cref{prop:dimension-one};
}{
 that \llabel{one-dimensional-profile}\(u^{-1}(\{0\})\) is a nonempty closed
 interval and that there exists \(a\in(0,\infty)\) such that for all
 \(x\in\R\) it holds that
 \(u(x)=\frac a2\inf_{y\in u^{-1}(\{0\})}\abs{x-y}^2\)\dott
}
\argument{
 \lref{one-dimensional-profile};
}{
 that \(u\) is convex in the case \(n=1\)\dott
}
We now prove that \(u\) is convex in the case
\begin{equation}\llabel{case-higher}
 n>1\ifnocf.
\end{equation}
\cfload[.]
In the following let \(\Omega=u^{-1}((0,\infty))\) \cfload.
\startnewargseq
\argument{
 \lref{case-higher};
 \cref{cv:global-bound};
 the fact that \(u^{-1}(\{0\})\ne\emptyset\);
}{
 that \(u\in C^1(\R^n,\R)\), that \(u|_\Omega\in C^2(\Omega,\R)\),
 that \(u^{-1}(\{0\})\) is closed, and that there exists \(\mathfrak{C}\in[1,\infty)\)
 which satisfies for all \(x,y\in\R^n\), \(z\in u^{-1}(\{0\})\) that $\abs{\grad{u}(x)-\grad{u}(y)}\le\mathfrak{C}\abs{x-y}$,
 \begin{equation}\llabel{lipschitz}
  \grad{u}(z)=0,\qquad
  \abs{\grad{u}(x)}\le\mathfrak{C}\abs{x-z},\qquad\text{and}\qquad
  0\le u(x)\le\frac{\mathfrak{C}\abs{x-z}^2}{2}\dott
 \end{equation}
}
\startnewargseq
\argument{
 \lref{lipschitz};
 the assumption that \(u\) is a \viscsol{} of
 \(\max\{-u,F(\Hess{u})-1\}=0\) in \(\R^n\);
}{
 that for all \(x\in\Omega\) it holds that
 \begin{equation}\llabel{positive-equation}
  F(\Hess{u}(x))=1
  \qquad\text{and}\qquad\opnorm{\Hess{u}(x)}\le\mathfrak{C}\dott
 \end{equation}
}

In the following we prove that for all \(x\in\Omega\) it holds that
\begin{equation}\llabel{positive-hessian}
 \Hess{u}(x)\matge0\ifnocf.
\end{equation}
\cfload[.]
We prove \lref{positive-hessian} by contradiction. In the following we thus assume that there
exist \(e\in\R^n\), \(m\in(0,\mathfrak{C}]\) which satisfy that 
\begin{equation}\llabel{infimum}
 \abs{e}=1\qquad\text{and}\qquad-m=\inf_{x\in\Omega}e^{\top}\Hess{u}(x)e<0.
\end{equation}
In the following for every \(k\in\mathbb N\) let \(\mathbf{a}_k\in\Omega\) satisfy
\begin{equation}\llabel{minimizing-sequence}
 -m\le e^{\top}\Hess{u}(\mathbf{a}_k)e<-m+k^{-1},
\end{equation}
let \(r_k\in(0,\infty)\) satisfy
\(r_k=\inf_{z\in u^{-1}(\{0\})}\abs{\mathbf{a}_k-z}\), and let
\(\mathbf{v}_k\colon\R^n\to\R\) satisfy for all \(x\in\R^n\) that
\begin{equation}\llabel{rescaling}
 \mathbf{v}_k(x)=(r_k)^{-2}u(\mathbf{a}_k+r_kx)\ifnocf.
\end{equation}
\cfload[.]
\startnewargseq
\argument{
 \lref{lipschitz};
 \lref{rescaling};
 the fact that for all \(k\in\mathbb N\) it holds that
 \(r_k=\inf_{z\in u^{-1}(\{0\})}\abs{\mathbf{a}_k-z}\);
}{
 that for all \(k\in\mathbb N\) it holds that \(\mathbf{v}_k\in C^1(\R^n,\R)\)
 and that for all \(x,y\in\R^n\) it holds that
 \begin{equation}\llabel{rescaled-bounds}
  0\le \mathbf{v}_k(x)\le\frac{\mathfrak{C}(1+\abs{x})^2}{2},\quad
  \abs{\grad{\mathbf{v}_k}(x)}\le\mathfrak{C}(1+\abs{x}),\quad\text{and}\quad
  \abs{\grad{\mathbf{v}_k}(x)-\grad{\mathbf{v}_k}(y)}\le\mathfrak{C}\abs{x-y}\dott
 \end{equation}
}
\argument{
 \lref{lipschitz};
 \lref{positive-equation};
 \lref{rescaling};
 the fact that for all \(k\in\mathbb N\) it holds that
 \(r_k=\inf_{z\in u^{-1}(\{0\})}\abs{\mathbf{a}_k-z}\);
}{
 that for all \(k\in\mathbb N\) it holds that
 \(\mathbf{v}_k|_{(\mathbf{v}_k)^{-1}((0,\infty))}\in C^2((\mathbf{v}_k)^{-1}((0,\infty)),\R)\), that
 \(\ball{1}{0}\subseteq (\mathbf{v}_k)^{-1}((0,\infty))\), and that for all
 \(x\in (\mathbf{v}_k)^{-1}((0,\infty))\) it holds that
 \begin{equation}\llabel{rescaled-equation}
  F(\Hess{\mathbf{v}_k}(x))=1\dott
 \end{equation}
}
\argument{
 \lref{rescaled-bounds};
 the Arzel\`a--Ascoli theorem;
}{
 that there exist a strictly increasing
 \(\theta\colon\mathbb N\to\mathbb N\) and \(\mathbf{w}\in C^1(\R^n,\R)\)
 which satisfy for all \(x,y\in\R^n\) that \(\mathbf{w}(x)\ge0\) and
 \(\abs{\grad{\mathbf{w}}(x)-\grad{\mathbf{w}}(y)}\le\mathfrak{C}\abs{x-y}\)
 and that for all \(r\in(0,\infty)\) it holds that
 \begin{equation}\llabel{compactness}
  \lim_{k\to\infty}\sup_{x\in\ball{r}{0}}
  (\abs{\mathbf{v}_{\theta(k)}(x)-\mathbf{w}(x)}
   +\abs{\grad{\mathbf{v}_{\theta(k)}}(x)-\grad{\mathbf{w}}(x)})=0\dott
 \end{equation}
}
\startnewargseq
\argument{
 \lref{rescaled-bounds};
 \lref{rescaled-equation};
 \cref{cv:interior-EK} (applied for every \(k\in\mathbb N\) with
 \(G\curvearrowleft(\Sn{n}\ni M\mapsto F(M)-1\in\R)\),
 \(u\curvearrowleft \mathbf{v}_{\theta(k)}|_{\ball{1}{0}}\)
 in the notation of \cref{cv:interior-EK});
}{
 that there exist \(\alpha\in(0,1)\), \(\mathbf{C}\in(0,\infty)\)
 such that for all \(k\in\mathbb N\), \(x,y\in\ball{1/2}{0}\) it holds that
 \begin{equation}\llabel{rescaled-hessian-bounds}
  \opnorm{\Hess{\mathbf{v}_{\theta(k)}}(x)}\le\mathbf{C}
  \quad\text{and}\quad
  \opnorm{\Hess{\mathbf{v}_{\theta(k)}}(x)-\Hess{\mathbf{v}_{\theta(k)}}(y)}
  \le\mathbf{C}\abs{x-y}^\alpha\dott
 \end{equation}
}
\argument{
 \lref{compactness};
 \lref{rescaled-hessian-bounds};
 the Arzel\`a--Ascoli theorem;
}{
 that \(\mathbf{w}|_{\ball{1/2}{0}}\in C^2(\ball{1/2}{0},\R)\) and that
 \begin{equation}\llabel{hessian-limit}
  \lim_{k\to\infty}\opnorm{\Hess{\mathbf{v}_{\theta(k)}}(0)-\Hess{\mathbf{w}}(0)}=0\dott
 \end{equation}
}
\argument{
 \lref{minimizing-sequence};
 \lref{rescaling};
 \lref{hessian-limit};
}{
 that
 \begin{equation}\llabel{attained-curvature}
  e^{\top}\Hess{\mathbf{w}}(0)e=-m<0\dott
 \end{equation}
}
\argument{
 \lref{compactness};
 \lref{hessian-limit};
 \lref{attained-curvature};
 the fact that for every open \(V\subseteq\R^n\) and all
 \(f\in C^2(V,\R)\), \(x\in V\) with the property that
 \(f\) has a local minimum at \(x\) we have that \(\Hess{f}(x)\matge0\);
}{
 that \(\mathbf{w}(0)>0\)\dott
}
\argument{
 \lref{compactness};
 the fact that \(\mathbf{w}\in C(\R^n,\R)\);
}{
 that for every compact \(E\subseteq \mathbf{w}^{-1}((0,\infty))\) there exists
 \(j\in\mathbb N\) such that for all \(k\in\N\cap[j,\infty)\)
 it holds that
 \begin{equation}\llabel{positive-phase-inclusion}
  E\subseteq (\mathbf{v}_{\theta(k)})^{-1}((0,\infty))\dott
 \end{equation}
}
\argument{
 \lref{rescaled-bounds};
 \lref{rescaled-equation};
 \lref{positive-phase-inclusion};
 \cref{cv:interior-EK} (applied for every \(\mathbf{x}\in\R^n\),
 \(r\in(0,\infty)\), \(k\in\mathbb N\) with
 \(\overline{\ball{2r}{\mathbf{x}}}\subseteq
 (\mathbf{v}_{\theta(k)})^{-1}((0,\infty))\),
 \(G\curvearrowleft(\Sn{n}\ni M\mapsto F(M)-1\in\R)\),
 \(u\curvearrowleft(\ball{1}{0}\ni y\mapsto
 (2r)^{-2}\mathbf{v}_{\theta(k)}(\mathbf{x}+2ry)\in\R)\)
 in the notation of \cref{cv:interior-EK});
}{
 that for all \(\mathbf{x}\in \mathbf{w}^{-1}((0,\infty))\), \(r\in(0,\infty)\)
 with \(\overline{\ball{2r}{\mathbf{x}}}\subseteq \mathbf{w}^{-1}((0,\infty))\)
 there exist \(\alpha\in(0,1)\), \(\mathbf{C}\in(0,\infty)\),
 \(j\in\mathbb N\) such that for all \(k\in\N\cap[j,\infty)\),
 \(x,y\in\ball{r}{\mathbf{x}}\) it holds that
 \begin{equation}\llabel{positive-phase-hessian-bounds}
  \opnorm{\Hess{\mathbf{v}_{\theta(k)}}(x)}\le\mathbf{C}
  \qquad\text{and}\qquad
  \opnorm{\Hess{\mathbf{v}_{\theta(k)}}(x)-\Hess{\mathbf{v}_{\theta(k)}}(y)}
  \le\mathbf{C}\abs{x-y}^\alpha\dott
 \end{equation}
}
\argument{
 \lref{compactness};
 \lref{positive-phase-hessian-bounds};
 the Arzel\`a--Ascoli theorem;
}{
 that \(\mathbf{w}|_{\mathbf{w}^{-1}((0,\infty))}\in C^2(\mathbf{w}^{-1}((0,\infty)),\R)\)
 and that for every nonempty compact \(E\subseteq \mathbf{w}^{-1}((0,\infty))\)
 it holds that
 \begin{equation}\llabel{positive-phase-hessian-limit}
  \lim_{k\to\infty}\sup_{x\in E}
  \opnorm{\Hess{\mathbf{v}_{\theta(k)}}(x)-\Hess{\mathbf{w}}(x)}=0\dott
 \end{equation}
}
\argument{
 \lref{infimum};
 \lref{rescaling};
 \lref{rescaled-equation};
}{
 that for all \(k\in\mathbb N\), \(x\in(\mathbf{v}_k)^{-1}((0,\infty))\)
 it holds that
 \begin{equation}\llabel{rescaled-curvature}
  e^{\top}\Hess{\mathbf{v}_k}(x)e
  =e^{\top}\Hess{u}(\mathbf{a}_k+r_kx)e\ge-m\dott
 \end{equation}
}
\argument{
 \lref{positive-phase-inclusion};
 \lref{positive-phase-hessian-limit};
 \lref{rescaled-curvature};
}{
 that for all \(x\in \mathbf{w}^{-1}((0,\infty))\) it holds that
 \begin{equation}\llabel{limit-curvature}
  e^{\top}\Hess{\mathbf{w}}(x)e
  =\lim_{k\to\infty}e^{\top}\Hess{\mathbf{v}_{\theta(k)}}(x)e\ge-m\dott
 \end{equation}
}
\argument{
 \lref{rescaled-equation};
 \lref{positive-phase-inclusion};
 \lref{positive-phase-hessian-limit};
 the fact that \(F\in C(\Sn{n},\R)\);
}{
 that for all \(x\in \mathbf{w}^{-1}((0,\infty))\) it holds that
 \begin{equation}\llabel{limit-equation}
  F(\Hess{\mathbf{w}}(x))
  =\lim_{k\to\infty}F(\Hess{\mathbf{v}_{\theta(k)}}(x))=1\dott
 \end{equation}
}
In the following let \(D\) be the connected component of
\(\mathbf{w}^{-1}((0,\infty))\) which satisfies that \(0\in D\),
let \(q\colon D\to\R\) satisfy for all \(x\in D\) that
\begin{equation}\llabel{q}
 q(x)=e^{\top}\Hess{\mathbf{w}}(x)e,
\end{equation}
and let \(b\colon D\to\Sn{n}\) satisfy for all \(x\in D\) that
\begin{equation}\llabel{b}
 b(x)=\grad{F}(\Hess{\mathbf{w}}(x))\ifnocf.
\end{equation}
\cfload[.]
\startnewargseq
\argument{
 \lref{limit-equation};
 \lref{q};
 \lref{b};
 \cref{cv:curvature} (applied with \(U\curvearrowleft D\), \(v\curvearrowleft \mathbf{w}|_D\),
 \(a\curvearrowleft b\), \(w\curvearrowleft q\)
 in the notation of \cref{cv:curvature});
}{
 that \(b\in C(D,\Sn{n})\), that for all \(x\in D\) it holds that
 \(\Lambda\mathbb I_n\matge b(x)\matge\lambda\mathbb I_n\), and that
 \(q\in C(D,\R)\) is a \viscsuper{} of
 \begin{equation}\llabel{linearized}
  \tr(b(x)\Hess{q})=0
 \end{equation}
 in \(D\)\dott
}
\argument{
 \lref{attained-curvature};
 \lref{limit-curvature};
 \lref{q};
 \lref{linearized};
 \cref{cv:strong-min} (applied with \(U\curvearrowleft D\), \(a\curvearrowleft b\),
 \(w\curvearrowleft q\),
 \(\mathbf{x}\curvearrowleft0\) in the notation of \cref{cv:strong-min});
}{
 that for all \(x\in D\) it holds that
 \begin{equation}\llabel{constant-curvature}
  e^{\top}\Hess{\mathbf{w}}(x)e=-m\dott
 \end{equation}
}
In the following let \(\mathbf{g}\colon\R\to\R\) satisfy for all \(t\in\R\) that \(\mathbf{g}(t)=\mathbf{w}(te)\)
and let \(J\) be the connected component of \(\mathbf{g}^{-1}((0,\infty))\)
which satisfies that \(0\in J\) \cfload.
\startnewargseq
\argument{
 \lref{constant-curvature};
 the fact that \(\{te\colon t\in J\}\subseteq D\);
 the fundamental theorem of calculus;
}{
 that for all \(t\in J\) it holds that
 \begin{equation}\llabel{line-profile}
  0<\mathbf{g}(t)=\mathbf{g}(0)+t\mathbf{g}'(0)-\frac{mt^2}{2}\dott
 \end{equation}
}
\argument{
 \lref{line-profile};
 the fact that \(m>0\);
 the fact that \(\mathbf{g}\in C^1(\R,\R)\); the fact that for all \(t\in\R\) it holds
 that \(\mathbf{g}(t)\ge0\);
}{
 that \(J\) is bounded and that there exists \(\beta\in(0,\infty)\) which
 satisfies that 
 \begin{equation}\llabel{endpoint}
  \beta=\sup_{t\in J}t\qquad\text{and}\qquad\mathbf{g}(\beta)=\mathbf{g}'(\beta)=0\dott
 \end{equation}
}
\startnewargseq
\argument{
 \lref{line-profile};
 \lref{endpoint};
}{
 that for all \(t\in J\) it holds that
 \begin{equation}\llabel{contradiction}
  0<\mathbf{g}(t)=-\frac{m(t-\beta)^2}{2}<0\dott
 \end{equation}
}
This contradiction proves 
 \lref{positive-hessian}\dott

\startnewargseq
\argument{
 \lref{case-higher};
 \cref{cv:strong-equation};
}{
 that there exists \(N\subseteq\R^n\) with Lebesgue measure zero which
 satisfies for all \(x\in\R^n\backslash N\) that \(\grad{u}\)
 is differentiable at \(x\) and that for all \(x\in u^{-1}(\{0\})\backslash N\)
 it holds that
 \begin{equation}\llabel{zero-hessian}
  \Hess{u}(x)=0\dott
 \end{equation}
}
\startnewargseq
\argument{
 \lref{lipschitz};
 \lref{positive-hessian};
 \lref{zero-hessian};
}{
 that for all \(x\in\R^n\backslash N\) it holds that
 \begin{equation}\llabel{hessian}
  \Hess{u}(x)\matge0\dott
 \end{equation}
}
In the following let \(\eta\in C^\infty(\R^n,[0,\infty))\) satisfy that
\begin{enumerate}[label=(\Roman*)]
 \item for all \(x\in\R^n\backslash\ball{1}{0}\) it holds that
 \(\eta(x)=0\), and
 \item it holds that \(\int_{\R^n}\eta(x)\,\mathrm{d}x=1\)
\end{enumerate}
and for every \(\delta\in(0,\infty)\) let \(p_\delta\colon\R^n\to\R\) satisfy for all
\(x\in\R^n\) that
\begin{equation}\llabel{mollification}
 p_\delta(x)=\int_{\R^n}\eta(y)u(x-\delta y)\,\mathrm{d}y\ifnocf.
\end{equation}
\cfload[.]
\startnewargseq
\argument{
 \lref{lipschitz};
 \lref{hessian};
 \lref{mollification};
 the fact that \(N\) has Lebesgue measure zero;
}{
 that for all \(\delta\in(0,\infty)\) it holds that
 \(p_\delta\in C^\infty(\R^n,\R)\) and that for all \(x\in\R^n\) it holds that
 \begin{equation}\llabel{mollified-hessian}
  \Hess{p_\delta}(x)
  =\int_{\R^n\backslash N}\delta^{-n}
  \eta\biggl(\frac{x-y}{\delta}\biggr)\Hess{u}(y)\,\mathrm{d}y\matge0\dott
 \end{equation}
}
\argument{
 \lref{mollified-hessian};
}{
 that for all \(\delta\in(0,\infty)\) it holds that \(p_\delta\) is convex\dott
}
\argument{
 \lref{mollification};
 the fact that \(u\) is continuous;
}{
 that for all \(r\in(0,\infty)\) it holds that
 \begin{equation}\llabel{mollified-limit}
  \lim_{\delta\searrow0}\sup_{x\in\ball{r}{0}}\abs{p_\delta(x)-u(x)}=0\dott
 \end{equation}
}
\argument{
 \lref{mollified-limit};
 the fact that for all \(\delta\in(0,\infty)\) it holds that \(p_\delta\) is convex;
}{
 that \(u\) is convex in the case \(n>1\)\dott
}
\end{aproof}

\begin{athm}{corollary}{cv:sharp}
Let \(n\in\mathbb N\backslash\{1\}\), \(\lambda,\Lambda\in(0,\infty)\), let \(F\in C^1(\Sn{n},\R)\) be convex and
\unifell{\lambda}{\Lambda}, assume \(F(0)=0\), let
\(u\in C(\R^n,\R)\) be a \viscsol{} of
\(\max\{-u,F(\Hess{u})-1\}=0\) in \(\R^n\), and assume
\(u^{-1}(\{0\})\ne\emptyset\)\dott \cfload[.]
Then
\begin{enumerate}[label=(\roman*)]
 \item\llabel{item-closed-convex} it holds that \(u^{-1}(\{0\})\) is closed
 and convex,
 \item\llabel{item-hessian} there exists \(N\subseteq\R^n\) with Lebesgue
 measure zero such that for all \(x\in\R^n\backslash N\) it holds that
 \(\grad{u}\) is differentiable at \(x\) and that
 \begin{equation}\llabel{hessian}
  \lambda^{-1}\mathbb I_n\matge\Hess{u}(x)\matge0
  \qquad\text{and}\qquad \tr(\Hess{u}(x))\le\lambda^{-1},
 \end{equation}
 and
 \item\llabel{item-distance} it holds for all \(x\in\R^n\) that
 \begin{equation}\llabel{distance}
  \abs{\grad{u}(x)}\le\lambda^{-1}\inf_{z\in u^{-1}(\{0\})}\abs{x-z}
  \qquad\text{and}\qquad
  0\le u(x)\le\frac{\inf_{z\in u^{-1}(\{0\})}\abs{x-z}^2}{2\lambda}.
 \end{equation}
\end{enumerate}
\cfout
\end{athm}

\begin{aproof}
\argument{
 \cref{cv:global-bound};
}{
 that \(\grad{u}\) is globally Lipschitz continuous, that for all
 \(x\in\R^n\) it holds that \(u(x)\ge0\), and that
 \begin{equation}\llabel{regularity}
  u\in C^1(\R^n,\R)
  \qquad\text{and}\qquad
  u|_{\R^n\backslash u^{-1}(\{0\})}\in C^2(\R^n\backslash u^{-1}(\{0\}),\R),
 \end{equation}
 and that
 for all \(z\in u^{-1}(\{0\})\) it holds that
 \begin{equation}\llabel{zero-gradient}
  \grad{u}(z)=0\dott
 \end{equation}
}
\argument{
 \cref{thm:convexity};
}{
 that \llabel{arg1} \(u\) is convex\dott
}
\argument{
 \lref{regularity};
\lref{arg1};
 the fact that for all \(x\in\R^n\) it holds that \(u(x)\ge0\);
}{
 \lref{item-closed-convex}\dott
}
\startnewargseq
\argument{
 \lref{regularity};
 the fact that \(u\) is convex;
 the assumption that \(u\) is a \viscsol{} of
 \(\max\{-u,F(\Hess{u})-1\}=0\) in \(\R^n\);
}{
 that for all \(x\in\R^n\backslash u^{-1}(\{0\})\) it holds that
 \begin{equation}\llabel{positive-phase}
  \Hess{u}(x)\matge0
  \qquad\text{and}\qquad F(\Hess{u}(x))=1\dott
 \end{equation}
}
\argument{
 \lref{positive-phase};
 the assumption that \(F\) is \unifell{\lambda}{\Lambda};
 the assumption that \(F(0)=0\);
}{
 that for all \(x\in\R^n\backslash u^{-1}(\{0\})\) it holds that
 \begin{equation}\llabel{trace-bound}
  0\le\lambda\tr(\Hess{u}(x))
  \le F(\Hess{u}(x))-F(0)=1\dott
 \end{equation}
}
\argument{
 \lref{positive-phase};
 \lref{trace-bound};
 the spectral theorem for real symmetric matrices;
}{
 that for all \(x\in\R^n\backslash u^{-1}(\{0\})\) it holds that
 \begin{equation}\llabel{positive-bound}
  \lambda^{-1}\mathbb I_n\matge\Hess{u}(x)\matge0
  \qquad\text{and}\qquad
  \opnorm{\Hess{u}(x)}\le\tr(\Hess{u}(x))\le\lambda^{-1}\dott
 \end{equation}
}
\argument{
 \cref{cv:strong-equation};
}{
 that there exists \(N\subseteq\R^n\) with Lebesgue measure zero which
 satisfies for all \(x\in\R^n\backslash N\) that \(\grad{u}\) is
 differentiable at \(x\) and that for all
 \(x\in u^{-1}(\{0\})\backslash N\) it holds that
 \begin{equation}\llabel{zero-hessian}
  \Hess{u}(x)=0\dott
 \end{equation}
}
\startnewargseq
\argument{
 \lref{positive-bound};
 \lref{zero-hessian};
 the fact that for all \(x\in\R^n\backslash N\) it holds that
 \(\grad{u}\) is differentiable at \(x\);
}{
 \lref{item-hessian}\dott
}
\startnewargseq
\argument{
 \lref{regularity};
 \lref{zero-gradient};
 \lref{positive-bound};
 \cref{cv:gradient-lipschitz} (applied with \(L\curvearrowleft\lambda^{-1}\),
 \(K\curvearrowleft u^{-1}(\{0\})\)
 in the notation of \cref{cv:gradient-lipschitz});
}{
 that for all \(x,y\in\R^n\) it holds that
 \begin{equation}\llabel{lipschitz}
  \abs{\grad{u}(x)-\grad{u}(y)}\le\lambda^{-1}\abs{x-y}\dott
 \end{equation}
}
\argument{
 \lref{zero-gradient};
 \lref{lipschitz};
}{
 that for all \(x\in\R^n\), \(z\in u^{-1}(\{0\})\) it holds that
 \begin{equation}\llabel{gradient-bound}
  \abs{\grad{u}(x)}=\abs{\grad{u}(x)-\grad{u}(z)}
  \le\lambda^{-1}\abs{x-z}\dott
 \end{equation}
}
\argument{
 \lref{regularity};
 \lref{gradient-bound};
 the fact that for all \(z\in u^{-1}(\{0\})\) it holds that \(u(z)=0\);
 the fundamental theorem of calculus;
}{
 that for all \(x\in\R^n\), \(z\in u^{-1}(\{0\})\) it holds that
 \begin{equation}\llabel{value-bound}
  \begin{aligned}
   0\le u(x)
   =u(x)-u(z)
     =\int_0^1\ip{\grad{u}(z+s(x-z)),x-z}\,\mathrm{d}s\le\int_0^1\frac{s\abs{x-z}^2}{\lambda}\,\mathrm{d}s
     =\frac{\abs{x-z}^2}{2\lambda}\dott
  \end{aligned}
 \end{equation}
}
\argument{
 \lref{gradient-bound};
 \lref{value-bound};
 the assumption that \(u^{-1}(\{0\})\ne\emptyset\);
}{
 \lref{item-distance}\dott
}
\end{aproof}

\section{Recession geometry and quadratic blow-downs}\label{geo:section}

In this section we study, in dimensions $n\geq2$, the recession cone of the contact set of
a global solution and the blow-downs of the solution; thereby, we essentially prove
\cref{thm:structure.item2} and the description of the recession cone in
\cref{thm:structure.item1} in \cref{thm:structure} above.

\subsection{Recession cones and directions of monotonicity}\label{geo:sub-monotonicity}

In this subsection we show that, for every global solution with nonempty contact set, the
recession cone of the contact set consists of the directions in which the solution is nonincreasing (see
\cref{geo:monotonicity} below, whose assumptions hold by \cref{cv:global-bound},
\cref{thm:convexity}, and \cref{cv:sharp} above). Moreover, we collect elementary properties of
the recession cones of nonempty closed convex sets (see \cref{geo:recession} below; cf.,
\eg, \cite[Section~1.4]{Bertsekas}).

\begin{athm}{lemma}{geo:monotonicity}
Let \(n\in\mathbb N\), \(\mathfrak{C}\in\R\), let
\(u\in C^1(\R^n,\R)\) be convex, let \(K\subseteq\R^n\) and \(L\subseteq\R^n\)
satisfy \(K=u^{-1}(\{0\})\), \(K\ne\emptyset\), and
\(L=\rec(K)\cap(-\rec(K))\),
and assume for all \(x\in\R^n\) that
\begin{equation}\llabel{growth}
 \textstyle 0\le u(x)\le\mathfrak{C}\inf_{z\in K}\abs{x-z}^2\ifnocf.
\end{equation}
\cfload[.]
Then
\begin{equation}\llabel{recession}
 \rec(K)=(\midcap_{x\in\R^n}\{v\in\R^n\colon\ip{\grad{u}(x),v}\le0\})
\end{equation}
and
\begin{equation}\llabel{lineality}
 \begin{split}
  L
  =(\midcap_{x\in\R^n}\{v\in\R^n\colon\ip{\grad{u}(x),v}=0\})
  =(\midcap_{x\in\R^n,\,t\in\R}\{v\in\R^n\colon u(x+tv)=u(x)\})\ifnocf.
 \end{split}
\end{equation}
\cfout[.]
\end{athm}

\begin{aproof}
\argument{
 \lref{growth};
 the fact that for all \(v\in\rec(K)\), \(z\in K\), \(t\in[0,\infty)\)
 it holds that \(z+tv\in K\);
}{
 that for all \(v\in\rec(K)\), \(z\in K\), \(x\in\R^n\),
 \(t\in[0,\infty)\) it holds that
 \begin{equation}\llabel{ray-bound}
  0\le u(x+tv)\le\max\{\mathfrak{C},0\}\inf_{y\in K}\abs{x+tv-y}^2
  \le\max\{\mathfrak{C},0\}\abs{x-z}^2\dott
 \end{equation}
}
\argument{
 \lref{ray-bound};
 the assumption that \(u\) is convex;
 the assumption that \(u\in C^1(\R^n,\R)\);
}{
 that for all \(v\in\rec(K)\), \(z\in K\), \(x\in\R^n\),
 \(t\in(0,\infty)\) it holds that
 \begin{equation}\llabel{slope-bound}
  \ip{\grad{u}(x),v}\le\frac{u(x+tv)-u(x)}{t}
  \le\frac{\max\{\mathfrak{C},0\}\abs{x-z}^2-u(x)}{t}\dott
 \end{equation}
}
\argument{
 \lref{slope-bound};
 the assumption that \(K\ne\emptyset\);
}{
 that
 \begin{equation}\llabel{recession-inclusion}
  \rec(K)\subseteq(\midcap_{x\in\R^n}
  \{v\in\R^n\colon\ip{\grad{u}(x),v}\le0\})\dott
 \end{equation}
}
\argument{
 \lref{growth};
 the assumption that \(u\in C^1(\R^n,\R)\);
 the fact that for all \(z\in K\) it holds that \(u(z)=0\);
 the fundamental theorem of calculus;
}{
 that for all
 \(v\in(\midcap_{x\in\R^n}\{w\in\R^n\colon\ip{\grad{u}(x),w}\le0\})\),
 \(z\in K\), \(t\in[0,\infty)\) it holds that
 \begin{equation}\llabel{zero-ray}
  0\le u(z+tv)=\int_0^t\ip{\grad{u}(z+sv),v}\,\mathrm{d}s\le0\dott
 \end{equation}
}
\argument{
 \lref{recession-inclusion};
 \lref{zero-ray};
 the fact that \(K=u^{-1}(\{0\})\);
}{
 \lref{recession}\dott
}
\startnewargseq
\argument{
 \lref{recession};
 the fact that \(L=\rec(K)\cap(-\rec(K))\);
}{
 that
 \begin{equation}\llabel{gradient-directions}
  L=(\midcap_{x\in\R^n}\{v\in\R^n\colon\ip{\grad{u}(x),v}=0\})\dott
 \end{equation}
}
\argument{
 \lref{gradient-directions};
 the assumption that \(u\in C^1(\R^n,\R)\);
 the fundamental theorem of calculus;
}{
 that for all \(v\in L\), \(x\in\R^n\), \(t\in\R\) it holds that
 \begin{equation}\llabel{invariance}
  u(x+tv)-u(x)=\int_0^t\ip{\grad{u}(x+sv),v}\,\mathrm{d}s=0\dott
 \end{equation}
}
\argument{
 the assumption that \(u\in C^1(\R^n,\R)\);
}{
 that for all
 \(v\in(\midcap_{y\in\R^n,\,t\in\R}\{w\in\R^n\colon u(y+tw)=u(y)\})\),
 \(x\in\R^n\) it holds that
 \begin{equation}\llabel{invariant-derivative}
  \ip{\grad{u}(x),v}=\lim_{h\to0}\frac{u(x+hv)-u(x)}{h}=0\dott
 \end{equation}
}
\argument{
 \lref{gradient-directions};
 \lref{invariance};
 \lref{invariant-derivative};
}{
 \lref{lineality}\dott
}
\end{aproof}

\begin{athm}{lemma}{geo:recession}
Let \(n\in\mathbb N\), let \(K\subseteq\R^n\) be closed and convex, let
\(z\in K\), and for every \(R\in[1,\infty)\) let \(\mathbf{K}_R\subseteq\R^n\)
satisfy
\begin{equation}\llabel{dilations}
 \mathbf{K}_R=\{R^{-1}(x-z)\colon x\in K\}\ifnocf.
\end{equation}
\cfload[.]
Then
\begin{enumerate}[label=(\roman*)]
 \item\llabel{item-nesting} it holds for all \(R,S\in[1,\infty)\) with
 \(R\le S\) that \(\mathbf{K}_S\subseteq \mathbf{K}_R\),
 \item\llabel{item-intersection} it holds that
 \((\midcap_{R\in[1,\infty)}\mathbf{K}_R)=\rec(K)\),
 \item\llabel{item-exclusion} for every compact
 \(E\subseteq\R^n\backslash\rec(K)\) there exists \(R\in[1,\infty)\)
 such that for all \(S\in[R,\infty)\) it holds that
 \(E\cap \mathbf{K}_S=\emptyset\),
 \item\llabel{item-escaping} it holds for all
 \((x_j)_{j\in\mathbb N}\in(K\backslash\{z\})^{\mathbb N}\),
 \(v\in\R^n\) with
 \(\limsup_{j\to\infty}\abs{x_j-z}=\infty\) and
 \(\limsup_{j\to\infty}\abs{(x_j-z)\abs{x_j-z}^{-1}-v}=0\) that
 \(v\in\rec(K)\) and \(\abs{v}=1\), and
 \item\llabel{item-bounded} it holds that \(K\) is bounded if and only if
 \(\rec(K)=\{0\}\).
\end{enumerate}
\cfout
\end{athm}

\begin{aproof}
\argument{
 \lref{dilations};
 the assumption that \(K\) is convex;
 the assumption that \(z\in K\);
}{
 that for all \(R,S\in[1,\infty)\), \(y\in \mathbf{K}_S\) with \(R\le S\)
 it holds that
 \begin{equation}\llabel{nesting-combination}
  z+Ry=(1-R/S)z+(R/S)(z+Sy)\in K\dott
 \end{equation}
}
\argument{
 \lref{dilations};
 \lref{nesting-combination};
}{
 \lref{item-nesting}\dott
}
\startnewargseq
\argument{
 the assumption that \(K\) is convex;
}{
 that for all \(v\in\R^n\), \(x\in K\), \(s\in[0,\infty)\),
 \(T\in(s,\infty)\) with
 \(\{z+tv\colon t\in[0,\infty)\}\subseteq K\) it holds that
 \begin{equation}\llabel{ray-combination}
  (1-s/T)x+(s/T)(z+Tv)=x+sv+(s/T)(z-x)\in K\dott
 \end{equation}
}
\argument{
 \lref{ray-combination};
 the assumption that \(K\) is closed;
}{
 that for all \(v\in\R^n\), \(x\in K\), \(s\in[0,\infty)\) with
 \(\{z+tv\colon t\in[0,\infty)\}\subseteq K\) it holds that
 \begin{equation}\llabel{ray-limit}
  x+sv=\lim_{T\to\infty}(x+sv+(s/T)(z-x))\in K\dott
 \end{equation}
}
\argument{
 \lref{ray-limit};
 the assumption that \(z\in K\);
}{
 that
 \begin{equation}\llabel{rays}
  \rec(K)=(\midcap_{t\in[0,\infty)}\{v\in\R^n\colon z+tv\in K\})\dott
 \end{equation}
}
\argument{
 \lref{dilations};
 \lref{rays};
 the assumption that \(K\) is convex;
 the assumption that \(z\in K\);
}{
 \lref{item-intersection}\dott
}
\startnewargseq
\argument{
 \lref{dilations};
 \lref{item-nesting};
 \lref{item-intersection};
 the assumption that \(K\) is closed;
}{
 that for every compact \(E\subseteq\R^n\backslash\rec(K)\) and all
 \(j\in\mathbb N\) it holds that \(E\cap \mathbf{K}_j\) is compact and that
 \begin{equation}\llabel{empty-intersection}
  (\midcap_{k\in\mathbb N}(E\cap \mathbf{K}_k))=E\cap\rec(K)=\emptyset\dott
 \end{equation}
}
\argument{
 \lref{item-nesting};
 \lref{empty-intersection};
 the fact that every decreasing sequence of nonempty compact subsets of
 \(\R^n\) has nonempty intersection;
}{
 \lref{item-exclusion}\dott
}

To prove \lref{item-escaping}, let
\((x_j)_{j\in\mathbb N}\in(K\backslash\{z\})^{\mathbb N}\),
\(v\in\R^n\) satisfy
\begin{equation}\llabel{escape-limits}
 \limsup_{j\to\infty}\abs{x_j-z}=\infty
 \qquad\text{and}\qquad
 \limsup_{j\to\infty}\abs{(x_j-z)\abs{x_j-z}^{-1}-v}=0\ifnocf.
\end{equation}
\cfload[.]
\startnewargseq
\argument{
 the assumption that \(K\) is convex;
 the assumption that \(z\in K\);
 the fact that for all \(j\in\mathbb N\) it holds that \(x_j\in K\);
}{
 that for all \(j\in\mathbb N\), \(s\in[0,\abs{x_j-z}]\) it holds that
 \begin{equation}\llabel{escape-segment}
  z+s(x_j-z)\abs{x_j-z}^{-1}
  =\left(1-\frac{s}{\abs{x_j-z}}\right)z
   +\frac{s}{\abs{x_j-z}}x_j\in K\dott
 \end{equation}
}
\argument{
 \lref{escape-limits};
}{
 that \llabel{ray-approximation}for all \(s\in[0,\infty)\),
 \(m\in\mathbb N\) there exists \(j\in\mathbb N\) such that
 \(\abs{x_j-z}\ge s\) and
 \(\abs{(x_j-z)\abs{x_j-z}^{-1}-v}\le m^{-1}\)\dott
}
\argument{
 \lref{ray-approximation};
 \lref{escape-segment};
 the assumption that \(K\) is closed;
}{
 that \(\abs{v}=1\) and that
 \begin{equation}\llabel{escape-ray}
  \{z+sv\colon s\in[0,\infty)\}\subseteq K\dott
 \end{equation}
}
\argument{
 \lref{rays};
 \lref{escape-ray};
 the fact that \((x_j)_{j\in\mathbb N}\) and \(v\) were arbitrary;
}{
 \lref{item-escaping}\dott
}

\startnewargseq
\argument{
 \lref{item-escaping};
 the fact that \(\{v\in\R^n\colon\abs{v}=1\}\) is compact;
}{
 that \llabel{unbounded-direction}if \(K\) is unbounded, then there exists
 \(v\in\rec(K)\) such that \(\abs{v}=1\)\dott
}
\argument{
 \lref{unbounded-direction};
 \lref{rays};
 the fact that for all \(v\in\R^n\backslash\{0\}\) it holds that
 \(\lim_{s\to\infty}\abs{z+sv}=\infty\);
}{
 \lref{item-bounded}\dott
}
\end{aproof}

\subsection{Restriction to the orthogonal complement of the lineality space}\label{geo:sub-splitting}

In \cref{geo:splitting} below we show that every nonzero global solution with nonempty
contact set is invariant under translations in the directions of the lineality space, and
that, if the lineality space is nonzero, the restriction of the solution to the orthogonal complement of the
lineality space is a lower-dimensional global solution whose contact set has a recession
cone without lines.

\begin{athm}{proposition}{geo:splitting}
Let \(n\in\mathbb N\backslash\{1\}\), \(\lambda,\Lambda\in(0,\infty)\), let
\(F\in C^1(\Sn{n},\R)\) be convex and \unifell{\lambda}{\Lambda}, assume
\(F(0)=0\), let \(u\in C(\R^n,\R)\) be a \viscsol{} of
\(\max\{-u,F(\Hess{u})-1\}=0\) in \(\R^n\), let
\(K\subseteq\R^n\), \(\cC\subseteq\R^n\), \(L\subseteq\R^n\),
\(d\in\mathbb N\) satisfy
\(K=u^{-1}(\{0\})\notin\{\emptyset,\R^n\}\),
\(\cC=\rec(K)\), \(L=\cC\cap(-\cC)\), and
\(d=\dim(L^\perp)\), let \(z\in K\), \(J\in\R^{n\times d}\) satisfy
\(J^{\top}J=\mathbb I_d\) and \(J(\R^d)=L^\perp\),
let \(A\in\Sn{n}\),
\(q\in C^2(\R^n,\R)\) satisfy for all \(x\in\R^n\) that
\(\Hess{q}(x)=A\), and let
\(\mathbf u\colon\R^d\to\R\), \(\mathbf F\colon\Sn{d}\to\R\)
satisfy for all \(\xi\in\R^d\), \(M\in\Sn{d}\) that
\begin{equation}\llabel{quotients}
 \mathbf u(\xi)=u(z+J\xi)
 \qquad\text{and}\qquad \mathbf F(M)=F(JMJ^{\top})\ifnocf.
\end{equation}
\cfload[.]
Then
\begin{enumerate}[label=(\roman*)]
 \item\llabel{item-invariance} it holds for all \(\xi\in\R^d\), \(\ell\in L\)
 that \(u(z+J\xi+\ell)=\mathbf u(\xi)\),
 \item\llabel{item-operator} it holds that \(\mathbf F\in C^1(\Sn{d},\R)\),
 that \(\mathbf F\) is convex and \unifell{\lambda}{\Lambda}, and that
 \(\mathbf F(0)=0\),
 \item\llabel{item-solution} it holds that \(\mathbf u\in C(\R^d,\R)\)
 and that \(\mathbf u\) is a \viscsol{} of
 \(\max\{-\mathbf u,\mathbf F(\Hess{\mathbf u})-1\}=0\) in \(\R^d\),
 \item\llabel{item-products} it holds that
 \(K=\{z+J\xi+\ell\colon\xi\in\mathbf u^{-1}(\{0\}),\ \ell\in L\}\)
 and
 \(\cC=\{J\eta+\ell\colon\eta\in\rec(\mathbf u^{-1}(\{0\})),\ \ell\in L\}\),
 \item\llabel{item-pointed} it holds that
 \(\rec(\mathbf u^{-1}(\{0\}))\cap(-\rec(\mathbf u^{-1}(\{0\})))=\{0\}\), and
 \item\llabel{item-limits} for all
 \((R_j)_{j\in\mathbb N}\in(0,\infty)^{\mathbb N}\)
 with \(\liminf_{j\to\infty}R_j=\infty\) and with the property that for all
 \(r\in(0,\infty)\) it holds that
 \(\limsup_{j\to\infty}\sup_{x\in\ball{r}{0}}
 \abs{(R_j)^{-2}u(z+R_jx)-q(x)}=0\)
 we have for all \(x\in\R^n\), \(\xi\in\R^d\), \(\ell\in L\) that
 \begin{equation}\llabel{quadratic-invariance}
  q(x+\ell)=q(x),\qquad A\ell=0,\qquad\text{and}\qquad
  \Hess{(q\circ J)}(\xi)=J^{\top}AJ.
 \end{equation}
\end{enumerate}
\cfout
\end{athm}

\begin{aproof}
\argument{
 \cref{thm:convexity};
}{
 that \(u\) is convex\dott
}
\argument{
 \cref{cv:sharp};
}{
 that \(K\) is closed and convex and that
 for all \(x\in\R^n\) it holds that
 \begin{equation}\llabel{contact-regularity}
 0\le u(x)\le(2\lambda)^{-1}\inf_{z\in K}\abs{x-z}^2\dott
 \end{equation}}
 \argument{
 \cref{cv:global-bound};
}{
 that \(u\in C^1(\R^n,\R)\)\dott\llabel{regularity}
}
\argument{\lref{regularity};
 \lref{contact-regularity};
 \cref{geo:monotonicity};
 the fact that \(u\) is convex;
 the fact that for every nonempty closed convex \(E\subseteq\R^n\)
 we have that \(\rec(E)\) is a closed convex cone and that
 \(\rec(E)\cap(-\rec(E))\) is a linear subspace of \(\R^n\);
}{
 that \(\cC\) is a closed convex cone, that \(L\) is a linear subspace of
 \(\R^n\), and that
 for all \(x\in\R^n\), \(\ell\in L\) it holds that
 \begin{equation}\llabel{invariance}
  u(x+\ell)=u(x)\dott
 \end{equation}
}
\argument{
 \lref{quotients};
 \lref{invariance};
}{
 \lref{item-invariance}\dott
}
\startnewargseq
\argument{
 the assumption that \(J^{\top}J=\mathbb I_d\);
 the assumption that \(J(\R^d)=L^\perp\);
}{
 that for all \(x\in\R^n\) it holds that
 \begin{equation}\llabel{decomposition}
  x-z=JJ^{\top}(x-z)+(\mathbb I_n-JJ^{\top})(x-z)
  \qquad\text{and}\qquad (\mathbb I_n-JJ^{\top})(x-z)\in L\dott
 \end{equation}
}
\argument{
 \lref{decomposition};
 \lref{item-invariance};
}{
 that for all \(x\in\R^n\) it holds that
 \begin{equation}\llabel{reconstruction}
  u(x)=\mathbf u(J^{\top}(x-z))\dott
 \end{equation}
}
\argument{
 the assumption that \(J^{\top}J=\mathbb I_d\);
}{
 that for all \(N\in\Sn{d}\) it holds that
 \begin{equation}\llabel{matrix-square}
  (JNJ^{\top})^2=JN^2J^{\top}
  \qquad\text{and}\qquad \tr(JN^2J^{\top})=\tr(N^2)\dott
 \end{equation}
}
\argument{
 \lref{quotients};
 \lref{matrix-square};
 the assumption that \(F\) is \unifell{\lambda}{\Lambda};
}{
 that for all \(M,N\in\Sn{d}\) it holds that
 \begin{equation}\llabel{reduced-ellipticity}
  \lambda\tr(N^2)\le\mathbf F(M+N^2)-\mathbf F(M)
  =F(JMJ^{\top}+(JNJ^{\top})^2)-F(JMJ^{\top})
  \le\Lambda\tr(N^2)\dott
 \end{equation}
}
\argument{
 \lref{quotients};
 the assumption that \(F\in C^1(\Sn{n},\R)\) is convex;
 the assumption that \(F(0)=0\);
}{
 that \llabel{operator-properties}\(\mathbf F\in C^1(\Sn{d},\R)\), that \(\mathbf F\) is convex,
 and that \(\mathbf F(0)=0\)\dott
}
\argument{
 \lref{operator-properties};
 \lref{reduced-ellipticity};
}{
 \lref{item-operator}\dott
}
In the following for every \(\psi\in C^2(\R^d,\R)\) let
\(\phi_\psi\colon\R^n\to\R\) satisfy for all \(x\in\R^n\) that
\begin{equation}\llabel{test-lift}
 \phi_\psi(x)=\psi(J^{\top}(x-z))\ifnocf.
\end{equation}
\cfload[.]
\startnewargseq
\argument{
 \lref{reconstruction};
 \lref{test-lift};
 the assumption that \(J^{\top}J=\mathbb I_d\);
 the chain rule;
}{
 that for all \(\psi\in C^2(\R^d,\R)\), \(\xi\in\R^d\) we have that
 \begin{enumerate}[label=(\Roman*)]
  \item it holds that \(\phi_\psi\in C^2(\R^n,\R)\),
  \item\llabel{contact-min} if \(\mathbf u-\psi\) has a local minimum at \(\xi\), then
  \(u-\phi_\psi\) has a local minimum at \(z+J\xi\),
  \item\llabel{contact-max} if \(\mathbf u-\psi\) has a local maximum at \(\xi\), then
  \(u-\phi_\psi\) has a local maximum at \(z+J\xi\), and
  \item\llabel{test-hessian} it holds that
  \(\Hess{\phi_\psi}(z+J\xi)=J\Hess{\psi}(\xi)J^{\top}\)\dott
 \end{enumerate}
}
\argument{
 \lref{quotients};
 \lref{contact-min};
 \lref{test-hessian};
 the assumption that \(u\) is a \viscsuper{} of
 \(\max\{-u,F(\Hess{u})-1\}=0\) in \(\R^n\);
}{
 that for all \(\xi\in\R^d\), \(\psi\in C^2(\R^d,\R)\) with the property
 that \(\mathbf u-\psi\) has a local minimum at \(\xi\) we have that
 \begin{equation}\llabel{super-test}
  \max\{-\mathbf u(\xi),\mathbf F(\Hess{\psi}(\xi))-1\}
  =\max\{-u(z+J\xi),F(\Hess{\phi_\psi}(z+J\xi))-1\}\le0\dott
 \end{equation}
}
\argument{
 \lref{quotients};
 \lref{contact-max};
 \lref{test-hessian};
 the assumption that \(u\) is a \viscsub{} of
 \(\max\{-u,F(\Hess{u})-1\}=0\) in \(\R^n\);
}{
 that for all \(\xi\in\R^d\), \(\psi\in C^2(\R^d,\R)\) with the property
 that \(\mathbf u-\psi\) has a local maximum at \(\xi\) we have that
 \begin{equation}\llabel{sub-test}
  \max\{-\mathbf u(\xi),\mathbf F(\Hess{\psi}(\xi))-1\}
  =\max\{-u(z+J\xi),F(\Hess{\phi_\psi}(z+J\xi))-1\}\ge0\dott
 \end{equation}
}
\argument{
 \lref{quotients};
 the assumption that \(u\in C(\R^n,\R)\);
}{
 that \llabel{quotient-continuity}\(\mathbf u\in C(\R^d,\R)\)\dott
}
\argument{
 \lref{quotient-continuity};
 \lref{super-test};
 \lref{sub-test};
}{
 \lref{item-solution}\dott
}
\startnewargseq
\argument{
 \lref{decomposition};
 \lref{reconstruction};
 the fact that \(K=u^{-1}(\{0\})\);
}{
 that
 \begin{equation}\llabel{contact-product}
  K=\{z+J\xi+\ell\colon\xi\in\mathbf u^{-1}(\{0\}),\ \ell\in L\}\dott
 \end{equation}
}
\argument{
 \lref{quotients};
 the assumption that \(K=u^{-1}(\{0\})\) and \(\cC=\rec(K)\);
}{
 that for all \(\ell\in L\), \(\eta\in\R^d\), \(\xi\in\mathbf u^{-1}(\{0\})\),
 \(t\in[0,\infty)\) with \(J\eta+\ell\in\cC\) it holds that
 \begin{equation}\llabel{ambient-contact-ray}
  z+J\xi\in K
  \qquad\text{and}\qquad z+J\xi+t(J\eta+\ell)\in K\dott
 \end{equation}
}
\argument{
 \lref{ambient-contact-ray};
 \lref{item-invariance};
 the fact that \(L\) is a linear subspace of \(\R^n\);
 the assumption that \(K=u^{-1}(\{0\})\);
}{
 that for all \(\ell\in L\), \(\eta\in\R^d\), \(\xi\in\mathbf u^{-1}(\{0\})\),
 \(t\in[0,\infty)\) with \(J\eta+\ell\in\cC\) it holds that
 \begin{equation}\llabel{quotient-contact-ray}
  \mathbf u(\xi+t\eta)=u(z+J(\xi+t\eta)+t\ell)
  =u(z+J\xi+t(J\eta+\ell))=0\dott
 \end{equation}
}
\argument{
 \lref{contact-product};
 the fact that \(L\) is a linear subspace of \(\R^n\);
}{
 that for all \(\eta\in\rec(\mathbf u^{-1}(\{0\}))\), \(\xi\in\mathbf u^{-1}(\{0\})\),
 \(q,\ell\in L\), \(t\in[0,\infty)\) it holds that
 \begin{equation}\llabel{lifted-contact-ray}
  (z+J\xi+q)+t(J\eta+\ell)
  =z+J(\xi+t\eta)+(q+t\ell)\in K\dott
 \end{equation}
}
\argument{
 \lref{lifted-contact-ray};
 \lref{contact-product};
}{
 that for all \(\eta\in\rec(\mathbf u^{-1}(\{0\}))\), \(\ell\in L\),
 \(t\in[0,\infty)\) it holds that
 \begin{equation}\llabel{translated-contact-set}
  K+t(J\eta+\ell)\subseteq K\dott
 \end{equation}
}
\argument{
 \lref{translated-contact-set};
 \lref{quotient-contact-ray};
 the assumption that \(\cC=\rec(K)\);
}{
 that for all \(\ell\in L\) it holds that
 \begin{equation}\llabel{recession-transfer}
  \{\eta\in\R^d\colon J\eta+\ell\in\cC\}
  =\rec(\mathbf u^{-1}(\{0\}))\dott
 \end{equation}
}
\argument{
 \lref{decomposition} (applied for every \(v\in\cC\) with
 \(x\curvearrowleft z+v\) in the notation of \lref{decomposition});
}{
 that for all \(v\in\cC\) it holds that
 \begin{equation}\llabel{recession-decomposition}
  (\mathbb I_n-JJ^{\top})v\in L
  \qquad\text{and}\qquad J(J^{\top}v)+(\mathbb I_n-JJ^{\top})v=v\in\cC\dott
 \end{equation}
}
\argument{
 \lref{recession-decomposition};
 \lref{recession-transfer} (applied for every \(v\in\cC\) with
 \(\ell\curvearrowleft(\mathbb I_n-JJ^{\top})v\) in the notation of \lref{recession-transfer});
}{
 that for all \(v\in\cC\) it holds that
 \begin{equation}\llabel{projected-recession-direction}
  J^{\top}v\in\{\eta\in\R^d\colon J\eta+(\mathbb I_n-JJ^{\top})v\in\cC\}
  =\rec(\mathbf u^{-1}(\{0\}))\dott
 \end{equation}
}
\argument{
 \lref{recession-decomposition};
 \lref{projected-recession-direction};
}{
 that
 \begin{equation}\llabel{recession-product-inclusion}
  \cC\subseteq\{J\eta+\ell\colon\eta\in\rec(\mathbf u^{-1}(\{0\})),\ \ell\in L\}\dott
 \end{equation}
}
\argument{
 \lref{recession-product-inclusion};
 \lref{contact-product};
 \lref{recession-transfer};
}{
 \lref{item-products}\dott
}
\startnewargseq
\argument{
 \lref{recession-transfer};
 the fact that \(L=\cC\cap(-\cC)\);
 the assumption that \(J^{\top}J=\mathbb I_d\);
 the assumption that \(J(\R^d)=L^\perp\);
}{
 that for all
 \(\eta\in\rec(\mathbf u^{-1}(\{0\}))\cap(-\rec(\mathbf u^{-1}(\{0\})))\)
 it holds that
 \begin{equation}\llabel{zero-lineality}
  J\eta\in L\cap L^\perp=\{0\}
  \qquad\text{and}\qquad \eta=J^{\top}J\eta=0\dott
 \end{equation}
}
\argument{
 \lref{zero-lineality};
 the fact that \(0\in\rec(\mathbf u^{-1}(\{0\}))\);
}{
 \lref{item-pointed}\dott
}

To prove \lref{item-limits}, let
\((R_j)_{j\in\mathbb N}\in(0,\infty)^{\mathbb N}\) satisfy
\(\liminf_{j\to\infty}R_j=\infty\) and assume for all
\(r\in(0,\infty)\) that
\(\limsup_{j\to\infty}\sup_{x\in\ball{r}{0}}
\abs{(R_j)^{-2}u(z+R_jx)-q(x)}=0\) \cfload.
\startnewargseq
\argument{
 \lref{invariance};
 the fact that \(L\) is a linear subspace of \(\R^n\);
}{
 that for all \(j\in\mathbb N\), \(x\in\R^n\), \(\ell\in L\) it holds that
 \begin{equation}\llabel{rescaled-invariance}
  (R_j)^{-2}u(z+R_j(x+\ell))=(R_j)^{-2}u(z+R_jx)\dott
 \end{equation}
}
\argument{
 \lref{rescaled-invariance};
 the assumption that for all \(r\in(0,\infty)\) it holds that
 \(\limsup_{j\to\infty}\sup_{x\in\ball{r}{0}}
 \abs{(R_j)^{-2}u(z+R_jx)-q(x)}=0\);
}{
 that for all \(x\in\R^n\), \(\ell\in L\) it holds that
 \begin{equation}\llabel{limit-invariance}
  q(x+\ell)=q(x)\dott
 \end{equation}
}
\argument{
 \lref{limit-invariance};
 the fact that \(L\) is a linear subspace of \(\R^n\);
 the assumption that \(q\in C^2(\R^n,\R)\);
 the assumption that for all \(x\in\R^n\) it holds that \(\Hess{q}(x)=A\);
}{
 that for all \(x\in\R^n\), \(\ell\in L\) it holds that
 \begin{equation}\llabel{kernel}
  A\ell=\lim_{t\to0}\frac{\grad{q}(x+t\ell)-\grad{q}(x)}{t}=0\dott
 \end{equation}
}
\argument{
 the assumption that for all \(x\in\R^n\) it holds that \(\Hess{q}(x)=A\);
 the chain rule;
}{
 that for all \(\xi\in\R^d\) it holds that
 \begin{equation}\llabel{quotient-hessian}
  \Hess{(q\circ J)}(\xi)=J^{\top}\Hess{q}(J\xi)J=J^{\top}AJ\dott
 \end{equation}
}
\argument{
 \lref{limit-invariance};
 \lref{kernel};
 \lref{quotient-hessian};
 the fact that \((R_j)_{j\in\mathbb N}\) was arbitrary;
}{
 \lref{item-limits}\dott
}
\end{aproof}

\subsection{Half-space solutions and quadratic blow-downs}\label{geo:sub-halfspace}

In this subsection we treat separately, for nonzero global solutions with nonempty contact sets, the cases in which the recession cone has nonempty interior and in which it has empty interior. In the first case, the contact set is uniformly thick, that is, there exists $\varepsilon\in(0,\infty)$ such that for every point $z$ of the contact set and every $r\in(0,\infty)$ the intersection of the contact set with the ball of radius $r$ around $z$ is not contained between two parallel hyperplanes at distance less than $\varepsilon r$. Hence, we deduce from \cite[Proposition~3.2]{FS} that the solution is a half-space solution (see \cref{geo:halfspace} below). In the second case, the rescaled contact sets shrink to the recession cone (see \cref{geo:recession} above), which has empty interior, so that every blow-down solves the equation outside a set of measure zero and, hence, is a quadratic polynomial (see \cref{geo:blowdowns} below).

\begin{athm}{proposition}{geo:halfspace}
Let \(n\in\mathbb N\backslash\{1\}\), \(\lambda,\Lambda\in(0,\infty)\),
let \(F\in C^1(\Sn{n},\R)\) be convex and \unifell{\lambda}{\Lambda},
assume \(F(0)=0\), let \(u\in C(\R^n,\R)\) be a \viscsol{} of
\(\max\{-u,F(\Hess{u})-1\}=0\) in \(\R^n\), let
\(K\subseteq\R^n\), \(\cC\subseteq\R^n\) satisfy
\(K=u^{-1}(\{0\})\), \(K\notin\{\emptyset,\R^n\}\), and
\(\cC=\rec(K)\), and assume \(\operatorname{int}(\cC)\ne\emptyset\) \cfload.
Then there exist \(y\in\R^n\), \(\eta\in\R^n\), \(a\in(0,\infty)\)
such that for all \(x\in\R^n\) it holds that
\begin{equation}\llabel{halfspace}
 \abs{\eta}=F(a\eta\eta^{\top})=1
 \qquad\text{and}\qquad
 u(x)=\frac a2(\max\{(x-y)^{\top}\eta,0\})^2\ifnocf.
\end{equation}
\cfout[.]
\end{athm}

\begin{aproof}
\argument{
 \cref{cv:global-bound};
}{
 that \(u\in C^1(\R^n,\R)\), that
 for all \(z\in K\) it holds that \(\grad{u}(z)=0\), that
 \(u|_{u^{-1}((0,\infty))}\in C^2(u^{-1}((0,\infty)),\R)\), and that
 there exists \(\mathfrak{C}\in(0,\infty)\) which satisfies for all
 \(x,y\in\R^n\) that
 \begin{equation}\llabel{regularity}
  \abs{\grad{u}(x)-\grad{u}(y)}\le\mathfrak{C}\abs{x-y}\dott
 \end{equation}
}
\startnewargseq
\argument{
 \cref{thm:convexity};
}{
 that \(u\) is convex\dott
}
\argument{
 \cref{cv:sharp};
}{
 that \(K\) is closed and convex and that for all \(x\in\R^n\),
 \(z\in K\) it holds that
 \begin{equation}\llabel{contact-bounds}
  0\le u(x)\le\frac{\abs{x-z}^2}{2\lambda}\dott
 \end{equation}
}
\argument{
 \cref{cv:strong-equation};
}{
 that there exists \(N\subseteq\R^n\) with Lebesgue measure zero such that
 for all \(x\in\R^n\backslash N\) it holds that \(\grad{u}\) is
 differentiable at \(x\) and that for all \(x\in K\backslash N\) it holds that
 \begin{equation}\llabel{contact-hessian}
  \Hess{u}(x)=0\dott
 \end{equation}
}
\argument{
 the assumption that \(\operatorname{int}(\cC)\ne\emptyset\);
 the fact that \(\cC\) is a cone;
}{
 that there exist \(q\in\R^n\), \(\rho\in(0,\infty)\) which satisfy that
 \begin{equation}\llabel{cone-ball}
  \ball{\rho}{q}\subseteq\cC\cap\ball{1}{0}\dott
 \end{equation}
}
\startnewargseq
\argument{
 \lref{cone-ball};
 the fact that for all \(k\in K\), \(v\in\cC\), \(r\in[0,\infty)\)
 it holds that \(k+rv\in K\);
}{
 that for all \(k\in K\), \(r\in(0,\infty)\) it holds that
 \begin{equation}\llabel{scaled-cone-ball}
  \textstyle \ball{r\rho}{k+rq}\subseteq K\cap\ball{r}{k}\dott
 \end{equation}
}
\argument{
 \lref{scaled-cone-ball};
}{
 that for all \(k\in K\), \(r\in(0,\infty)\), \(e\in\R^n\) with
 \(\abs{e}=1\) it holds that
 \begin{equation}\llabel{thickness}
  \textstyle \bigl(\sup_{x\in K\cap\ball{r}{k}}x^{\top}e\bigr)
  -\bigl(\inf_{x\in K\cap\ball{r}{k}}x^{\top}e\bigr)\ge2r\rho\dott
 \end{equation}
}
\argument{
 \lref{regularity};
 \lref{contact-bounds};
 \lref{contact-hessian};
 \lref{thickness};
 the assumption that \(F\) is convex and \unifell{\lambda}{\Lambda};
 the assumption that \(F(0)=0\);
 the fact that for all \(x\in u^{-1}((0,\infty))\) it holds that
 \(F(\Hess{u}(x))=1\);
 \cite[Proposition~3.2]{FS};
}{
 that there exist \(y\in\R^n\), \(\eta\in\R^n\),
 \(a\in(0,\infty)\), \(c\in\R\) which satisfy for all \(x\in\R^n\) that
 \begin{equation}\llabel{halfspace-constant}
  \abs{\eta}=F(a\eta\eta^{\top})=1
  \qquad\text{and}\qquad
  u(x)=\frac a2(\max\{(x-y)^{\top}\eta,0\})^2+c\dott
 \end{equation}
}
\startnewargseq
\argument{
 \lref{contact-bounds};
 \lref{halfspace-constant};
 the assumption that \(K\ne\emptyset\);
}{
 that \llabel{zero-constant}\(c=0\)\dott
}
\argument{
 \lref{zero-constant};
 \lref{halfspace-constant};
}{
 \lref{halfspace}\dott
}
\end{aproof}

\begin{athm}{proposition}{geo:blowdowns}
Let \(n\in\mathbb N\backslash\{1\}\), \(\lambda,\Lambda\in(0,\infty)\),
let \(F\in C^1(\Sn{n},\R)\) be convex and \unifell{\lambda}{\Lambda},
assume \(F(0)=0\), let \(u\in C(\R^n,\R)\) be a \viscsol{} of
\(\max\{-u,F(\Hess{u})-1\}=0\) in \(\R^n\), let
\(K\subseteq\R^n\), \(\cC\subseteq\R^n\), \(z\in K\)
satisfy \(K=u^{-1}(\{0\})\), \(K\notin\{\emptyset,\R^n\}\), and
\(\cC=\rec(K)\), assume \(\operatorname{int}(\cC)=\emptyset\),
for every \(j\in\mathbb N\) let \(R_j\in(0,\infty)\) and let
\(\mathbf u_j\colon\R^n\to\R\) satisfy for all \(x\in\R^n\) that
\(\mathbf u_j(x)=(R_j)^{-2}u(z+R_jx)\), and assume
\(\liminf_{j\to\infty}R_j=\infty\) \cfload.
Then there exist a strictly increasing
\(\theta\colon\mathbb N\to\mathbb N\) and \(A\in\Sn{n}\) such that
\begin{enumerate}[label=(\roman*)]
 \item\llabel{item-quadratic} for all \(r\in(0,\infty)\),
 \(\alpha\in(0,1)\) it holds that
 \(\limsup_{j\to\infty}\sup_{x\in\ball{r}{0}}
 (\abs{\mathbf u_{\theta(j)}(x)-\tfrac12x^{\top}Ax}
 +\abs{\grad{\mathbf u_{\theta(j)}}(x)-Ax})=0\) and
 \begin{equation}\label{geo:quadratic-limit}
  \limsup_{j\to\infty}\sup_{x,y\in\ball{r}{0},\,x\ne y}
  \frac{\abs{\grad{\mathbf u_{\theta(j)}}(x)
  -\grad{\mathbf u_{\theta(j)}}(y)-A(x-y)}}{\abs{x-y}^{\alpha}}=0,
 \end{equation}
 \item\llabel{item-geometry} it holds that \(\dim\Span(\cC)<n\),
 \(A\matge0\), \(F(A)=1\),
 and \(\Span(\cC)\subseteq\ker(A)\), and
 \item\llabel{item-hessian} for every nonempty compact
 \(E\subseteq\R^n\backslash\cC\)
 there exists \(N\in\mathbb N\) such that for all
 \(j\in\mathbb N\cap[N,\infty)\) it holds that
 \(E\subseteq(\mathbf u_{\theta(j)})^{-1}((0,\infty))\) and
 \(\limsup_{k\to\infty}\sup_{x\in E}
 \opnorm{\Hess{\mathbf u_{\theta(k)}}(x)-A}=0\).
\end{enumerate}
\cfout
\end{athm}

\begin{aproof}
\argument{
 \cref{thm:convexity};
}{
 that \(u\) is convex\dott
}
\argument{
 \cref{cv:global-bound};
}{
 that \(u\in C^1(\R^n,\R)\), that \(\grad{u}(z)=0\), that
 \(u|_{u^{-1}((0,\infty))}\in C^2(u^{-1}((0,\infty)),\R)\), and that
 there exists \(\mathfrak{C}\in(0,\infty)\) which satisfies for all
 \(x,y\in\R^n\) that
 \begin{equation}\llabel{regularity}
  \abs{\grad{u}(x)-\grad{u}(y)}\le\mathfrak{C}\abs{x-y}\dott
 \end{equation}
}
\startnewargseq
\argument{
 \cref{cv:sharp};
}{
 that \(K\) is closed and convex and that for all \(x\in\R^n\)
 it holds that
 \begin{equation}\llabel{contact-bounds}
  0\le u(x)\le\frac{\abs{x-z}^2}{2\lambda}\dott
 \end{equation}
}
\argument{
 \lref{regularity};
 \lref{contact-bounds};
 the fact that \(u\) is convex;
}{
 that for all \(j\in\mathbb N\), \(x,y\in\R^n\) it holds that
 \(\mathbf u_j\in C^1(\R^n,\R)\), that \(\mathbf u_j\) is convex, and that
 \begin{equation}\llabel{rescaled-bounds}
  \mathbf u_j(0)=\abs{\grad{\mathbf u_j}(0)}=0,\quad
  0\le \mathbf u_j(x)\le\frac{\abs{x}^2}{2\lambda},\quad\text{and}\quad
  \abs{\grad{\mathbf u_j}(x)-\grad{\mathbf u_j}(y)}\le\mathfrak{C}\abs{x-y}\dott
 \end{equation}
}
\argument{
 \lref{rescaled-bounds};
 the Arzel\`a--Ascoli theorem;
}{
 that there exist a strictly increasing \(\theta\colon\mathbb N\to\mathbb N\)
 and a convex \(U\in C^1(\R^n,\R)\) which satisfy that
 \(\grad{U}\) is globally Lipschitz continuous and that for all
 \(r\in(0,\infty)\) it holds that
 \begin{equation}\llabel{compactness}
  \limsup_{j\to\infty}\sup_{x\in\ball{r}{0}}
  \bigl(\abs{\mathbf u_{\theta(j)}(x)-U(x)}
  +\abs{\grad{\mathbf u_{\theta(j)}}(x)-\grad{U}(x)}\bigr)=0\dott
 \end{equation}
}
\startnewargseq
\argument{
 \lref{rescaled-bounds};
 \lref{compactness};
}{
 that for all \(x\in\R^n\) it holds that
 \begin{equation}\llabel{limit-growth}
  U(0)=\abs{\grad{U}(0)}=0
  \qquad\text{and}\qquad
  0\le U(x)\le\frac{\abs{x}^2}{2\lambda}\dott
 \end{equation}
}
\argument{
 \lref{rescaled-bounds};
 \lref{compactness};
 the fact that for all \(a,b\in[0,\infty)\), \(\alpha\in(0,1)\)
 it holds that \(\min\{a,b\}\le a^{1-\alpha}b^\alpha\);
}{
 that for all \(r\in(0,\infty)\), \(\alpha\in(0,1)\) it holds that
 \begin{equation}\llabel{holder-convergence}
  \limsup_{j\to\infty}\sup_{x,y\in\ball{r}{0},\,x\ne y}
  \frac{\abs{\grad{\mathbf u_{\theta(j)}}(x)-\grad{\mathbf u_{\theta(j)}}(y)
  -\grad{U}(x)+\grad{U}(y)}}{\abs{x-y}^{\alpha}}=0\dott
 \end{equation}
}
\argument{
 \lref{contact-bounds};
 \cref{geo:recession.item-exclusion} in \cref{geo:recession};
 the fact that \(\lim_{j\to\infty}R_{\theta(j)}=\infty\);
}{
 that for every compact \(E\subseteq\R^n\backslash\cC\) there exists
 \(N\in\mathbb N\) such that for all \(j\in\mathbb N\cap[N,\infty)\)
 it holds that
 \begin{equation}\llabel{off-cone-exclusion}
  E\cap\{(R_{\theta(j)})^{-1}(y-z)\colon y\in K\}=\emptyset\dott
 \end{equation}
}
\argument{
 \lref{contact-bounds};
 \lref{off-cone-exclusion};
 the fact that for all \(j\in\mathbb N\), \(x\in\R^n\) it holds that
 \(\mathbf u_j(x)=(R_j)^{-2}u(z+R_jx)\);
 the fact that \(K=u^{-1}(\{0\})\);
}{
 that for every compact \(E\subseteq\R^n\backslash\cC\) there exists
 \(N\in\mathbb N\) such that for all \(j\in\mathbb N\cap[N,\infty)\)
 it holds that
 \begin{equation}\llabel{off-cone-positive}
  E\subseteq(\mathbf u_{\theta(j)})^{-1}((0,\infty))\dott
 \end{equation}
}
\argument{
 \lref{regularity};
 the fact that for all \(j\in\mathbb N\), \(x\in\R^n\) it holds that
 \(\mathbf u_j(x)=(R_j)^{-2}u(z+R_jx)\);
 the chain rule;
}{
 that for all \(j\in\mathbb N\) it holds that
 \(\mathbf u_j|_{(\mathbf u_j)^{-1}((0,\infty))}\in
 C^2((\mathbf u_j)^{-1}((0,\infty)),\R)\) and that for all
 \(x\in(\mathbf u_j)^{-1}((0,\infty))\) it holds that
 \begin{equation}\llabel{off-cone-hessian}
  \Hess{\mathbf u_j}(x)=\Hess{u}(z+R_jx)\dott
 \end{equation}
}
\argument{
 \lref{regularity};
 \lref{off-cone-hessian};
 the assumption that \(u\) is a \viscsol{} of
 \(\max\{-u,F(\Hess{u})-1\}=0\) in \(\R^n\);
}{
 that for all \(j\in\mathbb N\),
 \(x\in(\mathbf u_j)^{-1}((0,\infty))\) it holds that
 \begin{equation}\llabel{off-cone-equation}
  F(\Hess{\mathbf u_j}(x))=F(\Hess{u}(z+R_jx))=1\dott
 \end{equation}
}
\argument{
 \lref{rescaled-bounds};
 \lref{off-cone-positive};
 \lref{off-cone-hessian};
 \lref{off-cone-equation};
 \cref{cv:interior-EK} (applied for every \(\mathbf{x}\in\R^n\backslash\cC\),
 \(r\in(0,\infty)\), \(j\in\mathbb N\) 
 with \(G\curvearrowleft(\Sn{n}\ni M\mapsto F(M)-1\in\R)\),
 \(u\curvearrowleft(\ball{1}{0}\ni y\mapsto
 (2r)^{-2}\mathbf u_{\theta(j)}(\mathbf{x}+2ry)\in\R)\)
 in the notation of \cref{cv:interior-EK});
}{
 that for all \(\mathbf{x}\in\R^n\backslash\cC\), \(r\in(0,\infty)\)
 with \(\overline{\ball{2r}{\mathbf{x}}}\subseteq\R^n\backslash\cC\)
 there exist \(\beta\in(0,1)\), \(\mathbf{C}\in(0,\infty)\),
 \(N\in\mathbb N\) such that for all \(j\in\mathbb N\cap[N,\infty)\),
 \(x,y\in\ball{r}{\mathbf{x}}\) it holds that
 \begin{equation}\llabel{off-cone-bounds}
  \opnorm{\Hess{\mathbf u_{\theta(j)}}(x)}\le\mathbf{C}
  \qquad\text{and}\qquad
  \opnorm{\Hess{\mathbf u_{\theta(j)}}(x)-\Hess{\mathbf u_{\theta(j)}}(y)}
  \le\mathbf{C}\abs{x-y}^{\beta}\dott
 \end{equation}
}
\argument{
 \lref{compactness};
 \lref{off-cone-bounds};
 the Arzel\`a--Ascoli theorem;
}{
 that \(U|_{\R^n\backslash\cC}\in C^2(\R^n\backslash\cC,\R)\) and that
 for every nonempty compact \(E\subseteq\R^n\backslash\cC\) it holds that
 \begin{equation}\llabel{off-cone-convergence}
  \limsup_{j\to\infty}\sup_{x\in E}
  \opnorm{\Hess{\mathbf u_{\theta(j)}}(x)-\Hess{U}(x)}=0\dott
 \end{equation}
}
\argument{
 \lref{off-cone-positive};
 \lref{off-cone-equation};
 \lref{off-cone-convergence};
 the assumption that \(F\) is continuous;
}{
 that for all \(x\in\R^n\backslash\cC\) it holds that
 \begin{equation}\llabel{limit-equation}
  F(\Hess{U}(x))=1\dott
 \end{equation}
}
\argument{
 the assumption that \(\cC=\rec(K)\);
 the fact that for all \(v\in\cC\), \(x\in K\), \(s\in[0,\infty)\)
 it holds that \(x+sv\in K\);
}{
 that for all \(v_1,v_2,\dots,v_n\in\cC\) it holds that
 \begin{equation}\llabel{cone-combinations}
  \{\textstyle\sum_{i=1}^nt_iv_i\colon t_1,t_2,\dots,t_n\in(0,\infty)\}
  \subseteq\cC\dott
 \end{equation}
}
\argument{
 \lref{cone-combinations};
 the assumption that \(\operatorname{int}(\cC)=\emptyset\);
 the fact that for all linearly independent \(v_1,v_2,\dots,v_n\in\R^n\)
 it holds that
 \(\{\sum_{i=1}^nt_iv_i\colon t_1,t_2,\dots,t_n\in(0,\infty)\}\)
 is nonempty and open;
}{
 that
 \begin{equation}\llabel{thin-cone}
  \dim\Span(\cC)<n\dott
 \end{equation}
}
\argument{
 \lref{thin-cone};
 the fact that \(\Span(\cC)\) is a linear subspace of \(\R^n\) ; the fact that
 \(\cC\subseteq\Span(\cC)\);
 the fact that for every linear subspace \(V\subseteq\R^n\) with
 \(\dim V<n\) we have that \(V\) has Lebesgue measure zero;
}{
 that \llabel{cone-null}\(\cC\) has Lebesgue measure zero\dott
}
\argument{
 \lref{compactness};
 \lref{off-cone-convergence};
 \lref{limit-equation};
 \lref{cone-null};
 \cref{cv:strong-viscosity} (applied with \(U\curvearrowleft\R^n\),
 \(v\curvearrowleft U\), \(N\curvearrowleft\cC\),
 \(f\curvearrowleft(\R^n\ni x\mapsto1\in\R)\)
 in the notation of \cref{cv:strong-viscosity});
}{
 that \(U\) is a \viscsol{} of
 \begin{equation}\llabel{global-equation}
  F(\Hess{U})-1=0
 \end{equation}
 in \(\R^n\)\dott
}
\argument{
 \lref{limit-growth};
 \lref{global-equation};
 \cref{cv:interior-EK} (applied for every \(r\in(0,\infty)\) with
 \(G\curvearrowleft(\Sn{n}\ni M\mapsto F(M)-1\in\R)\),
 \(u\curvearrowleft(\ball{1}{0}\ni y\mapsto(2r)^{-2}U(2ry)\in\R)\)
 in the notation of \cref{cv:interior-EK});
}{
 that \(U\in C^2(\R^n,\R)\) and that there exist
 \(\beta\in(0,1)\), \(\mathbf{C}\in(0,\infty)\) such that for all
 \(r\in(0,\infty)\), \(x,y\in\ball{r}{0}\) it holds that
 \begin{equation}\llabel{global-holder}
  \opnorm{\Hess{U}(x)-\Hess{U}(y)}
  \le\mathbf{C}r^{-\beta}\abs{x-y}^{\beta}\dott
 \end{equation}
}
\argument{
 \lref{limit-growth};
 \lref{global-holder};
 the fundamental theorem of calculus;
}{
 that there exists \(A\in\Sn{n}\) which satisfies for all \(x\in\R^n\) that
 \begin{equation}\llabel{quadratic-profile}
  \Hess{U}(x)=A\qquad\text{and}\qquad U(x)=\tfrac12x^{\top}Ax\dott
 \end{equation}
}
\startnewargseq
\argument{
 \lref{compactness};
 \lref{quadratic-profile};
 the fact that for all \(v\in\cC\), \(R\in(0,\infty)\) it holds that
 \(z+Rv\in K\);
}{
 that for all \(v\in\cC\) it holds that
 \begin{equation}\llabel{cone-zero}
  \tfrac12v^{\top}Av=U(v)=\lim_{j\to\infty}\mathbf u_{\theta(j)}(v)=0\dott
 \end{equation}
}
\argument{
 \lref{global-equation};
 \lref{quadratic-profile};
 the fact that \(U\) is convex;
}{
 that \llabel{matrix-properties}\(A\matge0\) and \(F(A)=1\)\dott
}
\argument{
 \lref{regularity};
 \lref{thin-cone};
 \lref{cone-zero};
 \lref{matrix-properties};
 the spectral theorem for real symmetric matrices;
}{
 \lref{item-geometry}\dott
}
\startnewargseq
\argument{
 \lref{compactness};
 \lref{holder-convergence};
 \lref{quadratic-profile};
}{
 \lref{item-quadratic}\dott
}
\startnewargseq
\argument{
 \lref{off-cone-positive};
 \lref{off-cone-convergence};
 \lref{quadratic-profile};
}{
 \lref{item-hessian}\dott
}
\end{aproof}

\section{Sign criterion for directional derivatives}
\label{geo:derivative-section}

In this section we establish in \cref{geo:subcritical} below a sign criterion: if the
recession cone of the contact set of a global solution $u$ spans a subspace of dimension
at most $n-2$, $z$ is a point of the contact set, and the derivative $\partial_eu$ in a
direction $e\in\R^n$ satisfies
$\sup_{x\in\R^n,\,\abs{x-z}<R}\abs{\partial_eu(x)}\le CR^{\beta}$ for some
$C\in(0,\infty)$, $\beta\in(-\infty,1)$, and arbitrarily large $R$, then $\partial_eu$
does not change sign. We use this criterion in \cref{cl:selection,sec:completion} to identify
the kernel of the Hessian of the blow-down.

\subsection{Linearized equation and mean-value estimate}\label{geo:sub-linearized}

In \cref{geo:pucci} below we show that every directional derivative of a global solution
satisfies a mean-value estimate on all balls and solves the linearized equation where the
solution is positive.

\begin{athm}{lemma}{geo:pucci}[Linearization and a global mean-value estimate]
Let \(n\in\mathbb N\backslash\{1\}\), \(\lambda,\Lambda\in(0,\infty)\).
Then there exists \(\C\in(0,\infty)\) such that for every
\(e\in\R^n\), every convex \(F\in C^1(\Sn{n},\R)\), and every
\(u\in C(\R^n,\R)\) with \(F(0)=0\) and
\(u^{-1}(\{0\})\ne\emptyset\),
with the property that \(F\) is \unifell{\lambda}{\Lambda},
and with the property that \(u\) is a
\viscsol{} of \(\max\{-u,F(\Hess{u})-1\}=0\) in \(\R^n\)
we have that there exist \(\mathbf{w},\mathbf{p},\mathbf{q}\in C(\R^n,\R)\) such that
\begin{enumerate}[label=(\roman*)]
 \item\llabel{item-derivatives} for all \(x\in\R^n\) it holds that
 \(\mathbf{w}(x)=\ip{\grad{u}(x),e}\),
 \(\mathbf{p}(x)=\max\{\mathbf{w}(x),0\}\), and
 \(\mathbf{q}(x)=\max\{-\mathbf{w}(x),0\}\),
 \item\llabel{item-linearized} it holds that \(\mathbf{w}|_{u^{-1}((0,\infty))}\)
 is a \viscsol{} of
 \(\tr\bigl(\grad{F}(\Hess{u}(x))\Hess{(\mathbf{w}|_{u^{-1}((0,\infty))})}\bigr)=0\)
 in \(u^{-1}((0,\infty))\),
 that \(\mathbf{p}\) is a \viscsub{} of
 \(\PucciP(\Hess{\mathbf{p}})=0\) in \(\R^n\), and that \(\mathbf{q}\) is a
 \viscsub{} of \(\PucciP(\Hess{\mathbf{q}})=0\) in \(\R^n\), and
 \item\llabel{item-mean} for all \(\mathbf{x}\in\R^n\), \(r\in(0,\infty)\)
 it holds that
 \begin{equation}\label{geo:mean-max}
  \sup_{x\in\ball{r}{\mathbf{x}}}\abs{\mathbf{w}(x)}
  \le\C r^{-n}\int_{\ball{2r}{\mathbf{x}}}\abs{\mathbf{w}(x)}\,\mathrm{d}x.
 \end{equation}
\end{enumerate}
\cfout[.]
\end{athm}

\begin{aproof}
In our proof of items~\labelcref{\loc.item-derivatives}, \labelcref{\loc.item-linearized},
and~\labelcref{\loc.item-mean} we distinguish between the case
\(\lambda>\Lambda\) and the case \(\lambda\le\Lambda\).
We first prove items~\labelcref{\loc.item-derivatives}, \labelcref{\loc.item-linearized},
and~\labelcref{\loc.item-mean} in the case
\begin{equation}\llabel{case-reversed}
 \lambda>\Lambda\ifnocf.
\end{equation}
\cfload[.]
\startnewargseq
\argument{
 \lref{case-reversed};
}{
 that there exists no \(F\colon\Sn{n}\to\R\) such that
 \(F\) is \unifell{\lambda}{\Lambda}\dott
}
This completes our proof of items~\labelcref{\loc.item-derivatives}, \labelcref{\loc.item-linearized},
and~\labelcref{\loc.item-mean} in the case \(\lambda>\Lambda\)\dott

We now prove items~\labelcref{\loc.item-derivatives}, \labelcref{\loc.item-linearized},
and~\labelcref{\loc.item-mean} in the case
\begin{equation}\llabel{case-ordered}
 \lambda\le\Lambda\ifnocf.
\end{equation}
\cfload[.]
\startnewargseq
\argument{
 \lref{case-ordered};
 \cite[Theorem~4.8\,(2)]{CC} (applied with \(p\curvearrowleft1\),
 \(f\curvearrowleft(( -\tfrac12,\tfrac12)^n\ni y\mapsto0\in\R)\)
 in the notation of \cite[Theorem~4.8\,(2)]{CC});
}{
 that there exists \(\C\in(0,\infty)\) which satisfies that for every
 \(v\in C(\R^n,\R)\) with the property that for all \(x\in\R^n\)
 it holds that \(v(x)\ge0\) and with the property that \(v\) is a
 \viscsub{} of \(\PucciP(\Hess{v})=0\) in \(\R^n\) we have that
 \begin{equation}\llabel{cube-maximum}
  v(0)\le\C n^{-n/2}\int_{(-1/2,1/2)^n}v(y)\,\mathrm{d}y\dott
 \end{equation}
}
\startnewargseq
In the following we prove that for every \(\mathbf{x}\in\R^n\),
every \(r\in(0,\infty)\), and every \(v\in C(\R^n,\R)\)
with the property that for all \(x\in\R^n\) it holds that
\(v(x)\ge0\) and with the property that \(v\) is a \viscsub{} of
\(\PucciP(\Hess{v})=0\) in \(\R^n\) we have that
\begin{equation}\llabel{local-maximum}
 \sup_{x\in\ball{r}{\mathbf{x}}}v(x)
 \le\C r^{-n}\int_{\ball{2r}{\mathbf{x}}}v(x)\,\mathrm{d}x\ifnocf.
\end{equation}
\cfload[.]
To prove \lref{local-maximum}, let \(v\in C(\R^n,\R)\) be a
\viscsub{} of \(\PucciP(\Hess{v})=0\) in \(\R^n\), assume for all
\(x\in\R^n\) that \(v(x)\ge0\), let \(\mathbf{x}\in\R^n\),
\(r\in(0,\infty)\), and for every \(z\in\ball{r}{\mathbf{x}}\) let
\(w_z\in C(\R^n,\R)\) satisfy for all \(y\in\R^n\) that
\begin{equation}\llabel{maximum-rescaling}
 w_z(y)=v(z+rn^{-1/2}y)\ifnocf.
\end{equation}
\cfload[.]
\startnewargseq
\argument{
 \lref{maximum-rescaling};
 \cref{cv:visc-transform} (applied for every \(z\in\ball{r}{\mathbf{x}}\)
 with \(a\curvearrowleft1\), \(b\curvearrowleft rn^{-1/2}\),
 \(U\curvearrowleft\R^n\), \(V\curvearrowleft\R^n\),
 \(u\curvearrowleft v\), \(v\curvearrowleft w_z\),
 \(F\curvearrowleft(\R^n\times\R\times\Sn{n}\ni(y,s,M)
 \mapsto\PucciP(M)\in\R)\),
 \(\mathbf F\curvearrowleft(\R^n\times\R\times\Sn{n}\ni(y,s,M)
 \mapsto\PucciP(M)\in\R)\)
 in the notation of \cref{cv:visc-transform});
 the fact that for all \(t\in(0,\infty)\), \(M\in\Sn{n}\) it holds
 that \(\PucciP(tM)=t\PucciP(M)\);
 the assumption that \(v\) is a \viscsub{} of
 \(\PucciP(\Hess{v})=0\) in \(\R^n\);
}{
 that for all \(z\in\ball{r}{\mathbf{x}}\) it holds that \(w_z\) is a
 \viscsub{} of
 \begin{equation}\llabel{maximum-rescaled-equation}
  \PucciP(\Hess{w_z})=0
 \end{equation}
 in \(\R^n\)\dott
}
\argument{
 the triangle inequality;
 the fact that for all \(y\in(-\tfrac12,\tfrac12)^n\) it holds that
 \(\abs{y}<\sqrt n/2\);
}{
 that for all \(z\in\ball{r}{\mathbf{x}}\),
 \(y\in(-\tfrac12,\tfrac12)^n\) it holds that
 \begin{equation}\llabel{maximum-cube-inclusion}
  \abs{z+rn^{-1/2}y-\mathbf{x}}
  \le\abs{z-\mathbf{x}}+rn^{-1/2}\abs{y}<3r/2<2r\dott
 \end{equation}
}
\argument{
 \lref{cube-maximum};
 \lref{maximum-rescaling};
 \lref{maximum-rescaled-equation};
 \lref{maximum-cube-inclusion};
 the assumption that for all \(x\in\R^n\) it holds that \(v(x)\ge0\);
}{
 that for all \(z\in\ball{r}{\mathbf{x}}\) it holds that
 \begin{equation}\llabel{maximum-pointwise}
  v(z)=w_z(0)
  \le\C n^{-n/2}\int_{(-1/2,1/2)^n}w_z(y)\,\mathrm{d}y
  \le\C r^{-n}\int_{\ball{2r}{\mathbf{x}}}v(x)\,\mathrm{d}x\dott
 \end{equation}
}
\argument{
 \lref{maximum-pointwise};
 the fact that \(v\in C(\R^n,\R)\), \(\mathbf{x}\in\R^n\),
 \(r\in(0,\infty)\) were arbitrary;
}{
 \lref{local-maximum}\dott
}

\startnewargseq
To prove items~\labelcref{\loc.item-derivatives}, \labelcref{\loc.item-linearized},
and~\labelcref{\loc.item-mean}, let \(F\in C^1(\Sn{n},\R)\) be convex and
\unifell{\lambda}{\Lambda}, assume \(F(0)=0\), let
\(u\in C(\R^n,\R)\) be a \viscsol{} of
\(\max\{-u,F(\Hess{u})-1\}=0\) in \(\R^n\), assume
\(u^{-1}(\{0\})\ne\emptyset\), let \(e\in\R^n\), let
\(D\subseteq\R^n\) satisfy \(D=u^{-1}((0,\infty))\), and for every
\(h\in(0,\infty)\) let \(E_h\subseteq\R^n\) satisfy
\(E_h=\{x\in D\colon x+he\in D\}\) \cfload.
\startnewargseq
\argument{
 \cref{cv:global-bound};
}{
 that \(u\in C^1(\R^n,\R)\), that \(u|_D\in C^2(D,\R)\), and that
 for all \(x\in\R^n\), \(z\in u^{-1}(\{0\})\) it holds that
 \begin{equation}\llabel{contact-gradient}
  u(x)\ge0\qquad\text{and}\qquad\grad{u}(z)=0\dott
 \end{equation}
}
In the following let \(\mathbf{w},\mathbf{p},\mathbf{q}\in C(\R^n,\R)\) satisfy for all
\(x\in\R^n\) that
\begin{equation}\llabel{parts}
 \mathbf{w}(x)=\ip{\grad{u}(x),e},\qquad
 \mathbf{p}(x)=\max\{\mathbf{w}(x),0\},\qquad\text{and}\qquad
 \mathbf{q}(x)=\max\{-\mathbf{w}(x),0\}\ifnocf.
\end{equation}
\cfload[.]
\startnewargseq
\argument{
 the assumption that \(u\) is a \viscsol{} of
 \(\max\{-u,F(\Hess{u})-1\}=0\) in \(\R^n\);
 the fact that \(u|_D\in C^2(D,\R)\);
 the fact that \(D=u^{-1}((0,\infty))\);
}{
 that for all \(x\in D\) it holds that
 \begin{equation}\llabel{positive-equation}
  F(\Hess{u}(x))=1\dott
 \end{equation}
}
\argument{
 \cref{cv:pucci-bounds.item-gradient} in \cref{cv:pucci-bounds};
 the fact that \(\grad{F}\) and \(\Hess{u}|_D\) are continuous;
}{
 that there exists \(a\in C(D,\Sn{n})\) which satisfies for all
 \(x\in D\) that
 \begin{equation}\llabel{coefficient}
  \Lambda\mathbb I_n\matge a(x)=\grad{F}(\Hess{u}(x))
  \matge\lambda\mathbb I_n\dott
 \end{equation}
}
\startnewargseq
\argument{
 the fact that \(u\in C^1(\R^n,\R)\) and \(u|_D\in C^2(D,\R)\);
 the assumption that \(F\in C^1(\Sn{n},\R)\);
}{
 that for every \(h\in(0,\infty)\) there exist
 \(\mathbf{v}_h\in C^1(\R^n,\R)\) and \(\mathbf{a}_h\in C(E_h,\Sn{n})\) which satisfy
 for all \(x\in\R^n\), \(y\in E_h\) that
 \begin{equation}\llabel{difference}
  \mathbf{v}_h(x)=\frac{u(x+he)-u(x)}{h}
  \quad\text{and}\quad
  \mathbf{a}_h(y)=\int_0^1(\grad{F})\bigl((1-s)\Hess{u}(y)
  +s\Hess{u}(y+he)\bigr)\,\mathrm{d}s\dott
 \end{equation}
}
\startnewargseq
\argument{
 \lref{difference};
\cref{cv:pucci-bounds.item-gradient} in \cref{cv:pucci-bounds};
}{
 that for all \(h\in(0,\infty)\), \(x\in E_h\) it holds that
 \begin{equation}\llabel{secant-bounds}
  \Lambda\mathbb I_n\matge \mathbf{a}_h(x)\matge\lambda\mathbb I_n\dott
 \end{equation}
}
\argument{
 \lref{positive-equation};
 \lref{difference};
 the fundamental theorem of calculus;
}{
 that for all \(h\in(0,\infty)\) it holds that
 \(\mathbf{v}_h|_{E_h}\in C^2(E_h,\R)\) and that for all \(x\in E_h\) it holds that
 \begin{equation}\llabel{difference-equation}
  \tr(\mathbf{a}_h(x)\Hess{\mathbf{v}_h}(x))
  =\frac{F(\Hess{u}(x+he))-F(\Hess{u}(x))}{h}=0\dott
 \end{equation}
}
\argument{
 \lref{parts};
 \lref{coefficient};
 \lref{difference};
 the fundamental theorem of calculus;
 the fact that \(u\in C^1(\R^n,\R)\) and \(u|_D\in C^2(D,\R)\);
 the fact that \(D\) is open;
}{
 that for every nonempty compact \(E\subseteq D\) there exists
 \(\delta\in(0,\infty)\) such that for all \(h\in(0,\delta)\)
 it holds that
 \begin{equation}\llabel{uniform-convergence}
  E\subseteq E_h\qquad\text{and}\qquad
  \limsup_{t\searrow0}\sup_{x\in E}
  \bigl(\abs{\mathbf{v}_t(x)-\mathbf{w}(x)}+\opnorm{\mathbf{a}_t(x)-a(x)}\bigr)=0\dott
 \end{equation}
}
\argument{
 \lref{coefficient};
 \lref{secant-bounds};
 \lref{difference-equation};
 \lref{uniform-convergence};
 \cite[Proposition~2.9]{CC};
}{
 that \(\mathbf{w}|_D\) is a \viscsol{} of
 \begin{equation}\llabel{linearized-solution}
  \tr(a(x)\Hess{(\mathbf{w}|_D)})=0
 \end{equation}
 in \(D\)\dott
}
\argument{
 \lref{contact-gradient};
 \lref{parts};
 the fact that \(D=u^{-1}((0,\infty))\);
}{
 that \llabel{positive-test-domain}for all \(v\in\{\mathbf{p},\mathbf{q}\}\),
 \(x\in\R^n\) with \(v(x)>0\) it holds that \(x\in D\)\dott
}
\argument{
 \lref{parts};
 \lref{coefficient};
 \lref{linearized-solution};
 \lref{positive-test-domain};
 \cref{cv:pucci-infsup};
}{
 that for every \(v\in\{\mathbf{p},\mathbf{q}\}\), every \(x\in\R^n\),
 and every \(\phi\in C^2(\R^n,\R)\) with \(v(x)>0\) and with the property that
 \(v-\phi\) has a local maximum at \(x\) we have that
 \begin{equation}\llabel{positive-test}
  \PucciP(\Hess{\phi}(x))\ge\tr(a(x)\Hess{\phi}(x))\ge0\dott
 \end{equation}
}
\argument{
 \lref{parts};
 the fact that for every \(x\in\R^n\) and every \(\phi\in C^2(\R^n,\R)\)
 with the property that \(\phi\) has a local minimum at \(x\) we have
 that \(\Hess{\phi}(x)\matge0\);
}{
 that for every \(v\in\{\mathbf{p},\mathbf{q}\}\), every \(x\in\R^n\),
 and every \(\phi\in C^2(\R^n,\R)\) with \(v(x)=0\) and with the property that
 \(v-\phi\) has a local maximum at \(x\) we have that
 \(\Hess{\phi}(x)\matge0\) and
 \begin{equation}\llabel{zero-test}
  \PucciP(\Hess{\phi}(x))=\Lambda\tr(\Hess{\phi}(x))\ge0\dott
 \end{equation}
}
\argument{
 \lref{parts};
 \lref{coefficient};
 \lref{linearized-solution};
 \lref{positive-test};
 \lref{zero-test};
}{
 \lref{item-linearized}\dott
}
\startnewargseq
\argument{
 \lref{item-linearized};
 \lref{local-maximum};
 \lref{parts};
}{
 that for all \(v\in\{\mathbf{p},\mathbf{q}\}\), \(\mathbf{x}\in\R^n\), \(r\in(0,\infty)\)
 it holds that
 \begin{equation}\llabel{part-estimate}
  \sup_{x\in\ball{r}{\mathbf{x}}}v(x)
  \le\C r^{-n}\int_{\ball{2r}{\mathbf{x}}}v(x)\,\mathrm{d}x
  \le\C r^{-n}\int_{\ball{2r}{\mathbf{x}}}\abs{\mathbf{w}(x)}\,\mathrm{d}x\dott
 \end{equation}
}
\argument{
 \lref{parts};
 \lref{part-estimate};
 the fact that for all \(x\in\R^n\) it holds that
 \(\abs{\mathbf{w}(x)}=\max\{\mathbf{p}(x),\mathbf{q}(x)\}\);
}{
 \lref{item-mean}\dott
}
This completes our proof of items~\labelcref{\loc.item-derivatives}, \labelcref{\loc.item-linearized},
and~\labelcref{\loc.item-mean} in the case \(\lambda\le\Lambda\)\dott
\end{aproof}

\subsection{Limits of normalized directional derivatives}\label{geo:sub-limits}

In this subsection we zoom out around a point $z$ of the contact set and show that,
along subsequences of radii $R\to\infty$, the rescalings $x\mapsto R^{-2}u(z+Rx)$ of a global
solution $u$ whose contact set has a recession cone in a subspace of codimension at least two converge to a quadratic polynomial and the normalized directional derivatives
$x\mapsto\partial_eu(z+Rx)/a_R$, $a_R\in(0,\infty)$, if bounded on a ball uniformly in $R$, converge to a solution of a linear
equation with constant coefficients (see \cref{geo:normal-limit}
below). A priori, the limits of the normalized directional derivatives solve this equation
only outside the recession cone, since the linearized equation is only available where the
solution is positive. As these limits are bounded, \cref{geo:capacity} below shows that they solve the
equation also at the points of the recession cone.

\begin{samepage}
\begin{athm}{definition}{geo:def-compact-support}[Compact support]
\cfconsiderloaded{geo:def-compact-support}
Let \(d\in\mathbb N\), let \(U\subseteq\R^d\) be open, and let
\(V\subseteq\R\) \cfload.
Then
\begin{enumerate}[label=(\roman*)]
 \item for every function \(f\colon U\to V\) we denote by \(\supp(f)\)
 the closure in \(\R^d\) of \(\{x\in U\colon f(x)\ne0\}\),
 \item for every function \(f\colon U\to V\) we say that \(f\) is
 compactly supported in \(U\) if and only if there exists a compact
 \(E\subseteq U\) such that for all \(x\in U\backslash E\) it holds that
 \(f(x)=0\), and
 \item we denote by \(\Ccinfty{U}{V}\) the set of all
 \(f\in C^\infty(U,V)\) with the property that \(f\) is compactly
 supported in \(U\).
\end{enumerate}
\cfout[.]
\end{athm}
\end{samepage}

\begin{athm}{lemma}{geo:capacity}
Let \(n\in\mathbb N\backslash\{1\}\), \(a\in(0,\infty)\), let
\(L\subseteq\R^n\) be a linear subspace of \(\R^n\), assume \(\dim L\le n-2\), let
\(D\subseteq L\) be closed, let \(B\in\Sn{n}\) satisfy \(B\matgt0\),
let \(h\in C(\ball{a}{0}\backslash D,\R)\) be a \viscsol{} of
\(\tr(B\Hess{h})=0\) in \(\ball{a}{0}\backslash D\), and assume for every
compact \(E\subseteq\ball{a}{0}\) with \(E\backslash D\ne\emptyset\) that
\begin{equation}\label{geo:bounded-across}
 \textstyle\sup_{x\in E\backslash D}\abs{h(x)}<\infty\ifnocf.
\end{equation}
\cfload[.]
Then there exists \(\mathbf h\in C^\infty(\ball{a}{0},\R)\)
such that for all \(x\in\ball{a}{0}\) it holds that
\begin{equation}\llabel{extension}
 \mathbf h|_{\ball{a}{0}\backslash D}=h
 \qquad\text{and}\qquad
 \tr(B\Hess{\mathbf h}(x))=0\ifnocf.
\end{equation}
\cfout[.]
\end{athm}

\begin{aproof}
Throughout this proof let \(m\in\mathbb N\) satisfy
\(m=n-\dim L\), let \(P\in\R^{n\times n}\) satisfy
\begin{equation}\llabel{projection}
 P^{\top}=P,\qquad P^2=P,\qquad\text{and}\qquad\ker(P)=L,
\end{equation}
let \(c\in(0,\infty)\),
\(\theta\in C^\infty(\R,[0,1])\) satisfy
\(\theta|_{(-\infty,0]}=1\), \(\theta|_{[1,\infty)}=0\), and
\(\sup_{t\in\R}\abs{\theta'(t)}\le c\), let
\(v\colon\ball{a}{0}\to\R\) satisfy for all \(x\in\ball{a}{0}\) that
\begin{equation}\llabel{zero-extension}
 v(x)=
 \begin{cases}
  h(x)&\colon x\in\ball{a}{0}\backslash D\\
  0&\colon x\in D
 \end{cases},
\end{equation}
for every \(j\in\mathbb N\) let \(\eta_j\colon\R^n\to[0,1]\) and
\(f_j\colon[0,\infty)\to[0,\infty)\) satisfy for all
\(x\in\R^n\), \(r\in[0,\infty)\) that
\begin{equation}\llabel{cutoffs}
 \eta_j(x)=
 \begin{cases}
  0&\colon Px=0\\
  1-\theta\bigl((\log\abs{Px}+2j)/j\bigr)&\colon Px\ne0
 \end{cases}
\end{equation}
and
\begin{equation}\llabel{radial-profile}
 f_j(r)=
 \begin{cases}
  0&\colon r=0\\
  \frac{(\theta'((\log r+2j)/j))^2}{j^2r^2}&\colon r>0
 \end{cases},
\end{equation}
and for every \(x\in\ball{a}{0}\backslash D\), \(r\in(0,\infty)\)
with \(\overline{\ball{r}{x}}\subseteq\ball{a}{0}\backslash D\)
let \(\mathbf{w}_{x,r}\in C(\ball{1}{0},\R)\) satisfy for all
\(y\in\ball{1}{0}\) that
\begin{equation}\llabel{rescaling}
 \mathbf{w}_{x,r}(y)=r^{-2}h(x+ry)\ifnocf.
\end{equation}
\cfload[.]
\startnewargseq
\argument{
 the assumption that \(B\in\Sn{n}\) and \(B\matgt0\);
}{
 that there exist \(\lambda,\Lambda\in(0,\infty)\) which satisfy that
 \begin{equation}\llabel{ellipticity}
  \Lambda\mathbb I_n\matge B\matge\lambda\mathbb I_n\dott
 \end{equation}
}
\startnewargseq
\argument{
 \lref{rescaling};
 \cref{cv:visc-transform} (applied for every
 \(x\in\ball{a}{0}\backslash D\), \(r\in(0,\infty)\) with
 \(a\curvearrowleft r^{-2}\), \(b\curvearrowleft r\),
 \(z\curvearrowleft x\),
 \(U\curvearrowleft\ball{a}{0}\backslash D\),
 \(V\curvearrowleft\ball{1}{0}\), \(u\curvearrowleft h\),
 \(v\curvearrowleft\mathbf{w}_{x,r}\),
 \(F\curvearrowleft((\ball{a}{0}\backslash D)\times\R\times\Sn{n}
 \ni(y,s,M)\mapsto\tr(BM)\in\R)\),
 \(\mathbf F\curvearrowleft(\ball{1}{0}\times\R\times\Sn{n}
 \ni(y,s,M)\mapsto\tr(BM)\in\R)\)
 in the notation of \cref{cv:visc-transform});
 the assumption that \(h\) is a \viscsol{} of \(\tr(B\Hess{h})=0\)
 in \(\ball{a}{0}\backslash D\);
}{
 that for all \(x\in\ball{a}{0}\backslash D\), \(r\in(0,\infty)\)
 with \(\overline{\ball{r}{x}}\subseteq\ball{a}{0}\backslash D\)
 it holds that \(\mathbf{w}_{x,r}\) is a \viscsol{} of
 \begin{equation}\llabel{rescaled-equation}
  \tr(B\Hess{\mathbf{w}_{x,r}})=0
 \end{equation}
 in \(\ball{1}{0}\)\dott
}
\argument{
 \lref{ellipticity};
}{
 that \llabel{linear-operator}
 \(\Sn{n}\ni M\mapsto\tr(BM)\in\R\) is convex and
 \unifell{\lambda}{\Lambda}\dott
}
\argument{
 \lref{rescaling};
 \lref{rescaled-equation};
 \lref{linear-operator};
 \cref{cv:interior-EK} (applied for every
 \(x\in\ball{a}{0}\backslash D\), \(r\in(0,\infty)\) with
 \(G\curvearrowleft(\Sn{n}\ni M\mapsto\tr(BM)\in\R)\),
 \(u\curvearrowleft\mathbf{w}_{x,r}\)
 in the notation of \cref{cv:interior-EK});
 the assumption that \(h\in C(\ball{a}{0}\backslash D,\R)\);
}{
 that for all \(x\in\ball{a}{0}\backslash D\), \(r\in(0,\infty)\)
 with \(\overline{\ball{r}{x}}\subseteq\ball{a}{0}\backslash D\)
 it holds that
 \begin{equation}\llabel{local-regularity}
  h|_{\ball{r/2}{x}}\in C^2(\ball{r/2}{x},\R)\dott
 \end{equation}
}
\argument{
 \lref{local-regularity};
 the assumption that \(D\) is closed;
}{
 that
 \begin{equation}\llabel{regularity}
  h\in C^2(\ball{a}{0}\backslash D,\R)\dott
 \end{equation}
}
\argument{
 \lref{regularity};
 the assumption that \(h\) is a \viscsol{} of \(\tr(B\Hess{h})=0\)
 in \(\ball{a}{0}\backslash D\);
}{
 that for all \(x\in\ball{a}{0}\backslash D\) it holds that
 \begin{equation}\llabel{classical-equation}
  \tr(B\Hess{h}(x))=0\dott
 \end{equation}
}
\argument{
 \lref{cutoffs};
 the fact that \(\theta|_{(-\infty,0]}=1\) and \(\theta|_{[1,\infty)}=0\);
}{
 that for all \(j\in\mathbb N\), \(x\in\R^n\) with
 \(\abs{Px}\notin(\exp(-2j),\exp(-j))\) it holds that
 \begin{equation}\llabel{cutoff-values}
  \eta_j(x)=
  \begin{cases}
   0&\colon \abs{Px}\le\exp(-2j)\\
   1&\colon \abs{Px}\ge\exp(-j)
  \end{cases}\dott
 \end{equation}
}
\argument{
 \lref{projection};
 \lref{cutoffs};
 \lref{cutoff-values};
 the fact that \(\theta\in C^\infty(\R,[0,1])\);
 the fact that
 \((\R^n\backslash\{0\}\ni y\mapsto\log\abs{y}\in\R)
 \in C^\infty(\R^n\backslash\{0\},\R)\);
 the fact that for all \(j\in\mathbb N\) it holds that
 \(\{x\in\R^n\colon\abs{Px}<\exp(-2j)\}\) is open;
 the chain rule;
}{
 that for all \(j\in\mathbb N\) it holds that
 \begin{equation}\llabel{cutoff-regularity}
  \eta_j\in C^\infty(\R^n,[0,1])\dott
 \end{equation}
}
\argument{
 \lref{projection};
 \lref{cutoffs};
 \lref{cutoff-values};
 \lref{cutoff-regularity};
 the fact that \(\sup_{t\in\R}\abs{\theta'(t)}\le c\);
 the chain rule;
}{
 that for all \(j\in\mathbb N\), \(x\in\R^n\) it holds that
 \begin{equation}\llabel{cutoff-gradient}
  \abs{\grad{\eta_j}(x)}\le
  \begin{cases}
   \frac{c}{j\abs{Px}}&\colon \exp(-2j)<\abs{Px}<\exp(-j)\\
   0&\colon \abs{Px}\notin(\exp(-2j),\exp(-j))
  \end{cases}\dott
 \end{equation}
}
\argument{
 \lref{projection};
 \lref{cutoffs};
 \lref{radial-profile};
 \lref{cutoff-values};
 \lref{cutoff-regularity};
 the fact that \(\theta\in C^\infty(\R,[0,1])\);
 the fact that for all \(t\in\R\backslash(0,1)\) it holds that
 \(\theta'(t)=0\);
 the chain rule;
}{
 that for all \(j\in\mathbb N\), \(x\in\R^n\) it holds that
 \(f_j\in C([0,\infty),[0,\infty))\) and 
 \begin{equation}\llabel{radial-profile-identity}
  \abs{\grad{\eta_j}(x)}^2=f_j(\abs{Px})\dott
 \end{equation}
}
\argument{
 \lref{radial-profile-identity};
}{
 that for all \(j\in\mathbb N\) it holds that
 \begin{equation}\llabel{radial-formula}
  \int_{\{y\in\R^m\colon\abs{y}<a\}}f_j(\abs{y})\,\mathrm{d}y
  =m\biggl(\int_{\{y\in\R^m\colon\abs{y}<1\}}1\,\mathrm{d}y\biggr)
  \int_0^a f_j(r)r^{m-1}\,\mathrm{d}r\dott
 \end{equation}
}
\argument{
 \lref{projection};
 \lref{radial-formula};
 the assumption that \(L\) is a linear subspace of \(\R^n\);
 the fact that \(m=n-\dim L\);
 Fubini's theorem;
}{
 that there exists \(K\in(0,\infty)\) such that for all
 \(j\in\mathbb N\) it holds that
 \begin{equation}\llabel{radial-integration}
  \int_{\ball{a}{0}}f_j(\abs{Px})\,\mathrm{d}x
  \le K\int_0^a f_j(r)r^{m-1}\,\mathrm{d}r\dott
 \end{equation}
}
\argument{
 \lref{radial-profile};
 \lref{radial-profile-identity};
 \lref{radial-integration};
 the fact that \(\sup_{t\in\R}\abs{\theta'(t)}\le c\);
 the fact that for all \(t\in\R\backslash(0,1)\) it holds that
 \(\theta'(t)=0\);
}{
 that there exists \(\mathfrak C\in(0,\infty)\) which satisfies for all
 \(j\in\mathbb N\) that
 \begin{equation}\llabel{cutoff-energy}
  \int_{\ball{a}{0}}\abs{\grad{\eta_j}(x)}^2\,\mathrm{d}x
  \le\frac{\mathfrak C}{j^2}
  \int_{\exp(-2j)}^{\exp(-j)}r^{m-3}\,\mathrm{d}r
  \le\frac{\mathfrak C}{j}\dott
 \end{equation}
}
\startnewargseq
\argument{
 \lref{regularity};
 \lref{classical-equation};
 \lref{cutoff-values};
 \lref{cutoff-regularity};
 the assumption that \(D\subseteq L\);
 the fact that for all
 \(\chi\in \Ccinfty{\ball{a}{0}}{[0,1]}\),
 \(j\in\mathbb N\) it holds that the function \(h\chi^2(\eta_j)^2\)
 is twice continuously differentiable and compactly supported in
 \(\ball{a}{0}\backslash D\);
 integration by parts;
}{
 that for all \(\chi\in \Ccinfty{\ball{a}{0}}{[0,1]}\),
 \(j\in\mathbb N\) it holds that
 \begin{equation}\llabel{energy-identity}
  \begin{split}
   &\int_{\ball{a}{0}\backslash D}
   (\chi(x)\eta_j(x))^2\ip{B\grad{h}(x),\grad{h}(x)}\,\mathrm{d}x\\
   &=-2\int_{\ball{a}{0}\backslash D}
   h(x)\chi(x)\eta_j(x)
   \ip{B\grad{h}(x),\grad{(\chi\eta_j)}(x)}\,\mathrm{d}x\dott
  \end{split}
 \end{equation}
}
\argument{
 \lref{ellipticity};
 \lref{cutoff-energy};
 \lref{energy-identity};
 the Cauchy--Schwarz inequality;
 the product rule;
}{
 that for all \(\chi\in \Ccinfty{\ball{a}{0}}{[0,1]}\),
 \(\mathbf{M}\in(0,\infty)\), \(j\in\mathbb N\) with the property that
 for all \(x\in\supp(\chi)\backslash D\) it holds that
 \(\abs{h(x)}\le\mathbf{M}\) we have that
 \begin{equation}\llabel{energy-bound}
  \begin{aligned}
   \int_{\ball{a}{0}\backslash D}
   (\chi(x)\eta_j(x))^2\abs{\grad{h}(x)}^2\,\mathrm{d}x
   &\le\frac{4\Lambda \mathbf{M}^2}{\lambda}
   \int_{\ball{a}{0}}\abs{\grad{(\chi\eta_j)}(x)}^2\,\mathrm{d}x\\
   &\le\frac{8\Lambda \mathbf{M}^2}{\lambda}
   \biggl(\int_{\ball{a}{0}}\abs{\grad{\chi}(x)}^2\,\mathrm{d}x
   +\frac{\mathfrak C}{j}\biggr)\dott
  \end{aligned}
 \end{equation}
}
\argument{
 \eqref{geo:bounded-across};
 \lref{cutoff-values};
 \lref{energy-bound};
 the fact that for every compact \(E\subseteq\ball{a}{0}\) there exists
 \(\chi\in \Ccinfty{\ball{a}{0}}{[0,1]}\) such that \(\chi|_E=1\);
 Fatou's lemma;
}{
 that for every compact \(E\subseteq\ball{a}{0}\) it holds that
 \begin{equation}\llabel{local-energy}
  \int_{E\backslash D}\abs{\grad{h}(x)}^2\,\mathrm{d}x<\infty\dott
 \end{equation}
}
\argument{
 \lref{regularity};
 \lref{classical-equation};
 \lref{cutoff-values};
 \lref{cutoff-regularity};
 the assumption that \(B\in\Sn{n}\);
 the fact that for all \(\varphi\in \Ccinfty{\ball{a}{0}}{\R}\),
 \(j\in\mathbb N\) there exists a compact
 \(E\subseteq\ball{a}{0}\backslash D\) such that for all
 \(x\in(\ball{a}{0}\backslash D)\backslash E\) it holds that
 \(\varphi(x)\eta_j(x)=0\) and \(\eta_j(x)B\grad{\varphi}(x)=0\);
 integration by parts;
 the product rule;
}{
 that for all \(\varphi\in \Ccinfty{\ball{a}{0}}{\R}\),
 \(j\in\mathbb N\) it holds that
 \begin{equation}\llabel{distribution-identity}
  \begin{aligned}
   &\int_{\ball{a}{0}\backslash D}
   h(x)\eta_j(x)\tr(B\Hess{\varphi}(x))\,\mathrm{d}x\\
   &=\int_{\ball{a}{0}\backslash D}\eta_j(x)
   \bigl[h(x)\tr(B\Hess{\varphi}(x))-\varphi(x)\tr(B\Hess{h}(x))\bigr]\,\mathrm{d}x\\
   &=\int_{\ball{a}{0}\backslash D}
   \bigl[\ip{B\grad{h}(x),\grad{(\varphi\eta_j)}(x)}
   -\ip{B\grad{\varphi}(x),\grad{(h\eta_j)}(x)}\bigr]\,\mathrm{d}x\\
   &=\int_{\ball{a}{0}\backslash D}\eta_j(x)
   \bigl[\ip{B\grad{h}(x),\grad{\varphi}(x)}
   -\ip{B\grad{\varphi}(x),\grad{h}(x)}\bigr]\,\mathrm{d}x\\
   &\quad+\int_{\ball{a}{0}\backslash D}
   \varphi(x)\ip{B\grad{h}(x),\grad{\eta_j}(x)}\,\mathrm{d}x
   -\int_{\ball{a}{0}\backslash D}
   h(x)\ip{B\grad{\varphi}(x),\grad{\eta_j}(x)}\,\mathrm{d}x\\
   &=\int_{\ball{a}{0}\backslash D}
   \varphi(x)\ip{B\grad{h}(x),\grad{\eta_j}(x)}\,\mathrm{d}x
   -\int_{\ball{a}{0}\backslash D}
   h(x)\ip{B\grad{\varphi}(x),\grad{\eta_j}(x)}\,\mathrm{d}x\dott
  \end{aligned}
 \end{equation}
}
\argument{
 \lref{ellipticity};
 \lref{cutoff-energy};
 \lref{distribution-identity};
 the Cauchy--Schwarz inequality;
}{
 that for all \(\varphi\in \Ccinfty{\ball{a}{0}}{\R}\),
 \(\mathbf{M}\in(0,\infty)\), \(j\in\mathbb N\) with the property that
 for all \(x\in\supp(\varphi)\backslash D\) it holds that
 \(\abs{h(x)}\le\mathbf{M}\) we have that
 \begin{equation}\llabel{distribution-error}
  \begin{aligned}
   &\biggl|\int_{\ball{a}{0}\backslash D}
   h(x)\eta_j(x)\tr(B\Hess{\varphi}(x))\,\mathrm{d}x\biggr|\\
   &\le\Lambda\sqrt{\frac{\mathfrak C}{j}}
   \biggl[
   \biggl(\sup_{x\in\ball{a}{0}}\abs{\varphi(x)}\biggr)
   \biggl(\int_{\supp(\varphi)\backslash D}
   \abs{\grad{h}(x)}^2\,\mathrm{d}x\biggr)^{1/2}+\mathbf{M}(2a)^{n/2}
   \sup_{x\in\ball{a}{0}}\abs{\grad{\varphi}(x)}\biggr]\dott
  \end{aligned}
 \end{equation}
}
\argument{
 \eqref{geo:bounded-across};
 \lref{zero-extension};
 the assumption that \(h\in C(\ball{a}{0}\backslash D,\R)\);
 the assumption that \(D\) is closed;
}{
 that \(v\) is Lebesgue-measurable and that for every compact
 \(E\subseteq\ball{a}{0}\) it holds that
 \begin{equation}\llabel{local-integrability}
  \int_E\abs{v(x)}\,\mathrm{d}x<\infty\dott
 \end{equation}
}
\argument{
 \eqref{geo:bounded-across};
 \lref{zero-extension};
 \lref{cutoff-values};
 \lref{local-energy};
 \lref{distribution-error};
 \lref{local-integrability};
 the fact that \(L\) has Lebesgue measure zero;
 the dominated convergence theorem;
}{
 that for all \(\varphi\in \Ccinfty{\ball{a}{0}}{\R}\) it holds that
 \begin{equation}\llabel{distribution-equation}
  \int_{\ball{a}{0}}v(x)\tr(B\Hess{\varphi}(x))\,\mathrm{d}x=0\dott
 \end{equation}
}
In the following let \(T\in\R^{n\times n}\) be invertible and satisfy
\(B=TT^{\top}\), let \(V\subseteq\R^n\) satisfy
\(V=\{y\in\R^n\colon Ty\in\ball{a}{0}\}\), let
\(q\colon V\to\R\) satisfy for all \(y\in V\) that \(q(y)=v(Ty)\),
and for every \(\psi\in\Ccinfty{V}{\R}\) let
\(\varphi_\psi\in\Ccinfty{\ball{a}{0}}{\R}\) satisfy for all
\(x\in\ball{a}{0}\) that \(\varphi_\psi(x)=\psi(T^{-1}x)\) \dott
\startnewargseq
\argument{
 \lref{local-integrability};
 \lref{distribution-equation};
 the fact that for all \(\psi\in\Ccinfty{V}{\R}\), \(y\in V\) it holds that
 \(\Hess{\psi}(y)=T^{\top}\Hess{\varphi_\psi}(Ty)T\);
}{
 that \(q\) is Lebesgue-measurable, that for every compact \(E\subseteq V\)
 it holds that \(\int_E\abs{q(y)}\,\mathrm{d}y<\infty\), and that for all
 \(\psi\in\Ccinfty{V}{\R}\) it holds that
 \begin{equation}\llabel{harmonic-equation}
  \int_Vq(y)\tr(\Hess{\psi}(y))\,\mathrm{d}y
  =\abs{\det T}^{-1}\int_{\ball{a}{0}}
  v(x)\tr(B\Hess{\varphi_\psi}(x))\,\mathrm{d}x=0\dott
 \end{equation}
}
\argument{
 \lref{harmonic-equation};
 the fact that \(V\) is open;
 \cite[Lemma~1]{DiFrattaFiorenza};
}{
 that there exist \(H\in C^\infty(V,\R)\) and a Lebesgue-measurable
 \(Z\subseteq V\) with Lebesgue measure zero which satisfy for all
 \(x\in V\), \(y\in V\backslash Z\) that
 \begin{equation}\llabel{weyl}
  \tr(\Hess{H}(x))=0
  \qquad\text{and}\qquad H(y)=q(y)\dott
 \end{equation}
}
\startnewargseq
In the following let \(\mathbf h\colon\ball{a}{0}\to\R\) and
\(N\subseteq\ball{a}{0}\) satisfy for all \(x\in\ball{a}{0}\) that
\begin{equation}\llabel{weyl-pullback}
 \mathbf h(x)=H(T^{-1}x)
 \qquad\text{and}\qquad N=T(Z)\ifnocf.
\end{equation}
\cfload[.]
\startnewargseq
\argument{
 \lref{weyl};
 \lref{weyl-pullback};
 the fact that \(B=TT^{\top}\);
}{
 that \(\mathbf h\in C^\infty(\ball{a}{0},\R)\), that \(N\) is
 Lebesgue-measurable with Lebesgue measure zero, and that for all
 \(x\in\ball{a}{0}\), \(y\in\ball{a}{0}\backslash N\) it holds that
 \begin{equation}\llabel{smooth-representative}
  \tr(B\Hess{\mathbf h}(x))=\tr(\Hess{H}(T^{-1}x))=0
  \qquad\text{and}\qquad \mathbf h(y)=v(y)\dott
 \end{equation}
}
\argument{
 \lref{zero-extension};
 \lref{smooth-representative};
 the assumption that \(h\in C(\ball{a}{0}\backslash D,\R)\);
 the assumption that \(D\) is closed;
 the fact that \((\ball{a}{0}\backslash D)\backslash N\) is dense in
 \(\ball{a}{0}\backslash D\);
}{
 \lref{extension}\dott
}
\end{aproof}

\begin{athm}{lemma}{geo:normal-limit}
Let \(n\in\mathbb N\backslash\{1\}\), \(\lambda,\Lambda\in(0,\infty)\).
Then there exists \(\mathfrak{C}\in(0,\infty)\) such that for every
convex \(F\in C^1(\Sn{n},\R)\), every
\(u\in C^1(\R^n,\R)\), \(\cC\subseteq\R^n\), \(z,e\in\R^n\),
\(a\in(0,\infty)\), \(\mathbf{M}\in[0,\infty)\), and every
\(R_j,a_j\in(0,\infty)\), \(\mathbf u_j\in C^1(\R^n,\R)\),
\(W_j\in C(\R^n,\R)\), \(j\in\mathbb N\),
with \(F(0)=0\), \(u^{-1}(\{0\})\notin\{\emptyset,\R^n\}\),
\(z\in u^{-1}(\{0\})\), \(\cC=\rec(u^{-1}(\{0\}))\),
\(\dim\Span(\cC)\le n-2\), \(\liminf_{j\to\infty}R_j=\infty\),
\(\sup_{j\in\mathbb N}\sup_{x\in\ball{a}{0}}\abs{W_j(x)}\le\mathbf{M}\),
with the property that \(F\) is \unifell{\lambda}{\Lambda},
with the property that \(u\) is a \viscsol{} of
\(\max\{-u,F(\Hess{u})-1\}=0\) in \(\R^n\), and with the property
that for all \(j\in\mathbb N\), \(x\in\R^n\) it holds that
\begin{equation}\llabel{rescalings}
 \mathbf u_j(x)=(R_j)^{-2}u(z+R_jx)
 \qquad\text{and}\qquad
 W_j(x)=(a_j)^{-1}\ip{\grad{u}(z+R_jx),e}
\end{equation}
(cf.\ \cref{cv:global-bound})
we have that there exist a strictly increasing
\(\theta\colon\mathbb N\to\mathbb N\), \(A\in\Sn{n}\), and
\(\mathbb{W}\in C^\infty(\ball{a}{0},\R)\) such that
\begin{enumerate}[label=(\roman*)]
 \item\llabel{item-geometry} it holds that \(A\matge0\), \(F(A)=1\),
 and \(\Span(\cC)\subseteq\ker(A)\),
 \item\llabel{item-quadratic} for all \(r\in(0,\infty)\),
 \(\alpha\in(0,1)\) it holds that
 \(\limsup_{j\to\infty}\sup_{x\in\ball{r}{0}}
 (\abs{\mathbf u_{\theta(j)}(x)-\tfrac12x^{\top}Ax}
 +\abs{\grad{\mathbf u_{\theta(j)}}(x)-Ax})=0\) and
 \begin{equation}\llabel{quadratic-convergence}
  \limsup_{j\to\infty}\sup_{x,y\in\ball{r}{0},\,x\ne y}
  \frac{\abs{\grad{\mathbf u_{\theta(j)}}(x)
  -\grad{\mathbf u_{\theta(j)}}(y)-A(x-y)}}{\abs{x-y}^{\alpha}}=0,
 \end{equation}
 \item\llabel{item-hessian} for every nonempty compact
 \(E\subseteq\R^n\backslash\cC\) there exists \(N\in\mathbb N\)
 such that for all \(j\in\mathbb N\cap[N,\infty)\) it holds that
 \(E\subseteq(\mathbf u_{\theta(j)})^{-1}((0,\infty))\) and
 \(\limsup_{k\to\infty}\sup_{x\in E}
 \opnorm{\Hess{\mathbf u_{\theta(k)}}(x)-A}=0\),
 \item\llabel{item-equation} for all \(x\in\ball{a}{0}\) it holds that
 \begin{equation}\label{geo:normal-equation}
  \abs{\mathbb{W}(x)}\le\mathbf{M}
  \qquad\text{and}\qquad
  \tr(\grad{F}(A)\Hess{\mathbb{W}}(x))=0,
 \end{equation}
 \item\llabel{item-limit} for every nonempty compact
 \(E\subseteq\ball{a}{0}\backslash\cC\)
 it holds that \(\limsup_{j\to\infty}\sup_{x\in E}
 \abs{W_{\theta(j)}(x)-\mathbb{W}(x)}=0\), and for all \(r\in(0,a)\)
 it holds that \(\limsup_{j\to\infty}\int_{\ball{r}{0}}
 \abs{W_{\theta(j)}(x)-\mathbb{W}(x)}\,\mathrm{d}x=0\), and
 \item\llabel{item-nontrivial} if for all \(j\in\mathbb N\) it holds
 that \(a>2\) and \(\sup_{x\in\ball{1}{0}}\abs{W_j(x)}=1\), then
 \begin{equation}\label{geo:nontrivial-normal}
  1\le\mathfrak{C}\int_{\ball{2}{0}}\abs{\mathbb{W}(x)}\,\mathrm{d}x.
 \end{equation}
\end{enumerate}
\cfout[.]
\end{athm}

\begin{aproof}
\argument{
 \cref{geo:pucci};
}{
 that there exists \(\mathfrak{C}\in(0,\infty)\) which satisfies that
 for every convex \(G\in C^1(\Sn{n},\R)\), every
 \(v\in C^1(\R^n,\R)\), and every \(\xi,y\in\R^n\), \(r\in(0,\infty)\)
 with \(G(0)=0\) and \(v^{-1}(\{0\})\ne\emptyset\),
 with the property that \(G\) is \unifell{\lambda}{\Lambda}, and with
 the property that \(v\) is a \viscsol{} of
 \(\max\{-v,G(\Hess{v})-1\}=0\) in \(\R^n\) we have that
 \begin{equation}\llabel{mean-estimate}
  \sup_{x\in\ball{r}{y}}\abs{\ip{\grad{v}(x),\xi}}
  \le\mathfrak{C}r^{-n}
  \int_{\ball{2r}{y}}\abs{\ip{\grad{v}(x),\xi}}\,\mathrm{d}x\dott
 \end{equation}
}
\startnewargseq
To prove items~\labelcref{\loc.item-geometry},
\labelcref{\loc.item-quadratic}, \labelcref{\loc.item-hessian},
\labelcref{\loc.item-equation}, \labelcref{\loc.item-limit},
and~\labelcref{\loc.item-nontrivial}, let \(F\in C^1(\Sn{n},\R)\) be convex and
\unifell{\lambda}{\Lambda}, assume \(F(0)=0\), let
\(u\in C^1(\R^n,\R)\) be a \viscsol{} of
\(\max\{-u,F(\Hess{u})-1\}=0\) in \(\R^n\), assume
\(u^{-1}(\{0\})\notin\{\emptyset,\R^n\}\), let
\(\cC\subseteq\R^n\), \(z\in u^{-1}(\{0\})\), \(e\in\R^n\),
\(a\in(0,\infty)\), \(\mathbf{M}\in[0,\infty)\) satisfy
\(\cC=\rec(u^{-1}(\{0\}))\) and \(\dim\Span(\cC)\le n-2\),
for every \(j\in\mathbb N\) let \(R_j,a_j\in(0,\infty)\) and let
\(\mathbf u_j\in C^1(\R^n,\R)\), \(W_j\in C(\R^n,\R)\) satisfy
for all \(x\in\R^n\) that
\(\mathbf u_j(x)=(R_j)^{-2}u(z+R_jx)\) and
\(W_j(x)=(a_j)^{-1}\ip{\grad{u}(z+R_jx),e}\), assume
\(\liminf_{j\to\infty}R_j=\infty\), and assume for all
\(j\in\mathbb N\), \(x\in\ball{a}{0}\) that
\begin{equation}\llabel{uniform-bound}
 \abs{W_j(x)}\le\mathbf{M}\ifnocf.
\end{equation}
\cfload[.]
\startnewargseq
\argument{
 \cref{cv:sharp};
}{
 that \llabel{contact-set}\(u^{-1}(\{0\})\) is closed and convex\dott
}
\argument{
 \lref{contact-set};
 \cref{geo:recession};
 the fact that \(\cC=\rec(u^{-1}(\{0\}))\);
}{
 that \llabel{cone-closed}\(\cC\) is closed\dott
}
\argument{
 \lref{cone-closed};
 the assumption that \(\dim\Span(\cC)\le n-2\);
}{
 that \(\cC\) is closed, that \(\cC\) has Lebesgue measure zero, and that
 \begin{equation}\llabel{thin-cone}
  \operatorname{int}(\cC)=\emptyset\dott
 \end{equation}
}
\argument{
 \lref{thin-cone};
 \cref{geo:blowdowns};
}{
 that there exist a strictly increasing
 \(\vartheta\colon\mathbb N\to\mathbb N\) and \(A\in\Sn{n}\) which
 satisfy that \(A\matge0\), \(F(A)=1\), and
 \(\Span(\cC)\subseteq\ker(A)\), that for all \(r\in(0,\infty)\),
 \(\alpha\in(0,1)\) it holds that
 \begin{equation}\llabel{quadratic-subsequence}
 \begin{split}
  \limsup_{j\to\infty}\biggl[&\sup_{x\in\ball{r}{0}}
  (\abs{\mathbf u_{\vartheta(j)}(x)-\tfrac12x^{\top}Ax}
  +\abs{\grad{\mathbf u_{\vartheta(j)}}(x)-Ax})\\
  &+\sup_{x,y\in\ball{r}{0},\,x\ne y}
  \frac{\abs{\grad{\mathbf u_{\vartheta(j)}}(x)
  -\grad{\mathbf u_{\vartheta(j)}}(y)-A(x-y)}}{\abs{x-y}^{\alpha}}\biggr]=0,
 \end{split}
 \end{equation}
 and that for every nonempty compact \(E\subseteq\R^n\backslash\cC\)
 there exists \(N\in\mathbb N\) such that for all
 \(j\in\mathbb N\cap[N,\infty)\) it holds that
 \(E\subseteq(\mathbf u_{\vartheta(j)})^{-1}((0,\infty))\) and
 \begin{equation}\llabel{hessian-subsequence}
  \limsup_{k\to\infty}\sup_{x\in E}
  \opnorm{\Hess{\mathbf u_{\vartheta(k)}}(x)-A}=0\dott
 \end{equation}
}
\startnewargseq
In the following let \(B\in\Sn{n}\) satisfy
\(B=\grad{F}(A)\) and for every
\(j\in\mathbb N\) let \(V_j\subseteq\R^n\) satisfy
\(V_j=(\mathbf u_j)^{-1}((0,\infty))\) \cfload.
\startnewargseq
\argument{
 \cref{cv:global-bound};
 the chain rule;
 the assumption that \(F\in C^1(\Sn{n},\R)\);
}{
 that for every \(j\in\mathbb N\) it holds that \(V_j\) is open,
 that \(\mathbf u_j|_{V_j}\in C^2(V_j,\R)\), and that there exists
 \(\mathbf B_j\in C(V_j,\Sn{n})\) which satisfies for all \(x\in V_j\) that
 \begin{equation}\llabel{coefficients}
  \mathbf B_j(x)=\grad{F}(\Hess{\mathbf u_j}(x))
  =\grad{F}(\Hess{u}(z+R_jx))\dott
 \end{equation}
}
\startnewargseq
\argument{
 \lref{coefficients};
 \cref{cv:pucci-bounds.item-gradient} in \cref{cv:pucci-bounds};
}{
 that \(\Lambda\mathbb I_n\matge B\matge\lambda\mathbb I_n\) and
 that for all \(j\in\mathbb N\), \(x\in V_j\) it holds that
 \begin{equation}\llabel{coefficient-bounds}
  \Lambda\mathbb I_n\matge\mathbf B_j(x)\matge\lambda\mathbb I_n\dott
 \end{equation}
}
\argument{
 \cref{geo:pucci};
}{
 that there exists \(\mathbf w\in C(u^{-1}((0,\infty)),\R)\) which
 satisfies that for all \(x\in u^{-1}((0,\infty))\) it holds that
 \(\mathbf w(x)=\ip{\grad{u}(x),e}\) and that \(\mathbf w\) is a
 \viscsol{} of
 \begin{equation}\llabel{linearized-equation}
  \tr(\grad{F}(\Hess{u}(x))\Hess{\mathbf w})=0
 \end{equation}
 in \(u^{-1}((0,\infty))\)\dott
}
\startnewargseq
\argument{
 \lref{coefficients};
 \lref{linearized-equation};
 \cref{cv:visc-transform} (applied for every \(j\in\mathbb N\) with
 \(a\curvearrowleft(a_j)^{-1}\), \(b\curvearrowleft R_j\),
 \(U\curvearrowleft u^{-1}((0,\infty))\), \(V\curvearrowleft V_j\),
 \(u\curvearrowleft\mathbf w\), \(v\curvearrowleft W_j|_{V_j}\),
 \(F\curvearrowleft(u^{-1}((0,\infty))\times\R\times\Sn{n}
 \ni(x,s,M)\mapsto\tr(\grad{F}(\Hess{u}(x))M)\in\R)\),
 \(\mathbf F\curvearrowleft(V_j\times\R\times\Sn{n}
 \ni(x,s,M)\mapsto\tr(\mathbf B_j(x)M)\in\R)\)
 in the notation of \cref{cv:visc-transform});
}{
 that for all \(j\in\mathbb N\) it holds that \(W_j|_{V_j}\) is a
 \viscsol{} of
 \begin{equation}\llabel{rescaled-linear}
  \tr(\mathbf B_j(x)\Hess{(W_j|_{V_j})})=0
 \end{equation}
 in \(V_j\)\dott
}
\argument{
 \lref{hessian-subsequence};
 \lref{coefficients};
 the assumption that \(F\in C^1(\Sn{n},\R)\);
}{
 that for every nonempty compact \(E\subseteq \ball{a}{0}\backslash\cC\) there exists
 \(N\in\mathbb N\) such that for all \(j\in\mathbb N\cap[N,\infty)\)
 it holds that \(E\subseteq V_{\vartheta(j)}\) and that
 \begin{equation}\llabel{coefficient-convergence}
  \limsup_{k\to\infty}\sup_{x\in E}
  \opnorm{\mathbf B_{\vartheta(k)}(x)-B}=0\dott
 \end{equation}
}
\argument{
 \lref{uniform-bound};
 \lref{hessian-subsequence};
 \lref{coefficient-bounds};
 \lref{rescaled-linear};
 \cite[Proposition~4.10 and Remark~5]{CC};
}{
 that for all \(y\in \ball{a}{0}\backslash\cC\), \(r\in(0,\infty)\) with
 \(\overline{\ball{2r}{y}}\subseteq \ball{a}{0}\backslash\cC\) there exist
 \(\beta\in(0,1)\), \(\mathbf{C}\in(0,\infty)\), \(N\in\mathbb N\)
 such that for all \(j\in\mathbb N\cap[N,\infty)\),
 \(x_1,x_2\in\ball{r}{y}\) it holds that
 \begin{equation}\llabel{holder-bounds}
  \abs{W_{\vartheta(j)}(x_1)-W_{\vartheta(j)}(x_2)}
  \le\mathbf{C}\abs{x_1-x_2}^{\beta}\dott
 \end{equation}
}
\argument{
 \lref{uniform-bound};
 \lref{holder-bounds};
 the Arzel\`a--Ascoli theorem;
}{
 that there exist a strictly increasing
 \(\eta\colon\mathbb N\to\mathbb N\) and \(\mathbf{W}\in C(\ball{a}{0}\backslash\cC,\R)\)
 which satisfy that for all \(x\in \ball{a}{0}\backslash\cC\) it holds that \(\abs{\mathbf{W}(x)}\le\mathbf{M}\)
 and for every nonempty compact \(E\subseteq \ball{a}{0}\backslash\cC\) it holds that
 \begin{equation}\llabel{normal-convergence}
  \limsup_{j\to\infty}\sup_{x\in E}
  \abs{W_{\vartheta(\eta(j))}(x)-\mathbf{W}(x)}=0\dott
 \end{equation}
}
\startnewargseq
\argument{
 \lref{rescaled-linear};
 \lref{coefficient-convergence};
 \lref{normal-convergence};
 \cite[Proposition~2.9]{CC};
}{
 that \(\mathbf{W}\) is a \viscsol{} of
 \begin{equation}\llabel{limit-off-cone}
  \tr(B\Hess{\mathbf{W}})=0
 \end{equation}
 in \(\ball{a}{0}\backslash\cC\)\dott
}
\argument{
 \lref{thin-cone};
 \lref{coefficient-bounds};
 \lref{normal-convergence};
 \lref{limit-off-cone};
 \cref{geo:capacity} (applied with \(L\curvearrowleft\Span(\cC)\),
 \(D\curvearrowleft\cC\), \(h\curvearrowleft \mathbf{W}\)
 in the notation of \cref{geo:capacity});
}{
 that there exists \(\mathbb{W}\in C^\infty(\ball{a}{0},\R)\) which satisfies
 for all \(x\in\ball{a}{0}\)~that
 \begin{equation}\llabel{extension}
  \mathbb{W}|_{\ball{a}{0}\backslash\cC}=\mathbf{W}\qquad\text{and}\qquad\tr(B\Hess{\mathbb{W}}(x))=0\dott
 \end{equation}
}
\startnewargseq
\argument{
 \lref{thin-cone};
 \lref{normal-convergence};
 \lref{extension};
 the fact that \(\mathbb{W}\in C(\ball{a}{0},\R)\);
}{
 that for all \(x\in\ball{a}{0}\) it holds that
 \begin{equation}\llabel{limit-bound}
  \abs{\mathbb{W}(x)}\le\mathbf{M}\dott
 \end{equation}
}
In the following let \(\theta\colon\mathbb N\to\mathbb N\) satisfy
for all \(j\in\mathbb N\) that \(\theta(j)=\vartheta(\eta(j))\)
\cfload.
\startnewargseq
\argument{
 \lref{uniform-bound};
 \lref{thin-cone};
 \lref{normal-convergence};
 \lref{extension};
 \lref{limit-bound};
 the dominated convergence theorem;
}{
 that for all \(r\in(0,a)\) it holds that
 \begin{equation}\llabel{integral-convergence}
  \limsup_{j\to\infty}\int_{\ball{r}{0}}
  \abs{W_{\theta(j)}(x)-\mathbb{W}(x)}\,\mathrm{d}x=0\dott
 \end{equation}
}
\argument{
 \lref{quadratic-subsequence};
 \lref{hessian-subsequence};
 \lref{normal-convergence};
 \lref{extension};
 \lref{limit-bound};
 \lref{integral-convergence};
 the fact that \(\vartheta\) and \(\eta\) are strictly increasing;
}{
 items~\ref{\loc.item-geometry}, \ref{\loc.item-quadratic},
 \ref{\loc.item-hessian}, \ref{\loc.item-equation}, and~\ref{\loc.item-limit}\dott
}

To prove \lref{item-nontrivial}, assume for all \(j\in\mathbb N\) that
\(a>2\) and \(\sup_{x\in\ball{1}{0}}\abs{W_j(x)}=1\)
\cfload.
\startnewargseq
\argument{
 \lref{rescalings};
 the fact that for all \(j\in\mathbb N\) it holds that
 \(\{z+R_jy\colon y\in\ball{2}{0}\}=\ball{2R_j}{z}\);
}{
 that for all \(j\in\mathbb N\) it holds that
 \begin{equation}\llabel{integral-rescaling}
 \begin{split}
  \int_{\ball{2}{0}}\abs{W_j(y)}\,\mathrm{d}y
  &=(a_j)^{-1}\int_{\ball{2}{0}}
  \abs{\ip{\grad{u}(z+R_jy),e}}\,\mathrm{d}y\\
  &=(a_j)^{-1}(R_j)^{-n}
  \int_{\ball{2R_j}{z}}\abs{\ip{\grad{u}(x),e}}\,\mathrm{d}x\dott
 \end{split}
 \end{equation}
}
\argument{
 \lref{rescalings};
 \lref{mean-estimate};
 \lref{integral-rescaling};
}{
 that for all \(j\in\mathbb N\) it holds that
 \begin{equation}\llabel{normalized-estimate}
  1=\sup_{x\in\ball{1}{0}}\abs{W_j(x)}
  \le\mathfrak{C}\int_{\ball{2}{0}}\abs{W_j(x)}\,\mathrm{d}x\dott
 \end{equation}
}
\argument{
 \lref{integral-convergence};
 \lref{normalized-estimate};
 the assumption that \(a>2\);
 the fact that for all \(s,t\in\R\) it holds that
 \(\abs{\abs{s}-\abs{t}}\le\abs{s-t}\);
}{
 \lref{item-nontrivial}\dott
}
\end{aproof}

\subsection{Growth of sign-changing directional derivatives}\label{geo:sub-growth}

In this subsection we show that a sign-changing directional derivative of a global solution
grows at least like $R^{\gamma}$ for every $\gamma\in(0,1)$ (see \cref{geo:growth}
below) and deduce the sign criterion (see \cref{geo:subcritical} below). The idea of the proof of \cref{geo:growth} is the following. We zoom out around a point $z$ of the contact set and consider the functions
$x\mapsto\partial_eu(z+Rx)/a_R$, where $a_R$ is the maximum of $\abs{\partial_eu}$ on the ball of
radius $R$ around $z$, so that they have maximum one on the unit ball. If the derivative grew
more slowly, then these functions would converge along a subsequence to a solution of a linear equation with constant coefficients which grows slowly and, hence, has a small gradient (see \cref{geo:normal-limit} above). Since the gradient of the solution vanishes at $z$ and the solution is convex, the derivative $\partial_eu$ is nonpositive at the points $z-te$ and nonnegative at the points $z+te$, $t\in[0,\infty)$. Hence, the limit is nonpositive at $-e$ and nonnegative at $e$ and, having a small gradient, is close to zero on a ball, which contradicts the mean-value estimate in \cref{geo:pucci} above.

\begin{athm}{proposition}{geo:growth}
Let \(n\in\mathbb N\backslash\{1\}\), \(\lambda,\Lambda\in(0,\infty)\),
\(\gamma\in(0,1)\).
Then there exists \(T\in[8,\infty)\) such that for every convex
\(F\in C^1(\Sn{n},\R)\) and every \(u\in C^1(\R^n,\R)\),
\(z\in u^{-1}(\{0\})\), \(e\in\R^n\) with \(F(0)=0\),
\(\abs{e}=1\), and \(\dim\Span\bigl(\rec(u^{-1}(\{0\}))\bigr)\le n-2\),
with the property that \(F\) is \unifell{\lambda}{\Lambda},
with the property that \(u\) is a \viscsol{} of
\(\max\{-u,F(\Hess{u})-1\}=0\) in \(\R^n\), and with
\(\inf_{x\in\R^n}\ip{\grad{u}(x),e}<0<
\sup_{x\in\R^n}\ip{\grad{u}(x),e}\) we have that there exist
\(\rho,c\in(0,\infty)\) such that for all \(R\in[\rho,\infty)\)
it holds that
\begin{equation}\llabel{bounds}
\textstyle \sup_{x\in\ball{TR}{z}}\abs{\ip{\grad{u}(x),e}}
 >T^\gamma\sup_{x\in\ball{R}{z}}\abs{\ip{\grad{u}(x),e}}
 \ge c(RT)^\gamma\ifnocf.
\end{equation}
\cfout[.]
\end{athm}

\begin{aproof}
\argument{
 \cref{geo:pucci};
}{
 that there exists \(\C\in(0,\infty)\) which satisfies that for every
 convex \(G\in C^1(\Sn{n},\R)\), every \(v\in C^1(\R^n,\R)\), and all
 \(y\in v^{-1}(\{0\})\), \(\xi\in\R^n\), \(r\in(0,\infty)\)
 with \(G(0)=0\), with the property that \(G\) is
 \unifell{\lambda}{\Lambda}, and with the property that \(v\) is a
 \viscsol{} of \(\max\{-v,G(\Hess{v})-1\}=0\) in \(\R^n\)
 we have that
 \begin{equation}\llabel{mean-estimate}
  \sup_{x\in\ball{r}{y}}\abs{\ip{\grad{v}(x),\xi}}
  \le\C r^{-n}\int_{\ball{2r}{y}}\abs{\ip{\grad{v}(x),\xi}}\,\mathrm{d}x\dott
 \end{equation}
}
\startnewargseq
\argument{
 the fact that for all \(N\in\Sn{n}\) it holds that \(N^2\matge0\);
}{
 that for all \(B,M,N\in\Sn{n}\) with
 \(\Lambda\mathbb I_n\matge B\matge\lambda\mathbb I_n\) we have that
 \(\Sn{n}\ni P\mapsto\tr(BP)\in\R\) is continuous and convex and that
 \begin{equation}\llabel{linear-operator}
  \lambda\tr(N^2)\le\tr(B(M+N^2))-\tr(BM)
  =\tr(BN^2)\le\Lambda\tr(N^2)\dott
 \end{equation}
}
In the following for every \(t\in[8,\infty)\) and every bounded
\(H\in C^\infty(\ball{t}{0},\R)\) let
\(\mathbf H_{t,H}\colon\ball{1}{0}\to\R\) satisfy for all
\(x\in\ball{1}{0}\) that
\begin{equation}\llabel{harmonic-rescaling}
 \mathbf H_{t,H}(x)=H(tx)\ifnocf.
\end{equation}
\cfload[.]
\startnewargseq
\argument{
 \lref{harmonic-rescaling};
 the chain rule;
}{
 that for every \(t\in[8,\infty)\) and every bounded
 \(H\in C^\infty(\ball{t}{0},\R)\) it holds that
 \(\mathbf H_{t,H}\in C^\infty(\ball{1}{0},\R)\), that
 \(\sup_{x\in\ball{1}{0}}\abs{\mathbf H_{t,H}(x)}
 =\sup_{x\in\ball{t}{0}}\abs{H(x)}<\infty\), and that for all
 \(x\in\ball{1}{0}\) it holds that
 \begin{equation}\llabel{harmonic-derivatives}
  \grad{\mathbf H_{t,H}}(x)=t\grad{H}(tx)
  \qquad\text{and}\qquad
  \Hess{\mathbf H_{t,H}}(x)=t^2\Hess{H}(tx)\dott
 \end{equation}
}
\argument{
 \lref{harmonic-derivatives};
}{
 that for all \(t\in[8,\infty)\), \(B\in\Sn{n}\) and every bounded
 \(H\in C^\infty(\ball{t}{0},\R)\) with the property that for all
 \(y\in\ball{t}{0}\) it holds that \(\tr(B\Hess{H}(y))=0\) we have
  for all \(x\in\ball{1}{0}\) that
 \begin{equation}\llabel{rescaled-classical-equation}
  \tr(B\Hess{\mathbf H_{t,H}}(x))=t^2\tr(B\Hess{H}(tx))=0\dott
 \end{equation}
}
\argument{
 \lref{linear-operator};
 \lref{harmonic-derivatives};
 \lref{rescaled-classical-equation};
 \cref{cv:strong-viscosity} (applied for every \(t\in[8,\infty)\),
 \(B\in\Sn{n}\), \(H\in C^\infty(\ball{t}{0},\R)\)
 with
 \(U\curvearrowleft\ball{1}{0}\),
 \(F\curvearrowleft(\Sn{n}\ni M\mapsto\tr(BM)\in\R)\),
 \(v\curvearrowleft\mathbf H_{t,H}\), \(N\curvearrowleft\emptyset\),
 \(f\curvearrowleft(\ball{1}{0}\ni x\mapsto0\in\R)\)
 in the notation of \cref{cv:strong-viscosity});
}{
 that for every \(t\in[8,\infty)\), \(B\in\Sn{n}\) and every bounded
 \(H\in C^\infty(\ball{t}{0},\R)\) with
 \(\Lambda\mathbb I_n\matge B\matge\lambda\mathbb I_n\) and with the
 property that for all \(x\in\ball{t}{0}\) it holds that
 \(\tr(B\Hess{H}(x))=0\) we have that \(\mathbf H_{t,H}\) is a
 \viscsol{} of
 \begin{equation}\llabel{rescaled-viscosity-equation}
  \tr(B\Hess{\mathbf H_{t,H}})=0
 \end{equation}
 in \(\ball{1}{0}\)\dott
}
\argument{
 \lref{linear-operator};
 \lref{harmonic-derivatives};
 \lref{rescaled-viscosity-equation};
 \cref{cv:interior-EK} (applied for every \(t\in[8,\infty)\),
 \(B\in\Sn{n}\), \(H\in C^\infty(\ball{t}{0},\R)\)
  with
 \(G\curvearrowleft(\Sn{n}\ni M\mapsto\tr(BM)\in\R)\),
 \(u\curvearrowleft\mathbf H_{t,H}\)
 in the notation of \cref{cv:interior-EK});
}{
 that there exists \(\mathbf C\in(0,\infty)\) which satisfies that for
 every \(t\in[8,\infty)\), \(B\in\Sn{n}\) and every bounded
 \(H\in C^\infty(\ball{t}{0},\R)\) with
 \(\Lambda\mathbb I_n\matge B\matge\lambda\mathbb I_n\) and with the
 property that for all \(x\in\ball{t}{0}\) it holds that
 \(\tr(B\Hess{H}(x))=0\) we have that
 \begin{equation}\llabel{unit-harmonic-gradient}
  \sup_{x\in\ball{1/2}{0}}\abs{\grad{\mathbf H_{t,H}}(x)}
  \le\mathbf C\sup_{x\in\ball{1}{0}}\abs{\mathbf H_{t,H}(x)}\dott
 \end{equation}
}
\startnewargseq
\argument{
 \lref{harmonic-derivatives};
 \lref{unit-harmonic-gradient};
}{
 that for every \(t\in[8,\infty)\), \(B\in\Sn{n}\) and every bounded
 \(H\in C^\infty(\ball{t}{0},\R)\) with
 \(\Lambda\mathbb I_n\matge B\matge\lambda\mathbb I_n\) and with the
 property that for all \(x\in\ball{t}{0}\) it holds that
 \(\tr(B\Hess{H}(x))=0\) we have that
 \begin{equation}\label{geo:harmonic-gradient}
  \sup_{x\in\ball{3}{0}}\abs{\grad{H}(x)}
  \le t^{-1}\sup_{x\in\ball{1/2}{0}}\abs{\grad{\mathbf H_{t,H}}(x)}
  \le\mathbf C t^{-1}\sup_{x\in\ball{t}{0}}\abs{H(x)}\dott
 \end{equation}
}
\startnewargseq
In the following let \(T\in[8,\infty)\) satisfy
\(T=8+(8^n\C\mathbf C)^{1/(1-\gamma)}\) \cfload.
\startnewargseq
\argument{
 the fact that \(n\geq 2\);
 the assumption that \(\gamma\in(0,1)\);
}{
 that
 \begin{equation}\label{geo:choose-scale}
  4^{n+1}\C\mathbf C T^{\gamma-1}<1\dott
 \end{equation}
}
To prove \lref{bounds},
let \(F\in C^1(\Sn{n},\R)\) be convex and \unifell{\lambda}{\Lambda},
assume \(F(0)=0\), let \(u\in C^1(\R^n,\R)\) be a \viscsol{} of
\(\max\{-u,F(\Hess{u})-1\}=0\) in \(\R^n\), let
\(z\in u^{-1}(\{0\})\), \(e\in\R^n\) satisfy \(\abs{e}=1\),
assume \(\dim\Span\bigl(\rec(u^{-1}(\{0\}))\bigr)\le n-2\), assume
\(\inf_{x\in\R^n}\ip{\grad{u}(x),e}<0<
\sup_{x\in\R^n}\ip{\grad{u}(x),e}\), let \(\cC\subseteq\R^n\)
satisfy \(\cC=\rec(u^{-1}(\{0\}))\), let
\(\mathbf w\in C(\R^n,\R)\) satisfy for all \(x\in\R^n\) that
\(\mathbf w(x)=\ip{\grad{u}(x),e}\), and let
\(M\colon(0,\infty)\to[0,\infty)\) satisfy for all \(R\in(0,\infty)\) that
\begin{equation}\llabel{maximum}
 M(R)=\sup_{x\in\ball{R}{z}}\abs{\mathbf w(x)}\ifnocf.
\end{equation}
\cfload[.]
\startnewargseq
\argument{
 \cref{thm:convexity};
}{
 that \(u\) is convex\dott
}
\argument{
 \cref{cv:sharp};
}{
 that for all \(x\in\R^n\) it holds that
 \begin{equation}\llabel{contact-bounds}
  \grad{u}(z)=0\qquad\text{and}\qquad
  0\le u(x)\le\frac{\inf_{y\in u^{-1}(\{0\})}\abs{x-y}^2}{2\lambda}\dott
 \end{equation}
}
\argument{
 \lref{contact-bounds};
 the fact that \(u\) is convex;
 the fact that for all \(x\in\R^n\) it holds that
 \(\mathbf w(x)=\ip{\grad{u}(x),e}\);
}{
 that for all \(t\in(0,\infty)\) it holds that
 \begin{equation}\label{geo:axis-signs}
  \mathbf w(z+te)\ge0\qquad\text{and}\qquad\mathbf w(z-te)\le0\dott
 \end{equation}
}
\argument{
 \lref{contact-bounds};
 \cref{geo:monotonicity};
 the fact that \(u\) is convex;
 the fact that \(\cC=\rec(u^{-1}(\{0\}))\);
 the assumption that \(\inf_{x\in\R^n}\ip{\grad{u}(x),e}<0<
 \sup_{x\in\R^n}\ip{\grad{u}(x),e}\);
}{
 that
 \begin{equation}\llabel{directions}
  \{e,-e\}\subseteq\R^n\backslash\cC\dott
 \end{equation}
}
\argument{
 \lref{maximum};
}{
 that for all \(s,R\in(0,\infty)\) with \(s\le R\) it holds that
 \begin{equation}\llabel{monotonicity}
  0\le M(s)\le M(R)<\infty\dott
 \end{equation}
}
\argument{
 \lref{maximum};
 \lref{monotonicity};
 the assumption that \(\sup_{x\in\R^n}\ip{\grad{u}(x),e}>0\);
 the fact that for all \(x\in\R^n\) it holds that
 \(\mathbf w(x)=\ip{\grad{u}(x),e}\);
}{
 that there exists \(r\in(0,\infty)\) which satisfies for all
 \(R\in[r,\infty)\) that
 \begin{equation}\llabel{positive-maximum}
  M(R)>0\dott
 \end{equation}
}

\startnewargseq
In the following we prove that there exists \(\rho\in[r,\infty)\)
which satisfies for all \(R\in[\rho,\infty)\) that
\begin{equation}\llabel{eventual-growth}
 M(TR)>T^\gamma M(R)\ifnocf.
\end{equation}
\cfload[.]
We prove \lref{eventual-growth} by contradiction. In the following we thus assume for all \(s\in[r,\infty)\) that
\begin{equation}\llabel{failure}
 \{R\in[s,\infty)\colon M(TR)\le T^\gamma M(R)\}\ne\emptyset\ifnocf.
\end{equation}
\cfload[.]
\startnewargseq
\argument{
 \lref{failure};
}{
 that for all $j\in\mathbb N$ there exists \(R_j\in(0,\infty)\)
 which satisfies that
 \begin{equation}\llabel{radii}
  R_j\ge r+j\qquad\text{and}\qquad M(TR_j)\le T^\gamma M(R_j)\dott
 \end{equation}
}
\startnewargseq
In the following for every \(j\in\mathbb N\) let \(\mathbf u_j\in C^1(\R^n,\R)\) and
let \(W_j\in C(\R^n,\R)\) satisfy for all \(x\in\R^n\) that
\begin{equation}\llabel{rescalings}
 \mathbf u_j(x)=(R_j)^{-2}u(z+R_jx)
 \qquad\text{and}\qquad W_j(x)=\frac{\mathbf w(z+R_jx)}{M(R_j)}\ifnocf.
\end{equation}
\cfload[.]
\startnewargseq
\argument{
 \lref{maximum};
 \lref{positive-maximum};
 \lref{radii};
 \lref{rescalings};
}{
 that for all \(j\in\mathbb N\) it holds that
 \begin{equation}\llabel{normalized-bounds}
  \sup_{x\in\ball{1}{0}}\abs{W_j(x)}=1
  \qquad\text{and}\qquad
  \sup_{x\in\ball{T}{0}}\abs{W_j(x)}\le T^\gamma\dott
 \end{equation}
}
\argument{
 \lref{mean-estimate};
 \lref{rescalings};
 \lref{normalized-bounds};
}{
 that for all \(j\in\mathbb N\) it holds that
 \begin{equation}\llabel{normalized-integral}
  1\le\C\int_{\ball{2}{0}}\abs{W_j(x)}\,\mathrm{d}x\dott
 \end{equation}
}
\argument{
 \lref{radii};
 \lref{rescalings};
 \lref{normalized-bounds};
 \cref{geo:normal-limit} (applied with \(a\curvearrowleft T\),
 \(\mathbf{M}\curvearrowleft T^\gamma\),
 \((a_j)_{j\in\mathbb N}\curvearrowleft(M(R_j))_{j\in\mathbb N}\)
 in the notation of \cref{geo:normal-limit});
}{
 that there exist a strictly increasing \(\theta\colon\mathbb N\to\mathbb N\),
 \(A\in\Sn{n}\), and \(\mathbf{W}\in C^\infty(\ball{T}{0},\R)\)
 which satisfy that for all \(x\in\ball{T}{0}\) it holds that
 \begin{equation}\llabel{limit-equation}
  \abs{\mathbf{W}(x)}\le T^\gamma
  \qquad\text{and}\qquad\tr(\grad{F}(A)\Hess{\mathbf{W}}(x))=0,
 \end{equation}
 which satisfy that for every nonempty compact
 \(E\subseteq\ball{T}{0}\backslash\cC\) it holds that
 \begin{equation}\llabel{limit-convergence}
  \limsup_{j\to\infty}\sup_{x\in E}\abs{W_{\theta(j)}(x)-\mathbf{W}(x)}=0,
 \end{equation}
 and which satisfy that
 \begin{equation}\llabel{integral-convergence}
  \limsup_{j\to\infty}\int_{\ball{2}{0}}\abs{W_{\theta(j)}(x)-\mathbf{W}(x)}\,\mathrm{d}x=0\dott
 \end{equation}
}
\startnewargseq
\argument{
 \lref{normalized-integral};
 \lref{integral-convergence};
 the fact that for all \(s,t\in\R\) it holds that
 \(\abs{\abs{s}-\abs{t}}\le\abs{s-t}\);
}{
 that
 \begin{equation}\llabel{nonzero-limit}
  1\le\C\int_{\ball{2}{0}}\abs{\mathbf{W}(x)}\,\mathrm{d}x\dott
 \end{equation}
}
\argument{
 \eqref{geo:axis-signs};
 \lref{positive-maximum};
 \lref{radii};
 \lref{rescalings};
}{
 that for all \(j\in\mathbb N\) it holds that
 \begin{equation}\llabel{rescaled-signs}
  W_j(-e)\le0\le W_j(e)\dott
 \end{equation}
}
\argument{
 \lref{directions};
 \lref{limit-convergence};
 the assumption that \(\abs{e}=1\);
 the fact that \(T\ge8\);
}{
 that
 \begin{equation}\llabel{axis-convergence}
  \limsup_{j\to\infty}\max\{\abs{W_{\theta(j)}(e)-\mathbf{W}(e)},
  \abs{W_{\theta(j)}(-e)-\mathbf{W}(-e)}\}=0\dott
 \end{equation}
}
\argument{
 \lref{rescaled-signs};
 \lref{axis-convergence};
}{
 that
 \begin{equation}\llabel{limit-signs}
  \mathbf{W}(-e)\le0\le\mathbf{W}(e)\dott
 \end{equation}
}
\argument{
 \cref{cv:pucci-bounds.item-gradient} in \cref{cv:pucci-bounds};
}{
 that
 \begin{equation}\llabel{matrix-bounds}
  \Lambda\mathbb I_n\matge\grad{F}(A)\matge\lambda\mathbb I_n\dott
 \end{equation}
}
\argument{
 \eqref{geo:harmonic-gradient};
 \lref{limit-equation};
 \lref{matrix-bounds};
}{
 that
 \begin{equation}\llabel{limit-gradient}
  \sup_{x\in\ball{3}{0}}\abs{\grad{\mathbf{W}}(x)}
  \le\mathbf C T^{\gamma-1}\dott
 \end{equation}
}
\argument{
 \lref{limit-signs};
 \lref{limit-gradient};
 the fundamental theorem of calculus;
 the assumption that \(\abs{e}=1\);
}{
 that
 \begin{equation}\llabel{origin-bound}
  -\mathbf C T^{\gamma-1}\le\mathbf{W}(e)-\mathbf C T^{\gamma-1}
  \le\mathbf{W}(0)\le\mathbf{W}(-e)+\mathbf C T^{\gamma-1}
  \le\mathbf C T^{\gamma-1}\dott
 \end{equation}
}
\argument{
 \lref{limit-gradient};
 \lref{origin-bound};
 the fundamental theorem of calculus;
}{
 that for all \(x\in\ball{2}{0}\) it holds that
 \begin{equation}\llabel{small-limit}
  \begin{split}
   \abs{\mathbf{W}(x)}&\le\abs{\mathbf{W}(0)}
   +\int_0^1\abs{\ip{\grad{\mathbf{W}}(tx),x}}\,\mathrm{d}t\le(1+\abs{x})\mathbf C T^{\gamma-1}
   \le3\mathbf C T^{\gamma-1}\dott
  \end{split}
 \end{equation}
}
\argument{
 \eqref{geo:choose-scale};
 \lref{nonzero-limit};
 \lref{small-limit};
 the fact that \(\int_{\ball{2}{0}}1\,\mathrm{d}x
 \le\int_{(-2,2)^n}1\,\mathrm{d}x=4^n\);
}{
 that
 \begin{equation}\llabel{contradiction}
  1\le\C\int_{\ball{2}{0}}\abs{\mathbf{W}(x)}\,\mathrm{d}x
  \le4^{n+1}\C\mathbf C T^{\gamma-1}<1\dott
 \end{equation}
}
This contradiction proves \lref{eventual-growth}.

In the following let \(c\in(0,\infty)\) satisfy
\(c=M(\rho)(T\rho)^{-\gamma}\) \cfload.
\startnewargseq
\argument{
 \lref{positive-maximum};
 \lref{eventual-growth};
  induction;
}{
 that for all \(k\in\N_0\) it holds that
 \begin{equation}\llabel{iteration}
  M(T^k\rho)\ge T^{k\gamma}M(\rho)\dott
 \end{equation}
}
\argument{
 \lref{monotonicity};
 \lref{iteration};
 the fact that \(c=M(\rho)(T\rho)^{-\gamma}\);
}{
 that for all \(R\in[\rho,\infty)\), \(k\in\N_0\)
 with \(T^k\rho\le R<T^{k+1}\rho\) it holds that
 \begin{equation}\llabel{power-bound}
  M(R)\ge M(T^k\rho)\ge T^{k\gamma}M(\rho)
  \ge cR^\gamma\dott
 \end{equation}
}
\argument{
 \lref{maximum};
 \lref{eventual-growth};
 \lref{power-bound};
}{
 \lref{bounds}\dott
}
\end{aproof}

\begin{athm}{corollary}{geo:subcritical}
Let \(n\in\mathbb N\backslash\{1\}\), \(\lambda,\Lambda\in(0,\infty)\),
let \(F\in C^1(\Sn{n},\R)\) be convex and \unifell{\lambda}{\Lambda},
assume \(F(0)=0\), let \(u\in C^1(\R^n,\R)\) be a \viscsol{} of
\(\max\{-u,F(\Hess{u})-1\}=0\) in \(\R^n\), let
\(z\in u^{-1}(\{0\})\), \(e\in\R^n\), \(\beta\in(-\infty,1)\),
\(\mathfrak C\in\R\), assume
\(\dim\Span\bigl(\rec(u^{-1}(\{0\}))\bigr)\le n-2\), for every \(j\in\mathbb N\)
let \(R_j\in(0,\infty)\) satisfy
\begin{equation}\label{geo:subcritical-hypothesis}
 \sup_{x\in\ball{R_j}{z}}\abs{\ip{\grad{u}(x),e}}
 \le\mathfrak C(R_j)^\beta,
\end{equation}
and assume \(\liminf_{j\to\infty}R_j=\infty\) \cfload.
Then there exists \(s\in\{-1,1\}\) such that for all \(x\in\R^n\)
it holds that
\begin{equation}\llabel{sign}
 s\ip{\grad{u}(x),e}\ge0\ifnocf.
\end{equation}
\cfout[.]
\end{athm}

\begin{aproof}
We prove \lref{sign} by contradiction.
In the following we thus assume that
\begin{equation}\llabel{sign-change}
 \inf_{x\in\R^n}\ip{\grad{u}(x),e}<0<
 \sup_{x\in\R^n}\ip{\grad{u}(x),e}\ifnocf.
\end{equation}
\cfload[.]
\startnewargseq
\argument{
 \lref{sign-change};
}{
 that \(e\ne0\)\dott
}
\startnewargseq
In the following let \(\nu\in\R^n\) satisfy \(\nu=e/\abs{e}\)
and let \(\eta\in\R\) satisfy \(\eta=(1+\max\{0,\beta\})/2\) \cfload.
\startnewargseq
\argument{
 \lref{sign-change};
 the fact that \(\nu=e/\abs{e}\);
}{
 that
 \begin{equation}\llabel{normalized-signs}
  \abs{\nu}=1\qquad\text{and}\qquad
  \inf_{x\in\R^n}\ip{\grad{u}(x),\nu}<0<
  \sup_{x\in\R^n}\ip{\grad{u}(x),\nu}\dott
 \end{equation}
}
\argument{
 the assumption that \(\beta\in(-\infty,1)\);
}{
 that
 \begin{equation}\llabel{exponent}
  \max\{0,\beta\}<\eta<1\dott
 \end{equation}
}
\argument{
 \lref{normalized-signs};
 \lref{exponent};
 \cref{geo:growth} (applied with \(\gamma\curvearrowleft\eta\),
 \(e\curvearrowleft\nu\) in the notation of \cref{geo:growth});
}{
 that there exist \(b,\rho\in(0,\infty)\) which satisfy for all
 \(R\in[\rho,\infty)\) that
 \begin{equation}\llabel{power-bound}
  R^{-\beta}\sup_{x\in\ball{R}{z}}\abs{\ip{\grad{u}(x),\nu}}
  \ge bR^{\eta-\beta}\dott
 \end{equation}
}
\startnewargseq
\argument{
 \lref{exponent};
 \lref{power-bound};
 the assumption that \(\liminf_{j\to\infty}R_j=\infty\);
}{
 that
 \begin{equation}\llabel{divergence}
  \textstyle\liminf_{j\to\infty}\bigl[(R_j)^{-\beta}
  \sup_{x\in\ball{R_j}{z}}\abs{\ip{\grad{u}(x),\nu}}\bigr]=\infty\dott
 \end{equation}
}
\argument{
 \eqref{geo:subcritical-hypothesis};
 the fact that \(\nu=e/\abs{e}\);
}{
 that for all \(j\in\mathbb N\) it holds that
 \begin{equation}\llabel{upper-bound}
  (R_j)^{-\beta}\sup_{x\in\ball{R_j}{z}}
  \abs{\ip{\grad{u}(x),\nu}}
  =\frac{\sup_{x\in\ball{R_j}{z}}\abs{\ip{\grad{u}(x),e}}}
        {\abs{e}(R_j)^\beta}
  \le\frac{\mathfrak C}{\abs{e}}\dott
 \end{equation}
}
\argument{
 \lref{divergence};
 \lref{upper-bound};
 the fact that \(e\ne0\) and \(\mathfrak C\in\R\);
}{
 that
 \begin{equation}\llabel{contradiction}
  \infty\le\frac{\mathfrak C}{\abs{e}}<\infty\dott
 \end{equation}
}
This contradiction proves \lref{sign}.
\end{aproof}

\section{Reduction of pointed recession cones}\label{cl:recession-reduction}

In this section we establish in \cref{cl:ray-cone} below that, in dimensions $n\geq2$,
if the recession cone of the contact set of a global solution is nonzero, contains no
lines (that is, is pointed), and has empty interior, then it is a single ray.

\subsection{Normalization by a positive derivative}\label{cl:positive}

In this subsection we construct the functions to which we apply the result of
\cref{cl:cone} in \cref{cl:identification}: limits at large scales of normalized
derivatives of the solution $u$ in the directions of the span of the recession cone $\cC$.
After a translation, we assume that $0$ lies in the contact set, and we fix a unit vector $v$
in the relative interior of $\cC$ (namely, in the interior of $\cC$ relative to its span).
By \cref{geo:monotonicity} above, $u$ is nonincreasing in every recession direction, in
particular in direction $v$, so that the function $q=-\partial_vu$ is nonnegative. We
normalize the derivatives of $u$ at scale $R$ by the value $b(R)=q(-Rv)$ of $q$ at the point
$-Rv$, that is, for every vector $e$ in the span of $\cC$ we study the function
$x\mapsto\partial_eu(Rx)/b(R)$ as $R\to\infty$.

In the next \cref{cl:connected} we show, among other things, that $q$ is positive where $u$
is positive and that $b(R)>0$ for large $R$. This essentially follows from the strong minimum principle
(see \cref{cv:strong-min} above) applied to $q$, which solves the linearized equation where $u$ is positive. 

\begin{athm}{lemma}{cl:connected}
Let \(n\in\mathbb N\backslash\{1\}\), \(\lambda,\Lambda\in(0,\infty)\),
let \(F\in C^1(\Sn{n},\R)\) be convex and \unifell{\lambda}{\Lambda},
assume \(F(0)=0\), let \(u\in C(\R^n,\R)\) be a \viscsol{} of
\(\max\{-u,F(\Hess{u})-1\}=0\) in \(\R^n\), let
\(K\subseteq\R^n\) and \(\cC\subseteq\R^n\) satisfy
\(K=u^{-1}(\{0\})\), \(0\in K\), \(\cC=\rec(K)\), and
\(\cC\cap(-\cC)=\{0\}\), and let \(v\in\cC\),
\(\delta\in(0,\infty)\) satisfy \(\abs{v}=1\) and
\(\ball{\delta}{v}\cap\Span(\cC)\subseteq\cC\) \cfload.
Then
\begin{enumerate}[label=(\roman*)]
 \item\llabel{item-minimum} there exist \(\xi\in\R^n\), \(y\in K\)
 such that for all \(x\in\cC\backslash\{0\}\), \(z\in K\) it holds that
 \(\ip{x,\xi}>0\) and \(\ip{y,\xi}\le\ip{z,\xi}\),
 \item\llabel{item-connected} it holds that \(u^{-1}((0,\infty))\) and
 \(\R^n\backslash\cC\) are connected,
 \item\llabel{item-positive} it holds for all \(x\in u^{-1}((0,\infty))\)
 that \(\ip{\grad{u}(x),v}<0\),
 \item\llabel{item-monotone} it holds for all \(r,s\in[0,\infty)\)
 with \(r\le s\) that
 \(\ip{\grad{u}(-sv),v}\le\ip{\grad{u}(-rv),v}\), and
 \item\llabel{item-eventual} there exists \(\rho\in(0,\infty)\) such that
 for all \(R\in[\rho,\infty)\) it holds that
 \(\ip{\grad{u}(-Rv),v}<0\).
\end{enumerate}
\cfout
\end{athm}

\begin{aproof}
In the following let \(\Omega\subseteq\R^n\) satisfy
\(\Omega=u^{-1}((0,\infty))\) \cfload.
\startnewargseq
\argument{
 \cref{cv:global-bound};
}{
 that for all \(z\in K\) it holds that
 \begin{equation}\llabel{regularity}
  u\in C^1(\R^n,\R),\qquad u|_\Omega\in C^2(\Omega,\R),
  \qquad\text{and}\qquad \grad{u}(z)=0\dott
 \end{equation}
}
\argument{
 \cref{cv:sharp};
}{
 that \(K\) is closed and convex, that \(\Omega=\R^n\backslash K\) is
 open, and that for all \(x\in\R^n\) it holds that
 \begin{equation}\llabel{contact-bounds}
  0\le u(x)\le\frac{\inf_{y\in K}\abs{x-y}^2}{2\lambda}\dott
 \end{equation}
}
\argument{
 \lref{contact-bounds};
 the assumption that \(\cC=\rec(K)\);
}{
 that \(\cC\) is closed and convex and that for all
 \(x,y\in\cC\), \(s,t\in[0,\infty)\) it holds that
 \begin{equation}\llabel{cone}
  sx+ty\in\cC\dott
 \end{equation}
}
\argument{
 \lref{regularity};
 \cref{thm:convexity};
}{
 that \(u\) is convex and that for all \(x,y\in\R^n\) it holds that
 \begin{equation}\llabel{convexity}
  u(y)\ge u(x)+\ip{\grad{u}(x),y-x}\dott
 \end{equation}
}
In the following let \(S\subseteq\R^n\) satisfy
\(S=\{x\in\cC\colon\abs{x}=1\}\) and let \(H\subseteq\R^n\)
be the convex hull of \(S\) \cfload.
\startnewargseq
\argument{
 \lref{cone};
 the assumption that \(v\in\cC\) and \(\abs{v}=1\);
 Carath\'eodory's theorem;
}{
 that \(S\) and \(H\) are nonempty and compact and that \(H\) is convex\dott
}
\argument{
 \lref{cone};
}{
 that for all \(k\in\mathbb N\),
 \(\alpha_1,\alpha_2,\dots,\alpha_k\in[0,\infty)\),
\(e_1,e_2,\dots,e_k\in S\) with
 \(\sum_{i=1}^k\alpha_i=1\) and \(\sum_{i=1}^k\alpha_i e_i=0\)
 there exists \(j\in\{1,\dots,k\}\) such that \(\alpha_j>0\) and
 \begin{equation}\llabel{opposite-direction}
  -e_j=\sum_{i\in\{1,\dots,k\}\backslash\{j\}}
  \frac{\alpha_i e_i}{\alpha_j}\in\cC\dott
 \end{equation}
}
\argument{
 \lref{opposite-direction};
 the assumption that \(\cC\cap(-\cC)=\{0\}\);
}{
 that \llabel{hull-zero}\(0\notin H\)\dott
}
\argument{
 \lref{hull-zero};
 the fact that \(H\) is nonempty and compact;
 the extreme value theorem;
}{
 that there exists \(\xi\in H\) which satisfies for all \(x\in H\) that
 \begin{equation}\llabel{nearest}
  0<\abs{\xi}\le\abs{x}\dott
 \end{equation}
}
\startnewargseq
\argument{
 \lref{nearest};
 the fact that \(H\) is convex;
}{
 that for all \(e\in H\), \(t\in(0,1]\) it holds that
 \begin{equation}\llabel{separation-variation}
  0\le\abs{\xi+t(e-\xi)}^2-\abs{\xi}^2
  =2t\ip{\xi,e-\xi}+t^2\abs{e-\xi}^2\dott
 \end{equation}
}
\argument{
 \lref{separation-variation};
}{
 that for all \(e\in H\) it holds that
 \begin{equation}\llabel{separation-hull}
  2\ip{\xi,e-\xi}
  =\lim_{t\searrow0}\bigl[2\ip{\xi,e-\xi}+t\abs{e-\xi}^2\bigr]\ge0\dott
 \end{equation}
}
\argument{
 \lref{nearest};
 \lref{separation-hull};
 the fact that for all \(x\in\cC\backslash\{0\}\) it holds that
 \(x\abs{x}^{-1}\in S\subseteq H\);
}{
 that for all \(x\in\cC\backslash\{0\}\) it holds that
 \begin{equation}\llabel{separation}
  \ip{x,\xi}\ge\abs{\xi}^2\abs{x}>0\dott
 \end{equation}
}
In the following we prove that
\begin{equation}\llabel{sublevel-bounded}
 \sup_{x\in K,\,\ip{x,\xi}\le0}\abs{x}<\infty\ifnocf.
\end{equation}
\cfload[.]
We prove \lref{sublevel-bounded} by contradiction. In the following we thus assume that
\(\sup_{x\in K,\,\ip{x,\xi}\le0}\abs{x}=\infty\) \cfload.
\startnewargseq
\argument{
 the assumption that \(\sup_{x\in K,\,\ip{x,\xi}\le0}\abs{x}=\infty\);
}{
 that there exist \((x_j)_{j\in\mathbb N}\in(K\backslash\{0\})^{\mathbb N}\),
 \(e\in\R^n\) which satisfy for all \(j\in\mathbb N\) that
 \(\abs{x_j}\ge j\) and \(\ip{x_j,\xi}\le0\) and which satisfy that
 \begin{equation}\llabel{escaping}
  \abs{e}=1\qquad\text{and}\qquad
  \limsup_{j\to\infty}\abs{x_j\abs{x_j}^{-1}-e}=0\dott
 \end{equation}
}
\startnewargseq
\argument{
 \lref{contact-bounds};
 \lref{separation};
 \lref{escaping};
 \cref{geo:recession.item-escaping} in \cref{geo:recession}
 (applied with \(z\curvearrowleft0\), \(v\curvearrowleft e\),
 \((\mathbf K_R)_{R\in[1,\infty)}
 \curvearrowleft(\{R^{-1}x\colon x\in K\})_{R\in[1,\infty)}\)
 in the notation of \cref{geo:recession});
}{
 that \(e\in\cC\backslash\{0\}\) and that
 \begin{equation}\llabel{escaping-height}
  0<\ip{e,\xi}
  =\lim_{j\to\infty}\frac{\ip{x_j,\xi}}{\abs{x_j}}\le0\dott
 \end{equation}
}
This contradiction proves \lref{sublevel-bounded}\dott
\startnewargseq

\argument{
 \lref{contact-bounds};
 \lref{sublevel-bounded};
 the assumption that \(0\in K\);
}{
 that \llabel{compact-sublevel}\(\{x\in K\colon\ip{x,\xi}\le0\}\)
 is nonempty and compact\dott
}
\argument{
 \lref{compact-sublevel};
 the extreme value theorem;
}{
 that there exist \(\mathbf y\in K\), \(m\in\R\) which satisfy for all
 \(z\in K\) that
 \begin{equation}\llabel{minimum}
  m=\ip{\mathbf y,\xi}\le\min\{0,\ip{z,\xi}\}\dott
 \end{equation}
}
\startnewargseq
\argument{
 \lref{separation};
 \lref{minimum};
}{
 \lref{item-minimum}\dott
}

To prove \lref{item-connected}, let \(D\in\{K,\cC\}\),
\(x,y\in\R^n\backslash D\) and let \(h,s,t\in\R\) satisfy
\begin{equation}\llabel{path-parameters}
 h=\min\{m,0,\ip{x,\xi},\ip{y,\xi}\}-1,\qquad
 s=\frac{\ip{x,\xi}-h}{\ip{v,\xi}},
 \qquad\text{and}\qquad t=\frac{\ip{y,\xi}-h}{\ip{v,\xi}}\ifnocf.
\end{equation}
\cfload[.]
\startnewargseq
\argument{
 \lref{cone};
 the assumption that \(v\in\cC=\rec(K)\);
}{
 that for all \(z\in D\), \(r\in[0,\infty)\) it holds that
 \(z+rv\in D\) and that for all \(z\in\R^n\backslash D\),
 \(r\in[0,\infty)\) it holds that
 \begin{equation}\llabel{backward-rays}
  z-rv\in\R^n\backslash D\dott
 \end{equation}
}
\argument{
 \lref{separation};
 \lref{minimum};
 \lref{path-parameters};
}{
 that \(s,t>0\) and that for all \(r\in[0,1]\), \(z\in D\)
 it holds that
 \begin{equation}\llabel{joining-segment}
  \ip{(1-r)(x-sv)+r(y-tv),\xi}=h<\min\{m,0\}\le\ip{z,\xi}\dott
 \end{equation}
}
\argument{
 \lref{backward-rays};
 \lref{joining-segment};
}{
 that
 \begin{equation}\llabel{path}
  \midcup_{r\in[0,1]}
  \{x-rsv,(1-r)(x-sv)+r(y-tv),y-rtv\}
  \subseteq\R^n\backslash D\dott
 \end{equation}
}
\argument{
 \lref{contact-bounds};
 \lref{path};
 the fact that \(D\in\{K,\cC\}\), \(x,y\in\R^n\backslash D\)
 were arbitrary;
}{
 \lref{item-connected}\dott
}

In the following let \(q\in C(\R^n,\R)\) satisfy for all
\(x\in\R^n\) that
\begin{equation}\llabel{derivative}
 q(x)=-\ip{\grad{u}(x),v}\ifnocf.
\end{equation}
\cfload[.]
\startnewargseq
\argument{
 \lref{regularity};
 \lref{contact-bounds};
 \lref{convexity};
 \lref{derivative};
 \cref{geo:monotonicity} (applied with
 \(\mathfrak C\curvearrowleft(2\lambda)^{-1}\), \(L\curvearrowleft\{0\}\)
 in the notation of \cref{geo:monotonicity});
}{
 that for all \(x\in\R^n\), \(z\in K\) it holds that
 \begin{equation}\llabel{nonnegative}
  q(x)\ge q(z)=0
  \qquad\text{and}\qquad
  (\midcap_{y\in\R^n}\{e\in\R^n\colon\ip{\grad{u}(y),e}=0\})=\{0\}\dott
 \end{equation}
}
\argument{
 \lref{regularity};
 \lref{derivative};
 \cref{geo:pucci} (applied with \(e\curvearrowleft-v\)
 in the notation of \cref{geo:pucci});
}{
 that \(q|_\Omega\) is a
 \viscsol{} of
 \begin{equation}\llabel{linearized}
  \tr\bigl(\grad{F}(\Hess{u}(x))\Hess{(q|_\Omega)}\bigr)=0
 \end{equation}
 in $\Omega$\dott
}
In the following let \(a\colon\Omega\to\Sn{n}\) satisfy for all
\(x\in\Omega\) that \(a(x)=\grad{F}(\Hess{u}(x))\) \cfload.
\startnewargseq
\argument{
 \lref{regularity};
 \cref{cv:pucci-bounds.item-gradient} in \cref{cv:pucci-bounds};
 the assumption that \(F\in C^1(\Sn{n},\R)\);
}{
 that \(a\in C(\Omega,\Sn{n})\) and that for all \(x\in\Omega\)
 it holds that
 \begin{equation}\llabel{coefficients}
  \Lambda\mathbb I_n\matge a(x)\matge\lambda\mathbb I_n\dott
 \end{equation}
}

We prove \lref{item-positive} by contradiction. In the following we thus assume that there exists
\(\mathbf{x}\in\Omega\) which satisfies that \(q(\mathbf{x})=0\) \cfload.
\startnewargseq
\argument{
 \lref{item-connected};
 \lref{contact-bounds};
 \lref{nonnegative};
 \lref{linearized};
 \lref{coefficients};
 \cref{cv:strong-min} (applied with \(U\curvearrowleft\Omega\),
 \(w\curvearrowleft q|_\Omega\)
 in the notation of \cref{cv:strong-min});
}{
 that for all \(x\in\Omega\) it holds that
 \begin{equation}\llabel{zero-positive}
  q(x)=q(\mathbf{x})=0\dott
 \end{equation}
}
\argument{
 \lref{contact-bounds};
 \lref{derivative};
 \lref{nonnegative};
 \lref{zero-positive};
}{
 that for all \(x\in\R^n\) it holds that
 \begin{equation}\llabel{zero-derivative}
  \ip{\grad{u}(x),v}=-q(x)=0\dott
 \end{equation}
}
\argument{
 \lref{nonnegative};
 \lref{zero-derivative};
 the assumption that \(\abs{v}=1\);
}{
 that
 \begin{equation}\llabel{positivity-contradiction}
  1=\abs{v}=0\dott
 \end{equation}
}
This contradiction proves \lref{item-positive}\dott

\startnewargseq
\argument{
 \lref{regularity};
 \lref{convexity};
}{
 that for all \(r,s\in[0,\infty)\) with \(r\le s\) it holds that
 \begin{equation}\llabel{monotonicity}
  \ip{\grad{u}(-sv),v}\le\ip{\grad{u}(-rv),v}\dott
 \end{equation}
}
\argument{
 \lref{monotonicity};
}{
 \lref{item-monotone}\dott
}
\startnewargseq
\argument{
 \lref{contact-bounds};
 \cref{geo:recession} (applied with \(z\curvearrowleft0\)
 in the notation of \cref{geo:recession});
 the assumption that \(0\in K\), \(\cC=\rec(K)\),
 \(\cC\cap(-\cC)=\{0\}\), \(v\in\cC\), and \(\abs{v}=1\);
}{
 that there exists \(\rho\in[1,\infty)\) which satisfies that
 \begin{equation}\llabel{positive-point}
  u(-\rho v)>0\dott
 \end{equation}
}
\startnewargseq
\argument{
 \lref{item-monotone};
 \lref{regularity};
 \lref{convexity};
 \lref{positive-point};
}{
 that for all \(R\in[\rho,\infty)\) it holds that
 \begin{equation}\llabel{eventual-bound}
  \ip{\grad{u}(-Rv),v}
  \le\ip{\grad{u}(-\rho v),v}
  \le-\frac{u(-\rho v)}{\rho}<0\dott
 \end{equation}
}
\end{aproof}

In the next \cref{cl:positive-normalization} we show that $b(R)$ controls $q$ at scale
$R$. More precisely, we show that for large $R$ it holds that $b(R)\le b(2R)\le Cb(R)$ for a constant $C$, and the
function $x\mapsto q(Rx)/b(R)$ is bounded on every ball uniformly in $R$.

\begin{athm}{lemma}{cl:positive-normalization}
Let \(n\in\mathbb N\backslash\{1\}\), \(\lambda,\Lambda\in(0,\infty)\),
let \(F\in C^1(\Sn{n},\R)\) be convex and \unifell{\lambda}{\Lambda},
assume \(F(0)=0\), let \(u\in C(\R^n,\R)\) be a \viscsol{} of
\(\max\{-u,F(\Hess{u})-1\}=0\) in \(\R^n\), let
\(K\subseteq\R^n\) and \(\cC\subseteq\R^n\) satisfy
\(K=u^{-1}(\{0\})\), \(0\in K\), \(\cC=\rec(K)\),
\(\cC\cap(-\cC)=\{0\}\), and \(\dim\Span(\cC)\le n-1\),
let \(v\in\cC\), \(\delta\in(0,\infty)\) satisfy \(\abs{v}=1\)
and \(\ball{\delta}{v}\cap\Span(\cC)\subseteq\cC\), and let
\(q\colon\R^n\to\R\) and \(b\colon(0,\infty)\to\R\) satisfy for all
\(x\in\R^n\), \(R\in(0,\infty)\) that
\begin{equation}\llabel{derivatives}
 q(x)=-\ip{\grad{u}(x),v}
 \qquad\text{and}\qquad b(R)=q(-Rv)\cfadd{cv:global-bound}\ifnocf.
\end{equation}
\cfload[.]
Then there exist \(\rho,\mathfrak C\in(0,\infty)\) such that for all
\(s\in[1,\infty)\), \(R\in[\rho,\infty)\) it holds that
\begin{equation}\llabel{bounds}
 0<b(R)\le b(2R)\le\mathfrak C b(R)
 \qquad\text{and}\qquad
 \sup_{x\in\ball{s}{0}}\frac{q(Rx)}{b(R)}\le\mathfrak C s^{\mathfrak C}\ifnocf.
\end{equation}
\cfout[.]
\end{athm}

\begin{aproof}
In the following let \(\Omega\subseteq\R^n\) and \(U\subseteq\R^n\)
satisfy \(\Omega=u^{-1}((0,\infty))\) and \(U=\R^n\backslash\cC\) \cfload.
\startnewargseq
\argument{
 \cref{cv:global-bound};
}{
 that for all \(z\in K\) it holds that
 \begin{equation}\llabel{regularity}
  u\in C^1(\R^n,\R),\qquad u|_\Omega\in C^2(\Omega,\R),
  \qquad\text{and}\qquad\grad{u}(z)=0\dott
 \end{equation}
}
\argument{
 \lref{derivatives};
 \lref{regularity};
}{
 that \(q\in C(\R^n,\R)\) and \(b\in C((0,\infty),\R)\)\dott
}
\argument{
 \lref{regularity};
 \cref{cv:sharp};
 the assumption that \(0\in K\);
}{
 that \(K\) is closed and convex, that \(\Omega=\R^n\backslash K\) is
 open, and that for all \(x\in\R^n\) it holds that
 \begin{equation}\llabel{contact-bounds}
  \abs{\grad{u}(x)}\le\lambda^{-1}\abs{x}\dott
 \end{equation}
}
In the following let \(M\colon(0,\infty)\to\R\) satisfy for all
\(R\in(0,\infty)\) that
\begin{equation}\llabel{maximum}
 M(R)=\sup_{y\in\ball{R}{0}}q(y)\ifnocf.
\end{equation}
\cfload[.]
\startnewargseq
\argument{
 \lref{derivatives};
 \lref{regularity};
 \lref{contact-bounds};
 \lref{maximum};
 \cref{cl:connected};
 the Cauchy--Schwarz inequality;
}{
 that \(U\) is open and connected and that there exists
 \(\tau\in[1,\infty)\) which satisfies for all \(x\in\R^n\),
 \(r\in(0,\infty)\), \(R,S\in[\tau,\infty)\) with \(R\le S\) that
 \begin{equation}\llabel{positive-bounds}
  0\le q(x)\le\lambda^{-1}\abs{x},\qquad
  0\le M(r)\le\lambda^{-1}r,
  \qquad\text{and}\qquad 0<b(R)\le b(S)\dott
 \end{equation}
}
\startnewargseq
\argument{
 \lref{derivatives};
 \lref{regularity};
 \cref{geo:pucci} (applied with \(e\curvearrowleft-v\)
 in the notation of \cref{geo:pucci});
}{
 that \(q|_\Omega\) is a
 \viscsol{} of
 \begin{equation}\llabel{linearized}
  \tr\bigl(\grad{F}(\Hess{u}(x))\Hess{(q|_\Omega)}\bigr)=0
 \end{equation}
 in \(\Omega\)\dott
}
\argument{
 \lref{derivatives};
 \lref{maximum};
 \lref{positive-bounds};
 \cref{geo:pucci} (applied with \(e\curvearrowleft-v\),
 \(\mathbf{x}\curvearrowleft0\) in the notation of \cref{geo:pucci});
}{
 that there exists \(\mathbf C\in(0,\infty)\) which satisfies for
 all \(R\in(0,\infty)\) that
 \begin{equation}\llabel{mean-estimate}
  M(R)\le\mathbf C R^{-n}
  \int_{\ball{2R}{0}}q(x)\,\mathrm{d}x\dott
 \end{equation}
}
\startnewargseq
In the following let \(a\colon\Omega\to\Sn{n}\) satisfy for all
\(x\in\Omega\) that \(a(x)=\grad{F}(\Hess{u}(x))\),
for every \(z\in\R^n\), \(r\in(0,\infty)\) let \(Q_{z,r}\subseteq\R^n\)
satisfy
\begin{equation}\llabel{cubes}
 Q_{z,r}=\{z+ry\colon y\in(-1/2,1/2)^n\},
\end{equation}
for every \(\varepsilon\in(0,\infty)\) let \(G_\varepsilon\subseteq\R^n\) satisfy
\begin{equation}\llabel{good-sets}
 \textstyle G_\varepsilon=\bigl\{x\in\R^n\colon
 \abs{x}\le2,\ \inf_{y\in\cC}\abs{x-y}\ge\varepsilon\bigr\},
\end{equation}
and for every \(z\in\R^n\), \(r,t\in(0,\infty)\) with
\(\overline{Q_{z,r}}\subseteq\Omega\) let
\(w_{z,r,t}\in C((-\frac12,\frac12)^n,\R)\) satisfy for all
\(y\in(-\frac12,\frac12)^n\) that
\begin{equation}\llabel{cube-rescaling}
 w_{z,r,t}(y)=tq(z+ry)\ifnocf.
\end{equation}
\cfload[.]
\startnewargseq
\argument{
 \lref{regularity};
 \cref{cv:pucci-bounds.item-gradient} in \cref{cv:pucci-bounds};
 the assumption that \(F\in C^1(\Sn{n},\R)\);
}{
 that \(\lambda\le\Lambda\), that \(a\in C(\Omega,\Sn{n})\), and that
 for all \(x\in\Omega\) it holds that
 \begin{equation}\llabel{coefficients}
  \Lambda\mathbb I_n\matge a(x)\matge\lambda\mathbb I_n\dott
 \end{equation}
}
\argument{
 \lref{linearized};
 \lref{cube-rescaling};
 \cref{cv:visc-transform} (applied for every \(z\in\R^n\),
 \(r,t\in(0,\infty)\) with
 \(a\curvearrowleft t\), \(b\curvearrowleft r\),
 \(U\curvearrowleft\Omega\), \(V\curvearrowleft(-\frac12,\frac12)^n\),
 \(u\curvearrowleft q|_\Omega\), \(v\curvearrowleft w_{z,r,t}\),
 \(F\curvearrowleft(\Omega\times\R\times\Sn{n}
 \ni(x,s,X)\mapsto\tr(a(x)X)\in\R)\),
 \(\mathbf F\curvearrowleft((-\frac12,\frac12)^n\times\R\times\Sn{n}
 \ni(y,s,X)\mapsto\tr(a(z+ry)X)\in\R)\)
 in the notation of \cref{cv:visc-transform});
}{
 that for all \(z\in\R^n\), \(r,t\in(0,\infty)\) with
 \(\overline{Q_{z,r}}\subseteq\Omega\) it holds that \(w_{z,r,t}\) is
 a \viscsol{} of
 \begin{equation}\llabel{cube-equation}
  \tr(a(z+ry)\Hess{w_{z,r,t}})=0
 \end{equation}
 in \((-\tfrac12,\tfrac12)^n\)\dott
}
\argument{
 \lref{coefficients};
 \lref{cube-equation};
 \cref{cv:pucci-infsup};
}{
 that for all \(z\in\R^n\), \(r,t\in(0,\infty)\) with
 \(\overline{Q_{z,r}}\subseteq\Omega\) it holds that \(w_{z,r,t}\)
 is a \viscsuper{} of \(\PucciM(\Hess{w_{z,r,t}})=0\) in
 \((-\frac12,\frac12)^n\) and a \viscsub{} of
 \begin{equation}\llabel{cube-pucci}
  \PucciP(\Hess{w_{z,r,t}})=0
 \end{equation}
 in \((-\tfrac12,\tfrac12)^n\)\dott
}
\argument{
 \lref{positive-bounds};
 \lref{cubes};
 \lref{cube-rescaling};
 \lref{cube-pucci};
 \cref{cv:harnack} (applied for every \(z\in\R^n\),
 \(r,t\in(0,\infty)\) with \(\overline{Q_{z,r}}\subseteq\Omega\), with
 \(v\curvearrowleft((-\tfrac12,\tfrac12)^n\ni y
 \mapsto w_{z,r,t}(y)\in[0,\infty))\)
 in the notation of \cref{cv:harnack});
}{
 that there exists \(\mathbf H\in[1,\infty)\) which satisfies for all
 \(z\in\R^n\), \(r,t\in(0,\infty)\) with
 \(\overline{Q_{z,r}}\subseteq\Omega\) that
 \begin{equation}\llabel{additive-harnack}
  \sup_{x\in Q_{z,r/2}}q(x)
  \le\mathbf H\Bigl(t^{-1}+\inf_{x\in Q_{z,r/2}}q(x)\Bigr)\dott
 \end{equation}
}
\startnewargseq
\argument{
 \lref{additive-harnack};
}{
 that for all \(z\in\R^n\), \(r\in(0,\infty)\) with
 \(\overline{Q_{z,r}}\subseteq\Omega\) it holds that
 \begin{equation}\llabel{homogeneous-harnack}
  \sup_{x\in Q_{z,r/2}}q(x)
  \le\mathbf H\inf_{x\in Q_{z,r/2}}q(x)\dott
 \end{equation}
}

In the following we prove that for every nonempty compact \(E\subseteq U\)
there exist \(\alpha,h\in[1,\infty)\) such that for all
\(R\in[\alpha,\infty)\) it holds that
\begin{equation}\llabel{compact-comparison}
 \sup_{x\in E}q(Rx)\le h b(R)\ifnocf.
\end{equation}
\cfload[.]
To prove \lref{compact-comparison}, let \(E\subseteq U\) be nonempty
and compact \cfload.
\startnewargseq
\argument{
 \lref{positive-bounds};
 \lref{cubes};
 the assumption that \(\cC\cap(-\cC)=\{0\}\), \(v\in\cC\), and \(\abs{v}=1\);
 the fact that \(E\) is compact;
}{
 that there exist \(m\in\mathbb N\),
 \(z_1,z_2,\dots,z_m\in\R^n\),
 \(r_1,r_2,\dots,r_m\in(0,\infty)\) which satisfy that
 \begin{equation}\llabel{finite-cover}
  -v\in Q_{z_1,r_1/2},\qquad
  E\subseteq\midcup_{i=1}^m Q_{z_i,r_i/2},
  \qquad\text{and}\qquad
  \midcup_{i=1}^m\overline{Q_{z_i,r_i}}\subseteq U
 \end{equation}
 and which satisfy for all \(i\in\{2,\dots,m\}\) that
 \begin{equation}\llabel{overlap}
  Q_{z_i,r_i/2}\cap\bigl(\midcup_{j=1}^{i-1}Q_{z_j,r_j/2}\bigr)
  \ne\emptyset\dott
 \end{equation}
}
\startnewargseq
\argument{
 \lref{contact-bounds};
 \lref{finite-cover};
 \cref{geo:recession.item-exclusion} in \cref{geo:recession}
 (applied with \(z\curvearrowleft0\),
 \((\mathbf K_R)_{R\in[1,\infty)}
 \curvearrowleft(\{R^{-1}x\colon x\in K\})_{R\in[1,\infty)}\),
 \(E\curvearrowleft\midcup_{i=1}^m\overline{Q_{z_i,r_i}}\)
 in the notation of \cref{geo:recession});
}{
 that there exists \(\alpha\in[1,\infty)\) which satisfies for all
 \(R\in[\alpha,\infty)\), \(i\in\{1,\dots,m\}\) that
 \begin{equation}\llabel{cube-exclusion}
  \overline{Q_{Rz_i,Rr_i}}\subseteq\Omega\dott
 \end{equation}
}
\startnewargseq
\argument{
 \lref{cubes};
 \lref{homogeneous-harnack};
 \lref{cube-exclusion};
}{
 that for all \(R\in[\alpha,\infty)\), \(i\in\{1,\dots,m\}\) it holds that
 \begin{equation}\llabel{chain-estimate}
  \sup_{x\in Q_{z_i,r_i/2}}q(Rx)
  \le\mathbf H\inf_{x\in Q_{z_i,r_i/2}}q(Rx)\dott
 \end{equation}
}
\argument{
 \lref{derivatives};
 \lref{finite-cover};
 \lref{chain-estimate};
}{
 that for all \(R\in[\alpha,\infty)\) it holds that
 \begin{equation}\llabel{chain-base}
  \sup_{x\in Q_{z_1,r_1/2}}q(Rx)
  \le\mathbf H q(-Rv)=\mathbf H b(R)\dott
 \end{equation}
}
\argument{
 \lref{overlap};
 \lref{chain-estimate};
}{
 that for all \(R\in[\alpha,\infty)\), \(i\in\{2,\dots,m\}\)
 there exist \(j\in\{1,\dots,i-1\}\),
 \(y\in Q_{z_i,r_i/2}\cap Q_{z_j,r_j/2}\) such that
 \begin{equation}\llabel{chain-transfer}
  \sup_{x\in Q_{z_i,r_i/2}}q(Rx)
  \le\mathbf H q(Ry)
  \le\mathbf H\sup_{x\in Q_{z_j,r_j/2}}q(Rx)\dott
 \end{equation}
}
\argument{
 \lref{derivatives};
 \lref{positive-bounds};
 \lref{chain-transfer};
 the fact that \(\mathbf H\ge1\);
}{
 that for all \(R\in[\alpha,\infty)\), \(i\in\{2,\dots,m\}\)
 with the property that for all \(j\in\{1,\dots,i-1\}\) it holds that
 \(\sup_{x\in Q_{z_j,r_j/2}}q(Rx)\le\mathbf H^j b(R)\)
 we have that
 \begin{equation}\llabel{chain-step}
  \sup_{x\in Q_{z_i,r_i/2}}q(Rx)
  \le\max_{j\in\{1,\dots,i-1\}}\mathbf H^{j+1}b(R)
  =\mathbf H^i b(R)\dott
 \end{equation}
}
\argument{
 \lref{chain-base};
 \lref{chain-step};
 induction;
}{
 that for all \(R\in[\alpha,\infty)\), \(i\in\{1,\dots,m\}\) it holds that
 \begin{equation}\llabel{chain-bound}
  \sup_{x\in Q_{z_i,r_i/2}}q(Rx)\le\mathbf H^i b(R)\dott
 \end{equation}
}
\argument{
 \lref{finite-cover};
 \lref{chain-bound};
 the fact that \(\mathbf H\ge1\);
 the fact that \(E\subseteq U\) was arbitrary;
}{
 \lref{compact-comparison}\dott
}

\startnewargseq
\argument{
 \lref{compact-comparison};
 the assumption that \(\cC=\rec(K)\), \(\cC\cap(-\cC)=\{0\}\),
 \(v\in\cC\), and \(\abs{v}=1\);
}{
 that there exist \(\kappa\in[1,\infty)\), \(H\in[2,\infty)\) which
 satisfy for all \(R\in[\kappa,\infty)\) that
 \begin{equation}\llabel{doubling}
  b(2R)=q(-2Rv)\le Hb(R)\dott
 \end{equation}
}
\startnewargseq
\argument{
 \lref{contact-bounds};
 the assumption that \(\cC=\rec(K)\) and \(\dim\Span(\cC)\le n-1\);
}{
 that \llabel{cone-measure}\(\cC\) is closed and has Lebesgue measure zero\dott
}
\argument{
 \lref{good-sets};
 \lref{cone-measure};
 the dominated convergence theorem;
}{
 that for all \(\varepsilon\in(0,\infty)\) it holds that \(G_\varepsilon\) is
 compact, that \(G_\varepsilon\subseteq U\), and that
 \begin{equation}\llabel{small-neighborhood}
  \lim_{\varepsilon\searrow0}
  \int_{\ball{2}{0}\backslash G_\varepsilon}1\,\mathrm{d}x=0\dott
 \end{equation}
}
\argument{
 \lref{small-neighborhood};
 the fact that \(0\in\cC\);
 the fact that \(-v\notin\cC\) and that \(\cC\) is closed;
}{
 that there exist \(\varepsilon,\theta\in(0,\infty)\) which satisfy that
 \(-v\in G_\varepsilon\) and that
 \begin{equation}\llabel{absorption-constant}
  \theta=\mathbf C
  \int_{\ball{2}{0}\backslash G_\varepsilon}1\,\mathrm{d}x
  <\frac{1}{2H}\dott
 \end{equation}
}
\startnewargseq
\argument{
 \lref{compact-comparison};
 \lref{small-neighborhood};
 \lref{absorption-constant};
}{
 that there exist \(\eta,\Gamma\in[1,\infty)\) which satisfy
 for all \(R\in[\eta,\infty)\) that
 \begin{equation}\llabel{good-set-bound}
  \sup_{x\in G_\varepsilon}q(Rx)\le\Gamma b(R)\dott
 \end{equation}
}
\startnewargseq
In the following let \(\rho\in[1,\infty)\) satisfy
\(\rho=\max\{\tau,\kappa,\eta\}\) \cfload.
\startnewargseq
\argument{
 \lref{mean-estimate};
}{
 that for all \(R\in(0,\infty)\) it holds that
 \begin{equation}\llabel{scaled-mean}
  M(R)\le\mathbf C R^{-n}
  \int_{\ball{2R}{0}}q(x)\,\mathrm{d}x
  =\mathbf C\int_{\ball{2}{0}}q(Rx)\,\mathrm{d}x\dott
 \end{equation}
}
\argument{
 \lref{derivatives};
 \lref{maximum};
 \lref{positive-bounds};
 \lref{absorption-constant};
 \lref{good-set-bound};
 \lref{scaled-mean};
 the fact that
 \(\int_{\ball{2}{0}}1\,\mathrm{d}x
 \le4^n\);
}{
 that for all \(R\in[\rho,\infty)\) it holds that
 \begin{equation}\label{cl:absorption}
  M(R)\le\mathbf C\int_{\ball{2}{0}\cap G_\varepsilon}q(Rx)\,\mathrm{d}x
  +\mathbf C\int_{\ball{2}{0}\backslash G_\varepsilon}q(Rx)\,\mathrm{d}x
  \le4^n\mathbf C\Gamma b(R)+\theta M(2R)\dott
 \end{equation}
}
\argument{
 \lref{doubling};
 induction;
}{
 that for all \(R\in[\rho,\infty)\), \(j\in\N_0\)
 it holds that
 \begin{equation}\llabel{iterated-doubling}
  b(2^jR)\le H^j b(R)\dott
 \end{equation}
}
\argument{
 \lref{positive-bounds};
 \eqref{cl:absorption};
 \lref{iterated-doubling};
 induction;
}{
 that for all \(R\in[\rho,\infty)\), \(k\in\mathbb N\) it holds that
 \begin{equation}\llabel{iteration}
  M(R)\le4^n\mathbf C\Gamma b(R)
  \sum_{j=0}^{k-1}(\theta H)^j
  +\lambda^{-1}R(2\theta)^k\dott
 \end{equation}
}
\argument{
 \lref{absorption-constant};
 \lref{iteration};
 the fact that \(H\ge2\);
}{
 that for all \(R\in[\rho,\infty)\) it holds that
 \begin{equation}\llabel{maximum-bound}
  M(R)\le\frac{4^n\mathbf C\Gamma}{1-\theta H}b(R)
  \le2^{2n+1}\mathbf C\Gamma b(R)\dott
 \end{equation}
}
In the following let \(N,\mathfrak C\in(0,\infty)\) satisfy
\(N=\log(H)/\log(2)\) and
\(\mathfrak C=\max\{2^{2n+1}\mathbf C\Gamma H,H,N\}\)
and for every \(s\in[1,\infty)\) let
\(k_s\in\N_0\) satisfy
\(2^{k_s-1}<s\le2^{k_s}\) \cfload.
\startnewargseq
\argument{
 \lref{maximum};
 \lref{positive-bounds};
 \lref{iterated-doubling};
 \lref{maximum-bound};
 the fact that for all \(s\in[1,\infty)\) it holds that
 \(s\le2^{k_s}<2s\);
 the fact that \(H=2^N\) and
 \(\mathfrak C\ge\max\{2^{2n+1}\mathbf C\Gamma H,N\}\);
}{
 that for all \(s\in[1,\infty)\), \(R\in[\rho,\infty)\) it holds that
 \begin{equation}\llabel{polynomial-bound}
  \sup_{x\in\ball{s}{0}}\frac{q(Rx)}{b(R)}
  =\frac{M(sR)}{b(R)}
  \le2^{2n+1}\mathbf C\Gamma\frac{b(sR)}{b(R)}
  \le2^{2n+1}\mathbf C\Gamma H^{k_s}
  \le\mathfrak C s^{\mathfrak C}\dott
 \end{equation}
}
\argument{
 \lref{positive-bounds};
 \lref{doubling};
 \lref{polynomial-bound};
 the fact that \(\mathfrak C\ge H\);
}{
 \lref{bounds}\dott
}
\end{aproof}

In the next elementary result, \cref{cl:span-domination}, we show that every derivative of
$u$ in a direction of the span of $\cC$ is dominated by $q$. The reason is that, since $v$ lies in the relative interior of $\cC$, there exists $\varepsilon\in(0,\infty)$ such that for every unit vector $e$ of the span the vectors $v+\varepsilon e$ and $v-\varepsilon e$ lie in $\cC$, and hence, by \cref{geo:monotonicity} above, it holds that $\partial_{v+\varepsilon e}u\le0$ and $\partial_{v-\varepsilon e}u\le0$, that is, $\abs{\partial_eu}\le\varepsilon^{-1}q$.

\begin{athm}{lemma}{cl:span-domination}
Let \(n\in\mathbb N\), let \(\cC\subseteq\R^n\) be a convex cone,
let \(v\in\cC\) and \(\delta\in(0,\infty)\) satisfy \(\abs{v}=1\)
and \(\ball{\delta}{v}\cap\Span(\cC)\subseteq\cC\),
and let \(u\in C^1(\R^n,\R)\) and let \(q\colon\R^n\to\R\)
satisfy for all \(x\in\R^n\), \(w\in\cC\) that
\begin{equation}\llabel{derivative}
 \ip{\grad{u}(x),w}\le0
 \qquad\text{and}\qquad
 q(x)=-\ip{\grad{u}(x),v}\ifnocf.
\end{equation}
\cfload[.]
Then there exists \(\mathfrak{C}\in(0,\infty)\) such that for all
\(e\in\Span(\cC)\), \(x\in\R^n\) it holds that
\begin{equation}\label{cl:domination}
 \abs{\ip{\grad{u}(x),e}}\le\mathfrak{C}\abs{e}q(x)\ifnocf.
\end{equation}
\cfout[.]
\end{athm}

\begin{aproof}
In the following let \(\mathfrak{C}\in(0,\infty)\) satisfy
\begin{equation}\llabel{radius}
 \mathfrak{C}=2/\delta\ifnocf.
\end{equation}
\cfload[.]
\startnewargseq
\argument{
 \lref{radius};
 the assumption that \(v\in\cC\);
 the fact that \(\Span(\cC)\) is a linear subspace of \(\R^n\);
}{
 that for all \(e\in\Span(\cC)\backslash\{0\}\), \(s\in\{-1,1\}\)
 it holds that \(v+s\mathfrak{C}^{-1}e\abs{e}^{-1}\in\Span(\cC)\) and that
 \begin{equation}\llabel{distance}
  \abs{v+s\mathfrak{C}^{-1}e\abs{e}^{-1}-v}
  =\mathfrak{C}^{-1}=\delta/2<\delta\dott
 \end{equation}
}
\argument{
 \lref{distance};
 the assumption that \(\ball{\delta}{v}\cap\Span(\cC)\subseteq\cC\);
}{
 that for all \(e\in\Span(\cC)\backslash\{0\}\), \(s\in\{-1,1\}\)
 it holds that
 \begin{equation}\llabel{cone-directions}
  v+s\mathfrak{C}^{-1}e\abs{e}^{-1}\in\cC\dott
 \end{equation}
}
\argument{
 \lref{derivative};
 \lref{cone-directions};
}{
 that for all \(x\in\R^n\), \(e\in\Span(\cC)\backslash\{0\}\),
 \(s\in\{-1,1\}\) it holds that
 \begin{equation}\llabel{signed-bound}
  s\mathfrak{C}^{-1}\abs{e}^{-1}\ip{\grad{u}(x),e}
  =\ip{\grad{u}(x),v+s\mathfrak{C}^{-1}e\abs{e}^{-1}}+q(x)\le q(x)\dott
 \end{equation}
}
\argument{
 \lref{signed-bound};
}{
 that for all \(x\in\R^n\), \(e\in\Span(\cC)\backslash\{0\}\)
 it holds that
 \begin{equation}\llabel{nonzero-bound}
  \mathfrak{C}^{-1}\abs{e}^{-1}\abs{\ip{\grad{u}(x),e}}\le q(x)\dott
 \end{equation}
}
\argument{
 \lref{nonzero-bound};
 the fact that \(\mathfrak{C}>0\);
 the fact that for all \(x\in\R^n\) it holds that
 \(\abs{\ip{\grad{u}(x),0}}=\mathfrak{C}\abs{0}q(x)=0\);
}{
 \eqref{cl:domination}\dott
}
\end{aproof}

In the next \cref{cl:cone-limits} we pass to the limit $R\to\infty$. By
\cref{cl:positive-normalization} and \cref{cl:span-domination} above, the normalized derivatives
$x\mapsto\partial_eu(Rx)/b(R)$ are bounded on every ball uniformly in large $R$, and they
solve the linearized equation where the rescaled solution is positive. Since $\cC$ has
empty interior, the rescalings $x\mapsto R^{-2}u(Rx)$ converge along a subsequence to a
quadratic polynomial with Hessian $A$, and their Hessians converge to $A$ outside $\cC$ (see
\cref{geo:blowdowns} above). Hence, along a subsequence, the normalized derivatives converge
outside $\cC$ to solutions $W_e$ of the linear equation $\tr(\grad{F}(A)\Hess{W_e})=0$ with
constant coefficients; the limits $W_e$ depend linearly on $e$ and satisfy $\abs{W_e}\le C\abs{e}Q$
for a constant $C$, where $Q=-W_v$ is positive outside $\cC$.

\begin{athm}{lemma}{cl:cone-limits}
Let \(n\in\mathbb N\backslash\{1\}\), \(\lambda,\Lambda\in(0,\infty)\),
let \(F\in C^1(\Sn{n},\R)\) be convex and \unifell{\lambda}{\Lambda},
assume \(F(0)=0\), let \(u\in C(\R^n,\R)\) be a \viscsol{} of
\(\max\{-u,F(\Hess{u})-1\}=0\) in \(\R^n\), let
\(K\subseteq\R^n\) and \(\cC\subseteq\R^n\) satisfy
\(K=u^{-1}(\{0\})\), \(0\in K\), \(\cC=\rec(K)\),
\(\cC\cap(-\cC)=\{0\}\), and \(\dim \Span(\cC)\le n-1\),
let \(v\in\cC\) and \(\delta\in(0,\infty)\) satisfy \(\abs{v}=1\)
and \(\ball{\delta}{v}\cap \Span(\cC)\subseteq\cC\),
let \(R_j\in(0,\infty)\), \(j\in\mathbb N\), satisfy
\(\liminf_{j\to\infty}R_j=\infty\), and let \(q\colon\R^n\to\R\) and
\(b\colon(0,\infty)\to\R\) satisfy for all \(x\in\R^n\),
\(R\in(0,\infty)\) that
\begin{equation}\llabel{derivatives}
 q(x)=-\ip{\grad{u}(x),v}
 \qquad\text{and}\qquad b(R)=q(-Rv)\cfadd{cv:global-bound}\ifnocf.
\end{equation}
\cfload[.]
Then there exist \(A\in\Sn{n}\), \(\C\in(0,\infty)\),
a strictly increasing \(\theta\colon\mathbb N\to\mathbb N\),
\(Q\in C(\R^n\backslash\cC,\R)\), and
\(W_e\in C(\R^n\backslash\cC,\R)\), \(e\in\Span(\cC)\), such that
\begin{enumerate}[label=(\roman*)]
 \item\llabel{item-derivatives} it holds for all \(j\in\mathbb N\) that
 \(b(R_{\theta(j)})>0\),
 \item\llabel{item-quadratic} it holds for all \(r\in(0,\infty)\) that
 \(\limsup_{j\to\infty}\sup_{x\in\ball{r}{0}}\allowbreak
 \abs{(R_{\theta(j)})^{-2}u(R_{\theta(j)}x)-\tfrac12x^{\top}Ax}=0\),
 \item\llabel{item-convergence} it holds for every nonempty compact \(E\subseteq \R^n\backslash\cC\)
 and every \(e\in \Span(\cC)\) that
 \begin{equation}\label{cl:normal-fields}
  \limsup_{j\to\infty}\sup_{x\in E}
  \Bigl(
  \abs[\Big]{\frac{q(R_{\theta(j)}x)}{b(R_{\theta(j)})}-Q(x)}
  +\abs[\Big]{\frac{\ip{\grad{u}(R_{\theta(j)}x),e}}{b(R_{\theta(j)})}
  -W_e(x)}\Bigr)=0,
 \end{equation}
 \item\llabel{item-equations} it holds for all \(e\in\Span(\cC)\) that
 \(Q\) is a \viscsol{} of \(\tr(\grad{F}(A)\Hess{Q})=0\) in
 \(\R^n\backslash\cC\) and that \(W_e\) is a \viscsol{} of
 \(\tr(\grad{F}(A)\Hess{W_e})=0\) in \(\R^n\backslash\cC\),
 \item\llabel{item-bounds} it holds for all
 \(x\in\R^n\backslash\cC\), \(e\in\Span(\cC)\) that
 \(Q(-v)=1\), \(0<Q(x)\le\C(1+\abs{x})^\C\), \(W_v(x)=-Q(x)\), and
 \(\abs{W_e(x)}\le\C\abs{e}Q(x)\),
 \item\llabel{item-linearity} it holds for all \(e,f\in \Span(\cC)\),
 \(s,t\in\R\), \(x\in \R^n\backslash\cC\) that
 \(W_{se+tf}(x)=sW_e(x)+tW_f(x)\), and
 \item\llabel{item-trace} if \(\dim \Span(\cC)=n-1\), then for all
 \(z\in\cC\), \(\varepsilon\in(0,\infty)\) with
 \(\ball{\varepsilon}{z}\cap \Span(\cC)\subseteq\cC\) it holds that
 \begin{equation}\llabel{trace}
  \limsup_{r\searrow0}\sup_{x\in\ball{r}{z}\backslash\cC}Q(x)=0.
 \end{equation}
\end{enumerate}
\cfout
\end{athm}

\begin{aproof}
Throughout this proof let \(\Omega\subseteq\R^n\) satisfy
\(\Omega=u^{-1}((0,\infty))\), let \(m\in\mathbb N\) satisfy
\(m=\dim\Span(\cC)\), let \((\mathbf{e}^1,\dots,\mathbf{e}^m)\) be an
orthonormal basis of \(\Span(\cC)\) which satisfies that \(\mathbf{e}^1=v\), for every
\(j\in\mathbb N\) let \(\mathbf u_j\colon\R^n\to\R\) satisfy for all
\(x\in\R^n\) that \(\mathbf u_j(x)=(R_j)^{-2}u(R_jx)\), and for every
\(k\in\mathbb N\) let \(\mathbb{E}_k\subseteq\R^n\) satisfy
\begin{equation}\llabel{compact-exhaustion}
 \textstyle \mathbb{E}_k=\bigl\{x\in\R^n\colon \abs{x}\le k,\,
 \inf_{y\in\cC}\abs{x-y}\ge k^{-1}\bigr\}\ifnocf.
\end{equation}
\cfload[.]
\startnewargseq
\argument{
 \cref{cv:global-bound};
}{
 that for all \(z\in K\) it holds that
 \begin{equation}\llabel{regularity}
  u\in C^1(\R^n,\R),\qquad u|_\Omega\in C^2(\Omega,\R),
  \qquad\text{and}\qquad\grad{u}(z)=0\dott
 \end{equation}
}
\argument{
 \lref{derivatives};
 \lref{regularity};
}{
 that \(q\in C(\R^n,\R)\) and \(b\in C((0,\infty),\R)\)\dott
}
\argument{
 \lref{regularity};
 \cref{cv:sharp};
}{
 that \(K\) is closed and convex, that \(\Omega=\R^n\backslash K\)
 is open, and that for all \(x\in\R^n\) it holds that
 \begin{equation}\llabel{contact-bounds}
  0\le u(x)\le\frac{\inf_{y\in K}\abs{x-y}^2}{2\lambda}\dott
 \end{equation}
}
\argument{
 \lref{derivatives};
 \cref{cl:positive-normalization};
}{
 that there exist \(\rho,\mathbf C,N\in(0,\infty)\) which satisfy for all
 \(s\in[1,\infty)\), \(\varrho\in[\rho,\infty)\) that
 \begin{equation}\llabel{normalization}
  b(\varrho)>0\qquad\text{and}\qquad
  \sup_{x\in\ball{s}{0}}\frac{q(\varrho x)}{b(\varrho)}\le\mathbf C s^N\dott
 \end{equation}
}
\startnewargseq
\argument{
 \cref{thm:convexity};
}{
 that \llabel{convexity}\(u\) is convex\dott
}
\argument{
 \lref{regularity};
 \lref{contact-bounds};
 \lref{convexity};
 \cref{geo:monotonicity} (applied with
 \(\mathfrak C\curvearrowleft(2\lambda)^{-1}\), \(L\curvearrowleft\{0\}\)
 in the notation of \cref{geo:monotonicity});
}{
 that for all \(x\in\R^n\), \(w\in\cC\) it holds that
 \begin{equation}\llabel{cone-monotonicity}
  \ip{\grad{u}(x),w}\le0\dott
 \end{equation}
}
\argument{
 \lref{derivatives};
 \lref{regularity};
 \lref{contact-bounds};
 \lref{cone-monotonicity};
 \cref{cl:span-domination};
}{
 that there exists \(\varepsilon\in(0,\infty)\) which satisfies for all
 \(x\in\R^n\), \(e\in\Span(\cC)\) that
 \begin{equation}\llabel{domination}
  \abs{\ip{\grad{u}(x),e}}
  \le\varepsilon^{-1}\abs{e}q(x)\dott
 \end{equation}
}
\startnewargseq
\argument{
 \lref{contact-bounds};
 \cref{cl:connected};
 the assumption that \(0\in K\), \(\cC=\rec(K)\),
 \(\cC\cap(-\cC)=\{0\}\), and \(\dim \Span(\cC)\le n-1\);
}{
 that \(K\notin\{\emptyset,\R^n\}\), that \(\cC\) is a closed convex cone and has
 Lebesgue measure zero, that \(\R^n\backslash\cC\) is open and connected, and that
 \begin{equation}\llabel{geometry}
  \cC\subseteq K\qquad\text{and}\qquad -v\in\R^n\backslash\cC\dott
 \end{equation}
}
\argument{
 \lref{normalization};
 \lref{geometry};
 \cref{geo:blowdowns} (applied with \(z\curvearrowleft0\)
 in the notation of \cref{geo:blowdowns});
 the assumption that \(\liminf_{j\to\infty}R_j=\infty\);
}{
 that there exist a strictly increasing
 \(\vartheta\colon\mathbb N\to\mathbb N\) and \(A\in\Sn{n}\) which
 satisfy that
 \begin{enumerate}[label=(\Roman*)]
  \item\llabel{subsequence-radii} it holds that
  \(\inf_{j\in\mathbb N}R_{\vartheta(j)}\ge\rho\),
  \item\llabel{quadratic-subsequence} it holds for all \(r\in(0,\infty)\) that
  \(\limsup_{j\to\infty}\sup_{x\in\ball{r}{0}}\allowbreak
  \abs{\mathbf u_{\vartheta(j)}(x)-\tfrac12x^{\top}Ax}=0\),
  \item\llabel{subsequence-inclusion} for every nonempty compact \(E\subseteq\R^n\backslash\cC\)
  there exists \(J\in\mathbb N\) such that for all
  \(j\in\mathbb N\cap[J,\infty)\) it holds that
  \(E\subseteq(\mathbf u_{\vartheta(j)})^{-1}((0,\infty))\), and
  \item\llabel{hessian-subsequence} for every nonempty compact \(E\subseteq\R^n\backslash\cC\)
  it holds that
  \begin{equation}
   \limsup_{k\to\infty}\sup_{x\in E}
   \opnorm{\Hess{\mathbf u_{\vartheta(k)}}(x)-A}=0\dott
  \end{equation}
 \end{enumerate}
}
\startnewargseq
In the following for every \(j\in\mathbb N\) let
\(\mathbf U_j\subseteq\R^n\) and let \(\mathbf Q_j\colon\R^n\to\R\)
satisfy for all \(x\in\R^n\) that
\begin{equation}\llabel{normalizations}
 \mathbf U_j=\{y\in\R^n\colon R_{\vartheta(j)}y\in\Omega\}
 \qquad\text{and}\qquad
 \mathbf Q_j(x)=\frac{q(R_{\vartheta(j)}x)}{b(R_{\vartheta(j)})}
\end{equation}
\cfload[.]
and for every \(j\in\mathbb N\), \(e\in\Span(\cC)\) let
\(\mathbf W_{e,j}\colon\R^n\to\R\) satisfy for all \(x\in\R^n\) that
\begin{equation}\llabel{directional-normalizations}
 \mathbf W_{e,j}(x)=\frac{\ip{\grad{u}(R_{\vartheta(j)}x),e}}{b(R_{\vartheta(j)})}\ifnocf.
\end{equation}
\cfload[.]
\startnewargseq
\argument{
 \lref{derivatives};
 \lref{regularity};
 \lref{normalization};
 \lref{subsequence-radii};
 \lref{normalizations};
 \lref{directional-normalizations};
}{
 that for all \(j\in\mathbb N\), \(e\in\Span(\cC)\) it holds that
 \begin{equation}\llabel{normalized-continuity}
  \mathbf Q_j\in C(\R^n,\R)\qquad\text{and}\qquad \mathbf W_{e,j}\in C(\R^n,\R)\dott
 \end{equation}
}
\argument{
 \lref{derivatives};
 \lref{normalization};
 \lref{domination};
 \lref{subsequence-radii};
 \lref{normalizations};
 \lref{directional-normalizations};
}{
 that for all \(j\in\mathbb N\), \(x\in\R^n\), \(e\in\Span(\cC)\)
 it holds that
 \begin{equation}\llabel{normalized-bounds}
  0\le \mathbf Q_j(x)\le\mathbf C(1+\abs{x})^N,\qquad
  \abs{\mathbf W_{e,j}(x)}\le\varepsilon^{-1}\abs{e}\mathbf Q_j(x),
  \qquad\text{and}\qquad \mathbf Q_j(-v)=1\dott
 \end{equation}
}
\argument{
 \lref{geometry};
 the fact that for all \(r\in(0,\infty)\), \(x\in\cC\)
 it holds that \(rx\in\cC\);
 the assumption that for all \(j\in\mathbb N\) it holds that \(R_j>0\);
}{
 that for all \(j\in\mathbb N\), \(x\in\cC\) it holds that
 \begin{equation}\llabel{scaled-contact}
  R_{\vartheta(j)}x\in\cC\subseteq K\dott
 \end{equation}
}
\argument{
 \lref{derivatives};
 \lref{regularity};
 \lref{scaled-contact};
}{
 that for all \(j\in\mathbb N\), \(x\in\cC\) it holds that
 \begin{equation}\llabel{scaled-derivatives-zero}
  \grad{u}(R_{\vartheta(j)}x)=0
  \qquad\text{and}\qquad q(R_{\vartheta(j)}x)=0\dott
 \end{equation}
}
\argument{
 \lref{normalizations};
 \lref{directional-normalizations};
 \lref{scaled-derivatives-zero};
}{
 that for all \(j\in\mathbb N\), \(x\in\cC\), \(e\in\Span(\cC)\)
 it holds that
 \begin{equation}\llabel{normalized-zero}
  \mathbf Q_j(x)=\mathbf W_{e,j}(x)=0\dott
 \end{equation}
}
\argument{
 \lref{derivatives};
 \lref{domination};
 \cref{geo:pucci} (applied with \(e\curvearrowleft-v\)
 in the notation of \cref{geo:pucci});
}{
 that \(q\) is a \viscsub{} of
 \begin{equation}\llabel{positive-derivative-pucci}
  \PucciP(\Hess{q})=0
 \end{equation}
 in \(\R^n\)\dott
}
\argument{
 \lref{normalization};
 \lref{subsequence-radii};
 \lref{normalizations};
 \lref{normalized-continuity};
 \lref{positive-derivative-pucci};
 \cref{cv:visc-transform} (applied for every \(j\in\mathbb N\)
 with \(a\curvearrowleft(b(R_{\vartheta(j)}))^{-1}\), \(b\curvearrowleft R_{\vartheta(j)}\),
 \(z\curvearrowleft0\), \(U\curvearrowleft\R^n\),
 \(V\curvearrowleft\R^n\), \(u\curvearrowleft q\),
 \(v\curvearrowleft \mathbf Q_j\),
 \(F\curvearrowleft(\R^n\times\R\times\Sn{n}\ni(x,s,M)
 \mapsto\PucciP(M)\in\R)\),
 \(\mathbf F\curvearrowleft(\R^n\times\R\times\Sn{n}\ni(x,s,M)
 \mapsto\PucciP(M)\in\R)\)
 in the notation of \cref{cv:visc-transform});
 the fact that for all \(t\in(0,\infty)\), \(M\in\Sn{n}\)
 it holds that \(\PucciP(tM)=t\PucciP(M)\);
}{
 that for all \(j\in\mathbb N\) it holds that \(\mathbf Q_j\) is a
 \viscsub{} of
 \begin{equation}\llabel{normalized-pucci}
  \PucciP(\Hess{\mathbf Q_j})=0
 \end{equation}
 in \(\R^n\)\dott
}
\argument{
 \lref{regularity};
 \cref{geo:pucci};
}{
 that for every \(e\in\Span(\cC)\) there exists \(\mathbf{h}_e\in C(\Omega,\R)\)
 such that for all \(x\in\Omega\) it holds that
 \(\mathbf{h}_e(x)=\ip{\grad{u}(x),e}\) and that \(\mathbf{h}_e\) is a
 \viscsol{} of
 \begin{equation}\llabel{directional-equations}
  \tr\bigl(\grad{F}(\Hess{u}(x))\Hess{\mathbf{h}_e}\bigr)=0
 \end{equation}
 in \(\Omega\)\dott
}
In the following for every \(j\in\mathbb N\) let
\(\mathbf B_j\colon\mathbf U_j\to\Sn{n}\) satisfy for all \(x\in\mathbf U_j\) that
\begin{equation}\llabel{normalized-coefficients}
 \mathbf B_j(x)=\grad{F}(\Hess{\mathbf u_{\vartheta(j)}}(x))
 =\grad{F}(\Hess{u}(R_{\vartheta(j)}x))\ifnocf.
\end{equation}
\cfload[.]
\startnewargseq
\argument{
 \lref{regularity};
 \lref{normalizations};
 \lref{normalized-coefficients};
 \cref{cv:pucci-bounds.item-gradient} in \cref{cv:pucci-bounds};
 the assumption that \(F\in C^1(\Sn{n},\R)\);
}{
 that \(\lambda\le\Lambda\), that
 \(\Lambda\mathbb I_n\matge\grad{F}(A)\matge\lambda\mathbb I_n\), and that
 for all \(j\in\mathbb N\), \(x\in\mathbf U_j\) it holds that
 \begin{equation}\llabel{normalized-ellipticity}
  \mathbf B_j\in C(\mathbf U_j,\Sn{n})
  \qquad\text{and}\qquad
  \Lambda\mathbb I_n\matge \mathbf B_j(x)\matge\lambda\mathbb I_n\dott
 \end{equation}
}
\argument{
 \lref{subsequence-inclusion};
 \lref{hessian-subsequence};
 \lref{normalizations};
 \lref{normalized-coefficients};
 the assumption that \(F\in C^1(\Sn{n},\R)\);
}{
 that for every nonempty compact \(E\subseteq\R^n\backslash\cC\) there exists
 \(J\in\mathbb N\) such that for all \(j\in\mathbb N\cap[J,\infty)\)
 it holds that \(E\subseteq\mathbf U_j\) and that
 \begin{equation}\llabel{normalized-coefficient-limit}
  \limsup_{k\to\infty,\,k\ge J}\sup_{x\in E}\opnorm{\mathbf B_k(x)-\grad{F}(A)}=0\dott
 \end{equation}
}
\argument{
 \lref{normalization};
 \lref{subsequence-radii};
 \lref{normalizations};
 \lref{directional-normalizations};
 \lref{normalized-continuity};
 \lref{directional-equations};
 \lref{normalized-coefficients};
 \cref{cv:visc-transform} (applied for every \(e\in\Span(\cC)\),
 \(j\in\mathbb N\) with \(a\curvearrowleft(b(R_{\vartheta(j)}))^{-1}\),
 \(b\curvearrowleft R_{\vartheta(j)}\), \(z\curvearrowleft0\),
 \(U\curvearrowleft\Omega\), \(V\curvearrowleft\mathbf U_j\),
 \(u\curvearrowleft(\Omega\ni x\mapsto\ip{\grad{u}(x),e}\in\R)\),
 \(v\curvearrowleft \mathbf W_{e,j}|_{\mathbf U_j}\),
 \(F\curvearrowleft(\Omega\times\R\times\Sn{n}\ni(x,s,M)
 \mapsto\tr(\grad{F}(\Hess{u}(x))M)\in\R)\),
 \(\mathbf F\curvearrowleft(\mathbf U_j\times\R\times\Sn{n}\ni(x,s,M)
 \mapsto\tr(\mathbf B_j(x)M)\in\R)\)
 in the notation of \cref{cv:visc-transform});
}{
 that for all \(e\in\Span(\cC)\), \(j\in\mathbb N\) it holds that
 \(\mathbf W_{e,j}|_{\mathbf U_j}\) is a \viscsol{} of
 \begin{equation}\llabel{normalized-equations}
  \tr\bigl(\mathbf B_j(x)\Hess{(\mathbf W_{e,j}|_{\mathbf U_j})}\bigr)=0
 \end{equation}
 in \(\mathbf U_j\)\dott
}
\argument{
 \lref{normalized-bounds};
 \lref{normalized-ellipticity};
 \lref{normalized-coefficient-limit};
 \lref{normalized-equations};
 \cite[Proposition~4.10 and Remark~5]{CC};
}{
 that for all \(y\in\R^n\backslash\cC\), \(r\in(0,\infty)\) with
 \(\overline{\ball{2r}{y}}\subseteq\R^n\backslash\cC\) there exist
 \(\beta\in(0,1)\), \(\mathbf H\in(0,\infty)\), \(J\in\mathbb N\)
 such that for all \(j\in\mathbb N\cap[J,\infty)\),
 \(i\in\{1,2,\dots,m\}\), \(x,z\in\ball{r}{y}\) it holds that
 \begin{equation}\llabel{directional-holder}
  \abs{\mathbf W_{\mathbf{e}^i,j}(x)-\mathbf W_{\mathbf{e}^i,j}(z)}
  \le\mathbf H\abs{x-z}^{\beta}\dott
 \end{equation}
}
\argument{
 \lref{compact-exhaustion};
 \lref{geometry};
}{
 that for all \(k\in\mathbb N\) it holds that \(\mathbb{E}_k\) is compact
 and that
 \begin{equation}\llabel{exhaustion-properties}
  \mathbb{E}_k\subseteq\operatorname{int}(\mathbb{E}_{k+1})\subseteq\R^n\backslash\cC
  \qquad\text{and}\qquad \R^n\backslash\cC=\midcup_{k\in\mathbb N}\mathbb{E}_k\dott
 \end{equation}
}
\argument{
 \lref{normalized-continuity};
 \lref{normalized-bounds};
 \lref{directional-holder};
 \lref{exhaustion-properties};
 the Arzel\`a--Ascoli theorem;
}{
 that there exist a strictly increasing \(\eta\colon\mathbb N\to\mathbb N\)
 and \(Z_1,Z_2,\dots,Z_m\in C(\R^n\backslash\cC,\R)\) which satisfy for every
 nonempty compact \(E\subseteq\R^n\backslash\cC\) that
 \begin{equation}\llabel{basis-convergence}
  \limsup_{j\to\infty}\sup_{x\in E}
  \sum_{i=1}^m\abs{\mathbf W_{\mathbf{e}^i,\eta(j)}(x)-Z_i(x)}=0\dott
 \end{equation}
}
\startnewargseq
In the following let \(\theta\colon\mathbb N\to\mathbb N\) satisfy
for all \(j\in\mathbb N\) that \(\theta(j)=\vartheta(\eta(j))\),
let \(Q\in C(\R^n\backslash\cC,\R)\) satisfy for all
\(x\in\R^n\backslash\cC\) that \(Q(x)=-Z_1(x)\),
and for every \(e\in\Span(\cC)\) let \(W_e\in C(\R^n\backslash\cC,\R)\) satisfy for all
\(x\in\R^n\backslash\cC\) that
\begin{equation}\llabel{limit-fields}
 W_e(x)=\sum_{i=1}^m\ip{e,\mathbf{e}^i}Z_i(x)\ifnocf.
\end{equation}
\cfload[.]
\startnewargseq
\argument{
 the fact that \(\vartheta\) is strictly increasing;
 the fact that \(\eta\) is strictly increasing;
 the fact that for all \(j\in\mathbb N\) it holds that
 \(\theta(j)=\vartheta(\eta(j))\);
}{
 that \(\theta\) is strictly increasing\dott
}
\argument{
 \lref{derivatives};
 \lref{normalizations};
 \lref{directional-normalizations};
}{
 that for all \(j\in\mathbb N\), \(x\in\R^n\) it holds that
 \begin{equation}\llabel{normalized-normal-identity}
  \mathbf Q_j(x)=-\mathbf W_{v,j}(x)\dott
 \end{equation}
}
\argument{
 \lref{basis-convergence};
 the fact that \(\mathbf{e}^1=v\);
 the fact that for all \(x\in\R^n\backslash\cC\) it holds that
 \(Q(x)=-Z_1(x)\);
}{
 that for every nonempty compact \(E\subseteq\R^n\backslash\cC\)
 it holds that
 \begin{equation}\llabel{normal-basis-convergence}
  \limsup_{j\to\infty}\sup_{x\in E}
  \abs{\mathbf W_{v,\eta(j)}(x)+Q(x)}=0\dott
 \end{equation}
}
\argument{
 \lref{directional-normalizations};
 the fact that for all \(e\in\Span(\cC)\) it holds that
 \(e=\sum_{i=1}^m\ip{e,\mathbf{e}^i}\mathbf{e}^i\);
}{
 that for all \(j\in\mathbb N\), \(x\in\R^n\),
 \(e\in\Span(\cC)\) it holds that
 \begin{equation}\llabel{normalized-basis-expansion}
  \mathbf W_{e,j}(x)=\sum_{i=1}^m
  \ip{e,\mathbf{e}^i}\mathbf W_{\mathbf{e}^i,j}(x)\dott
 \end{equation}
}
\argument{
 \lref{basis-convergence};
 \lref{limit-fields};
 \lref{normalized-basis-expansion};
}{
 that for every nonempty compact \(E\subseteq\R^n\backslash\cC\)
 and every \(e\in\Span(\cC)\) it holds that
 \begin{equation}\llabel{directional-field-convergence}
  \limsup_{j\to\infty}\sup_{x\in E}
  \abs{\mathbf W_{e,\eta(j)}(x)-W_e(x)}=0\dott
 \end{equation}
}
\argument{
 \lref{normalized-normal-identity};
 \lref{normal-basis-convergence};
 \lref{directional-field-convergence};
}{
 that for every nonempty
 compact \(E\subseteq\R^n\backslash\cC\) and every \(e\in\Span(\cC)\) it holds that
 \begin{equation}\llabel{field-convergence}
  \limsup_{j\to\infty}\sup_{x\in E}
  \bigl(\abs{\mathbf Q_{\eta(j)}(x)-Q(x)}
  +\abs{\mathbf W_{e,\eta(j)}(x)-W_e(x)}\bigr)=0\dott
 \end{equation}
}
\argument{
 \lref{geometry};
 \lref{normalized-bounds};
 \lref{field-convergence};
}{
 that for all \(x\in\R^n\backslash\cC\), \(e\in\Span(\cC)\) it holds that
 \begin{equation}\llabel{limit-domination}
  0\le Q(x)\le\mathbf C(1+\abs{x})^N,\qquad
  \abs{W_e(x)}\le\varepsilon^{-1}\abs{e}Q(x),
  \qquad\text{and}\qquad Q(-v)=1\dott
 \end{equation}
}
\argument{
 \lref{limit-fields};
 the fact that \((\mathbf{e}^1,\mathbf{e}^2,\dots,\mathbf{e}^m)\) is an orthonormal basis of \(\Span(\cC)\)
 and that \(\mathbf{e}^1=v\);
}{
 that for all \(e,f\in\Span(\cC)\), \(s,t\in\R\), \(x\in\R^n\backslash\cC\) it holds that
 \begin{equation}\llabel{limit-linearity}
  W_{se+tf}(x)=sW_e(x)+tW_f(x)
  \qquad\text{and}\qquad W_v(x)=-Q(x)\dott
 \end{equation}
}
\argument{
 \lref{normalized-ellipticity};
 \lref{normalized-coefficient-limit};
 \lref{normalized-equations};
 \lref{field-convergence};
 \cite[Proposition~2.9]{CC};
}{
 that for all \(e\in\Span(\cC)\), \(y\in\R^n\backslash\cC\), \(r\in(0,\infty)\) with
 \(\overline{\ball{r}{y}}\subseteq\R^n\backslash\cC\) it holds that
 \(W_e|_{\ball{r}{y}}\) is a \viscsol{} of
 \begin{equation}\llabel{local-limit-equations}
  \tr\bigl(\grad{F}(A)\Hess{(W_e|_{\ball{r}{y}})}\bigr)=0
 \end{equation}
 in \(\ball{r}{y}\)\dott
}
\argument{
 \lref{geometry};
 \lref{local-limit-equations};
}{
 that for all \(e\in\Span(\cC)\) it holds that \(W_e\) is a \viscsol{} of
 \begin{equation}\llabel{limit-directional-equations}
  \tr(\grad{F}(A)\Hess{W_e})=0
 \end{equation}
 in \(\R^n\backslash\cC\)\dott
}
\argument{
 \lref{limit-linearity};
 \lref{limit-directional-equations};
 the fact that \(-v\in\Span(\cC)\) and that \(W_{-v}=Q\);
}{
 that \(Q\) is a \viscsol{} of
 \begin{equation}\llabel{limit-positive-equation}
  \tr(\grad{F}(A)\Hess{Q})=0
 \end{equation}
 in \(\R^n\backslash\cC\)\dott
}
\argument{
 \lref{geometry};
 \lref{normalized-ellipticity};
 \lref{limit-domination};
 \lref{limit-positive-equation};
 \cref{cv:strong-min} (applied for every \(x\in\R^n\backslash\cC\) with \(Q(x)=0\),
 with \(U\curvearrowleft\R^n\backslash\cC\),
 \(a\curvearrowleft(\R^n\backslash\cC\ni y\mapsto\grad{F}(A)\in\Sn{n})\),
 \(w\curvearrowleft Q\), \(\mathbf{x}\curvearrowleft x\)
 in the notation of \cref{cv:strong-min});
}{
 that for all \(x\in\R^n\backslash\cC\) with \(Q(x)=0\) it holds that
 \begin{equation}\llabel{limit-zero-value}
  Q(-v)=0\dott
 \end{equation}
}
\argument{
 \lref{limit-domination};
 \lref{limit-zero-value};
}{
 that for all \(x\in\R^n\backslash\cC\) it holds that
 \begin{equation}\llabel{positive-limit}
  Q(x)>0\dott
 \end{equation}
}
In the following let \(\C\in(0,\infty)\) satisfy
\(\C=\max\{\mathbf C,N,\varepsilon^{-1}\}\) \cfload.
\startnewargseq
\argument{
 \lref{normalization};
 \lref{subsequence-radii};
 \lref{quadratic-subsequence};
 \lref{limit-fields};
}{
 \lref{item-derivatives,item-quadratic}\dott
}
\startnewargseq
\argument{
 \lref{normalizations};
 \lref{directional-normalizations};
 \lref{limit-fields};
 \lref{field-convergence};
}{
 \lref{item-convergence}\dott
}
\startnewargseq
\argument{
 \lref{limit-directional-equations};
 \lref{limit-positive-equation};
}{
 \lref{item-equations}\dott
}
\startnewargseq
\argument{
 \lref{limit-domination};
 \lref{limit-linearity};
 \lref{positive-limit};
 the fact that \(\C\ge\max\{\mathbf C,N,\varepsilon^{-1}\}\);
}{
 \lref{item-bounds,item-linearity}\dott
}

To prove \lref{item-trace}, assume that \(\dim \Span(\cC)=n-1\) and let
\(z\in\cC\), \(\tau\in(0,\infty)\) satisfy
\(\ball{\tau}{z}\cap\Span(\cC)\subseteq\cC\) \cfload.
\startnewargseq
\argument{
 the assumption that \(\dim \Span(\cC)=n-1\);
 the assumption that \(\ball{\tau}{z}\cap\Span(\cC)\subseteq\cC\);
}{
 that there exist \(p\in(0,\infty)\), \(\nu\in\R^n\) which satisfy that
 \begin{equation}\llabel{boundary-parameters}
  \overline{\ball{\frac{\tau}{2}}{z}}\cap\Span(\cC)\subseteq\cC,\quad
  \abs{\nu}=1,\quad
  \Span(\cC)=\{x\in\R^n\colon\ip{x,\nu}=0\},
  \quad\text{and}\quad \lambda(p+1)>\Lambda(n-1)\dott
 \end{equation}
}
\startnewargseq
In the following for every \(s\in\{-1,1\}\) let \(D_s\subseteq\R^n\) satisfy
\begin{equation}\llabel{boundary-domains-definition}
 D_s=\{x\in\ball{\frac{\tau}{2}}{z}\colon s\ip{x-z,\nu}>0\},
\end{equation}
let \(\mathfrak B,\mathcal A,\mathfrak L\in(0,\infty)\) satisfy
\begin{equation}\llabel{boundary-constants}
 \mathfrak B=\mathfrak C\left(1+\abs{z}+\frac{\tau}{2}\right)^N,\qquad
 \mathcal A=\frac{\mathfrak B\left(\frac{\tau}{2}\right)^p}{1-2^{-\frac{p}{2}}},
 \qquad\text{and}\qquad
 \mathfrak L=\mathcal A p\left(\frac{\tau}{2}\right)^{-p-1},
\end{equation}
and for every \(s\in\{-1,1\}\) let
\(\Phi_s\colon\R^n\backslash\{z-s\tau\nu/2\}\to\R\) satisfy for all
\(x\in\R^n\backslash\{z-s\tau\nu/2\}\) that
\begin{equation}\llabel{boundary-barrier}
 \Phi_s(x)=\mathcal A\Bigl(\left(\frac{\tau}{2}\right)^{-p}-\abs*{x-z+\frac{s\tau\nu}{2}}^{-p}\Bigr)\ifnocf.
\end{equation}
\cfload[.]
\startnewargseq
\argument{
 \lref{geometry};
 \lref{boundary-parameters};
 \lref{boundary-domains-definition};
 the assumption that \(z\in\cC\);
}{
 that for all \(s\in\{-1,1\}\) it holds that \(D_s\) is nonempty and
 open, that \(\overline{D_s}\) is compact, that \(D_s\subseteq\R^n\backslash\cC\), that
 \(\overline{D_s}=\{x\in\overline{\ball{\tau/2}{z}}\colon
 s\ip{x-z,\nu}\ge0\}\), and that
 \begin{equation}\llabel{boundary-domains}
  \partial D_s=\bigl(\overline{\ball{\frac{\tau}{2}}{z}}\cap\Span(\cC)\bigr)
  \cup\{x\in\partial\ball{\frac{\tau}{2}}{z}\colon s\ip{x-z,\nu}\ge0\}\dott
 \end{equation}
}
\argument{
 \lref{boundary-parameters};
 \lref{boundary-domains};
}{
 that for all \(s\in\{-1,1\}\), \(x\in\overline{D_s}\) it holds that
 \begin{equation}\llabel{boundary-distance}
  \biggl|x-z+\frac{s\tau\nu}{2}\biggr|^2
  =\frac{\tau^2}{4}+\abs{x-z}^2+s\tau\ip{x-z,\nu}\ge \frac{\tau^2}{4}\dott
 \end{equation}
}
\argument{
 \lref{normalized-bounds};
 \lref{boundary-constants};
 the triangle inequality;
}{
 that for all \(j\in\mathbb N\), \(x\in\overline{\ball{\tau/2}{z}}\)
 it holds that
 \begin{equation}\llabel{boundary-uniform-bound}
  0\le \mathbf Q_j(x)\le\mathfrak C(1+\abs{x})^N\le\mathfrak B\dott
 \end{equation}
}
\argument{
 \lref{boundary-barrier};
 the fact that \((0,\infty)\ni t\mapsto t^{-p}\in\R\) is smooth;
 the chain rule;
}{
 that for all \(s\in\{-1,1\}\) it holds that
 \llabel{boundary-barrier-smoothness}
 \(\Phi_s\in C^\infty(\R^n\backslash\{z-s\tau\nu/2\},\R)\)\dott
}
\argument{
 \lref{boundary-barrier};
 \lref{boundary-barrier-smoothness};
 the chain rule;
}{
 that for all \(s\in\{-1,1\}\), \(x\in\R^n\backslash\{z-s\tau\nu/2\}\)
 it holds that
 \begin{equation}\llabel{boundary-barrier-gradient}
  \grad{\Phi_s}(x)
  =\mathcal A p\abs*{x-z+\frac{s\tau\nu}{2}}^{-p-2}\left(x-z+\frac{s\tau\nu}{2}\right)\dott
 \end{equation}
}
\argument{
 \lref{boundary-barrier-gradient};
 the product rule;
 the chain rule;
}{
 that for all \(s\in\{-1,1\}\), \(x\in\R^n\backslash\{z-s\tau\nu/2\}\)
 it holds that
 \begin{equation}\llabel{boundary-barrier-hessian}
  \Hess{\Phi_s}(x)
  =\mathcal A p\abs*{x-z+\frac{s\tau\nu}{2}}^{-p-2}
  \left(\mathbb I_n-
  \frac{(p+2)\left(x-z+\frac{s\tau\nu}{2}\right)\left(x-z+\frac{s\tau\nu}{2}\right)^{\top}}{\abs*{x-z+\frac{s\tau\nu}{2}}^2}\right)\dott
 \end{equation}
}
\argument{
 \lref{boundary-barrier-hessian};
 \lref{boundary-parameters};
 \lref{boundary-distance};
}{
 that for all \(s\in\{-1,1\}\), \(x\in\overline{D_s}\) it holds that
 \begin{equation}\llabel{boundary-strict-barrier}
  \PucciP(\Hess{\Phi_s}(x))
  =\mathcal A p\abs*{x-z+\frac{s\tau\nu}{2}}^{-p-2}
  \bigl(\Lambda(n-1)-\lambda(p+1)\bigr)<0\dott
 \end{equation}
}
\argument{
 \lref{normalized-zero};
 \lref{boundary-parameters};
 \lref{boundary-barrier};
 \lref{boundary-distance};
}{
 that for all \(j\in\mathbb N\), \(s\in\{-1,1\}\),
 \(x\in\overline{\ball{\tau/2}{z}}\cap\Span(\cC)\) it holds that
 \begin{equation}\llabel{boundary-flat-order}
  \mathbf Q_j(x)=0\le\Phi_s(x)\dott
 \end{equation}
}
\argument{
 \lref{boundary-constants};
 \lref{boundary-barrier};
 \lref{boundary-distance};
 \lref{boundary-uniform-bound};
}{
 that for all \(j\in\mathbb N\), \(s\in\{-1,1\}\),
 \(x\in\partial\ball{\tau/2}{z}\) with \(s\ip{x-z,\nu}\ge0\)
 it holds that
 \begin{equation}\llabel{boundary-curved-order}
  \abs*{x-z+\frac{s\tau\nu}{2}}\ge\frac{\tau}{\sqrt{2}}
  \qquad\text{and}\qquad
  \Phi_s(x)\ge\mathcal A\left(\frac{\tau}{2}\right)^{-p}(1-2^{-\frac{p}{2}})
  =\mathfrak B\ge \mathbf Q_j(x)\dott
 \end{equation}
}
\argument{
 \lref{boundary-domains};
 \lref{boundary-flat-order};
 \lref{boundary-curved-order};
}{
 that for all \(j\in\mathbb N\), \(s\in\{-1,1\}\),
 \(x\in\partial D_s\) it holds that
 \begin{equation}\llabel{boundary-order}
  \mathbf Q_j(x)\le\Phi_s(x)\dott
 \end{equation}
}
\argument{
 \lref{normalized-pucci};
 \lref{boundary-domains};
 \cref{cv:visc-transform} (applied for every \(j\in\mathbb N\),
 \(s\in\{-1,1\}\), with \(a\curvearrowleft1\),
 \(b\curvearrowleft1\), \(z\curvearrowleft0\),
 \(U\curvearrowleft\R^n\), \(V\curvearrowleft D_s\),
 \(u\curvearrowleft \mathbf Q_j\), \(v\curvearrowleft \mathbf Q_j|_{D_s}\),
 \(F\curvearrowleft(\R^n\times\R\times\Sn{n}
 \ni(x,t,X)\mapsto\PucciP(X)\in\R)\),
 \(\mathbf F\curvearrowleft(D_s\times\R\times\Sn{n}
 \ni(x,t,X)\mapsto\PucciP(X)\in\R)\)
 in the notation of \cref{cv:visc-transform});
}{
 that for all \(j\in\mathbb N\), \(s\in\{-1,1\}\) it holds that
 \(\mathbf Q_j|_{D_s}\) is a \viscsub{} of
 \begin{equation}\llabel{boundary-restricted-subsolution}
  \PucciP(\Hess{(\mathbf Q_j|_{D_s})})=0
 \end{equation}
 in \(D_s\)\dott
}
In the following we prove that for all \(j\in\mathbb N\), \(s\in\{-1,1\}\),
\(x\in\overline{D_s}\) it holds that
\begin{equation}\llabel{boundary-comparison}
 \mathbf Q_j(x)\le\Phi_s(x)\ifnocf.
\end{equation}
\cfload[.]
We prove \lref{boundary-comparison} by contradiction. In the following we thus assume that there exist 
\(j\in\mathbb N\), \(s\in\{-1,1\}\) which satisfy that
\(\sup_{x\in\overline{D_s}}(\mathbf Q_j(x)-\Phi_s(x))>0\) \cfload.
\startnewargseq
\argument{
 \lref{normalized-pucci};
 \lref{boundary-barrier};
 \lref{boundary-domains};
 \lref{boundary-distance};
 \lref{boundary-order};
 the assumption that
 \(\sup_{x\in\overline{D_s}}(\mathbf Q_j(x)-\Phi_s(x))>0\);
 the extreme value theorem;
}{
 that there exist \(\mathbf x\in D_s\), \(\mathfrak m\in(0,\infty)\)
 which satisfy for all \(x\in\overline{D_s}\) that
 \begin{equation}\llabel{boundary-positive-maximum}
  \mathbf Q_j(\mathbf x)-\Phi_s(\mathbf x)=\mathfrak m
  \ge \mathbf Q_j(x)-\Phi_s(x)\dott
 \end{equation}
}
\startnewargseq
\argument{
 \lref{boundary-strict-barrier};
 \lref{boundary-restricted-subsolution};
 \lref{boundary-positive-maximum};
 the fact that \((\Phi_s+\mathfrak m)|_{D_s}\in C^2(D_s,\R)\);
}{
 that
 \begin{equation}\llabel{boundary-contradiction}
  0\le\PucciP(\Hess{((\Phi_s+\mathfrak m)|_{D_s})}(\mathbf x))
  =\PucciP(\Hess{\Phi_s}(\mathbf x))<0\dott
 \end{equation}
}
This contradiction proves \lref{boundary-comparison}\dott
\startnewargseq
\argument{
 \lref{boundary-parameters};
 \lref{boundary-constants};
 \lref{boundary-barrier};
 \lref{boundary-distance};
 \lref{boundary-barrier-gradient};
}{
 that for all \(s\in\{-1,1\}\), \(x\in\overline{D_s}\) it holds that
 \begin{equation}\llabel{boundary-gradient-bound}
  \Phi_s(z)=0
  \qquad\text{and}\qquad
  \abs{\grad{\Phi_s}(x)}
  =\mathcal A p\abs*{x-z+\frac{s\tau\nu}{2}}^{-p-1}\le\mathfrak L\dott
 \end{equation}
}
\argument{
 \lref{boundary-domains};
 \lref{boundary-gradient-bound};
 the fact that for all \(s\in\{-1,1\}\), \(x\in\overline{D_s}\),
 \(t\in[0,1]\) it holds that \(z+t(x-z)\in\overline{D_s}\);
 the fundamental theorem of calculus;
 the Cauchy--Schwarz inequality;
}{
 that for all \(s\in\{-1,1\}\), \(x\in\overline{D_s}\) it holds that
 \begin{equation}\llabel{boundary-linear-barrier}
  \Phi_s(x)
  =\int_0^1\ip{\grad{\Phi_s}(z+t(x-z)),x-z}\,\mathrm{d}t
  \le\mathfrak L\abs{x-z}\dott
 \end{equation}
}
\argument{
 \lref{normalized-bounds};
 \lref{boundary-comparison};
 \lref{boundary-linear-barrier};
}{
 that for all \(j\in\mathbb N\), \(s\in\{-1,1\}\),
 \(x\in\overline{D_s}\) it holds that
 \begin{equation}\llabel{boundary-half-modulus}
  0\le\mathbf Q_j(x)\le\Phi_s(x)\le\mathfrak L\abs{x-z}\dott
 \end{equation}
}
\argument{
 \lref{boundary-domains};
}{
 that
 \begin{equation}\llabel{boundary-half-cover}
  \overline{\ball{\frac{\tau}{2}}{z}}
  =\overline{D_{-1}}\cup\overline{D_1}\dott
 \end{equation}
}
\argument{
 \lref{boundary-half-modulus};
 \lref{boundary-half-cover};
}{
 that for all \(j\in\mathbb N\), \(x\in\ball{\tau/2}{z}\) it holds that
 \begin{equation}\llabel{boundary-uniform-modulus}
  0\le \mathbf Q_j(x)\le\mathfrak L\abs{x-z}\dott
 \end{equation}
}
\argument{
 \lref{field-convergence};
 \lref{boundary-uniform-modulus};
}{
 that for all \(x\in\ball{\tau/2}{z}\backslash\cC\) it holds that
 \begin{equation}\llabel{boundary-limit-modulus}
  0\le Q(x)=\lim_{j\to\infty}\mathbf Q_{\eta(j)}(x)
  \le\mathfrak L\abs{x-z}\dott
 \end{equation}
}
\argument{
 \lref{boundary-limit-modulus};
 the fact that \(\cC\subseteq\Span(\cC)\);the fact that \(\dim \Span(\cC)<n\);
}{
 that for all \(r\in(0,\tau/2)\) it holds that
 \begin{equation}\llabel{boundary-trace-bound}
  0\le\sup_{x\in\ball{r}{z}\backslash\cC}Q(x)\le\mathfrak L r\dott
 \end{equation}
}
\argument{
 \lref{boundary-trace-bound};
}{
 that
 \begin{equation}\llabel{boundary-trace}
  \limsup_{r\searrow0}\sup_{x\in\ball{r}{z}\backslash\cC}Q(x)=0\dott
 \end{equation}
}
\argument{
 \lref{boundary-trace};
 the fact that \(z\) and \(\tau\) were arbitrary;
}{
 \lref{item-trace}\dott
}
\end{aproof}

\subsection{Positive harmonic functions outside a convex cone}\label{cl:cone}

In this subsection we show, under a growth condition and a boundary condition on the cone,
that, outside a pointed convex cone with empty interior, every solution of a linear equation
with constant coefficients which is dominated by a positive solution $u$ is a constant multiple
of $u$ (see \cref{cl:positive-cone} below). If the cone spans a hyperplane, we rely for this on a result of Ancona \cite[Theorem~1.1]{AnconaCones} on the uniqueness of
positive harmonic functions outside a cone which vanish on the cone.
Positive directional derivatives outside convex cones are also compared, by means of a
boundary Harnack inequality, in the analysis of the fully nonlinear thin obstacle problem
(cf.\ \cite{ROS}).

\begin{samepage}
In the next \cref{cl:def-polar} we recall the concept of polar sets (cf.\
\cite[pp.~131 and~193]{HKM}).
\begin{athm}{definition}{cl:def-polar}[Polar sets]
\cfconsiderloaded{cl:def-polar}
Let \(n\in\mathbb N\backslash\{1\}\) and let \(E\subseteq\R^n\) \cfload.
Then we say that \(E\) is \polar{} in \(\R^n\) if and only if there exist
an open \(V\subseteq\R^n\) with \(E\subseteq V\) and a superharmonic
\(v\colon V\to(-\infty,\infty]\) with
\((\forall\,x\in E\colon v(x)=\infty)\) such that for every connected
component \(W\) of \(V\) there exists \(y\in W\) such that
\begin{equation}\llabel{finite-in-component}
 v(y)<\infty\ifnocf.
\end{equation}
\cfout[.]
\end{athm}
\end{samepage}

\begin{athm}{lemma}{cl:positive-cone}
Let \(n\in\mathbb N\backslash\{1\}\), let \(\mathcal C\subseteq\R^n\) be a
closed convex cone,
assume \(\mathcal C\ne\{0\}\), \(\mathcal C\cap(-\mathcal C)=\{0\}\), and
\(\dim\Span(\mathcal C)\le n-1\), let \(B\in\Sn{n}\) satisfy \(B\matgt0\),
let \(u,W\in C(\R^n\backslash\mathcal C,\R)\), assume for all \(f\in\{u,W\}\) that
\(f\) is a \viscsol{} of \(\tr(B\Hess{f})=0\) in \(\R^n\backslash\mathcal C\),
let \(\rho\in(0,\infty)\) satisfy for all \(x\in \R^n\backslash\mathcal C\) that
\begin{equation}\label{cl:cone-polynomial}
 0<u(x)\le\rho(1+\abs{x})^\rho
 \qquad\text{and}\qquad \abs{W(x)}\le \rho u(x),
\end{equation}
and assume for all \(z\in \mathcal C\), \(\delta\in(0,\infty)\) with
\(\dim\Span(\mathcal C)=n-1\) and \(\ball{\delta}{z}\cap \Span(\mathcal C)\subseteq \mathcal C\) that
\begin{equation}\llabel{trace}
 \limsup_{r\searrow0}\sup_{x\in\ball{r}{z}\backslash \mathcal C}u(x)=0\ifnocf.
\end{equation}
\cfload[.]
Then
\begin{enumerate}[label=(\roman*)]
 \item\llabel{item-proportional} there exists \(c\in\R\) such that
 for all \(x\in \R^n\backslash\mathcal C\) it holds that \(W(x)=cu(x)\),
 \item\llabel{item-constant} if \(\dim\Span(\mathcal C)\le n-2\), then for all
 \(x,y\in \R^n\backslash\mathcal C\) it holds that \(u(x)=u(y)\), and
 \item\llabel{item-homogeneous} if \(\dim\Span(\mathcal C)=n-1\), then there exists
 \(\alpha\in[0,\infty)\) such that for all \(t\in(0,\infty)\), \(x\in \R^n\backslash\mathcal C\)
 it holds that \((\alpha-\tfrac12)\one_{\{2\}}(n)=0\) and
 \(u(tx)=t^\alpha u(x)\)\ifnocf.
\end{enumerate}
\cfout[.]
\end{athm}

\begin{aproof}
\argument{
 the assumption that \(B\in\Sn{n}\) and \(B\matgt0\);
 the spectral theorem for real symmetric matrices;
}{
 that there exists an invertible \(T\in\R^{n\times n}\) which satisfies that
 \begin{equation}\llabel{linear-change}
  B=TT^{\top}\dott
 \end{equation}
}
\startnewargseq
\argument{
 the assumption that \(\mathcal C\) is closed;
 the assumption that \(\dim\Span(\mathcal C)\le n-1\);
}{
 that \(\R^n\backslash\mathcal C\) is open and that
 \begin{equation}\llabel{domain}
  \overline{\R^n\backslash\mathcal C}=\R^n\dott
 \end{equation}
}
In our proof of items~\labelcref{\loc.item-proportional},
\labelcref{\loc.item-constant}, and~\labelcref{\loc.item-homogeneous}
we distinguish between the case \(\dim\Span(\mathcal C)\le n-2\) and the case
\(\dim\Span(\mathcal C)=n-1\).
We first prove items~\labelcref{\loc.item-proportional},
\labelcref{\loc.item-constant}, and~\labelcref{\loc.item-homogeneous} in the case
\begin{equation}\llabel{case-higher-codimension}
 \dim\Span(\mathcal C)\le n-2\ifnocf.
\end{equation}
\cfload[.]
\startnewargseq
\argument{
 \lref{case-higher-codimension};
}{
 \lref{item-homogeneous}\dott
}
\startnewargseq
\argument{
 \eqref{cl:cone-polynomial};
}{
 that for all \(j\in\mathbb N\) it holds that
 \begin{equation}\llabel{bounded-across}
  \sup_{x\in\ball{j}{0}\backslash \mathcal C}
  \max\{u(x),\abs{W(x)}\}
  \le\rho\max\{1,\rho\}(1+j)^\rho<\infty\dott
 \end{equation}
}
\argument{
 \lref{bounded-across};
 \cref{cv:visc-transform} (applied for every \(j\in\mathbb N\),
 \(f\in\{u,W\}\) with \(a\curvearrowleft1\), \(b\curvearrowleft1\),
 \(z\curvearrowleft0\), \(U\curvearrowleft\R^n\backslash\mathcal C\),
 \(V\curvearrowleft\ball{j}{0}\backslash \mathcal C\),
 \(u\curvearrowleft f\),
 \(v\curvearrowleft f|_{\ball{j}{0}\backslash \mathcal C}\),
 \(F\curvearrowleft((\R^n\backslash\mathcal C)\times\R\times\Sn{n}\ni(x,s,M)
 \mapsto\tr(BM)\in\R)\),
 \(\mathbf F\curvearrowleft((\ball{j}{0}\backslash \mathcal C)\times\R\times\Sn{n}
 \ni(x,s,M)\mapsto\tr(BM)\in\R)\)
 in the notation of \cref{cv:visc-transform});
 the assumption that for all \(f\in\{u,W\}\) it holds that
 \(f\) is a \viscsol{} of \(\tr(B\Hess{f})=0\) in \(\R^n\backslash\mathcal C\);
}{
 that for all \(j\in\mathbb N\), \(f\in\{u,W\}\) it holds that
 \(f|_{\ball{j}{0}\backslash \mathcal C}\) is bounded and that
 \(f|_{\ball{j}{0}\backslash \mathcal C}\) is a \viscsol{} of
 \begin{equation}\llabel{restricted-equations}
  \tr(B\Hess{(f|_{\ball{j}{0}\backslash \mathcal C})})=0
 \end{equation}
 in \(\ball{j}{0}\backslash \mathcal C\)\dott
}
\argument{
 \lref{case-higher-codimension};
 \lref{restricted-equations};
 \cref{geo:capacity} (applied for every \(j\in\mathbb N\) with
 \(a\curvearrowleft j\), \(L\curvearrowleft \Span(\mathcal C)\),
 \(D\curvearrowleft\mathcal C\),
 \(h\curvearrowleft u|_{\ball{j}{0}\backslash \mathcal C}\)
 in the notation of \cref{geo:capacity});
}{
 that for all \(j\in\mathbb N\) there exists
 \(\mathbf q_j\in C^\infty(\ball{j}{0},\R)\) which satisfies for all
 \(x\in\ball{j}{0}\) that
 \begin{equation}\llabel{Q-extension}
  \mathbf q_j|_{\ball{j}{0}\backslash \mathcal C}
  =u|_{\ball{j}{0}\backslash \mathcal C}
  \qquad\text{and}\qquad
  \tr(B\Hess{\mathbf q_j}(x))=0\dott
 \end{equation}
}
\startnewargseq
\argument{
 \lref{case-higher-codimension};
 \lref{restricted-equations};
 \cref{geo:capacity} (applied for every \(j\in\mathbb N\) with
 \(a\curvearrowleft j\), \(L\curvearrowleft \Span(\mathcal C)\),
 \(D\curvearrowleft\mathcal C\),
 \(h\curvearrowleft W|_{\ball{j}{0}\backslash \mathcal C}\)
 in the notation of \cref{geo:capacity});
}{
 that for every \(j\in\mathbb N\) there exists
 \(\mathbf w_j\in C^\infty(\ball{j}{0},\R)\) which satisfies for all
 \(x\in\ball{j}{0}\) that
 \begin{equation}\llabel{W-extension}
  \mathbf w_j|_{\ball{j}{0}\backslash \mathcal C}
  =W|_{\ball{j}{0}\backslash \mathcal C}
  \qquad\text{and}\qquad
  \tr(B\Hess{\mathbf w_j}(x))=0\dott
 \end{equation}
}
\startnewargseq
\argument{
 \lref{domain};
 \lref{Q-extension};
 \lref{W-extension};
}{
 that for all \(j,k\in\mathbb N\) with \(j\le k\) it holds that
 \begin{equation}\llabel{compatible-extensions}
  \mathbf q_k|_{\ball{j}{0}}=\mathbf q_j
  \qquad\text{and}\qquad
  \mathbf w_k|_{\ball{j}{0}}=\mathbf w_j\dott
 \end{equation}
}
\argument{
 \lref{compatible-extensions};
 the fact that \(\midcup_{j\in\mathbb N}\ball{j}{0}=\R^n\);
}{
 that there exist \(Q\colon\R^n\to\R\) and
 \(\mathbb W\colon\R^n\to\R\)
 which satisfy for all \(j\in\mathbb N\) that
 \begin{equation}\llabel{global-restrictions}
  Q|_{\ball{j}{0}}=\mathbf q_j
  \qquad\text{and}\qquad
  \mathbb W|_{\ball{j}{0}}=\mathbf w_j\dott
 \end{equation}
}
\startnewargseq
\argument{
 \lref{Q-extension};
 \lref{W-extension};
 \lref{global-restrictions};
}{
 that \(Q,\mathbb W\in C^\infty(\R^n,\R)\) and that for all
 \(x\in\R^n\) it holds that
 \begin{equation}\llabel{global-extensions}
  Q|_{\R^n\backslash\mathcal C}=u,\qquad \mathbb W|_{\R^n\backslash\mathcal C}=W,
  \qquad\text{and}\qquad
  \tr(B\Hess{Q}(x))
  =\tr(B\Hess{\mathbb W}(x))=0\dott
 \end{equation}
}
\argument{
 \eqref{cl:cone-polynomial};
 \lref{domain};
 \lref{global-extensions};
}{
 that for all \(x\in\R^n\) it holds that
 \begin{equation}\llabel{extension-bounds}
  0\le Q(x)\le\rho(1+\abs{x})^\rho
  \qquad\text{and}\qquad
  \abs{\mathbb W(x)}\le \rho Q(x)\dott
 \end{equation}
}
In the following let \(h_1\colon\R^n\to\R\) and let
\(h_2\colon\R^n\to\R\) satisfy for all
\(x\in\R^n\) that
\begin{equation}\llabel{nonnegative-transforms}
 h_1(x)=Q(Tx)
 \qquad\text{and}\qquad
 h_2(x)=\rho Q(Tx)+\mathbb W(Tx)\ifnocf.
\end{equation}
\cfload[.]
\startnewargseq
\argument{
 \lref{linear-change};
 \lref{global-extensions};
 \lref{nonnegative-transforms};
}{
 that \(h_1,h_2\in C^\infty(\R^n,\R)\) and that for all
 \(i\in\{1,2\}\), \(x\in\R^n\) it holds that
 \begin{equation}\llabel{harmonic-transforms}
  \tr(\Hess{h_i}(x))=0\dott
 \end{equation}
}
\argument{
 \lref{extension-bounds};
 \lref{nonnegative-transforms};
}{
 that for all \(i\in\{1,2\}\), \(x\in\R^n\) it holds that
 \begin{equation}\llabel{transform-signs}
  h_i(x)\ge0\dott
 \end{equation}
}
\argument{
 \lref{harmonic-transforms};
 \cite[Theorem~1.6]{ABR};
}{
 that for all \(i\in\{1,2\}\), \(x\in\R^n\), \(r\in(0,\infty)\)
 it holds that
 \begin{equation}\llabel{mean-value}
  \int_{\ball{r}{x}}h_i(y)\,\mathrm{d}y
  =r^n h_i(x)\int_{\ball{1}{0}}1\,\mathrm{d}y\dott
 \end{equation}
}
\argument{
 \lref{transform-signs};
 the fact that for all \(x,y\in\R^n\), \(r\in(\abs{x-y},\infty)\)
 it holds that \(\ball{r-\abs{x-y}}{y}\subseteq\ball{r}{x}\);
}{
 that for all \(i\in\{1,2\}\), \(x,y\in\R^n\),
 \(r\in(\abs{x-y},\infty)\) it holds that
 \begin{equation}\llabel{mean-integral-comparison}
  \int_{\ball{r-\abs{x-y}}{y}}h_i(z)\,\mathrm{d}z
  \le\int_{\ball{r}{x}}h_i(z)\,\mathrm{d}z\dott
 \end{equation}
}
\argument{
 \lref{mean-value};
 \lref{mean-integral-comparison};
}{
 that for all \(i\in\{1,2\}\), \(x,y\in\R^n\),
 \(r\in(\abs{x-y},\infty)\) it holds that
 \begin{equation}\llabel{mean-comparison}
  h_i(x)\ge\biggl(1-\frac{\abs{x-y}}{r}\biggr)^n h_i(y)\dott
 \end{equation}
}
\argument{
 \lref{mean-comparison};
 the fact that for all \(x,y\in\R^n\) it holds that
 \(\lim_{r\to\infty}(1-\abs{x-y}/r)^n=1\);
}{
 that for all \(i\in\{1,2\}\), \(x,y\in\R^n\) it holds that
 \begin{equation}\llabel{constant-transforms}
  h_i(x)=h_i(y)\dott
 \end{equation}
}
\argument{
 \lref{nonnegative-transforms};
 \lref{constant-transforms};
 the fact that \(T\) is invertible;
}{
 that for all \(x,y\in\R^n\) it holds that
 \begin{equation}\llabel{global-constant-values}
  Q(x)=Q(y)
  \qquad\text{and}\qquad
  \mathbb W(x)=\mathbb W(y)\dott
 \end{equation}
}
\argument{
 \lref{global-extensions};
 \lref{global-constant-values};
}{
 that for all \(x,y\in \R^n\backslash\mathcal C\) it holds that
 \begin{equation}\llabel{constant-functions}
  u(x)=u(y)\qquad\text{and}\qquad W(x)=W(y)\dott
 \end{equation}
}
\argument{
 \eqref{cl:cone-polynomial};
 \lref{domain};
 \lref{constant-functions};
}{
 \lref{item-proportional,item-constant}\dott
}
This completes our proof of items~\labelcref{\loc.item-proportional},
\labelcref{\loc.item-constant}, and~\labelcref{\loc.item-homogeneous}
in the case \(\dim\Span(\mathcal C)\le n-2\).

We now prove items~\labelcref{\loc.item-proportional},
\labelcref{\loc.item-constant}, and~\labelcref{\loc.item-homogeneous} in the case
\begin{equation}\llabel{case-hyperplane}
 \dim\Span(\mathcal C)=n-1\ifnocf.
\end{equation}
\cfload[.]
\startnewargseq
\argument{
 \lref{case-hyperplane};
}{
 \lref{item-constant}\dott
}
\startnewargseq
In the following for every \(f\in\{u,W\}\), \(x\in \R^n\backslash\mathcal C\), \(r\in(0,\infty)\) with
\(\overline{\ball{r}{x}}\subseteq \R^n\backslash\mathcal C\) let
\(\psi_{f,x,r}\in C(\ball{1}{0},\R)\) satisfy for all
\(y\in\ball{1}{0}\) that
\begin{equation}\llabel{local-rescalings}
 \psi_{f,x,r}(y)=r^{-2}f(x+ry)\ifnocf.
\end{equation}
\cfload[.]
\startnewargseq
\argument{
 \eqref{cl:cone-polynomial};
 \lref{local-rescalings};
}{
 that for all \(f\in\{u,W\}\), \(x\in \R^n\backslash\mathcal C\), \(r\in(0,\infty)\) with
 \(\overline{\ball{r}{x}}\subseteq \R^n\backslash\mathcal C\) it holds that
 \begin{equation}\llabel{local-bounds}
  \sup_{y\in\ball{1}{0}}\abs{\psi_{f,x,r}(y)}
  \le r^{-2}\rho\max\{1,\rho\}(1+\abs{x}+r)^\rho<\infty\dott
 \end{equation}
}
\argument{
 \lref{local-rescalings};
 \cref{cv:visc-transform} (applied for every \(f\in\{u,W\}\),
 \(x\in \R^n\backslash\mathcal C\), \(r\in(0,\infty)\) with
 \(\overline{\ball{r}{x}}\subseteq\R^n\backslash\mathcal C\), with
 \(a\curvearrowleft r^{-2}\), \(b\curvearrowleft r\),
 \(z\curvearrowleft x\), \(U\curvearrowleft\R^n\backslash\mathcal C\),
 \(V\curvearrowleft\ball{1}{0}\),
 \(u\curvearrowleft f\), \(v\curvearrowleft\psi_{f,x,r}\),
 \(F\curvearrowleft((\R^n\backslash\mathcal C)\times\R\times\Sn{n}\ni(y,s,M)
 \mapsto\tr(BM)\in\R)\),
 \(\mathbf F\curvearrowleft(\ball{1}{0}\times\R\times\Sn{n}
 \ni(y,s,M)\mapsto\tr(BM)\in\R)\)
 in the notation of \cref{cv:visc-transform});
 the assumption that for all \(f\in\{u,W\}\) it holds that
 \(f\) is a \viscsol{} of \(\tr(B\Hess{f})=0\) in \(\R^n\backslash\mathcal C\);
}{
 that for all \(f\in\{u,W\}\), \(x\in \R^n\backslash\mathcal C\), \(r\in(0,\infty)\) with
 \(\overline{\ball{r}{x}}\subseteq \R^n\backslash\mathcal C\) it holds that
 \(\psi_{f,x,r}\) is a \viscsol{} of
 \begin{equation}\llabel{local-equations}
  \tr(B\Hess{\psi_{f,x,r}})=0
 \end{equation}
 in \(\ball{1}{0}\)\dott
}
\argument{
 \lref{local-bounds};
 \lref{local-equations};
 \cref{geo:capacity} (applied for every \(f\in\{u,W\}\),
 \(x\in \R^n\backslash\mathcal C\), \(r\in(0,\infty)\) with
 \(\overline{\ball{r}{x}}\subseteq \R^n\backslash\mathcal C\), with
 \(a\curvearrowleft1\), \(L\curvearrowleft\{0\}\),
 \(D\curvearrowleft\emptyset\), \(h\curvearrowleft\psi_{f,x,r}\)
 in the notation of \cref{geo:capacity});
}{
 that for all \(f\in\{u,W\}\), \(x\in \R^n\backslash\mathcal C\), \(r\in(0,\infty)\),
 \(y\in\ball{1}{0}\) with \(\overline{\ball{r}{x}}\subseteq \R^n\backslash\mathcal C\)
 it holds that
 \begin{equation}\llabel{smooth-rescalings}
  \psi_{f,x,r}\in C^\infty(\ball{1}{0},\R)
  \qquad\text{and}\qquad
  \tr(B\Hess{\psi_{f,x,r}}(y))=0\dott
 \end{equation}
}
\argument{
 \lref{domain};
 \lref{local-rescalings};
 \lref{smooth-rescalings};
}{
 that for all \(f\in\{u,W\}\), \(x\in \R^n\backslash\mathcal C\) it holds that
 \begin{equation}\llabel{classical-equations}
  f\in C^\infty(\R^n\backslash\mathcal C,\R)\qquad\text{and}\qquad
  \tr(B\Hess{f}(x))=0\dott
 \end{equation}
}
In the following let \(\mathbf D\subseteq\R^n\) and
\(\mathbf V\subseteq\R^n\) satisfy
\begin{equation}\llabel{transformed-sets}
 \mathbf D=\{y\in\R^n\colon Ty\in \mathcal C\}
 \qquad\text{and}\qquad
 \mathbf V=\{y\in\R^n\colon Ty\in \Span(\mathcal C)\}
\end{equation}
and let \(\mathbf Q\colon\R^n\backslash\mathbf D\to\R\) and
\(\mathbf W\colon\R^n\backslash\mathbf D\to\R\) satisfy for all
\(y\in\R^n\backslash\mathbf D\) that
\begin{equation}\llabel{transformed-functions}
 \mathbf Q(y)=u(Ty)\qquad\text{and}\qquad \mathbf W(y)=W(Ty)\ifnocf.
\end{equation}
\cfload[.]
\startnewargseq
\argument{
 \lref{transformed-sets};
 the fact that \(T\) is invertible;
 the assumption that \(\dim\Span(\mathcal C)=n-1\);
}{
 that there exist \(J\in\R^{n\times(n-1)}\), \(\nu\in\R^n\),
 \(\mathbf M\in[1,\infty)\) which satisfy for all \(x\in\R^n\) that
 \begin{equation}\llabel{normal-coordinates}
  J^{\top}J=\mathbb I_{n-1},\qquad J^{\top}\nu=0,\qquad
  \abs{\nu}=1,\qquad
  \mathbf V=J(\R^{n-1}),
 \end{equation}
 \begin{equation}\llabel{linear-distortion}
  \abs{Tx}\le\mathbf M\abs{x},
  \qquad\text{and}\qquad
  \abs{T^{-1}x}\le\mathbf M\abs{x}\dott
 \end{equation}
}
\startnewargseq
\argument{
 \lref{transformed-sets};
 the fact that \(T\) is an invertible linear map;
 the assumptions that \(\mathcal C\) is a closed convex cone;
 the fact that \(\mathcal C\ne\{0\}\), \(\mathcal C\cap(-\mathcal C)=\{0\}\), and \(\dim\Span(\mathcal C)=n-1\);
}{
 that \(\mathbf D\) is a closed convex cone,
 that \(\R^n\backslash\mathbf D\) is an open cone, and that
 \begin{equation}\llabel{transformed-geometry}
  \mathbf D\ne\{0\},\quad \mathbf D\cap(-\mathbf D)=\{0\},\quad
  \Span(\mathbf D)=\mathbf V,\quad \dim\mathbf V=n-1,
  \quad\text{and}\quad \mathbf V\backslash\mathbf D\ne\emptyset\dott
 \end{equation}
}
\argument{
 \lref{normal-coordinates};
 \lref{transformed-geometry};
}{
 that for all \(z\in\mathbf V\backslash\mathbf D\) there exists
 \(\varepsilon\in(0,\infty)\) such that for all \(s\in\{-1,1\}\)
 it holds that
 \begin{equation}\llabel{connecting-balls}
  \ball{\varepsilon}{z}\subseteq\R^n\backslash\mathbf D
  \qquad\text{and}\qquad
  \ball{\varepsilon}{z}\cap\{x\in\R^n\colon s\ip{x,\nu}>0\}
  \ne\emptyset\dott
 \end{equation}
}
\argument{
 \lref{transformed-geometry};
 \lref{connecting-balls};
 the fact that for all \(s\in\{-1,1\}\) it holds that
 \(\{x\in\R^n\colon s\ip{x,\nu}>0\}\) is connected;
}{
 that \(\R^n\backslash\mathbf D\) is connected and that
 \begin{equation}\llabel{connected-complement}
  \partial(\R^n\backslash\mathbf D)=\mathbf D\dott
 \end{equation}
}
\argument{
 \lref{classical-equations};
 \lref{transformed-functions};
 the chain rule;
}{
 that \(\mathbf Q,\mathbf W\in C^\infty(\R^n\backslash\mathbf D,\R)\) and that for all
 \(y\in\R^n\backslash\mathbf D\) it holds that
 \begin{equation}\llabel{transformed-hessians}
  \Hess{\mathbf Q}(y)=T^{\top}\Hess{u}(Ty)T
  \qquad\text{and}\qquad
  \Hess{\mathbf W}(y)=T^{\top}\Hess{W}(Ty)T\dott
 \end{equation}
}
\argument{
 \lref{linear-change};
 \lref{classical-equations};
 \lref{transformed-hessians};
}{
 that \(\mathbf Q,\mathbf W\in C^2(\R^n\backslash\mathbf D,\R)\) and that for all
 \(y\in\R^n\backslash\mathbf D\) it holds that
 \begin{equation}\llabel{harmonic-profile}
  \tr(\Hess{\mathbf Q}(y))
  =\tr(T^{\top}\Hess{u}(Ty)T)
  =\tr(B\Hess{u}(Ty))=0
 \end{equation}
 and
 \begin{equation}\llabel{harmonic-companion}
  \tr(\Hess{\mathbf W}(y))
  =\tr(T^{\top}\Hess{W}(Ty)T)
  =\tr(B\Hess{W}(Ty))=0\dott
 \end{equation}
}
\argument{
 \eqref{cl:cone-polynomial};
 \lref{transformed-functions};
 \lref{linear-distortion};
}{
 that for all \(y\in\R^n\backslash\mathbf D\) it holds that
 \begin{equation}\llabel{harmonic-bounds}
  0<\mathbf Q(y)\le\rho\mathbf M^\rho(1+\abs{y})^\rho
  \qquad\text{and}\qquad \abs{\mathbf W(y)}\le \rho\mathbf Q(y)\dott
 \end{equation}
}
In the following let \(E\subseteq\R^n\) satisfy
\begin{equation}\llabel{edge}
 E=\mathbf D\backslash
 \{z\in\mathbf D\colon
 (\exists\,\varepsilon\in(0,\infty)\colon
 \ball{\varepsilon}{z}\cap\mathbf V\subseteq\mathbf D)\}\ifnocf.
\end{equation}
\cfload[.]
\startnewargseq
\argument{
 \lref{transformed-geometry};
 \cite[Lemma~1 in Section~13.4.2]{MakarovPodkorytov};
}{
 that there exists \(\mathcal L\colon\mathbf V\to\mathbf D\) which satisfies
 for all \(x\in\mathbf V\) that
 \begin{equation}\llabel{edge-projection}
  \abs{x-\mathcal L(x)}=\inf_{y\in\mathbf D}\abs{x-y}\dott
 \end{equation}
}
\startnewargseq
\argument{
 \lref{normal-coordinates};
 \lref{edge-projection};
 \cite[Lemma~2 in Section~13.4.2]{MakarovPodkorytov};
}{
 that for all \(x,y\in\R^{n-1}\) it holds that
 \begin{equation}\llabel{edge-projection-lipschitz}
  \abs{\mathcal L(Jx)-\mathcal L(Jy)}\le\abs{J(x-y)}=\abs{x-y}\dott
 \end{equation}
}
\argument{
 \lref{normal-coordinates};
 \lref{transformed-geometry};
 \lref{edge};
}{
 that \(E\) is closed, that \(J^{\top}\mathbf D\) is closed and convex, and that
 \begin{equation}\llabel{edge-in-coordinates}
  J^{\top}E=\partial(J^{\top}\mathbf D)\dott
 \end{equation}
}
\argument{
 \lref{edge-in-coordinates};
 \cite[Corollary~1 in Section~13.4.1]{MakarovPodkorytov}
 (applied for every \(z\in E\) with
 \(m\curvearrowleft n-1\), \(A\curvearrowleft J^{\top}\mathbf D\),
 \(p\curvearrowleft J^{\top}z\) in the notation of
 \cite[Corollary~1 in Section~13.4.1]{MakarovPodkorytov});
}{
 that for all \(z\in E\) there exists \(\eta\in\R^{n-1}\) such that
 for all \(x\in\mathbf D\) it holds that
 \begin{equation}\llabel{edge-coordinate-normal}
  \abs{\eta}=1\qquad\text{and}\qquad
  \ip{\eta,J^{\top}(x-z)}\le0\dott
 \end{equation}
}
\argument{
 \lref{normal-coordinates};
 \lref{edge-coordinate-normal};
 the fact that for all \(\eta\in\R^{n-1}\), \(x,z\in\R^n\) it holds that
 \(\ip{J\eta,x-z}=\ip{\eta,J^{\top}(x-z)}\);
}{
 that for all \(z\in E\) there exists
 \(\xi\in\mathbf V\) such that for all \(x\in\mathbf D\),
 \(t\in[0,\infty)\) it holds that
 \begin{equation}\llabel{edge-normal-ray}
  \abs{\xi}=1,\qquad \ip{\xi,x-z}\le0,
  \qquad\text{and}\qquad
  \abs{z+t\xi-x}^2\ge t^2=\abs{z+t\xi-z}^2\dott
 \end{equation}
}
\argument{
 \lref{normal-coordinates};
 \lref{edge-projection};
 \lref{edge-normal-ray};
}{
 that for all \(r\in(0,\infty)\), \(z\in E\cap\overline{\ball{r}{0}}\)
 there exists \(y=(y_1,\dots,y_{n-1})\in[-2r,2r]^{n-1}\) such that
 \begin{equation}\llabel{edge-cube-projection}
  \max_{i\in\{1,\dots,n-1\}}\abs{y_i}=2r
  \qquad\text{and}\qquad \mathcal L(Jy)=z\dott
 \end{equation}
}
\argument{
 \lref{edge-projection-lipschitz};
 \lref{edge-cube-projection};
 the fact that for all \(r\in(0,\infty)\), \(k\in\mathbb N\) there exist
 a finite nonempty \(I\subseteq\mathbb N\) and
 \(z^i\in[-2r,2r]^{n-1}\), \(i\in I\), such that for all
 \(y=(y_1,\dots,y_{n-1})\in[-2r,2r]^{n-1}\) with
 \(\max_{j\in\{1,\dots,n-1\}}\abs{y_j}=2r\) it holds that
 \begin{equation}\llabel{edge-cube-boundary-coverings}
  \#I\le2(n-1)k^{n-2}
  \qquad\text{and}\qquad
  \min_{i\in I}\abs{y-z^i}
  \le\frac{2r\sqrt{n-2}}{k}<\frac{2r\sqrt{n-1}}{k}
 \end{equation};
}{
 that for all \(r\in(0,\infty)\), \(k\in\mathbb N\) there exist
 a finite \(I\subseteq\mathbb N\) and
 \(x^i\in\mathbf D\), \(i\in I\), such that
 \begin{equation}\llabel{edge-cube-coverings}
  E\cap\overline{\ball{r}{0}}
  \subseteq\midcup_{i\in I}\ball{\frac{2r\sqrt{n-1}}{k}}{x^i}
  \qquad\text{and}\qquad \#I\le2(n-1)k^{n-2}\dott
 \end{equation}
}
\argument{
 \lref{edge-cube-coverings};
 the fact that for all \(r,\delta\in(0,\infty)\) there exists
 \(k\in\mathbb N\) such that \(2r\sqrt{n-1}/k\le\delta\);
 the fact that for all \(r\in(0,\infty)\), \(k\in\mathbb N\)
 it holds that
 \(2(n-1)k^{n-2}(2r\sqrt{n-1}/k)^{n-2}
 =2(n-1)(2r\sqrt{n-1})^{n-2}\);
}{
 that for all \(r\in(0,\infty)\) there exists
 \(\mathfrak C\in(0,\infty)\) such that for all
 \(\delta\in(0,\infty)\) there exist \(I\subseteq\mathbb N\),
 \(x^i\in\R^n\), \(\mathbf r_i\in(0,\delta]\), \(i\in I\), such that
 \begin{equation}\llabel{edge-coverings}
  E\cap\overline{\ball{r}{0}}\subseteq\midcup_{i\in I}\ball{\mathbf r_i}{x^i}
  \qquad\text{and}\qquad
  \sum_{i\in I}(\mathbf r_i)^{n-2}\le\mathfrak C\dott
 \end{equation}
}
In the following let \(h\colon[0,1)\to[0,\infty)\) satisfy \(h(0)=0\) and
satisfy for all \(t\in(0,1)\) that
\begin{equation}\llabel{edge-gauge}
 h(t)=
 \begin{cases}
  t^{n-2}&\colon n>2\\
  (\log(1/t))^{-1}&\colon n=2
 \end{cases}
\end{equation}
and for every \(A\subseteq\R^n\) let \(\mathbb{H}(A)\in[0,\infty]\) satisfy
\begin{equation}\llabel{edge-hausdorff-formula}
 \mathbb{H}(A)=
 \sup_{\delta\in(0,1)}
 \inf_{\substack{I\subseteq\mathbb N,\ (x^i,r_i)_{i\in I}\in(\R^n\times(0,\delta/2])^I\\
                 A\subseteq\midcup_{i\in I}\ball{r_i}{x^i}}}
 \sum_{i\in I}h(2r_i)\ifnocf.
\end{equation}
\cfload[.]
\startnewargseq
\argument{
 \lref{edge-coverings};
 \lref{edge-gauge};
 the fact that for all \(t\in(0,1/8]\) it holds that \(h(2t)\le(2t)^{n-2}\);
}{
 that for all \(m\in\mathbb N\) it holds that
 \begin{equation}\llabel{edge-hausdorff-measure}
  \mathbb{H}(E\cap\overline{\ball{m}{0}})<\infty\dott
 \end{equation}
}
\argument{
 \lref{edge-in-coordinates};
 \lref{edge-gauge};
 \lref{edge-hausdorff-measure};
 \cite[Theorem~2.27]{HKM} (applied for every \(m\in\mathbb N\) with
 \(p\curvearrowleft2\), \(E\curvearrowleft E\cap\overline{\ball{m}{0}}\)
 in the notation of \cite[Theorem~2.27]{HKM});
}{
 that for all \(m\in\mathbb N\) it holds that
 \begin{equation}\llabel{edge-piece-capacity}
  \inf_{\substack{\varphi\in\Ccinfty{\ball{2m}{0}}{\R}\\
                  \forall\,x\in E\cap\overline{\ball{m}{0}}\colon\varphi(x)\ge1}}
  \int_{\ball{2m}{0}}\abs{\grad{\varphi}(x)}^2\,\mathrm{d}x=0\dott
 \end{equation}
}
\argument{
 \lref{edge-in-coordinates};
 \lref{edge-piece-capacity};
 \cite[Lemma~2.9]{HKM} (applied for every \(m\in\mathbb N\) with
 \(p\curvearrowleft2\), \(E\curvearrowleft E\cap\overline{\ball{m}{0}}\),
 \(\Omega\curvearrowleft\ball{2m}{0}\) in the notation of \cite[Lemma~2.9]{HKM});
}{
 that for every \(m\in\mathbb N\), every open \(U\subseteq\R^n\), and every
 \(\varepsilon\in(0,\infty)\) there exists an open \(G\subseteq U\) with
 \(E\cap\overline{\ball{m}{0}}\cap U\subseteq G\) such that for every compact
 \(K\subseteq G\) there exists \(\varphi\in\Ccinfty{U}{\R}\) such that
 \begin{equation}\llabel{edge-piece-open-tests}
  (\forall\,x\in K\colon\varphi(x)\ge1)
  \qquad\text{and}\qquad
  \int_U\abs{\grad{\varphi}(x)}^2\,\mathrm{d}x<\varepsilon\dott
 \end{equation}
}
\argument{
 \lref{edge-piece-open-tests};
 the fact that \(E=\midcup_{m\in\mathbb N}(E\cap\overline{\ball{m}{0}})\);
 \cite[Lemma~2.8]{HKM};
}{
 that for every open \(U\subseteq\R^n\) and every \(\varepsilon\in(0,\infty)\)
 there exists an open \(G\subseteq U\) with \(E\cap U\subseteq G\) such that
 for every compact \(K\subseteq G\) there exists \(\varphi\in\Ccinfty{U}{\R}\)
 such that
 \begin{equation}\llabel{edge-union-open-tests}
  (\forall\,x\in K\colon\varphi(x)\ge1)
  \qquad\text{and}\qquad
  \int_U\abs{\grad{\varphi}(x)}^2\,\mathrm{d}x<\varepsilon\dott
 \end{equation}
}
\argument{
 \lref{edge-union-open-tests};
 \cite[Theorem~10.1, (iii)\(\Rightarrow\)(i)]{HKM} (applied for Lebesgue measure
 on \(\R^n\) with \(p\curvearrowleft2\) and
 \(\mathcal A\curvearrowleft(\R^n\times\R^n\ni(x,\xi)\mapsto\xi\in\R^n)\)
 in the notation of \cite[Theorem~10.1]{HKM});
}{
 that \llabel{polar-edge}\(E\) is \polar{} in \(\R^n\)\dott
}
\argument{
 \lref{polar-edge};
 \lref{connected-complement};
 the fact that for all \(z\in\mathbf D\), \(y\in\ball{1}{z}\) it holds that
 \(1+\abs{y}\le2+\abs{z}\);
 the fact that every subset of a \polar{} set is \polar{};
}{
 that for all \(f\in C(\R^n\backslash\mathbf D,[0,\infty))\), \(\mathfrak A,\beta\in(0,\infty)\)
 with the property that for all \(y\in\R^n\backslash\mathbf D\) it holds that
 \(f(y)\le\mathfrak A(1+\abs{y})^\beta\) and with the property that for all
 \(z\in\mathbf D\backslash E\) it holds that \(\limsup_{\R^n\backslash\mathbf D\ni y\to z}f(y)=0\)
 we have that for all \(z\in\mathbf D\) it holds that
 \begin{equation}\llabel{weak-trace-bound}
  \sup_{y\in\ball{1}{z}\backslash\mathbf D}f(y)
  \le\mathfrak A(2+\abs{z})^\beta<\infty
 \end{equation}
 and that for all \(z\in\mathbf D\backslash E\) it holds that
 \begin{equation}\llabel{weak-trace}
  \lim_{y\to z}f(y)=0\dott
 \end{equation}
}
\argument{
 \lref{transformed-sets};
 \lref{linear-distortion};
 \lref{edge};
}{
 that for all \(z\in\mathbf D\backslash E\) there exists
 \(\varepsilon\in(0,\infty)\) such that
 \begin{equation}\llabel{transformed-interior}
  \ball{\varepsilon}{Tz}\cap \Span(\mathcal C)\subseteq \mathcal C\dott
 \end{equation}
}
\argument{
 \lref{trace};
 \lref{case-hyperplane};
 \lref{transformed-interior};
}{
 that for all \(z\in\mathbf D\backslash E\) it holds that
 \begin{equation}\llabel{original-interior-trace}
  \limsup_{r\searrow0}\sup_{x\in\ball{r}{Tz}\backslash \mathcal C}u(x)=0\dott
 \end{equation}
}
\argument{
 \lref{transformed-sets};
 \lref{transformed-functions};
 \lref{linear-distortion};
}{
 that for all \(z\in\mathbf D\), \(r\in(0,\infty)\) it holds that
 \begin{equation}\llabel{trace-transfer}
  \sup_{y\in\ball{r}{z}\backslash\mathbf D}\mathbf Q(y)
  \le\sup_{x\in\ball{\mathbf M r}{Tz}\backslash \mathcal C}u(x)\dott
 \end{equation}
}
\argument{
 \lref{harmonic-bounds};
 \lref{original-interior-trace};
 \lref{trace-transfer};
}{
 that for all \(z\in\mathbf D\backslash E\) it holds that
 \begin{equation}\llabel{transformed-trace}
  0\le\limsup_{r\searrow0}
  \sup_{y\in\ball{r}{z}\backslash\mathbf D}
  \bigl(\mathbf Q(y)+\abs{\mathbf W(y)}\bigr)
  \le(\rho+1)\limsup_{r\searrow0}
  \sup_{x\in\ball{\mathbf M r}{Tz}\backslash \mathcal C}u(x)=0\dott
 \end{equation}
}
\argument{
 \lref{harmonic-profile};
 \lref{harmonic-bounds};
 \lref{transformed-trace};
}{
 that \(\mathbf Q\in C^2(\R^n\backslash\mathbf D,\R)\), that for all
 \(z\in\mathbf D\backslash E\) it holds that
 \(\limsup_{r\searrow0}\sup_{x\in\ball{r}{z}\backslash\mathbf D}\mathbf Q(x)=0\),
 and that for all \(y\in\R^n\backslash\mathbf D\) it holds that
 \begin{equation}\llabel{positive-profile-properties}
  0<\mathbf Q(y)\le\rho\mathbf M^\rho(1+\abs{y})^\rho
  \qquad\text{and}\qquad \tr(\Hess{\mathbf Q}(y))=0\dott
 \end{equation}
}
\argument{
 \lref{transformed-geometry};
 \lref{connected-complement};
}{
 that \(\partial\ball{1}{0}\backslash\mathbf D\) is a relatively open connected
 subset of \(\partial\ball{1}{0}\) and that
 \begin{equation}\llabel{spherical-section}
  \partial\ball{1}{0}\backslash\mathbf D
  =\{x/\abs{x}\colon x\in\R^n\backslash\mathbf D\}
  \qquad\text{and}\qquad
  \R^n\backslash\mathbf D
  =\{t\omega\colon t\in(0,\infty),\,\omega\in\partial\ball{1}{0}\backslash\mathbf D\}\dott
 \end{equation}
}
\argument{
 \lref{spherical-section};
 \lref{weak-trace-bound};
 \lref{weak-trace};
 \lref{positive-profile-properties};
 the fact that \(E\) is \polar{} in \(\R^n\);
 \cite[Theorem~1.1]{AnconaCones} (applied with \(d\curvearrowleft n\)
 in the notation of \cite[Theorem~1.1]{AnconaCones});
}{
 that for all \(f\in C^2(\R^n\backslash\mathbf D,\R)\), \(\mathfrak A,\beta\in(0,\infty)\)
 with the property that for all \(y\in\R^n\backslash\mathbf D\) it holds that
 \(0<f(y)\le\mathfrak A(1+\abs{y})^\beta\) and
 \(\tr(\Hess{f}(y))=0\), and with the property that for all
 \(z\in\mathbf D\backslash E\) it holds that
 \(\limsup_{r\searrow0}\sup_{y\in\ball{r}{z}\backslash\mathbf D}f(y)=0\)
 we have that for all \(x,y\in\R^n\backslash\mathbf D\) it holds that
 \begin{equation}\llabel{positive-profile-uniqueness}
  f(x)\mathbf Q(y)=f(y)\mathbf Q(x)\dott
 \end{equation}
}
\argument{
 \lref{weak-trace-bound};
 \lref{weak-trace};
 \lref{positive-profile-properties};\lref{spherical-section};
 the fact that \(E\) is \polar{} in \(\R^n\);
 \cite[Theorem~1.1]{AnconaCones} (applied with \(d\curvearrowleft n\),
 \(h\curvearrowleft\mathbf Q\)
 in the notation of \cite[Theorem~1.1]{AnconaCones});
}{
 that there exists \(\alpha\in[0,\infty)\) which satisfies for all
 \(t\in(0,\infty)\), \(y\in\R^n\backslash\mathbf D\) that
 \begin{equation}\llabel{homogeneous-profile}
  \mathbf Q(ty)=t^{\alpha}\mathbf Q(y)\dott
 \end{equation}
}
\startnewargseq
In the following let \(\mathcal H\colon\R^n\backslash\mathbf D\to\R\) satisfy for all
\(y\in\R^n\backslash\mathbf D\) that
\begin{equation}\llabel{positive-combination}
 \mathcal H(y)=(\rho+1)\mathbf Q(y)+\mathbf W(y)\ifnocf.
\end{equation}
\cfload[.]
\startnewargseq
\argument{
 \lref{harmonic-profile};
 \lref{harmonic-companion};
 \lref{positive-combination};
}{
 that \(\mathcal H\in C^2(\R^n\backslash\mathbf D,\R)\) and that for all
 \(y\in\R^n\backslash\mathbf D\) it holds that
 \begin{equation}\llabel{positive-combination-harmonic}
  \tr(\Hess{\mathcal H}(y))=0\dott
 \end{equation}
}
\argument{
 \lref{harmonic-bounds};
 \lref{transformed-trace};
 \lref{positive-combination};
}{
 that for all \(y\in\R^n\backslash\mathbf D\) it holds that
 \(0<\mathbf Q(y)\le\mathcal H(y)\le(2\rho+1)\mathbf Q(y)\)
 and that for all \(z\in\mathbf D\backslash E\) it holds that
 \begin{equation}\llabel{positive-combination-trace}
  \limsup_{r\searrow0}
  \sup_{x\in\ball{r}{z}\backslash\mathbf D}\mathcal H(x)=0\dott
 \end{equation}
}
\argument{
 \lref{positive-profile-properties};
 \lref{positive-combination-harmonic};
 \lref{positive-combination-trace};
}{
 that \(\mathcal H\in C^2(\R^n\backslash\mathbf D,\R)\), that for all
 \(z\in\mathbf D\backslash E\) it holds that
 \(\limsup_{r\searrow0}\sup_{x\in\ball{r}{z}\backslash\mathbf D}
 \mathcal H(x)=0\), and that for all \(y\in\R^n\backslash\mathbf D\) it holds that
 \begin{equation}\llabel{positive-combination-equation}
  \tr(\Hess{\mathcal H}(y))=0
  \qquad\text{and}\qquad
  0<\mathcal H(y)\le(2\rho+1)\rho\mathbf M^\rho(1+\abs{y})^\rho\dott
 \end{equation}
}
\argument{
 \lref{positive-profile-uniqueness};
 \lref{positive-combination-equation};
}{
 that for all \(x,y\in\R^n\backslash\mathbf D\) it holds that
 \begin{equation}\llabel{proportional-combination}
  \mathcal H(x)\mathbf Q(y)=\mathcal H(y)\mathbf Q(x)\dott
 \end{equation}
}
\argument{
 \lref{positive-combination};
 \lref{proportional-combination};
}{
 that for all \(x,y\in\R^n\backslash\mathbf D\) it holds that
 \begin{equation}\llabel{transformed-proportionality}
  \mathbf W(x)\mathbf Q(y)=\mathbf W(y)\mathbf Q(x)\dott
 \end{equation}
}
\argument{
 \lref{transformed-sets};
 \lref{transformed-functions};
 \lref{transformed-proportionality};
}{
 that for all \(x,y\in \R^n\backslash\mathcal C\) it holds that
 \begin{equation}\llabel{proportional-profile}
  W(x)u(y)=\mathbf W(T^{-1}x)\mathbf Q(T^{-1}y)
  =\mathbf W(T^{-1}y)\mathbf Q(T^{-1}x)=W(y)u(x)\dott
 \end{equation}
}
\argument{
 \eqref{cl:cone-polynomial};
 \lref{domain};
 \lref{proportional-profile};
}{
 \lref{item-proportional}\dott
}
\argument{
 \lref{transformed-sets};
 \lref{transformed-functions};
 \lref{homogeneous-profile};
}{
 that for all \(t\in(0,\infty)\), \(x\in\R^n\backslash\mathcal C\) it holds that
 \begin{equation}\llabel{original-homogeneity}
  u(tx)=\mathbf Q(tT^{-1}x)
  =t^\alpha\mathbf Q(T^{-1}x)=t^\alpha u(x)\dott
 \end{equation}
}

\startnewargseq
In the following we prove that if \(n=2\), then
\begin{equation}\llabel{planar-degree}
 \alpha=\frac12\ifnocf.
\end{equation}
\cfload[.]
To prove \lref{planar-degree}, assume \(n=2\) \cfload.
\startnewargseq
\argument{
 \lref{transformed-geometry};
 the assumption that \(n=2\);
}{
 that there exists \(e\in\mathbf V\) which satisfies that
 \begin{equation}\llabel{planar-ray}
  \abs{e}=1\qquad\text{and}\qquad\mathbf D=[0,\infty)e\dott
 \end{equation}
}
In the following let \(\mathcal A\in C(\R^2,[0,\infty))\) satisfy for all \(x\in\R^2\) that
\begin{equation}\llabel{square-root-profile}
 \mathcal A(x)=\sqrt{\frac{\abs{x}-\ip{x,e}}{2}}\ifnocf.
\end{equation}
\cfload[.]
\startnewargseq
\argument{
 \lref{planar-ray};
 \lref{square-root-profile};
 the Cauchy--Schwarz inequality;
}{
 that for all \(z\in\mathbf D\) it holds that \(\mathcal A(z)=0\),
 that \(\mathcal A|_{\R^2\backslash\mathbf D}\in C^2(\R^2\backslash\mathbf D,\R)\),
 and that for all \(x\in\R^2\backslash\mathbf D\) it holds that
 \begin{equation}\llabel{square-root-bound}
  0<\mathcal A(x)\le(1+\abs{x})^{1/2}\dott
 \end{equation}
}
\argument{
 \lref{planar-ray};
 \lref{square-root-profile};
 \lref{square-root-bound};
 the chain rule;
}{
 that for all \(x\in\R^2\backslash\mathbf D\) it holds that
 \begin{equation}\llabel{square-root-harmonic}
  \tr(\Hess{\mathcal A}(x))
  =\frac{1}{4\abs{x}\mathcal A(x)}
   -\frac{\abs{x/\abs{x}-e}^2}{16\mathcal A(x)^3}
  =\frac{1}{4\abs{x}\mathcal A(x)}
   -\frac{4\mathcal A(x)^2}{16\abs{x}\mathcal A(x)^3}=0\dott
 \end{equation}
}
\argument{
 \lref{planar-ray};
 \lref{square-root-profile};
 \lref{square-root-bound};
 \lref{square-root-harmonic};
 \lref{positive-profile-properties};
 \lref{positive-profile-uniqueness} (applied with
 \(f\curvearrowleft \mathcal A|_{\R^2\backslash\mathbf D}\), \(\mathfrak A\curvearrowleft1\),
 \(\beta\curvearrowleft1/2\), \(x\curvearrowleft-4e\), \(y\curvearrowleft-e\));
 \lref{homogeneous-profile} (applied with \(t\curvearrowleft4\), \(y\curvearrowleft-e\));
}{
 that
 \begin{equation}\llabel{planar-scale}
  4^\alpha=\frac{\mathbf Q(-4e)}{\mathbf Q(-e)}
  =\frac{\mathcal A(-4e)}{\mathcal A(-e)}=2\dott
 \end{equation}
}
\argument{
 \lref{planar-scale};
}{
 \lref{planar-degree}\dott
}

\startnewargseq
\argument{
 \lref{homogeneous-profile};
 \lref{original-homogeneity};
 \lref{planar-degree};
}{
 \lref{item-homogeneous}\dott
}
This completes our proof of items~\labelcref{\loc.item-proportional},
\labelcref{\loc.item-constant}, and~\labelcref{\loc.item-homogeneous}
in the case \(\dim\Span(\mathcal C)=n-1\).
\end{aproof}

\subsection{Identification of the recession ray}\label{cl:identification}

In this subsection we combine the results of \cref{cl:positive,cl:cone} to prove the main
result of this section, \cref{cl:ray-cone} below. The idea is that, by \cref{cl:cone-limits} and
\cref{cl:positive-cone} above, the limit of the normalized derivative in each direction $e$ of
the span is a multiple $c_eQ$ of one positive function $Q$, where $e\mapsto c_e$ is linear and
$c_v=-1$. Convexity forces $c_e=0$ for the directions of the span outside $\cC\cup(-\cC)$, and if
the cone were not a ray these directions would form a nonempty open subset of the span, which
is impossible for a nonzero linear map.

\begin{athm}{theorem}{cl:ray-cone}
Let \(n\in\mathbb N\backslash\{1\}\), \(\lambda,\Lambda\in(0,\infty)\),
let \(F\in C^1(\Sn{n},\R)\) be convex and \unifell{\lambda}{\Lambda},
assume \(F(0)=0\), let \(u\in C(\R^n,\R)\) be a \viscsol{} of
\(\max\{-u,F(\Hess{u})-1\}=0\) in \(\R^n\), assume
\(u^{-1}(\{0\})\ne\emptyset\), and let \(\cC\subseteq\R^n\) satisfy
\(\cC=\rec(u^{-1}(\{0\}))\), \(\cC\ne\{0\}\),
\(\cC\cap(-\cC)=\{0\}\), and \(\dim\Span(\cC)\le n-1\) \cfload.
Then there exists \(\nu\in\R^n\) such that \(\abs{\nu}=1\) and
\(\cC=[0,\infty)\nu\)\ifnocf.
\cfout[.]
\end{athm}

\begin{aproof}
In the following let \(z\in u^{-1}(\{0\})\), let
\(w\in C(\R^n,\R)\) satisfy for all \(x\in\R^n\) that
\begin{equation}\llabel{translation}
 w(x)=u(z+x),
\end{equation}
and let \(K\subseteq\R^n\) satisfy \(K=w^{-1}(\{0\})\) \cfload.
\startnewargseq
\argument{
 \lref{translation};
 \cref{cv:visc-transform} (applied with
 \(a\curvearrowleft1\), \(b\curvearrowleft1\),
 \(U\curvearrowleft\R^n\), \(V\curvearrowleft\R^n\),
 \(v\curvearrowleft w\),
 \(F\curvearrowleft(\R^n\times\R\times\Sn{n}
 \ni(x,s,M)\mapsto\max\{-s,F(M)-1\}\in\R)\),
 \(\mathbf F\curvearrowleft(\R^n\times\R\times\Sn{n}
 \ni(x,s,M)\mapsto\max\{-s,F(M)-1\}\in\R)\)
 in the notation of \cref{cv:visc-transform});
}{
 that \(w\) is a \viscsol{} of
 \begin{equation}\llabel{translated-equation}
  \max\{-w,F(\Hess{w})-1\}=0
 \end{equation}
 in \(\R^n\)\dott
}
\argument{
 \lref{translation};
 the fact that \(z\in u^{-1}(\{0\})\);
 the assumption that \(\cC=\rec(u^{-1}(\{0\}))\);
}{
 that
 \begin{equation}\llabel{translated-contact}
  K=\{x-z\colon x\in u^{-1}(\{0\})\},\qquad
  0\in K,\qquad\text{and}\qquad \rec(K)=\cC\dott
 \end{equation}
}
\argument{
 \lref{translated-equation};
 \lref{translated-contact};
 \cref{cv:global-bound} (applied with \(u\curvearrowleft w\)
 in the notation of \cref{cv:global-bound});
}{
 that
 \begin{equation}\llabel{regularity}
  w\in C^1(\R^n,\R)\qquad\text{and}\qquad\grad{w}(0)=0\dott
 \end{equation}
}
\argument{
 \lref{translated-equation};
 \lref{translated-contact};
 \lref{regularity};
 \cref{thm:convexity} (applied with \(u\curvearrowleft w\)
 in the notation of \cref{thm:convexity});
}{
 that \(w\) is convex and that for all \(x,y\in\R^n\) it holds that
 \begin{equation}\llabel{gradient-monotonicity}
  \ip{\grad{w}(x)-\grad{w}(y),x-y}\ge0\dott
 \end{equation}
}
\argument{
 \lref{translated-equation};
 \lref{translated-contact};
 \cref{cv:sharp} (applied with \(u\curvearrowleft w\)
 in the notation of \cref{cv:sharp});
}{
 that \llabel{contact-closed-convex}\(K\) is closed and convex\dott
}
\argument{
 \lref{translated-contact};
 \lref{contact-closed-convex};
 the assumption that \(\cC\ne\{0\}\) and \(\dim\Span(\cC)\le n-1\);
}{
 that \(\cC\) is a nonzero closed convex cone, that \(\Span(\cC)\) is a linear
 subspace of \(\R^n\), and that
 \begin{equation}\llabel{cone-dimension}
  1\le\dim\Span(\cC)\le n-1\dott
 \end{equation}
}
\argument{
 \lref{cone-dimension};
}{
 that there exist \(v\in\cC\), \(\delta\in(0,\infty)\) which satisfy that
 \begin{equation}\llabel{interior-direction}
  \abs{v}=1\qquad\text{and}\qquad
  \ball{\delta}{v}\cap\Span(\cC)\subseteq\cC\dott
 \end{equation}
}
\startnewargseq
\argument{
 \lref{interior-direction};
 the assumption that \(\cC\cap(-\cC)=\{0\}\);
}{
 that
 \begin{equation}\llabel{opposite-direction}
  -v\in\R^n\backslash\cC\dott
 \end{equation}
}
\argument{
 \cref{cv:pucci-bounds.item-gradient} in \cref{cv:pucci-bounds};
 the assumption that \(\lambda>0\);
}{
 that for all \(M\in\Sn{n}\) it holds that
 \begin{equation}\llabel{gradient-positive}
  \grad{F}(M)\matgt0\dott
 \end{equation}
}
\argument{
 \lref{translated-equation};
 \lref{translated-contact};
 \lref{regularity};
 \lref{cone-dimension};
 \lref{interior-direction};
 \lref{gradient-positive};
 \cref{cl:cone-limits} (applied with \(u\curvearrowleft w\),
 \(q\curvearrowleft(\R^n\ni x\mapsto-\ip{\grad{w}(x),v}\in\R)\),
 \(b\curvearrowleft((0,\infty)\ni R\mapsto-\ip{\grad{w}(-Rv),v}\in\R)\),
 \((R_j)_{j\in\mathbb N}\curvearrowleft(j)_{j\in\mathbb N}\)
 in the notation of \cref{cl:cone-limits});
}{
 that there exist \(B\in\Sn{n}\), \(\C\in(0,\infty)\),
 a strictly increasing \(\theta\colon\mathbb N\to\mathbb N\),
 \((a_j)_{j\in\mathbb N}\in(0,\infty)^{\mathbb N}\),
 \(Q\in C(\R^n\backslash\cC,\R)\), and
 \(W_e\in C(\R^n\backslash\cC,\R)\), \(e\in\Span(\cC)\), which satisfy that
 \begin{enumerate}[label=\roman*)]
  \item\llabel{limit-matrix} it holds that \(B\matgt0\),
  \item\llabel{normalization} it holds for all \(j\in\mathbb N\) that
  \(a_j=-\ip{\grad{w}(-\theta(j)v),v}>0\),
  \item it holds for every nonempty compact \(E\subseteq\R^n\backslash\cC\)
  and every \(e\in\Span(\cC)\) that
  \begin{equation}\llabel{convergence}
   \limsup_{j\to\infty}\sup_{x\in E}
   \abs[\Big]{\frac{\ip{\grad{w}(\theta(j)x),e}}{a_j}-W_e(x)}=0,
  \end{equation}
  \item\llabel{limit-equations} it holds for all \(e\in\Span(\cC)\) that
  \(Q\) is a \viscsol{} of \(\tr(B\Hess{Q})=0\) in
  \(\R^n\backslash\cC\) and that \(W_e\) is a \viscsol{} of
  \(\tr(B\Hess{W_e})=0\) in \(\R^n\backslash\cC\),
  \item\llabel{limit-bounds} it holds for all
  \(x\in\R^n\backslash\cC\), \(e\in\Span(\cC)\) that
  \(Q(-v)=1\), \(0<Q(x)\le\C(1+\abs{x})^\C\), \(W_v(x)=-Q(x)\), and
  \(\abs{W_e(x)}\le\C\abs{e}Q(x)\),
  \item\llabel{linearity} it holds for all \(e,f\in\Span(\cC)\), \(s,t\in\R\),
  \(x\in\R^n\backslash\cC\) that
  \(W_{se+tf}(x)=sW_e(x)+tW_f(x)\), and
  \item if \(\dim\Span(\cC)=n-1\), then for all
  \(z\in\cC\), \(\varepsilon\in(0,\infty)\) with
  \(\ball{\varepsilon}{z}\cap\Span(\cC)\subseteq\cC\) it holds that
  \begin{equation}\llabel{trace}
   \limsup_{r\searrow0}\sup_{x\in\ball{r}{z}\backslash\cC}Q(x)=0\dott
  \end{equation}
 \end{enumerate}
}
\startnewargseq
\argument{
 \lref{cone-dimension};
 \lref{limit-matrix};
 \lref{limit-bounds};
 \lref{limit-equations};
 \lref{trace};
 \cref{cl:positive-cone} (applied for every \(e\in\Span(\cC)\) with
 \(u\curvearrowleft Q\), \(W\curvearrowleft W_e\),
 \(\rho\curvearrowleft\C\max\{1,\abs{e}\}\)
 in the notation of \cref{cl:positive-cone});
}{
 that for all \(e\in\Span(\cC)\) there exists \(c\in\R\) such that for all
 \(x\in\R^n\backslash\cC\) it holds that
 \begin{equation}\llabel{proportional}
  W_e(x)=cQ(x)\dott
 \end{equation}
}
\argument{
 \lref{regularity};
 \lref{gradient-monotonicity};
}{
 that for all \(e\in\Span(\cC)\), \(t\in(0,\infty)\) it holds that
 \begin{equation}\llabel{derivative-signs}
  \ip{\grad{w}(te),e}\ge0\ge\ip{\grad{w}(-te),e}\dott
 \end{equation}
}
\argument{
 \lref{normalization};
 \lref{convergence};
 \lref{derivative-signs};
 the fact that for all \(e\in\Span(\cC)\backslash(\cC\cup(-\cC))\)
 it holds that \(\{e,-e\}\subseteq\R^n\backslash\cC\);
}{
 that for all \(e\in\Span(\cC)\backslash(\cC\cup(-\cC))\) it holds that
 \begin{equation}\llabel{limit-signs}
  W_e(e)\ge0\ge W_e(-e)\dott
 \end{equation}
}
\argument{
 \lref{limit-bounds};
 \lref{proportional};
 \lref{limit-signs};
}{
 that for all \(e\in\Span(\cC)\backslash(\cC\cup(-\cC))\),
 \(x\in\R^n\backslash\cC\) it holds that
 \begin{equation}\llabel{zero-fields}
  W_e(x)=0\dott
 \end{equation}
}
In the following we prove that
\begin{equation}\llabel{dimension-one}
 \dim\Span(\cC)=1\ifnocf.
\end{equation}
\cfload[.]
We prove \lref{dimension-one} by contradiction.
In the following we thus assume that \(\dim\Span(\cC)\ne1\).
\startnewargseq
\argument{
 \lref{cone-dimension};
 the assumption that \(\dim\Span(\cC)\ne1\);
}{
 that
 \begin{equation}\llabel{dimension-two}
  \dim\Span(\cC)\ge2\dott
 \end{equation}
}
\argument{
 \lref{translated-equation};
 \lref{translated-contact};
 \lref{interior-direction};
 \cref{cl:connected} (applied with \(u\curvearrowleft w\)
 in the notation of \cref{cl:connected});
}{
 that there exists \(\xi\in\R^n\) which satisfies for all
 \(x\in\cC\backslash\{0\}\) that
 \begin{equation}\llabel{separation}
  \ip{x,\xi}>0\dott
 \end{equation}
}
\startnewargseq
\argument{
 \lref{dimension-two};
 the fact that \(\Span(\cC)\) is a linear subspace of \(\R^n\);
}{
 that there exists \(\mathbf e\in\Span(\cC)\backslash\{0\}\) which satisfies that
 \begin{equation}\llabel{transverse-direction}
  \ip{\mathbf e,\xi}=0\dott
 \end{equation}
}
\startnewargseq
\argument{
 \lref{separation};
 \lref{transverse-direction};
 the fact that \(\mathbf e\ne0\);
}{
 that
 \begin{equation}\llabel{outside-cones}
  \mathbf e\in\Span(\cC)\backslash(\cC\cup(-\cC))\dott
 \end{equation}
}
\argument{
 \lref{interior-direction};
 \lref{outside-cones};
 the fact that \(\cC\cup(-\cC)\) is closed;
 the fact that \(\Span(\cC)\) is a linear subspace of \(\R^n\);
}{
 that there exists \(\varepsilon\in(0,\infty)\) which satisfies that
 \begin{equation}\llabel{perturbed-direction}
  \mathbf e+\varepsilon v\in\Span(\cC)\backslash(\cC\cup(-\cC))\dott
 \end{equation}
}
\startnewargseq
\argument{
 \lref{opposite-direction};
 \lref{limit-matrix};
 \lref{limit-bounds};
 \lref{linearity};
 \lref{zero-fields};
 \lref{outside-cones};
 \lref{perturbed-direction};
}{
 that
 \begin{equation}\llabel{contradiction}
  0=W_{\mathbf e+\varepsilon v}(-v)
  =W_{\mathbf e}(-v)+\varepsilon W_v(-v)
  =-\varepsilon<0\dott
 \end{equation}
}
This contradiction proves \lref{dimension-one}.

\startnewargseq
\argument{
 \lref{interior-direction};
 \lref{dimension-one};
 the fact that \(\cC\) is a cone;
 the assumption that \(\cC\cap(-\cC)=\{0\}\);
}{
 that
 \begin{equation}\llabel{ray}
  \cC=[0,\infty)v\qquad\text{and}\qquad\abs{v}=1\dott
 \end{equation}
}
\end{aproof}

\section{Uniqueness of the quadratic blow-down}\label{cl:selection}

In this section we establish in \cref{cl:ray-rate} and \cref{cl:kernel-line} below
that, in dimensions $n\geq2$, for every global solution whose contact set has a single
recession direction the blow-down is unique, the rescalings converge to it at an algebraic
rate, and the kernel of its Hessian is the line spanned by the recession direction. The difficulty is that, a priori, different sequences of rescalings could converge to
different quadratic polynomials (see \cref{geo:blowdowns} above).

\subsection{Growth of the axial derivative}\label{cl:sec-ray-growth}

In \cref{cl:ray-growth} below we show that the derivative of the solution along the
recession direction grows at most like $\abs{x}^{3/4}$. 

\begin{athm}{proposition}{cl:ray-growth}
Let \(n\in\mathbb N\backslash\{1\}\), \(\lambda,\Lambda\in(0,\infty)\),
let \(F\in C^1(\Sn{n},\R)\) be convex and \unifell{\lambda}{\Lambda},
assume \(F(0)=0\), let \(u\in C(\R^n,\R)\) be a \viscsol{} of
\(\max\{-u,F(\Hess{u})-1\}=0\) in \(\R^n\), assume \(u(0)=0\),
let \(\nu\in\R^n\), \(\alpha\in[0,\infty)\) satisfy
\(\abs{\nu}=1\), \(\rec(u^{-1}(\{0\}))=[0,\infty)\nu\), and
\begin{equation}\llabel{degree}
 \alpha=\tfrac12\one_{\{2\}}(n),
\end{equation}
and let \(q\colon\R^n\to\R\) and \(b\colon(0,\infty)\to\R\)
satisfy for all \(x\in\R^n\), \(R\in(0,\infty)\) that
\begin{equation}\llabel{derivatives}
 q(x)=-\ip{\grad{u}(x),\nu}
 \qquad\text{and}\qquad b(R)=q(-R\nu)\cfadd{cv:global-bound}\ifnocf.
\end{equation}
\cfload[.]
Then
\begin{enumerate}[label=(\roman*)]
 \item\llabel{item-variation} for all \(s\in(0,\infty)\) it holds that
 \(\liminf_{R\to\infty}b(R)>0\) and
 \(\limsup_{R\to\infty}\abs{(b(R))^{-1}b(sR)-s^\alpha}=0\),
 \item\llabel{item-power} for all \(\varepsilon\in(0,\infty)\)
 there exists \(\mathfrak C\in(0,\infty)\) such that for all
 \(x\in\R^n\) it holds that
 \(0\le q(x)\le\mathfrak C(1+\abs{x})^{\alpha+\varepsilon}\),
 \item\llabel{item-common-power} there exists \(\mathfrak C\in(0,\infty)\)
 such that for all \(x\in\R^n\) it holds that
 \(0\le q(x)\le\mathfrak C(1+\abs{x})^{3/4}\), and
 \item\llabel{item-outer} for every nonempty compact
 \(E\subseteq\R^n\backslash[0,\infty)\nu\) it holds that
 \begin{equation}\label{cl:q-outer}
  \limsup_{R\to\infty}\sup_{x\in E}
  \Bigl(\abs[\Big]{\frac{q(Rx)}{b(R)}-1}\one_{(2,\infty)}(n)\Bigr)=0\ifnocf.
 \end{equation}
\end{enumerate}
\cfout[.]
\end{athm}

\begin{aproof}
\argument{
 \cref{cv:global-bound};
}{
 that for all \(x\in\R^n\), \(z\in u^{-1}(\{0\})\) it holds that
 \begin{equation}\llabel{solution-regularity}
  u\in C^1(\R^n,\R),\qquad u(x)\ge0,
  \qquad\text{and}\qquad\grad{u}(z)=0\dott
 \end{equation}
}
\argument{
 \lref{derivatives};
 \lref{solution-regularity};
}{
 that for all \(z\in u^{-1}(\{0\})\) it holds that
 \begin{equation}\llabel{regularity}
  q\in C(\R^n,\R),\qquad b\in C((0,\infty),\R),
  \qquad\text{and}\qquad q(z)=0\dott
 \end{equation}
}
\argument{
 the assumption that \(\abs{\nu}=1\);
 the assumption that \(n\in\mathbb N\backslash\{1\}\);
}{
 that \([0,\infty)\nu\) is a closed convex cone, that
 \(([0,\infty)\nu)\cap((-\infty,0]\nu)=\{0\}\), that for all
 \(s\in(0,\infty)\) it holds that \(-s\nu\notin[0,\infty)\nu\), and that
 \begin{equation}\llabel{ray-geometry}
  \dim\Span([0,\infty)\nu)=1\le n-1
  \qquad\text{and}\qquad
  \ball{\frac12}{\nu}\cap\Span([0,\infty)\nu)\subseteq[0,\infty)\nu\dott
 \end{equation}
}
\argument{
 \lref{derivatives};
 \lref{ray-geometry};
 \cref{cl:connected} (applied with \(K\curvearrowleft u^{-1}(\{0\})\),
 \(\cC\curvearrowleft[0,\infty)\nu\), \(v\curvearrowleft\nu\),
 \(\delta\curvearrowleft1/2\) in the notation of \cref{cl:connected});
}{
 that for all \(r,s\in(0,\infty)\), \(x\in u^{-1}((0,\infty))\)
 with \(r\le s\) it holds that
 \begin{equation}\llabel{axial-properties}
  b(r)\le b(s)\qquad\text{and}\qquad q(x)>0\dott
 \end{equation}
}
\argument{
 \lref{solution-regularity};
 \lref{regularity};
 \lref{axial-properties};
}{
 that for all \(x\in\R^n\), \(r,s\in(0,\infty)\) with \(r\le s\)
 it holds that
 \begin{equation}\llabel{normalization-monotonicity}
  b(r)\le b(s)\qquad\text{and}\qquad q(x)\ge0\dott
 \end{equation}
}
\argument{
 \lref{derivatives};
 \lref{ray-geometry};
 \cref{cl:positive-normalization} (applied with
 \(K\curvearrowleft u^{-1}(\{0\})\), \(\cC\curvearrowleft[0,\infty)\nu\),
 \(v\curvearrowleft\nu\), \(\delta\curvearrowleft1/2\)
 in the notation of \cref{cl:positive-normalization});
}{
 that there exist \(\rho,\mathbf C\in(0,\infty)\) which satisfy for all
 \(R\in[\rho,\infty)\) that \(b(R)>0\) and
 \begin{equation}\llabel{maximum-bound}
  \sup_{x\in\ball{R}{0}}q(x)\le\mathbf C b(R)\dott
 \end{equation}
}
\startnewargseq

In the following we prove that for all \(R_j\in(0,\infty)\), \(j\in\mathbb N\),
with \(\liminf_{j\to\infty}R_j=\infty\) there exists a strictly increasing
\(\theta\colon\mathbb N\to\mathbb N\) such that for all
\(s\in(0,\infty)\) and every nonempty compact
\(E\subseteq\R^n\backslash[0,\infty)\nu\) it holds that
\begin{equation}\llabel{subsequence-limits}
 \limsup_{j\to\infty}
 \abs[\Big]{\frac{b(sR_{\theta(j)})}{b(R_{\theta(j)})}-s^\alpha}=0
 \qquad\text{and}\qquad
 \limsup_{j\to\infty}\sup_{x\in E}
 \biggl(\abs[\Big]{\frac{q(R_{\theta(j)}x)}{b(R_{\theta(j)})}-1}
 \one_{(2,\infty)}(n)\biggr)=0\ifnocf.
\end{equation}
\cfload[.]
To prove \lref{subsequence-limits},
 let \(R_j\in(0,\infty)\), \(j\in\mathbb N\), satisfy
\(\liminf_{j\to\infty}R_j=\infty\) \cfload.
\startnewargseq
\argument{
 \lref{derivatives};
 \lref{ray-geometry};
 \cref{cl:cone-limits} (applied with
 \(K\curvearrowleft u^{-1}(\{0\})\), \(\cC\curvearrowleft[0,\infty)\nu\),
 \(v\curvearrowleft\nu\), \(\delta\curvearrowleft1/2\)
 in the notation of \cref{cl:cone-limits});
}{
 that there exist \(A\in\Sn{n}\), \(\mathfrak B\in(0,\infty)\), a strictly
 increasing \(\theta\colon\mathbb N\to\mathbb N\), and
 \(Q\in C(\R^n\backslash[0,\infty)\nu,\R)\) which satisfy that
 \begin{enumerate}[label=(\Roman*)]
  \item\llabel{item-subsequence-profile} it holds that \(Q\) is a \viscsol{} of
  \(\tr(\grad{F}(A)\Hess{Q})=0\) in
  \(\R^n\backslash[0,\infty)\nu\),
  \item\llabel{profile-bounds} for all
  \(x\in\R^n\backslash[0,\infty)\nu\) it holds that
  \(Q(-\nu)=1\) and \(0<Q(x)\le\mathfrak B(1+\abs{x})^{\mathfrak B}\),
  \item for all \(z\in[0,\infty)\nu\), \(\delta\in(0,\infty)\) with
  \(\ball{\delta}{z}\cap\Span([0,\infty)\nu)\subseteq[0,\infty)\nu\)
  it holds that
  \begin{equation}\llabel{profile-trace}
   \limsup_{r\searrow0}\sup_{x\in\ball{r}{z}\backslash[0,\infty)\nu}
   \bigl(Q(x)\one_{\{2\}}(n)\bigr)=0,
  \end{equation}
  \item\llabel{item-subsequence-positivity} for all
  \(j\in\mathbb N\)  it holds that \(b(R_{\theta(j)})>0\), and
  \item\llabel{item-subsequence-convergence}  for every
  nonempty compact \(E\subseteq\R^n\backslash[0,\infty)\nu\) it holds  that
  \begin{equation}\llabel{profile-convergence}
   \limsup_{j\to\infty}\sup_{x\in E}
   \abs[\Big]{\frac{q(R_{\theta(j)}x)}{b(R_{\theta(j)})}-Q(x)}=0\dott
  \end{equation}
 \end{enumerate}
}
\startnewargseq
\argument{
 item~\ref{cv:pucci-bounds.item-gradient} in \cref{cv:pucci-bounds};
 the assumption that \(\lambda>0\);
}{
 that
 \begin{equation}\llabel{coefficient-positivity}
  \grad{F}(A)\matge\lambda\mathbb I_n\matgt0\dott
 \end{equation}
}
\argument{
 \lref{degree};
 \lref{ray-geometry};
 \lref{item-subsequence-profile};
 \lref{profile-bounds};
 \lref{profile-trace};
 \lref{coefficient-positivity};
 \cref{cl:positive-cone} (applied with
 \(\mathcal C\curvearrowleft[0,\infty)\nu\),
 \(B\curvearrowleft\grad{F}(A)\), \(u\curvearrowleft Q\),
 \(W\curvearrowleft Q\), \(\rho\curvearrowleft\max\{1,\mathfrak B\}\)
 in the notation of \cref{cl:positive-cone});
}{
 that for all \(x\in\R^n\backslash[0,\infty)\nu\), \(s\in(0,\infty)\)
 it holds that
 \begin{equation}\llabel{profile-identities}
  (Q(x)-1)\one_{(2,\infty)}(n)=0
  \qquad\text{and}\qquad
  Q(-s\nu)=s^\alpha\dott
 \end{equation}
}
\argument{
 \lref{derivatives};
 \lref{item-subsequence-positivity};
 \lref{item-subsequence-convergence};
 \lref{profile-identities};
 the fact that \(R_j\in(0,\infty)\), \(j\in\mathbb N\), with
 \(\liminf_{j\to\infty}R_j=\infty\) were arbitrary;
}{
 \lref{subsequence-limits}\dott
}

\startnewargseq
\argument{
 \lref{normalization-monotonicity};
 \lref{maximum-bound};
}{
 that \(\liminf_{R\to\infty}b(R)\ge b(\rho)>0\)\dott
}
We prove \lref{item-variation} by contradiction.
In the following we thus assume that there exists \(s\in(0,\infty)\) such that
\begin{equation}\llabel{variation-assumption}
 \limsup_{R\to\infty}\abs{(b(R))^{-1}b(sR)-s^\alpha}>0\ifnocf.
\end{equation}
\cfload[.]
\startnewargseq
\argument{ \lref{maximum-bound};
 \lref{variation-assumption};
}{
 that there exist \(s,\varepsilon\in(0,\infty)\) and
 \(S_j\in[\max\{\rho,j\},\infty)\), \(j\in\mathbb N\), which satisfy
 for all \(j\in\mathbb N\) that
 \begin{equation}\llabel{variation-failure}
  \abs[\Big]{\frac{b(sS_j)}{b(S_j)}-s^\alpha}\ge\varepsilon\dott
 \end{equation}
}
\startnewargseq
\argument{
 \lref{subsequence-limits};
 \lref{variation-failure};
}{
 that there exists a strictly increasing
 \(\vartheta\colon\mathbb N\to\mathbb N\) such that
 \begin{equation}\llabel{variation-contradiction}
  0<\varepsilon\le\limsup_{j\to\infty}
  \abs[\Big]{\frac{b(sS_{\vartheta(j)})}{b(S_{\vartheta(j)})}-s^\alpha}=0\dott
 \end{equation}
}
This contradiction proves \lref{item-variation}.

To prove \lref{item-power}, let \(\varepsilon\in(0,\infty)\) \cfload.
\startnewargseq
\argument{
 \lref{item-variation};
 \lref{maximum-bound};
 the fact that \(2^\alpha<2^{\alpha+\varepsilon}\);
}{
 that there exists \(\sigma\in[\max\{1,\rho\},\infty)\) which satisfies
 for all \(R\in[\sigma,\infty)\) that
 \begin{equation}\llabel{doubling-power}
  b(2R)\le2^{\alpha+\varepsilon}b(R)\dott
 \end{equation}
}
\startnewargseq
\argument{
 \lref{doubling-power};
}{
 that for all \(k\in\N_0\) with
 \(b(2^k\sigma)\le2^{k(\alpha+\varepsilon)}b(\sigma)\) it holds that
 \begin{equation}\llabel{dyadic-step}
  b(2^{k+1}\sigma)
  \le2^{\alpha+\varepsilon}b(2^k\sigma)
  \le2^{(k+1)(\alpha+\varepsilon)}b(\sigma)\dott
 \end{equation}
}
\argument{
 \lref{dyadic-step};
 the fact that \(b(2^0\sigma)=2^{0(\alpha+\varepsilon)}b(\sigma)\);
 induction;
}{
 that for all \(k\in\N_0\) it holds that
 \begin{equation}\llabel{dyadic-bound}
  b(2^k\sigma)\le2^{k(\alpha+\varepsilon)}b(\sigma)\dott
 \end{equation}
}
\argument{
 \lref{normalization-monotonicity};
 \lref{dyadic-bound};
 the fact that for all \(R\in[\sigma,\infty)\) there exists
 \(k\in\N_0\) such that
 \(2^k\sigma\le R\le2^{k+1}\sigma\);
}{
 that for all \(R\in[\sigma,\infty)\) it holds that
 \begin{equation}\llabel{normalization-power}
  b(R)\le2^{\alpha+\varepsilon}b(\sigma)
  \biggl(\frac{R}{\sigma}\biggr)^{\alpha+\varepsilon}\dott
 \end{equation}
}
\argument{
 \lref{maximum-bound};
 \lref{normalization-power};
 the fact that \(\sigma\ge\max\{1,\rho\}\);
}{
 that \(2^{\alpha+\varepsilon}\mathbf C b(\sigma)>0\) and that for all
 \(x\in\R^n\) it holds that
 \begin{equation}\llabel{global-power-bound}
  q(x)\le\sup_{y\in\ball{\sigma+\abs{x}}{0}}q(y)
  \le\mathbf C b(\sigma+\abs{x})
  \le2^{\alpha+\varepsilon}\mathbf C b(\sigma)
  (1+\abs{x})^{\alpha+\varepsilon}\dott
 \end{equation}
}
\argument{
 \lref{normalization-monotonicity};
 \lref{global-power-bound};
 the fact that \(\varepsilon\in(0,\infty)\) was arbitrary;
}{ \lref{item-power}\dott
}

\startnewargseq
\argument{
 \lref{degree};
 \lref{item-power};
 the fact that \(3/4-\alpha>0\) and \(\alpha+(3/4-\alpha)=3/4\);
}{
 \lref{item-common-power}\dott
}
\startnewargseq
We prove \lref{item-outer} by contradiction.
In the following we thus assume that there exists a
nonempty compact \(E\subseteq\R^n\backslash[0,\infty)\nu\) which satisfies that
\begin{equation}\llabel{outer-assumption}
 \limsup_{R\to\infty}\sup_{x\in E}
 \Bigl(\abs[\Big]{\frac{q(Rx)}{b(R)}-1}\one_{(2,\infty)}(n)\Bigr)>0\ifnocf.
\end{equation}
\cfload[.]
\startnewargseq
\argument{
 \lref{regularity};
 \lref{maximum-bound};
 \lref{outer-assumption};
}{
 that there exist \(\varepsilon\in(0,\infty)\) and
 \(T_j\in[\max\{\rho,j\},\infty)\), \(j\in\mathbb N\), which satisfy
 for all \(j\in\mathbb N\) that
 \begin{equation}\llabel{outer-failure}
  \sup_{x\in E}
  \Bigl(\abs[\Big]{\frac{q(T_jx)}{b(T_j)}-1}\one_{(2,\infty)}(n)\Bigr)
  \ge\varepsilon\dott
 \end{equation}
}
\startnewargseq
\argument{
 \lref{subsequence-limits};
 \lref{outer-failure};
}{
 that there exists a strictly increasing
 \(\eta\colon\mathbb N\to\mathbb N\) such that
 \begin{equation}\llabel{outer-contradiction}
  0<\varepsilon\le\limsup_{j\to\infty}\sup_{x\in E}
  \Bigl(\abs[\Big]{\frac{q(T_{\eta(j)}x)}{b(T_{\eta(j)})}-1}
  \one_{(2,\infty)}(n)\Bigr)=0\dott
 \end{equation}
}
This contradiction proves \lref{item-outer}.
\end{aproof}

\subsection{Quadratic approximation with a decaying equation error}
\label{cl:sec-approximate-Liouville}

In \cref{cl:approximate-Liouville} below we show that convex functions with Lipschitz
continuous gradients approach a quadratic polynomial at an algebraic rate if they solve a
convex uniformly elliptic equation up to an error which decays at infinity like a negative
power of the distance to the origin.

\begin{athm}{lemma}{cl:approximate-Liouville}
Let \(n\in\mathbb N\), \(\lambda\in(0,\infty)\),
\(\Lambda\in[\lambda,\infty)\), \(\delta\in(0,1)\).
Then there exists \(\eta\in(0,1)\) such that for all
\(\Gamma\in(0,\infty)\) there exists \(\mathfrak C\in(0,\infty)\)
such that for every convex \(G\colon\Sn{n}\to\R\) and every convex
\(f\in C^1(\R^n,\R)\)
with \(G(0)=f(0)=0\) and \(\grad{f}(0)=0\),
with the property that \(G\) is \unifell{\lambda}{\Lambda},
with the property that for all \(x,y\in\R^n\) it holds that
\begin{equation}\llabel{gradient-bound}
 \abs{\grad{f}(x)-\grad{f}(y)}\le\Gamma\abs{x-y},
\end{equation}
and with the property that for Lebesgue-almost all \(y\in\R^n\) it holds
that \(\grad{f}\) is differentiable at \(y\) and that
\begin{equation}\label{cl:decaying-error}
 \abs{G(\Hess{f}(y))-1}\le\Gamma(1+\abs{y})^{-\delta}
\end{equation}
we have that there exists \(A\in\Sn{n}\) such that for all
\(r\in[1,\infty)\) it holds that \(A\matge0\), \(G(A)=1\), and
\begin{equation}\label{cl:approximate-rate}
 \sup_{y\in\ball{r}{0}}\abs{f(y)-\tfrac12y^{\top}Ay}
 \le\mathfrak C r^{2-\eta}\ifnocf.
\end{equation}
\cfout[.]
\end{athm}

\begin{aproof}
In our proof of \eqref{cl:approximate-rate} we distinguish between the case
\(n=1\) and the case \(n>1\).
We first prove \eqref{cl:approximate-rate} in the case
\begin{equation}\llabel{case-one}
 n=1\ifnocf.
\end{equation}
\cfload[.]
In the following let \(\eta\in(0,1)\) satisfy \(\eta=\delta\),
let \(\Gamma\in(0,\infty)\) and let \(\mathfrak C\in(0,\infty)\)
satisfy \(\mathfrak C=\Gamma/(\lambda(1-\delta)(2-\delta))\).
\startnewargseq
To prove \eqref{cl:approximate-rate}, let
\(G\colon\Sn{1}\to\R\) be convex and \unifell{\lambda}{\Lambda},
let \(f\in C^1(\R,\R)\) be convex, assume
\(G(0)=f(0)=0\), assume \(\grad{f}(0)=0\), assume for all
\(x,y\in\R\) that \(\abs{\grad{f}(x)-\grad{f}(y)}\le\Gamma\abs{x-y}\),
and assume for Lebesgue-almost all \(y\in\R\) that \(\grad{f}\) is
differentiable at \(y\) and
\(\abs{G(\Hess{f}(y))-1}\le\Gamma(1+\abs{y})^{-\delta}\) \cfload.
\startnewargseq
\argument{
 the assumption that \(G\) is \unifell{\lambda}{\Lambda};
}{
 that for all \(s,t\in\R\) with \(s\le t\) it holds that
 \begin{equation}\llabel{scalar-ellipticity}
  \lambda(t-s)\le G(t\mathbb I_1)-G(s\mathbb I_1)
  \le\Lambda(t-s)\dott
 \end{equation}
}
\argument{
 \lref{scalar-ellipticity};
 the assumption that \(G(0)=0\);
 the intermediate value theorem;
}{
 that there exists \(a\in[1/\Lambda,1/\lambda]\)
 which satisfies that
 \begin{equation}\llabel{scalar-root}
  G(a\mathbb I_1)=1\dott
 \end{equation}
}
\startnewargseq
\argument{
 \eqref{cl:decaying-error};
 \lref{scalar-ellipticity};
 \lref{scalar-root};
}{
 that for Lebesgue-almost all \(y\in\R\) it holds that
 \begin{equation}\llabel{scalar-error}
  \opnorm{\Hess{f}(y)-a\mathbb I_1}
  \le\frac{\Gamma}{\lambda}(1+\abs{y})^{-\delta}\dott
 \end{equation}
}
\argument{
 \lref{gradient-bound};
 \lref{scalar-error};
 the fundamental theorem of calculus for Lipschitz continuous functions;
}{
 that for all \(x\in\R\) it holds that
 \begin{equation}\llabel{scalar-integral}
  \abs{f(x)-f(0)-f'(0)x-\tfrac a2x^2}
  \le\frac{\Gamma}{\lambda}
  \int_0^{\abs{x}}(\abs{x}-t)(1+t)^{-\delta}\,\mathrm{d}t
  \le\frac{\Gamma\abs{x}^{2-\delta}}
  {\lambda(1-\delta)(2-\delta)}\dott
 \end{equation}
}
\argument{
 \lref{scalar-root};
 \lref{scalar-integral};
 the assumptions that \(f(0)=f'(0)=0\);
}{
 that for all \(r\in[1,\infty)\) it holds that
 \begin{equation}\llabel{scalar-rate}
  a\mathbb I_1\matge0,\qquad G(a\mathbb I_1)=1,
  \qquad\text{and}\qquad
  \sup_{x\in\ball[1]{r}{0}}\abs{f(x)-\tfrac12x^{\top}(a\mathbb I_1)x}
  \le\mathfrak C r^{2-\eta}\dott
 \end{equation}
}
This proves \eqref{cl:approximate-rate} in the case \(n=1\).

\startnewargseq
We now prove \eqref{cl:approximate-rate} in the case
\begin{equation}\llabel{case-higher}
 n>1\ifnocf.
\end{equation}
\cfload[.]
\argument{
 \cref{cv:interior-EK};
}{
 that there exist \(\sigma\in(0,1)\) and \(\mathbf K\in(0,\infty)\)
 which satisfy that for every convex \(J\colon\Sn{n}\to\R\) and every
 bounded \(H\in C(\ball{1}{0},\R)\) with the property that \(J\) is
 \unifell{\lambda}{\Lambda} and with the property that \(H\) is a
 \viscsol{} of \(J(\Hess{H})=0\) in \(\ball{1}{0}\) we have that
 \(H|_{\ball{1/2}{0}}\in C^2(\ball{1/2}{0},\R)\) and that for all
 \(x,y\in\ball{1/2}{0}\) with \(x\ne y\) it holds that
 \begin{equation}\llabel{unit-hessian-bound}
  \max\Bigl\{\opnorm{\Hess{H}(x)},
  \frac{\opnorm{\Hess{H}(x)-\Hess{H}(y)}}{\abs{x-y}^\sigma}\Bigr\}
  \le\mathbf K\bigl(\abs{J(0)}+\sup_{z\in\ball{1}{0}}\abs{H(z)}\bigr)\dott
 \end{equation}
}
\startnewargseq
\argument{
 \cite[Theorem~3.2]{CC};
}{
 that there exists \(\mathbf L\in(0,\infty)\) which satisfies that
 for all \(R\in(0,\infty)\), all bounded
 \(g\in C(\ball{R}{0},[0,\infty))\), and all
 \(v\in C(\R^n,\R)\) with the property that
 \(v|_{\ball{R}{0}}\) is a \viscsuper{} of
 \(\PucciM(\Hess{(v|_{\ball{R}{0}})})-g=0\) in \(\ball{R}{0}\) and with the property
 that for all \(x\in\R^n\) with \(\abs{x}=R\) it holds that \(v(x)\ge0\)
 we have that
 \begin{equation}\llabel{abp-estimate}
  \sup_{x\in\ball{R}{0}}\max\{-v(x),0\}
  \le\mathbf L R
  \Bigl(\int_{\ball{R}{0}}(g(x))^n\,\mathrm{d}x\Bigr)^{1/n}\dott
 \end{equation}
}
\startnewargseq
In the following let \(\eta\in(0,1)\) satisfy
\(\eta=\sigma\delta/(4(2-\delta))\), let \(\Gamma\in(0,\infty)\),
and let \(\mathbf C,\mathfrak C\in(0,\infty)\) satisfy
\begin{equation}\llabel{constants}
 \mathbf C=\max\Bigl\{1,
 \mathbf K\Bigl(1+\frac\Gamma2+\frac{1}{2n\lambda}\Bigr),
 \frac{2\mathbf L\Gamma}{(1-\delta)^{1/n}}\Bigr\}
 \quad\text{and}\quad
 \mathfrak C=\Gamma+31\mathbf C+\frac{800\mathbf C}{1-2^{-2\eta}}\ifnocf.
\end{equation}
\cfload[.]
\startnewargseq
To prove \eqref{cl:approximate-rate}, let
\(G\colon\Sn{n}\to\R\) be convex and \unifell{\lambda}{\Lambda},
let \(f\in C^1(\R^n,\R)\) be convex, assume that
\begin{equation}\llabel{normalization}
 G(0)=f(0)=0\qquad\text{and}\qquad\grad{f}(0)=0,
\end{equation}
assume for all \(x,y\in\R^n\) that
\begin{equation}\llabel{gradient-assumption}
 \abs{\grad{f}(x)-\grad{f}(y)}\le\Gamma\abs{x-y},
\end{equation}
and assume for Lebesgue-almost all \(y\in\R^n\) that \(\grad{f}\) is
differentiable at \(y\) and
\begin{equation}\llabel{error-assumption}
 \abs{G(\Hess{f}(y))-1}\le\Gamma(1+\abs{y})^{-\delta}\ifnocf.
\end{equation}
\cfload[.]
\startnewargseq
\argument{
 \lref{normalization};
 the assumption that \(f\) is convex;
}{
 that \llabel{nonnegative}for all \(x\in\R^n\) it holds that
 \(f(x)\ge f(0)+\ip{\grad{f}(0),x}=0\)\dott
}
\argument{
 \lref{normalization};
 \lref{gradient-assumption};
 \lref{nonnegative};
 the fundamental theorem of calculus;
}{
 that for all \(x\in\R^n\) it holds that
 \begin{equation}\llabel{basic-growth}
  0\le f(x)=\int_0^1\ip{\grad{f}(tx),x}\,\mathrm{d}t
  \le\frac\Gamma2\abs{x}^2\dott
 \end{equation}
}
\argument{
 \cref{cv:pucci-bounds} (applied with
 \(F\curvearrowleft G\) in the notation of \cref{cv:pucci-bounds});
}{
 that \(G\in C(\Sn{n},\R)\) and that for all \(A,B\in\Sn{n}\)
 it holds that
 \begin{equation}\llabel{operator-bounds}
  \PucciM(A-B)\le G(A)-G(B)\le\PucciP(A-B)
  \qquad\text{and}\qquad
  \abs{G(A)-G(B)}\le n\Lambda\opnorm{A-B}\dott
 \end{equation}
}
\argument{
 \lref{operator-bounds};
 the assumption that \(G\) is convex;
 \cite[Proposition~9.8]{CC} (applied for every \(R\in[2,\infty)\) with
 \(\lambda\curvearrowleft\lambda\),
 \(\Lambda\curvearrowleft n\Lambda\),
 \(F\curvearrowleft(\Sn{n}\ni A\mapsto1-G(-A)\in\R)\),
 \(g\curvearrowleft(\{x\in\R^n\colon\abs{x}=1\}\ni x\mapsto
 -R^{-2}f(Rx)\in\R)\)
 in the notation of \cite[Proposition~9.8]{CC});
}{
 that for all \(R\in[2,\infty)\) there exists
 \(v_R\in C(\overline{\ball{1}{0}},\R)\) which satisfies that
 \(v_R|_{\ball{1}{0}}\in C^2(\ball{1}{0},\R)\) and which satisfies
 for all \(x\in\ball{1}{0}\), \(y\in\R^n\) with \(\abs{y}=1\) that
 \begin{equation}\llabel{unit-replacement}
  1-G(-\Hess{v_R}(x))=0\qquad\text{and}\qquad v_R(y)=-R^{-2}f(Ry)\dott
 \end{equation}
}
In the following for every \(R\in[2,\infty)\) let \(h_R\colon\R^n\to\R\)
satisfy for all \(x\in\R^n\) that
\begin{equation}\llabel{replacement-definition}
 h_R(x)=
 \begin{cases}
  -R^2v_R(x/R)&\colon \abs{x}<R\\
  f(x)&\colon \abs{x}\ge R
 \end{cases}\ifnocf.
\end{equation}
\cfload[.]
\startnewargseq
\argument{
 \lref{unit-replacement};
 \lref{replacement-definition};
 the assumption that \(f\in C^1(\R^n,\R)\);
 the chain rule;
}{
 that for all \(R\in[2,\infty)\) it holds that \(h_R\in C(\R^n,\R)\), that
 \(h_R|_{\ball{R}{0}}\in C^2(\ball{R}{0},\R)\), and that for all
 \(x\in\ball{R}{0}\), \(y\in\R^n\backslash\ball{R}{0}\) it holds that
 \begin{equation}\llabel{replacement-equation}
  G(\Hess{h_R}(x))=G(-\Hess{v_R}(x/R))=1
  \qquad\text{and}\qquad h_R(y)=f(y)\dott
 \end{equation}
}
In the following for every \(R\in[2,\infty)\) let \(P_R\colon\R^n\to\R\)
satisfy for all \(x\in\R^n\) that
\begin{equation}\llabel{lower-barrier}
 P_R(x)=\frac{\abs{x}^2-R^2}{2n\lambda}\ifnocf.
\end{equation}
\cfload[.]
\startnewargseq
\argument{
 \lref{normalization};
 \lref{basic-growth};
 \lref{operator-bounds};
 \lref{replacement-equation};
 \lref{lower-barrier};
}{
 that for all \(R\in[2,\infty)\), \(x\in\ball{R}{0}\),
 \(y\in\R^n\) with \(\abs{y}=R\) it holds that
 \begin{equation}\llabel{quadratic-barriers}
  G((n\lambda)^{-1}\mathbb I_n)\ge1
  =G(\Hess{h_R}(x))>0=G(0)
  \qquad\text{and}\qquad
  P_R(y)=0\le h_R(y)=f(y)\le\frac{\Gamma R^2}{2}\dott
 \end{equation}
}
\argument{
 \lref{operator-bounds};
 \lref{lower-barrier};
 \lref{quadratic-barriers};
}{
 that for all \(R\in[2,\infty)\), \(x\in\ball{R}{0}\) it holds that
 \begin{equation}\llabel{barrier-inequalities}
  \begin{aligned}
   &\PucciM(\Hess{(h_R-P_R)}(x))
   \le G(\Hess{h_R}(x))-G((n\lambda)^{-1}\mathbb I_n)\le0\\
   &\text{and}\qquad \PucciM\bigl(\Hess{(\tfrac{\Gamma R^2}{2}-h_R)}(x)\bigr)
   \le G(0)-G(\Hess{h_R}(x))=-1\dott
  \end{aligned}
 \end{equation}
}
\argument{
 \lref{replacement-equation};
 \lref{lower-barrier};
 \lref{quadratic-barriers};
 \lref{barrier-inequalities};
 item~\ref{cv:strong-viscosity.item-super} in \cref{cv:strong-viscosity};
 \cite[Corollary~3.7(2)]{CC} (applied for every \(R\in[2,\infty)\) with
 \(\Omega\curvearrowleft\ball{R}{0}\) and
 \(u\curvearrowleft w|_{\overline{\ball{R}{0}}}\) for every
 \(w\in\{h_R-P_R,\tfrac{\Gamma R^2}{2}-h_R\}\)
 in the notation of \cite[Corollary~3.7(2)]{CC});
}{
 that for all \(R\in[2,\infty)\), \(x\in\ball{R}{0}\) it holds that
 \begin{equation}\llabel{replacement-bound}
  \frac{\abs{x}^2-R^2}{2n\lambda}\le h_R(x)\le\frac{\Gamma R^2}{2}\qquad \text{and}\qquad
  \sup_{y\in\ball{R}{0}}\abs{h_R(y)}
  \le\Bigl(\frac\Gamma2+\frac1{2n\lambda}\Bigr)R^2\dott
 \end{equation}
}
In the following for every \(R\in[2,\infty)\) let
\(H_R\colon\ball{1}{0}\to\R\) satisfy for all \(x\in\ball{1}{0}\) that
\begin{equation}\llabel{replacement-rescaling}
 H_R(x)=R^{-2}h_R(Rx)\ifnocf.
\end{equation}
\cfload[.]
\startnewargseq
\argument{
 \lref{replacement-equation};
 \lref{replacement-rescaling};
}{
 that \llabel{rescaling-continuity}for all \(R\in[2,\infty)\) it holds that
 \(H_R\in C(\ball{1}{0},\R)\)\dott
}
\argument{
 \lref{rescaling-continuity};
 \lref{replacement-equation};
 \lref{replacement-rescaling};
 \cref{cv:visc-transform} (applied for every \(R\in[2,\infty)\) with
 \(a\curvearrowleft R^{-2}\),
 \(b\curvearrowleft R\), \(z\curvearrowleft0\),
 \(U\curvearrowleft\ball{R}{0}\), \(V\curvearrowleft\ball{1}{0}\),
 \(u\curvearrowleft h_R|_{\ball{R}{0}}\), \(v\curvearrowleft H_R\),
 \(F\curvearrowleft(\ball{R}{0}\times\R\times\Sn{n}
 \ni(x,s,A)\mapsto G(A)-1\in\R)\),
 \(\mathbf F\curvearrowleft(\ball{1}{0}\times\R\times\Sn{n}
 \ni(x,s,A)\mapsto G(A)-1\in\R)\)
 in the notation of \cref{cv:visc-transform});
}{
 that for all \(R\in[2,\infty)\) it holds that \(H_R\) is a
 \viscsol{} of
 \begin{equation}\llabel{rescaled-equation}
  G(\Hess{H_R})-1=0
 \end{equation}
 in \(\ball{1}{0}\)\dott
}
\argument{
 \lref{replacement-bound};
 \lref{replacement-rescaling};
}{
 that for all \(R\in[2,\infty)\), \(x\in\ball{1}{0}\) it holds that
 \begin{equation}\llabel{rescaled-bounds}
  \Hess{H_R}(x)=\Hess{h_R}(Rx)
  \qquad\text{and}\qquad
  \sup_{y\in\ball{1}{0}}\abs{H_R(y)}\le\frac\Gamma2+\frac1{2n\lambda}\dott
 \end{equation}
}
\argument{
 \lref{unit-hessian-bound};
 \lref{rescaled-equation};
 \lref{rescaled-bounds};
}{
 that for all \(R\in[2,\infty)\), \(x,y\in\ball{R/2}{0}\) it holds that
 \begin{equation}\label{cl:replacement-EK}
  \opnorm{\Hess{h_R}(x)}\le\mathbf C
  \qquad\text{and}\qquad
  \opnorm{\Hess{h_R}(x)-\Hess{h_R}(y)}
  \le\mathbf C R^{-\sigma}\abs{x-y}^\sigma\dott
 \end{equation}
}
\argument{
 \lref{gradient-assumption};
 \lref{error-assumption};
 \lref{operator-bounds};
 \cref{cv:strong-viscosity} (applied with
 \(U\curvearrowleft\R^n\), \(F\curvearrowleft G\), \(v\curvearrowleft f\),
 \(f\curvearrowleft(\R^n\ni x\mapsto1-\Gamma(1+\abs{x})^{-\delta}\in\R)\)
 in the notation of \cref{cv:strong-viscosity});
}{
 that \(f\) is a \viscsub{} of
 \begin{equation}\llabel{viscosity-lower}
  G(\Hess{f})-1+\Gamma(1+\abs{x})^{-\delta}=0
 \end{equation}
 in \(\R^n\)\dott
}
\argument{
 \lref{operator-bounds};
 \lref{replacement-equation};
 \lref{viscosity-lower};
}{
 that for all \(R\in[2,\infty)\) it holds that
 \((f-h_R)|_{\ball{R}{0}}\) is a \viscsub{} of
 \begin{equation}\llabel{difference-subsolution}
  \PucciP(\Hess{((f-h_R)|_{\ball{R}{0}})})+\Gamma(1+\abs{x})^{-\delta}=0
 \end{equation}
 in \(\ball{R}{0}\)\dott
}
\argument{
 \lref{gradient-assumption};
 \lref{error-assumption};
 \lref{operator-bounds};
 \cref{cv:strong-viscosity} (applied with
 \(U\curvearrowleft\R^n\), \(F\curvearrowleft G\), \(v\curvearrowleft f\),
 \(f\curvearrowleft(\R^n\ni x\mapsto1+\Gamma(1+\abs{x})^{-\delta}\in\R)\)
 in the notation of \cref{cv:strong-viscosity});
}{
 that \(f\) is a \viscsuper{} of
 \begin{equation}\llabel{viscosity-upper}
  G(\Hess{f})-1-\Gamma(1+\abs{x})^{-\delta}=0
 \end{equation}
 in \(\R^n\)\dott
}
\argument{
 \lref{operator-bounds};
 \lref{replacement-equation};
 \lref{viscosity-upper};
}{
 that for all \(R\in[2,\infty)\) it holds that
 \((f-h_R)|_{\ball{R}{0}}\) is a \viscsuper{} of
 \begin{equation}\llabel{difference-supersolution}
  \PucciM(\Hess{((f-h_R)|_{\ball{R}{0}})})-\Gamma(1+\abs{x})^{-\delta}=0
 \end{equation}
 in \(\ball{R}{0}\)\dott
}
\argument{
 \lref{difference-subsolution};
 \lref{difference-supersolution};
 the fact that for all \(A\in\Sn{n}\) it holds that
 \(\PucciM(-A)=-\PucciP(A)\);
}{
 that for all \(R\in[2,\infty)\), \(s\in\{-1,1\}\) it holds that
 \((s(f-h_R))|_{\ball{R}{0}}\) is a \viscsuper{} of
 \begin{equation}\llabel{signed-differences}
  \PucciM(\Hess{((s(f-h_R))|_{\ball{R}{0}})})-\Gamma(1+\abs{x})^{-\delta}=0
 \end{equation}
 in \(\ball{R}{0}\)\dott
}
\argument{
 \lref{abp-estimate};
 \lref{replacement-equation};
 \lref{signed-differences};
}{
 that for all \(R\in[2,\infty)\) it holds that
 \begin{equation}\llabel{replacement-integral}
  \sup_{x\in\ball{R}{0}}\abs{f(x)-h_R(x)}
  \le\mathbf L\Gamma R
  \Bigl(\int_{\ball{R}{0}}(1+\abs{x})^{-n\delta}\,\mathrm{d}x\Bigr)^{1/n}\dott
 \end{equation}
}
\argument{
 the fact that for all \(R\in(0,\infty)\) it holds that
 \(\int_{\ball{R}{0}}(1+\abs{x})^{-n\delta}\,\mathrm{d}x
 =n(\int_{\ball{1}{0}}1\,\mathrm{d}x)
 \int_0^R t^{n-1}(1+t)^{-n\delta}\,\mathrm{d}t\);
 the fact that \(\int_{\ball{1}{0}}1\,\mathrm{d}x\le2^n\);
 the assumption that \(\delta\in(0,1)\);
}{
 that for all \(R\in[2,\infty)\) it holds that
 \begin{equation}\llabel{forcing-integral}
  \int_{\ball{R}{0}}(1+\abs{x})^{-n\delta}\,\mathrm{d}x
  \le n2^n\int_0^R t^{n(1-\delta)-1}\,\mathrm{d}t
  =\frac{2^n}{1-\delta}R^{n(1-\delta)}\dott
 \end{equation}
}
\argument{
 \lref{replacement-integral};
 \lref{forcing-integral};
 the fact that \(\mathbf C\ge2\mathbf L\Gamma/(1-\delta)^{1/n}\);
}{
 that for all \(R\in[2,\infty)\) it holds that
 \begin{equation}\label{cl:replacement}
  \sup_{x\in\ball{R}{0}}\abs{f(x)-h_R(x)}
  \le\frac{2\mathbf L\Gamma}{(1-\delta)^{1/n}}R^{2-\delta}
  \le\mathbf C R^{2-\delta}\dott
 \end{equation}
}
\argument{
 \eqref{cl:replacement-EK};
 the fact that for all \(R\in[2,\infty)\),
 \(x\in\ball{R/2}{0}\) it holds that
 \(h_R(x)=h_R(0)+\ip{\grad{h_R}(0),x}
 +\int_0^1(1-t)x^{\top}\Hess{h_R}(tx)x\,\mathrm{d}t\);
}{
 that for all \(R\in[2,\infty)\), \(x\in\ball{R/2}{0}\) it holds that
 \begin{equation}\llabel{taylor-error}
  \abs{h_R(x)-h_R(0)-\ip{\grad{h_R}(0),x}
  -\tfrac12x^{\top}\Hess{h_R}(0)x}
  \le\mathbf C R^{-\sigma}\abs{x}^{2+\sigma}\dott
 \end{equation}
}
\argument{
 \eqref{cl:replacement};
 \lref{taylor-error};
}{
 that for all \(R\in[2,\infty)\), \(r\in[1,R/2]\) it holds that
 \begin{equation}\label{cl:two-errors}
  \sup_{x\in\ball{r}{0}}
  \abs{f(x)-h_R(0)-\ip{\grad{h_R}(0),x}
  -\tfrac12x^{\top}\Hess{h_R}(0)x}
  \le\mathbf C(R^{2-\delta}+R^{-\sigma}r^{2+\sigma})\dott
 \end{equation}
}
In the following let \(\beta\in(1,\infty)\) satisfy
\(\beta=1+\delta/(2(2-\delta))\) and for every \(r\in[1,\infty)\)
let \(\mathcal P_r\colon\R^n\to\R\) satisfy for all \(x\in\R^n\) that
\begin{equation}\llabel{polynomials}
 \mathcal P_r(x)=h_{2r^\beta}(0)
 +\ip{\grad{h_{2r^\beta}}(0),x}
 +\tfrac12x^{\top}\Hess{h_{2r^\beta}}(0)x\ifnocf.
\end{equation}
\cfload[.]
\startnewargseq
\argument{
 \eqref{cl:two-errors};
 \lref{polynomials};
 the fact that \(\beta(2-\delta)=2-\delta/2\),
 \((\beta-1)\sigma=2\eta<\delta/2\); the fact that \(\beta>1\);
}{
 that for all \(r\in[1,\infty)\) it holds that
 \begin{equation}\label{cl:polynomial-approximants}
  \sup_{x\in\ball{r}{0}}\abs{f(x)-\mathcal P_r(x)}
  \le5\mathbf C r^{2-2\eta}\dott
 \end{equation}
}
\argument{
 \lref{replacement-equation};
 \eqref{cl:replacement-EK};
 \lref{polynomials};
}{
 that for all \(r\in[1,\infty)\) there exist
 \(c_r\in\R\), \(b_r\in\R^n\), \(\mathcal A_r\in\Sn{n}\)
 which satisfy for all \(x\in\R^n\) that
 \begin{equation}\llabel{polynomial-coefficients}
  \mathcal P_r(x)=c_r+\ip{b_r,x}+\tfrac12x^{\top}\mathcal A_rx,
  \qquad G(\mathcal A_r)=1,
  \qquad\text{and}\qquad\opnorm{\mathcal A_r}\le\mathbf C\dott
 \end{equation}
}
\startnewargseq
\argument{
 \eqref{cl:polynomial-approximants};
 the fact that \(0<2\eta<1\);
}{
 that for all \(r\in[1,\infty)\), \(s\in[r,2r]\) it holds that
 \begin{equation}\llabel{polynomial-comparison}
  \sup_{x\in\ball{r}{0}}\abs{\mathcal P_s(x)-\mathcal P_r(x)}
  \le5\mathbf C(r^{2-2\eta}+s^{2-2\eta})
  \le25\mathbf C r^{2-2\eta}\dott
 \end{equation}
}
\argument{
 \lref{polynomial-coefficients};
}{
 that for all \(r\in[1,\infty)\), \(s\in[r,2r]\),
 \(e\in\R^n\) with \(\abs{e}=1\) it holds that
 \begin{equation}\llabel{central-difference}
  \frac{r^2}{4}e^{\top}(\mathcal A_s-\mathcal A_r)e
  =\sum_{t\in\{-1,1\}}
  \biggl(\mathcal P_s\biggl(\frac{tr e}{2}\biggr)
  -\mathcal P_r\biggl(\frac{tr e}{2}\biggr)
  -\mathcal P_s(0)+\mathcal P_r(0)\biggr)\dott
 \end{equation}
}
\argument{
 \lref{polynomial-comparison};
 \lref{central-difference};
 the fact that for all \(H\in\Sn{n}\) it holds that
 \(\opnorm{H}=\sup_{e\in\R^n,\,\abs{e}=1}\abs{e^{\top}He}\);
}{
 that for all \(r\in[1,\infty)\), \(s\in[r,2r]\) it holds that
 \begin{equation}\llabel{coefficient-comparison}
  \opnorm{\mathcal A_s-\mathcal A_r}
  \le\frac{16}{r^2}\sup_{x\in\ball{r}{0}}
  \abs{\mathcal P_s(x)-\mathcal P_r(x)}
  \le400\mathbf C r^{-2\eta}\dott
 \end{equation}
}
\argument{
 \lref{coefficient-comparison};
 the fact that for all \(j,k\in\N_0\) with \(j<k\)
 it holds that
 \(\mathcal A_{2^k}-\mathcal A_{2^j}
 =\sum_{i=j}^{k-1}(\mathcal A_{2^{i+1}}-\mathcal A_{2^i})\);
 the fact that for all \(j,k\in\N_0\) with \(j<k\)
 it holds that
 \(\sum_{i=j}^{k-1}2^{-2\eta i}
 =(2^{-2\eta j}-2^{-2\eta k})/(1-2^{-2\eta})\);
}{
 that for all \(j,k\in\N_0\) with \(j<k\)
 it holds that
 \begin{equation}\llabel{dyadic-coefficients}
  \opnorm{\mathcal A_{2^k}-\mathcal A_{2^j}}
  \le400\mathbf C\sum_{i=j}^{k-1}2^{-2\eta i}
  \le\frac{400\mathbf C}{1-2^{-2\eta}}2^{-2\eta j}\dott
 \end{equation}
}
\argument{
 \lref{dyadic-coefficients};
 the fact that \(\Sn{n}\) is complete;
}{
 that there exists \(A\in\Sn{n}\) which satisfies that
 \begin{equation}\llabel{matrix-limit}
  \limsup_{j\to\infty}\opnorm{\mathcal A_{2^j}-A}=0\dott
 \end{equation}
}
\startnewargseq
\argument{
 \lref{dyadic-coefficients};
 \lref{matrix-limit};
}{
 that for all \(j\in\N_0\) it holds that
 \begin{equation}\llabel{dyadic-matrix-rate}
  \opnorm{\mathcal A_{2^j}-A}
  \le\frac{400\mathbf C}{1-2^{-2\eta}}2^{-2\eta j}\dott
 \end{equation}
}
\argument{
 \lref{coefficient-comparison};
 \lref{dyadic-matrix-rate};
 the fact that for all \(r\in[1,\infty)\) there exists
 \(j\in\N_0\) such that \(2^j\le r<2^{j+1}\);
}{
 that for all \(r\in[1,\infty)\) it holds that
 \begin{equation}\label{cl:matrix-rate}
  \opnorm{\mathcal A_r-A}
  \le\frac{1600\mathbf C}{1-2^{-2\eta}}r^{-2\eta}\dott
 \end{equation}
}
\argument{
 \lref{basic-growth};
 \eqref{cl:polynomial-approximants};
 \lref{polynomial-coefficients};
}{
 that for all \(r\in[1,\infty)\), \(t\in(0,r)\),
 \(e\in\R^n\) with \(\abs{e}=1\) it holds that
 \begin{equation}\llabel{affine-coefficients}
  \abs{c_r}\le5\mathbf C r^{2-2\eta}
  \qquad\text{and}\qquad
  t\abs{\ip{b_r,e}}
  \le10\mathbf C r^{2-2\eta}+\frac{\Gamma+\mathbf C}{2}t^2\dott
 \end{equation}
}
\argument{
 \lref{affine-coefficients};
 the fact that for all \(r\in[1,\infty)\) it holds that
 \(r^{1-\eta}/2\in(0,r)\);
 the fact that for all \(b\in\R^n\) it holds that
 \(\abs{b}=\sup_{e\in\R^n,\,\abs{e}=1}\abs{\ip{b,e}}\);
}{
 that for all \(r\in[1,\infty)\) it holds that
 \begin{equation}\llabel{linear-coefficient}
  \abs{b_r}\le(\Gamma+21\mathbf C)r^{1-\eta}\dott
 \end{equation}
}
\argument{
 \eqref{cl:polynomial-approximants};
 \lref{polynomial-coefficients};
 \eqref{cl:matrix-rate};
}{
 that for all \(r\in[1,\infty)\) it holds that
 \begin{equation}\llabel{quadratic-error}
  \sup_{x\in\ball{r}{0}}
  \abs{f(x)-\tfrac12x^{\top}Ax}
  \le\biggl(5\mathbf C+\frac{800\mathbf C}{1-2^{-2\eta}}\biggr)
  r^{2-2\eta}+\abs{c_r}+r\abs{b_r}\dott
 \end{equation}
}
\argument{
 \lref{affine-coefficients};
 \lref{linear-coefficient};
 \lref{quadratic-error};
}{
 that for all \(r\in[1,\infty)\) it holds that
 \begin{equation}\llabel{final-rate}
  \sup_{x\in\ball{r}{0}}\abs{f(x)-\tfrac12x^{\top}Ax}
  \le\mathfrak C r^{2-\eta}\dott
 \end{equation}
}
\argument{
 \lref{final-rate};
}{
 that for all \(r\in[1,\infty)\), \(x\in\R^n\) it holds that
 \begin{equation}\llabel{scaled-error}
  \abs{r^{-2}f(rx)-\tfrac12x^{\top}Ax}
  \le\mathfrak C r^{-\eta}(1+\abs{x})^{2-\eta}\dott
 \end{equation}
}
\argument{
 \lref{basic-growth};
 \lref{scaled-error};
 the fact that \(\eta>0\);
}{
 that for all \(x\in\R^n\) it holds that
 \begin{equation}\llabel{scaled-limit}
  0\le\lim_{r\to\infty}r^{-2}f(rx)=\tfrac12x^{\top}Ax\dott
 \end{equation}
}
\argument{
 \lref{scaled-limit};
}{
 that \(A\matge0\)\dott
}
\argument{
 \lref{operator-bounds};
 \lref{polynomial-coefficients};
 \lref{matrix-limit};
}{
 that \llabel{limit-properties}\(G(A)=1\) and \(\opnorm{A}\le\mathbf C\)\dott
}
\argument{
 \lref{limit-properties};
 \lref{final-rate};
 the fact that \(A\matge0\);
 the fact that \(\Gamma\), \(G\), and \(f\) were arbitrary;
}{
 \eqref{cl:approximate-rate} in the case \(n>1\)\dott
}
\end{aproof}

\subsection{Transverse slices and the quadratic kernel}\label{cl:slicing}

In this subsection we show that the restriction of the solution to a hyperplane which is
orthogonal to the recession direction and passes through a point of the contact set almost
solves the equation in the remaining $n-1$ variables (see \cref{cl:slice} below), deduce
from \cref{cl:approximate-Liouville} above the uniqueness of the blow-down and the convergence
rate (see \cref{cl:ray-rate} below), and identify the kernel of the Hessian of the
blow-down by means of the sign criterion of \cref{geo:derivative-section} for $n\geq3$ (see
\cref{cl:kernel-line} below).
\begin{athm}{proposition}{cl:slice}
Let \(n\in\mathbb N\backslash\{1\}\), \(\lambda,\Lambda\in(0,\infty)\).
Then there exists \(\delta\in(0,1)\) such that for every convex
\(F\in C^1(\Sn{n},\R)\), every \(u\in C(\R^n,\R)\), and every
\(\nu\in\R^n\) with \(F(0)=u(0)=0\), \(\abs{\nu}=1\),
and \(\rec(u^{-1}(\{0\}))=[0,\infty)\nu\),
with the property that \(F\) is \unifell{\lambda}{\Lambda},
and with the property that \(u\) is a \viscsol{} of
\(\max\{-u,F(\Hess{u})-1\}=0\) in \(\R^n\)
we have that there exists \(\mathfrak C\in(0,\infty)\) which satisfies that for every
\(J\in\R^{n\times(n-1)}\) and every \(f\colon\R^{n-1}\to\R\)
with \(J^{\top}J=\mathbb I_{n-1}\) and \(J^{\top}\nu=0\)
and with the property that for all \(y\in\R^{n-1}\)
it holds that
\begin{equation}\label{cl:slice-definition}
 f(y)=u(Jy)
\end{equation}
we have that \(f\in C^1(\R^{n-1},\R)\) and that for Lebesgue-almost all
\(y\in\R^{n-1}\) it holds that
\(\grad{f}\) is differentiable at \(y\) and that
\begin{equation}\label{cl:slice-error}
 \abs{F(J\Hess{f}(y)J^{\top})-1}\le\mathfrak C(1+\abs{y})^{-\delta}\ifnocf.
\end{equation}
\cfout[.]
\end{athm}

\begin{aproof}
\argument{
 \cref{cv:interior-EK};
}{
 that there exist \(\varepsilon\in(0,1)\), \(\mathbf C\in(0,\infty)\)
 which satisfy that for every convex \(\mathbf F\colon\Sn{n}\to\R\)
 and every bounded \(w\in C(\ball{1}{0},\R)\) with the property that
 \(\mathbf F\) is \unifell{\lambda}{\Lambda} and with the property
 that \(w\) is a \viscsol{} of \(\mathbf F(\Hess{w})=0\)
 in \(\ball{1}{0}\) we have that
 \(w|_{\ball{1/2}{0}}\in C^2(\ball{1/2}{0},\R)\) and that for all
 \(x,z\in\ball{1/2}{0}\) it holds that
 \begin{equation}\llabel{interior-estimate}
  \opnorm{\Hess{w}(x)-\Hess{w}(z)}
  \le\mathbf C\biggl(\abs{\mathbf F(0)}
  +\sup_{a\in\ball{1}{0}}\abs{w(a)}\biggr)\abs{x-z}^\varepsilon\dott
 \end{equation}
}
\startnewargseq
In the following let \(\delta\in(0,1)\) satisfy
\(\delta=\varepsilon/(4(1+\varepsilon))\).
\startnewargseq
To prove \eqref{cl:slice-error}, let
\(F\in C^1(\Sn{n},\R)\) be convex and \unifell{\lambda}{\Lambda},
let \(u\in C(\R^n,\R)\) satisfy that \(u\) is a \viscsol{} of
\(\max\{-u,F(\Hess{u})-1\}=0\) in \(\R^n\), assume
\(F(0)=u(0)=0\), and let \(\nu\in\R^n\) satisfy \(\abs{\nu}=1\)
and \(\rec(u^{-1}(\{0\}))=[0,\infty)\nu\) \cfload.
\startnewargseq
\argument{
 \cref{cv:global-bound};
}{
 that
 \begin{equation}\llabel{regularity}
  u\in C^1(\R^n,\R)
  \qquad\text{and}\qquad
  u|_{u^{-1}((0,\infty))}\in C^2(u^{-1}((0,\infty)),\R)
 \end{equation}
 and that there exists \(\mathfrak L\in(0,\infty)\) which satisfies
 for all \(x,z\in\R^n\) that
 \begin{equation}\llabel{global-gradient}
  \abs{\grad{u}(x)-\grad{u}(z)}\le\mathfrak L\abs{x-z}\dott
 \end{equation}
}
\startnewargseq
\argument{
 \lref{regularity};
 the assumption that \(u\) is a \viscsol{} of
 \(\max\{-u,F(\Hess{u})-1\}=0\) in \(\R^n\);
}{
 that for all \(x\in u^{-1}((0,\infty))\) it holds that
 \begin{equation}\llabel{positive-equation}
  F(\Hess{u}(x))=1\dott
 \end{equation}
}
\argument{
 \cref{cv:sharp};
}{
 that \(u^{-1}(\{0\})\) is closed and convex and that for all
 \(x\in\R^n\) it holds that
 \begin{equation}\llabel{contact-growth}
  0\le u(x)\le\frac{\abs{x}^2}{2\lambda}\dott
 \end{equation}
}
In the following let \(q\colon\R^n\to\R\) satisfy for all
\(x\in\R^n\) that
\begin{equation}\llabel{q-definition}
 q(x)=-\ip{\grad{u}(x),\nu}
\end{equation}
and let \(E\subseteq\R^n\) satisfy
\begin{equation}\llabel{equatorial-neighborhood}
 E=\{x\in\R^n\colon (\tfrac34\le\abs{x}\le\tfrac54)
 \wedge(\abs{\ip{x,\nu}}\le\tfrac14)\}\ifnocf.
\end{equation}
\cfload[.]
\startnewargseq
\argument{
 \lref{regularity};
 \lref{q-definition};
 item~\ref{cl:ray-growth.item-common-power} in \cref{cl:ray-growth}
 (applied with \(\alpha\curvearrowleft\max\{3-n,0\}/2\),
 \(b\curvearrowleft((0,\infty)\ni R\mapsto q(-R\nu)\in\R)\)
 in the notation of \cref{cl:ray-growth});
}{
 that \(q\in C(\R^n,\R)\) and that there exists
 \(\mathfrak B\in(0,\infty)\) which satisfies for all
 \(x\in\R^n\) that
 \begin{equation}\llabel{q-growth}
  0\le q(x)\le\mathfrak B(1+\abs{x})^{3/4}\dott
 \end{equation}
}
\startnewargseq
\argument{
 \lref{equatorial-neighborhood};
 the assumption that \(\abs{\nu}=1\);
}{
 that \llabel{compact-neighborhood}\(E\) is compact and that
 \(E\subseteq\R^n\backslash[0,\infty)\nu\)\dott
}
\argument{
 \lref{contact-growth};
 \lref{compact-neighborhood};
 item~\ref{geo:recession.item-exclusion} in \cref{geo:recession}
 (applied with \(K\curvearrowleft u^{-1}(\{0\})\),
 \(z\curvearrowleft0\),
 \((\mathbf K_R)_{R\in[1,\infty)}
 \curvearrowleft(\{R^{-1}x\colon x\in u^{-1}(\{0\})\})_{R\in[1,\infty)}\)
 in the notation of \cref{geo:recession});
}{
 that there exists \(\rho\in[1,\infty)\) which satisfies for all
 \(R\in[\rho,\infty)\), \(x\in E\) that
 \begin{equation}\llabel{equatorial-exclusion}
  u(Rx)>0\dott
 \end{equation}
}
\startnewargseq
In the following let \(\mathbf A,\mathfrak C\in(0,\infty)\) satisfy
\begin{equation}\llabel{constants}
 \mathbf A=64\mathfrak B+\mathbf C\Bigl(1+\frac{25}{2\lambda}\Bigr)
 \qquad\text{and}\qquad
 \mathfrak C=\max\{2^{1+\delta}n\Lambda\mathbf A,
 (1+\rho)^\delta(1+(n-1)\Lambda\mathfrak L)\}\ifnocf.
\end{equation}
\cfload[.]
\startnewargseq

We claim that for every \(J\in\R^{n\times(n-1)}\) and every
\(f\colon\R^{n-1}\to\R\)
with \(J^{\top}J=\mathbb I_{n-1}\) and \(J^{\top}\nu=0\)
and with the property that for all \(y\in\R^{n-1}\)
it holds that \(f(y)=u(Jy)\)
we have that \(f\in C^1(\R^{n-1},\R)\) and that for Lebesgue-almost all
\(y\in\R^{n-1}\) it holds that \(\grad{f}\) is differentiable at \(y\) and that
\begin{equation}\llabel{uniform-slice-error}
 \abs{F(J\Hess{f}(y)J^{\top})-1}\le\mathfrak C(1+\abs{y})^{-\delta}\ifnocf.
\end{equation}
\cfload[.]
To prove \lref{uniform-slice-error}, let
\(J\in\R^{n\times(n-1)}\) satisfy \(J^{\top}J=\mathbb I_{n-1}\)
and \(J^{\top}\nu=0\) and let \(f\colon\R^{n-1}\to\R\) satisfy for all
\(y\in\R^{n-1}\) that
\begin{equation}\llabel{slice-definition}
 f(y)=u(Jy)\ifnocf.
\end{equation}
\cfload[.]
\startnewargseq
\argument{
 the assumption that \(J^{\top}J=\mathbb I_{n-1}\);
 the assumption that \(J^{\top}\nu=0\) and \(\abs{\nu}=1\);
}{
 that for all \(y\in\R^{n-1}\), \(x\in\R^n\) it holds that
 \begin{equation}\llabel{orthogonal-decomposition}
  JJ^{\top}+\nu\nu^{\top}=\mathbb I_n,\qquad
  \abs{Jy}=\abs{y},\qquad\text{and}\qquad
  \abs{J^{\top}x}\le\abs{x}\dott
 \end{equation}
}
\argument{
 \lref{equatorial-neighborhood};
 \lref{orthogonal-decomposition};
 the assumption that \(J^{\top}\nu=0\);
}{
 that for all \(y\in\R^{n-1}\), \(x\in\R^n\) with
 \(\abs{y}\ge\rho\) and \(\abs{x-Jy}\le\abs{y}/4\) it holds that
 \begin{equation}\llabel{normalized-ball}
  \frac34\le\frac{\abs{x}}{\abs{y}}\le\frac54,
  \qquad\frac{\abs{\ip{x,\nu}}}{\abs{y}}\le\frac14,
  \qquad\text{and}\qquad\frac{x}{\abs{y}}\in E\dott
 \end{equation}
}
\argument{
 \lref{equatorial-exclusion};
 \lref{normalized-ball};
}{
 that for all \(y\in\R^{n-1}\) with \(\abs{y}\ge\rho\)
 it holds that
 \begin{equation}\label{cl:slice-balls}
  \overline{\ball{\frac{\abs{y}}4}{Jy}}\subseteq u^{-1}((0,\infty))\dott
 \end{equation}
}
In the following for every \(y\in\R^{n-1}\) with \(\abs{y}\ge\rho\)
let \(\mathbf u_y\colon\R^n\to\R\) and let
\(\mathbf q_y\colon\R^n\to\R\) satisfy for all \(x\in\R^n\) that
\begin{equation}\llabel{slice-rescalings}
 \mathbf u_y(x)=\frac{16}{\abs{y}^2}
 u\biggl(Jy+\frac{\abs{y}}4x\biggr)
 \qquad\text{and}\qquad
 \mathbf q_y(x)=\frac4{\abs{y}}
 q\biggl(Jy+\frac{\abs{y}}4x\biggr)\ifnocf.
\end{equation}
\cfload[.]
\startnewargseq
\argument{
 \lref{regularity};
 \eqref{cl:slice-balls};
 \lref{slice-rescalings};
}{
 that for all \(y\in\R^{n-1}\) with \(\abs{y}\ge\rho\) it holds that
 \begin{equation}\llabel{rescaled-regularity}
  \mathbf u_y|_{\ball{1}{0}}\in C^2(\ball{1}{0},\R)\dott
 \end{equation}
}
\argument{
 \lref{q-definition};
 \lref{slice-rescalings};
 \lref{rescaled-regularity};
}{
 that for all \(y\in\R^{n-1}\), \(x\in\ball{1}{0}\) with
 \(\abs{y}\ge\rho\) it holds that
 \(\mathbf q_y|_{\ball{1}{0}}\in C^1(\ball{1}{0},\R)\) and that
 \begin{equation}\llabel{rescaled-derivatives}
  \Hess{\mathbf u_y}(x)
  =(\Hess{u})\biggl(Jy+\frac{\abs{y}}4x\biggr)
  \qquad\text{and}\qquad
  \grad{\mathbf q_y}(x)=-\Hess{\mathbf u_y}(x)\nu\dott
 \end{equation}
}
\argument{
 \lref{q-growth};
 \lref{slice-rescalings};
 the fact that for all \(y\in\R^{n-1}\), \(x\in\ball{1}{0}\)
 with \(\abs{y}\ge\rho\) it holds that
 \(1+\abs{Jy+\abs{y}x/4}\le9\abs{y}/4\);
}{
 that for all \(y\in\R^{n-1}\), \(x\in\ball{1}{0}\) with
 \(\abs{y}\ge\rho\) it holds that
 \begin{equation}\llabel{rescaled-q-bound}
  0\le\mathbf q_y(x)\le8\mathfrak B\abs{y}^{-1/4}\dott
 \end{equation}
}
\argument{
 \lref{positive-equation};
 \eqref{cl:slice-balls};
 \lref{rescaled-derivatives};
}{
 that for all \(y\in\R^{n-1}\), \(x\in\ball{1}{0}\) with
 \(\abs{y}\ge\rho\) it holds that
 \begin{equation}\llabel{rescaled-classical-equation}
  F(\Hess{\mathbf u_y}(x))=1\dott
 \end{equation}
}
\argument{
 \lref{rescaled-regularity};
 \lref{rescaled-classical-equation};
 \cref{cv:strong-viscosity} (applied for every
 \(y\in\R^{n-1}\) with \(\abs{y}\ge\rho\), with
 \(U\curvearrowleft\ball{1}{0}\),
 \(v\curvearrowleft\mathbf u_y|_{\ball{1}{0}}\),
 \(N\curvearrowleft\emptyset\),
 \(f\curvearrowleft(\ball{1}{0}\ni x\mapsto1\in\R)\)
 in the notation of \cref{cv:strong-viscosity});
}{
 that for all \(y\in\R^{n-1}\) with \(\abs{y}\ge\rho\) it holds that
 \(\mathbf u_y|_{\ball{1}{0}}\) is a \viscsol{} of
 \begin{equation}\llabel{rescaled-equation}
  F(\Hess{(\mathbf u_y|_{\ball{1}{0}})})-1=0
 \end{equation}
 in \(\ball{1}{0}\)\dott
}
\argument{
 \lref{contact-growth};
 \lref{slice-rescalings};
 the fact that for all \(y\in\R^{n-1}\), \(x\in\ball{1}{0}\)
 it holds that \(\abs{Jy+\abs{y}x/4}\le5\abs{y}/4\);
}{
 that for all \(y\in\R^{n-1}\), \(x\in\ball{1}{0}\) with
 \(\abs{y}\ge\rho\) it holds that
 \begin{equation}\llabel{rescaled-growth}
  0\le\mathbf u_y(x)\le\frac{25}{2\lambda}\dott
 \end{equation}
}
\argument{
 \lref{interior-estimate};
 \lref{rescaled-growth};
 \lref{rescaled-equation};
}{
 that for all \(y\in\R^{n-1}\), \(x,z\in\ball{1/2}{0}\) with
 \(\abs{y}\ge\rho\) it holds that
 \begin{equation}\llabel{rescaled-hessian-holder}
  \opnorm{\Hess{\mathbf u_y}(x)-\Hess{\mathbf u_y}(z)}
  \le\mathbf C\biggl(1+\frac{25}{2\lambda}\biggr)\abs{x-z}^\varepsilon\dott
 \end{equation}
}
\argument{
 \lref{rescaled-derivatives};
 \lref{rescaled-hessian-holder};
 the assumption that \(\abs{\nu}=1\);
}{
 that for all \(y\in\R^{n-1}\), \(x,z\in\ball{1/2}{0}\) with
 \(\abs{y}\ge\rho\) it holds that
 \begin{equation}\llabel{rescaled-gradient-holder}
  \abs{\grad{\mathbf q_y}(x)-\grad{\mathbf q_y}(z)}
  \le\mathbf C\biggl(1+\frac{25}{2\lambda}\biggr)\abs{x-z}^\varepsilon\dott
 \end{equation}
}
\argument{
 \lref{rescaled-gradient-holder};
 the fundamental theorem of calculus;
}{
 that for all \(y\in\R^{n-1}\), \(e\in\R^n\), \(t\in(0,1/2)\)
 with \(\abs{y}\ge\rho\), \(\abs{e}=1\) it holds that
 \begin{equation}\llabel{rescaled-taylor}
  \abs{\mathbf q_y(te)-\mathbf q_y(0)-t\ip{\grad{\mathbf q_y}(0),e}}
  \le\mathbf C\biggl(1+\frac{25}{2\lambda}\biggr)t^{1+\varepsilon}\dott
 \end{equation}
}
\argument{
 \lref{rescaled-q-bound};
 \lref{rescaled-taylor};
}{
 that for all \(y\in\R^{n-1}\), \(e\in\R^n\), \(t\in(0,1/2)\)
 with \(\abs{y}\ge\rho\) and \(\abs{e}=1\) it holds that
 \begin{equation}\llabel{derivative-estimate}
  \abs{\ip{\grad{\mathbf q_y}(0),e}}
  \le\frac{16\mathfrak B\abs{y}^{-1/4}}{t}
  +\mathbf C\biggl(1+\frac{25}{2\lambda}\biggr)t^\varepsilon\dott
 \end{equation}
}
\argument{
 \lref{derivative-estimate};
 the fact that for all \(y\in\R^{n-1}\) with \(\abs{y}\ge\rho\)
 it holds that \(\abs{y}^{-1/(4(1+\varepsilon))}/4\in(0,1/2)\);
 the fact that \(\delta=\varepsilon/(4(1+\varepsilon))\);
}{
 that for all \(y\in\R^{n-1}\) and \(e\in\R^n\) with
 \(\abs{y}\ge\rho\) and \(\abs{e}=1\) it holds that
 \begin{equation}\llabel{directional-interpolation}
  \abs{\ip{\grad{\mathbf q_y}(0),e}}
  \le\biggl(64\mathfrak B
  +\mathbf C\biggl(1+\frac{25}{2\lambda}\biggr)\biggr)
  \abs{y}^{-\delta}\dott
 \end{equation}
}
\argument{
 \lref{constants};
 \lref{directional-interpolation};
 the fact that for all \(v\in\R^n\) it holds that
 \(\abs{v}=\sup_{e\in\R^n,\,\abs{e}=1}\abs{\ip{v,e}}\);
}{
 that for all \(y\in\R^{n-1}\) with \(\abs{y}\ge\rho\) it holds that
 \begin{equation}\llabel{gradient-interpolation}
  \abs{\grad{\mathbf q_y}(0)}\le\mathbf A\abs{y}^{-\delta}\dott
 \end{equation}
}
\argument{
 \lref{rescaled-derivatives};
 \lref{gradient-interpolation};
}{
 that for all \(y\in\R^{n-1}\) with \(\abs{y}\ge\rho\) it holds that
 \begin{equation}\label{cl:axial-block-decay}
  \abs{\Hess{u}(Jy)\nu}
  =\abs{\grad{\mathbf q_y}(0)}\le\mathbf A\abs{y}^{-\delta}\dott
 \end{equation}
}
\argument{
 \lref{slice-definition};
 \lref{regularity};
}{
 that \(f\in C^1(\R^{n-1},\R)\) and that for all \(y\in\R^{n-1}\)
 it holds that
 \begin{equation}\llabel{slice-chain-rule}
  \grad{f}(y)=J^{\top}\grad{u}(Jy)\dott
 \end{equation}
}
\argument{
 \lref{global-gradient};
 \lref{orthogonal-decomposition};
 \lref{slice-chain-rule};
}{
 that for all \(y,z\in\R^{n-1}\) it holds that
 \begin{equation}\llabel{slice-gradient}
  \abs{\grad{f}(y)-\grad{f}(z)}
  \le\abs{\grad{u}(Jy)-\grad{u}(Jz)}
  \le\mathfrak L\abs{J(y-z)}=\mathfrak L\abs{y-z}\dott
 \end{equation}
}
\argument{
 \lref{slice-chain-rule};
 \lref{slice-gradient};
 Rademacher's theorem (cf., \eg, \cite[Theorem~3.2]{EG});
}{
 that for Lebesgue-almost all \(y\in\R^{n-1}\) it holds that
 \(\grad{f}\) is differentiable at \(y\) and that
 \begin{equation}\llabel{slice-hessian-bound}
  \Hess{f}(y)\in\Sn{n-1}
  \qquad\text{and}\qquad\opnorm{\Hess{f}(y)}\le\mathfrak L\dott
 \end{equation}
}
\argument{
 \lref{orthogonal-decomposition};
 the assumption that \(F\) is \unifell{\lambda}{\Lambda};
}{
 that \llabel{slice-operator}the function
 \(\Sn{n-1}\ni M\mapsto F(JMJ^{\top})\in\R\)
 is \unifell{\lambda}{\Lambda}\dott
}
\argument{
 \lref{slice-operator};
 the assumption that \(F(0)=0\);
 \cref{cv:pucci-bounds} (applied with \(n\curvearrowleft n-1\),
 \(F\curvearrowleft(\Sn{n-1}\ni M\mapsto F(JMJ^{\top})\in\R)\),
 \(N\curvearrowleft0\)
 in the notation of \cref{cv:pucci-bounds});
}{
 that for all \(M\in\Sn{n-1}\) it holds that
 \begin{equation}\llabel{slice-operator-bound}
  \abs{F(JMJ^{\top})}\le(n-1)\Lambda\opnorm{M}\dott
 \end{equation}
}
\argument{
 \lref{slice-hessian-bound};
 \lref{slice-operator-bound};
}{
 that for Lebesgue-almost all \(y\in\R^{n-1}\) it holds that
 \begin{equation}\llabel{bounded-slice-error}
  \abs{F(J\Hess{f}(y)J^{\top})-1}\le1+(n-1)\Lambda\mathfrak L\dott
 \end{equation}
}
\argument{
 \lref{slice-definition};
 \lref{regularity};
 \eqref{cl:slice-balls};
}{
 that for all \(y\in\R^{n-1}\) with \(\abs{y}\ge\rho\) it holds
 that \(\grad{f}\) is differentiable at \(y\) and that
 \begin{equation}\llabel{slice-hessian}
  \Hess{f}(y)=J^{\top}\Hess{u}(Jy)J\dott
 \end{equation}
}
\argument{
 \lref{orthogonal-decomposition};
}{
 that for all \(A\in\Sn{n}\) it holds that
 \begin{equation}\llabel{compression-identity}
  A-J(J^{\top}AJ)J^{\top}
  =\nu(A\nu)^{\top}+JJ^{\top}(A\nu)\nu^{\top}\dott
 \end{equation}
}
\argument{
 \lref{orthogonal-decomposition};
 \lref{compression-identity};
 the fact that for all \(a,b\in\R^n\) it holds that
 \(\opnorm{ab^{\top}}=\abs{a}\abs{b}\);
}{
 that for all \(A\in\Sn{n}\) it holds that
 \begin{equation}\llabel{compression-bound}
  \opnorm{A-J(J^{\top}AJ)J^{\top}}
  \le\abs{A\nu}+\abs{JJ^{\top}A\nu}\le2\abs{A\nu}\dott
 \end{equation}
}
\argument{
 \cref{cv:pucci-bounds};
}{
 that for all \(A,B\in\Sn{n}\) it holds that
 \begin{equation}\llabel{operator-lipschitz}
  \abs{F(A)-F(B)}\le n\Lambda\opnorm{A-B}\dott
 \end{equation}
}
\argument{
 \lref{positive-equation};
 \eqref{cl:slice-balls};
 \lref{operator-lipschitz};
}{
 that for all \(y\in\R^{n-1}\), \(M\in\Sn{n-1}\) with
 \(\abs{y}\ge\rho\) it holds that
 \begin{equation}\llabel{equation-comparison}
  \abs{F(JMJ^{\top})-1}
  =\abs{F(JMJ^{\top})-F(\Hess{u}(Jy))}
  \le n\Lambda\opnorm{JMJ^{\top}-\Hess{u}(Jy)}\dott
 \end{equation}
}
\argument{
 \lref{slice-hessian};
 \lref{equation-comparison};
}{
 that for all \(y\in\R^{n-1}\) with \(\abs{y}\ge\rho\) it holds that
 \begin{equation}\llabel{compressed-slice-error}
  \abs{F(J\Hess{f}(y)J^{\top})-1}
  \le n\Lambda\opnorm{J(J^{\top}\Hess{u}(Jy)J)J^{\top}-\Hess{u}(Jy)}\dott
 \end{equation}
}
\argument{
 \eqref{cl:axial-block-decay};
 \lref{compression-bound};
 \lref{compressed-slice-error};
}{
 that for all \(y\in\R^{n-1}\) with \(\abs{y}\ge\rho\) it holds that
 \begin{equation}\llabel{exterior-slice-error}
  \abs{F(J\Hess{f}(y)J^{\top})-1}
  \le2n\Lambda\abs{\Hess{u}(Jy)\nu}
  \le2n\Lambda\mathbf A\abs{y}^{-\delta}
  \le2^{1+\delta}n\Lambda\mathbf A(1+\abs{y})^{-\delta}\dott
 \end{equation}
}
\argument{
 \lref{constants};
 \lref{slice-chain-rule};
 \lref{slice-hessian-bound};
 \lref{bounded-slice-error};
 \lref{exterior-slice-error};
 the fact that \(J\) and \(f\) were arbitrary;
}{
 \lref{uniform-slice-error}\dott
}
\startnewargseq
\argument{
 \lref{uniform-slice-error};
 the fact that \(F\), \(u\), and \(\nu\) were arbitrary;
}{
 \eqref{cl:slice-error}\dott
}
\end{aproof}

\begin{athm}{proposition}{cl:ray-rate}
Let \(n\in\mathbb N\backslash\{1\}\), \(\lambda,\Lambda\in(0,\infty)\).
Then there exists \(\delta\in(0,1)\) such that for every convex
\(F\in C^1(\Sn{n},\R)\), every \(u\in C(\R^n,\R)\), and every
\(\nu\in\R^n\) with \(F(0)=u(0)=0\), \(\abs{\nu}=1\), and
\(\rec(u^{-1}(\{0\}))=[0,\infty)\nu\),
with the property that \(F\) is \unifell{\lambda}{\Lambda},
and with the property that \(u\) is a \viscsol{} of
\(\max\{-u,F(\Hess{u})-1\}=0\) in \(\R^n\)
we have that there exist \(\mathfrak C\in(0,\infty)\), \(A\in\Sn{n}\)
such that for all \(R\in[1,\infty)\)
it holds that \(A\matge0\), \(F(A)=1\), \(A\nu=0\), and
\begin{equation}\label{cl:ray-rate-estimate}
 \sup_{x\in\ball{R}{0}}\abs{u(x)-\tfrac12x^{\top}Ax}
 \le\mathfrak C R^{2-\delta}\ifnocf.
\end{equation}
\cfout[.]
\end{athm}

\begin{aproof}
In our proof of \eqref{cl:ray-rate-estimate} we distinguish between the case
\(\lambda>\Lambda\) and the case \(\lambda\le\Lambda\).
We first prove \eqref{cl:ray-rate-estimate} in the case
\begin{equation}\llabel{case-reversed}
 \lambda>\Lambda\ifnocf.
\end{equation}
\cfload[.]
\argument{
 \lref{case-reversed};
}{
 that there exists no \(F\colon\Sn{n}\to\R\) such that
 \(F\) is \unifell{\lambda}{\Lambda}\dott
}
This proves \eqref{cl:ray-rate-estimate} in the case \(\lambda>\Lambda\).

We now prove \eqref{cl:ray-rate-estimate} in the case
\begin{equation}\llabel{case-ordered}
 \lambda\le\Lambda\ifnocf.
\end{equation}
\cfload[.]
\startnewargseq
\argument{
 \cref{cl:slice} (applied with \(\delta\curvearrowleft\theta\)
 in the notation of \cref{cl:slice});
}{
 that there exists \(\theta\in(0,1)\) which satisfies that for every
 convex \(F\in C^1(\Sn{n},\R)\), every \(u\in C(\R^n,\R)\), every
 \(\nu\in\R^n\), \(J\in\R^{n\times(n-1)}\), and every
 \(f\colon\R^{n-1}\to\R\)
 with \(F(0)=u(0)=0\), \(\abs{\nu}=1\),
 \(\rec(u^{-1}(\{0\}))=[0,\infty)\nu\),
 \(J^{\top}J=\mathbb I_{n-1}\), and \(J^{\top}\nu=0\),
 with the property that \(F\) is \unifell{\lambda}{\Lambda},
 with the property that \(u\) is a \viscsol{} of
 \(\max\{-u,F(\Hess{u})-1\}=0\) in \(\R^n\), and with the property
 that for all \(y\in\R^{n-1}\) it holds that
 \(f(y)=u(Jy)\) we have that there exists
 \(\Gamma\in(0,\infty)\) such that \(f\in C^1(\R^{n-1},\R)\)
 and that for Lebesgue-almost all
 \(y\in\R^{n-1}\) it holds that \(\grad{f}\) is
 differentiable at \(y\) and that
 \begin{equation}\llabel{slice-decay}
  \abs{F(J\Hess{f}(y)J^{\top})-1}\le\Gamma(1+\abs{y})^{-\theta}\dott
 \end{equation}
}
\startnewargseq
\argument{
 \lref{case-ordered};
 \cref{cl:approximate-Liouville} (applied with
 \(n\curvearrowleft n-1\), \(\delta\curvearrowleft\theta\)
 in the notation of \cref{cl:approximate-Liouville});
}{
 that there exists \(\eta\in(0,1)\) which satisfies that for all
 \(\Gamma\in(0,\infty)\), every convex \(F\colon\Sn{n-1}\to\R\),
 and every convex \(f\in C^1(\R^{n-1},\R)\)
 with \(F(0)=f(0)=0\) and \(\grad{f}(0)=0\),
 with the property that \(F\) is \unifell{\lambda}{\Lambda},
 with the property that for all \(x,y\in\R^{n-1}\) it holds that
 \(\abs{\grad{f}(x)-\grad{f}(y)}\le\Gamma\abs{x-y}\), and with the property
 that for Lebesgue-almost all \(y\in\R^{n-1}\) it holds that
 \(\grad{f}\) is differentiable at \(y\) and that
 \(\abs{F(\Hess{f}(y))-1}\le\Gamma(1+\abs{y})^{-\theta}\)
 we have that there exist \(\mathfrak{c}\in(0,\infty)\)
 and \(B\in\Sn{n-1}\) such that for all \(R\in[1,\infty)\) it holds
 that \(B\matge0\), \(F(B)=1\), and
 \begin{equation}\llabel{approximation}
  \sup_{y\in\ball[n-1]{R}{0}}\abs{f(y)-\tfrac12y^{\top}By}
  \le\mathfrak{c} R^{2-\eta}\dott
 \end{equation}
}
\startnewargseq
In the following let \(\delta\in(0,1)\) satisfy
\begin{equation}\llabel{exponents}
 \delta=\min\{\eta,\tfrac14\}\ifnocf.
\end{equation}
\cfload[.]
\startnewargseq
To prove \eqref{cl:ray-rate-estimate}, let
\(F\in C^1(\Sn{n},\R)\) be convex and \unifell{\lambda}{\Lambda},
let \(u\in C(\R^n,\R)\) be a \viscsol{} of
\(\max\{-u,F(\Hess{u})-1\}=0\) in \(\R^n\), assume
\(F(0)=u(0)=0\), and let \(\nu\in\R^n\) satisfy \(\abs{\nu}=1\)
and \(\rec(u^{-1}(\{0\}))=[0,\infty)\nu\) \cfload.
\startnewargseq
\argument{
 \cref{cv:global-bound};
}{
 that
 \begin{equation}\llabel{regularity}
  u\in C^1(\R^n,\R)\qquad\text{and}\qquad\grad{u}(0)=0
 \end{equation}
 and that there exists \(\mathfrak L\in(0,\infty)\) which satisfies
 for all \(x,z\in\R^n\) that
 \begin{equation}\llabel{global-gradient}
  \abs{\grad{u}(x)-\grad{u}(z)}\le\mathfrak L\abs{x-z}\dott
 \end{equation}
}
\startnewargseq
\argument{
 \cref{thm:convexity};
}{
 that for all \(x,z\in\R^n\), \(t\in[0,1]\) it holds that
 \begin{equation}\llabel{convexity}
  u((1-t)x+tz)\le(1-t)u(x)+tu(z)\dott
 \end{equation}
}
\argument{
 the assumption that \(\abs{\nu}=1\);
}{
 that there exists \(J\in\R^{n\times(n-1)}\) which satisfies for all
 \(y\in\R^{n-1}\), \(x\in\R^n\) that
 \begin{equation}\llabel{orthogonal-decomposition}
  J^{\top}J=\mathbb I_{n-1},\qquad J^{\top}\nu=0,
  \qquad\abs{Jy}=\abs{y},
  \qquad\text{and}\qquad\abs{J^{\top}x}\le\abs{x}\dott
 \end{equation}
}
\startnewargseq
In the following let \(f\colon\R^{n-1}\to\R\) satisfy for all
\(y\in\R^{n-1}\) that
\begin{equation}\llabel{slice-definition}
 f(y)=u(Jy)\ifnocf.
\end{equation}
\cfload[.]
\startnewargseq
\argument{
 \lref{regularity};
 \lref{convexity};
 \lref{slice-definition};
}{
 that \(f\) is convex, that \(f\in C^1(\R^{n-1},\R)\), and that
 for all \(y\in\R^{n-1}\) it holds that
 \begin{equation}\llabel{slice-chain-rule}
  f(0)=0,\qquad\grad{f}(0)=0,
  \qquad\text{and}\qquad\grad{f}(y)=J^{\top}\grad{u}(Jy)\dott
 \end{equation}
}
\argument{
 \lref{global-gradient};
 \lref{orthogonal-decomposition};
 \lref{slice-chain-rule};
}{
 that for all \(y,z\in\R^{n-1}\) it holds that
 \begin{equation}\llabel{slice-gradient}
  \abs{\grad{f}(y)-\grad{f}(z)}
  \le\abs{\grad{u}(Jy)-\grad{u}(Jz)}
  \le\mathfrak L\abs{J(y-z)}=\mathfrak L\abs{y-z}\dott
 \end{equation}
}
\argument{
 the fact that \(J^{\top}J=\mathbb I_{n-1}\);
}{
 that for all \(P\in\Sn{n-1}\) it holds that
 \begin{equation}\llabel{lift-square}
  (JPJ^{\top})^2=JP^2J^{\top}
  \qquad\text{and}\qquad
  \tr((JPJ^{\top})^2)=\tr(P^2)\dott
 \end{equation}
}
\argument{
 \lref{lift-square};
 the assumption that \(F\) is \unifell{\lambda}{\Lambda};
}{
 that for all \(M,P\in\Sn{n-1}\) it holds that
 \begin{equation}\llabel{slice-ellipticity}
  \lambda\tr(P^2)
  \le F(J(M+P^2)J^{\top})-F(JMJ^{\top})
  \le\Lambda\tr(P^2)\dott
 \end{equation}
}
\argument{
 \lref{slice-decay};
 \lref{orthogonal-decomposition};
 \lref{slice-definition};
}{
 that there exists \(\Gamma\in(0,\infty)\) which satisfies for Lebesgue-almost all
 \(y\in\R^{n-1}\) that \(\grad{f}\) is differentiable at
 \(y\) and that
 \begin{equation}\llabel{slice-decaying-error}
  \abs{F(J\Hess{f}(y)J^{\top})-1}\le\Gamma(1+\abs{y})^{-\theta}\dott
 \end{equation}
}
\startnewargseq
\argument{
 \lref{slice-ellipticity};
 the assumption that \(F\) is convex;
}{
 that \llabel{slice-operator}
 \((\Sn{n-1}\ni M\mapsto F(JMJ^{\top})\in\R)\)
 is convex and \unifell{\lambda}{\Lambda}\dott
}
\argument{
 \lref{slice-operator};
 \lref{approximation} (applied with
 \(F\curvearrowleft(\Sn{n-1}\ni M\mapsto F(JMJ^{\top})\in\R)\),
 \(\Gamma\curvearrowleft\max\{\mathfrak L,\Gamma\}\)
 in the notation of \lref{approximation});
 \lref{slice-chain-rule};
 \lref{slice-gradient};
 \lref{slice-decaying-error};
 the assumption that \(F(0)=0\);
}{
 that there exist \(B\in\Sn{n-1}\) and \(\mathfrak{c}\in(0,\infty)\)
 which satisfy for all \(r\in[1,\infty)\) that
 \begin{equation}\llabel{slice-approximation}
  B\matge0,\qquad F(JBJ^{\top})=1,\qquad\text{and}\qquad
  \sup_{y\in\ball[n-1]{r}{0}}\abs{f(y)-\tfrac12y^{\top}By}
  \le\mathfrak{c} r^{2-\eta}\dott
 \end{equation}
}
\startnewargseq
\argument{
 \lref{regularity};
 item~\ref{cl:ray-growth.item-common-power} in \cref{cl:ray-growth}
 (applied with \(\alpha\curvearrowleft\max\{3-n,0\}/2\),
 \(q\curvearrowleft(\R^n\ni x\mapsto-\ip{\grad{u}(x),\nu}\in\R)\),
 \(b\curvearrowleft((0,\infty)\ni R\mapsto
 -\ip{\grad{u}(-R\nu),\nu}\in\R)\)
 in the notation of \cref{cl:ray-growth});
}{
 that there exists \(\mathfrak B\in(0,\infty)\) which satisfies for all
 \(x\in\R^n\) that
 \begin{equation}\llabel{axial-growth}
  0\le-\ip{\grad{u}(x),\nu}\le\mathfrak B(1+\abs{x})^{3/4}\dott
 \end{equation}
}
\startnewargseq
\argument{
 \lref{regularity};
 the fundamental theorem of calculus;
}{
 that for all \(y\in\R^{n-1}\), \(t\in\R\) it holds that
 \begin{equation}\llabel{axial-integration}
  u(Jy+t\nu)-u(Jy)
  =t\int_0^1\ip{\grad{u}(Jy+st\nu),\nu}\,\mathrm{d}s\dott
 \end{equation}
}
\argument{
 \lref{axial-growth};
 the fact that for all \(R\in[1,\infty)\), \(y\in\R^{n-1}\),
 \(t\in\R\), \(s\in[0,1]\) with \(\max\{\abs{y},\abs{t}\}\le R\)
 it holds that \(\abs{Jy+st\nu}\le2R\);
}{
 that for all \(R\in[1,\infty)\), \(y\in\R^{n-1}\), \(t\in\R\),
 \(s\in[0,1]\) with \(\max\{\abs{y},\abs{t}\}\le R\) it holds that
 \begin{equation}\llabel{segment-derivative}
  0\le-\ip{\grad{u}(Jy+st\nu),\nu}
  \le\mathfrak B(1+2R)^{3/4}
  \le3\mathfrak B R^{3/4}\dott
 \end{equation}
}
\argument{
 \lref{axial-integration};
 \lref{segment-derivative};
}{
 that for all \(R\in[1,\infty)\), \(y\in\R^{n-1}\), \(t\in\R\)
 with \(\max\{\abs{y},\abs{t}\}\le R\) it holds that
 \begin{equation}\label{cl:vertical-transfer}
  \abs{u(Jy+t\nu)-u(Jy)}
  =-\abs{t}\int_0^1\ip{\grad{u}(Jy+st\nu),\nu}\,\mathrm{d}s
  \le3\mathfrak B R^{7/4}\dott
 \end{equation}
}
In the following let \(A\in\Sn{n}\), \(\mathfrak C\in(0,\infty)\)
satisfy
\begin{equation}\llabel{final-objects}
 A=JBJ^{\top}
 \qquad\text{and}\qquad
 \mathfrak C=\mathfrak{c}+3\mathfrak B\ifnocf.
\end{equation}
\cfload[.]
\startnewargseq
\argument{
 \lref{slice-approximation};
 \lref{final-objects};
}{
 that \(F(A)=F(JBJ^{\top})=1\)\dott
}
\argument{
 \lref{orthogonal-decomposition};
}{
 that for all \(x\in\R^n\) it holds that
 \begin{equation}\llabel{point-decomposition}
  x=JJ^{\top}x+\ip{x,\nu}\nu
  \qquad\text{and}\qquad
  \abs{J^{\top}x}^2+\abs{\ip{x,\nu}}^2=\abs{x}^2\dott
 \end{equation}
}
\argument{
 \eqref{cl:vertical-transfer};
 \lref{point-decomposition};
}{
 that for all \(R\in[1,\infty)\), \(x\in\ball{R}{0}\) it holds that
 \begin{equation}\llabel{axial-error}
  \abs{u(x)-u(JJ^{\top}x)}\le3\mathfrak B R^{7/4}\dott
 \end{equation}
}
\argument{
 \lref{slice-definition};
 \lref{slice-approximation};
 \lref{final-objects};
}{
 that for all \(R\in[1,\infty)\), \(x\in\R^n\) with
 \(\abs{J^{\top}x}<R\) it holds that
 \begin{equation}\llabel{projected-error}
  \abs{u(JJ^{\top}x)-\tfrac12x^{\top}Ax}
  =\abs{f(J^{\top}x)
  -\tfrac12(J^{\top}x)^{\top}B(J^{\top}x)}
  \le\mathfrak{c} R^{2-\eta}\dott
 \end{equation}
}
\argument{
 \lref{point-decomposition};
 \lref{axial-error};
 \lref{projected-error};
}{
 that for all \(R\in[1,\infty)\) it holds that
 \begin{equation}\llabel{global-comparison}
  \sup_{x\in\ball{R}{0}}\abs{u(x)-\tfrac12x^{\top}Ax}
  \le\mathfrak{c} R^{2-\eta}+3\mathfrak B R^{7/4}\dott
 \end{equation}
}
\argument{
 \lref{exponents};
 \lref{final-objects};
 \lref{global-comparison};
}{
 that for all \(R\in[1,\infty)\) it holds that
 \begin{equation}\llabel{global-rate}
  \sup_{x\in\ball{R}{0}}\abs{u(x)-\tfrac12x^{\top}Ax}
  \le\mathfrak C R^{2-\delta}\dott
 \end{equation}
}
\argument{
 \lref{orthogonal-decomposition};
 \lref{slice-approximation};
 \lref{final-objects};
}{
 that \llabel{matrix-positivity}\(A\matge0\) and that \(A\nu=JBJ^{\top}\nu=0\)\dott
}
\argument{
 \lref{matrix-positivity};
 \lref{global-rate};
 the fact that \(F\), \(u\), and \(\nu\) were arbitrary;
}{
 \eqref{cl:ray-rate-estimate} in the case \(\lambda\le\Lambda\)\dott
}
\end{aproof}

\begin{athm}{proposition}{cl:kernel-line}
Let \(n\in\mathbb N\backslash\{1\}\),
\(\lambda,\Lambda,\delta,\mathfrak C\in(0,\infty)\), let
\(F\in C^1(\Sn{n},\R)\) be convex and \unifell{\lambda}{\Lambda},
let \(u\in C(\R^n,\R)\) be a \viscsol{} of
\(\max\{-u,F(\Hess{u})-1\}=0\) in \(\R^n\), assume \(u(0)=F(0)=0\),
let \(\nu\in\R^n\), \(A\in\Sn{n}\) satisfy \(\abs{\nu}=1\),
\(\rec(u^{-1}(\{0\}))=[0,\infty)\nu\), \(F(A)=1\), and \(A\nu=0\),
and assume for all \(R\in[1,\infty)\) that
\begin{equation}\llabel{approximation}
 \sup_{x\in\ball{R}{0}}\abs{u(x)-\tfrac12x^{\top}Ax}
 \le\mathfrak C R^{2-\delta}\ifnocf.
\end{equation}
\cfload[.]
Then
\begin{equation}\llabel{kernel}
 \ker(A)=\R\nu\ifnocf.
\end{equation}
\cfout[.]
\end{athm}

\begin{aproof}
\argument{
 the assumption that \(F(0)=0\) and \(F(A)=1\);
}{
 that
 \begin{equation}\llabel{matrix-nonzero}
  A\ne0\dott
 \end{equation}
}
\argument{
 the assumption that \(A\nu=0\);
}{
 that
 \begin{equation}\llabel{line-inclusion}
  \R\nu\subseteq\ker(A)\dott
 \end{equation}
}
In our proof of \lref{kernel} we distinguish between the case \(n=2\)
and the case \(n>2\).
We first prove \lref{kernel} in the case
\begin{equation}\llabel{case-planar}
 n=2\ifnocf.
\end{equation}
\cfload[.]
\startnewargseq
\argument{
 \lref{matrix-nonzero};
 \lref{case-planar};
 the assumption that \(\abs{\nu}=1\);
}{
 that
 \begin{equation}\llabel{planar-dimension}
  \dim(\ker(A))\le1=\dim(\R\nu)\dott
 \end{equation}
}
\argument{
 \lref{line-inclusion};
 \lref{planar-dimension};
}{
 \lref{kernel}\dott
}
This proves \lref{kernel} in the case \(n=2\).

We now prove \lref{kernel} in the case
\begin{equation}\llabel{case-higher}
 n>2\ifnocf.
\end{equation}
\cfload[.]
\startnewargseq
\argument{
 \cref{cv:global-bound};
}{
 that there exists \(\mathfrak L\in(0,\infty)\) which satisfies
 for all \(x,z\in\R^n\) that
 \begin{equation}\llabel{global-gradient}
  u\in C^1(\R^n,\R),\qquad u(x)\ge0,\qquad\text{and}\qquad
  \abs{\grad{u}(x)-\grad{u}(z)}\le\mathfrak L\abs{x-z}\dott
 \end{equation}
}
\startnewargseq
\argument{
 \lref{global-gradient};
 the fundamental theorem of calculus;
}{
 that for all \(x,e\in\R^n\), \(t\in(0,\infty)\) with
 \(\abs{e}=1\) it holds that
 \begin{equation}\llabel{centered-remainder}
  \abs{u(x+te)-u(x-te)-2t\ip{\grad{u}(x),e}}
  \le\int_{-t}^t\abs{\grad{u}(x+se)-\grad{u}(x)}\,\mathrm{d}s
  \le\mathfrak L t^2\dott
 \end{equation}
}
\argument{
 \lref{approximation};
 the fact that for all \(x,e\in\R^n\), \(t\in\R\) with \(Ae=0\)
 it holds that
 \((x+te)^{\top}A(x+te)=(x-te)^{\top}A(x-te)=x^{\top}Ax\);
 the fact that for all \(R\in[1,\infty)\), \(x\in\ball{R}{0}\),
 \(e\in\R^n\), \(t\in(0,R]\) with \(\abs{e}=1\) it holds that
 \(x+te,x-te\in\ball{2R}{0}\);
}{
 that for all \(R\in[1,\infty)\), \(x\in\ball{R}{0}\),
 \(e\in\R^n\), \(t\in(0,R]\) with \(\abs{e}=1\), \(Ae=0\)
 it holds that
 \begin{equation}\llabel{centered-difference}
  \abs{u(x+te)-u(x-te)}\le2\mathfrak C(2R)^{2-\delta}\dott
 \end{equation}
}
\argument{
 \lref{centered-remainder};
 \lref{centered-difference};
}{
 that for all \(R\in[1,\infty)\), \(x\in\ball{R}{0}\),
 \(e\in\R^n\), \(t\in(0,R]\) with \(\abs{e}=1\) and \(Ae=0\)
 it holds that
 \begin{equation}\llabel{kernel-interpolation}
  \abs{\ip{\grad{u}(x),e}}
  \le\frac{\mathfrak C(2R)^{2-\delta}}{t}
  +\frac{\mathfrak L t}{2}\dott
 \end{equation}
}
\argument{
 \lref{kernel-interpolation};
 the fact that for all \(R\in[1,\infty)\) it holds that
 \(R^{1-\delta/2}/2\in(0,R]\);
 the assumption that \(\delta>0\);
}{
 that for all \(R\in[1,\infty)\), \(e\in\R^n\) with
 \(\abs{e}=1\), \(Ae=0\) it holds that
 \begin{equation}\llabel{unit-kernel-gradient}
  \sup_{x\in\ball{R}{0}}\abs{\ip{\grad{u}(x),e}}
  \le\biggl(2^{3-\delta}\mathfrak C+\frac{\mathfrak L}{4}\biggr)
  R^{1-\delta/2}
  \le\biggl(8\mathfrak C+\frac{\mathfrak L}{4}\biggr)
  R^{1-\delta/2}\dott
 \end{equation}
}
\argument{
 \lref{unit-kernel-gradient};
 the fact that for all \(e\in\R^n\backslash\{0\}\) with \(Ae=0\)
 it holds that
 \(e/\abs{e}\in\{v\in\R^n\colon\abs{v}=1,\ Av=0\}\);
}{
 that for all
 \(R\in[1,\infty)\), \(e\in\R^n\) with \(Ae=0\) it holds that
 \begin{equation}\llabel{kernel-gradient-bound}
  \sup_{x\in\ball{R}{0}}\abs{\ip{\grad{u}(x),e}}
  \le\biggl(8\mathfrak C+\frac{\mathfrak L}{4}\biggr)\abs{e}R^{1-\delta/2}\dott
 \end{equation}
}
\argument{
 \lref{case-higher};
 the assumption that \(\rec(u^{-1}(\{0\}))=[0,\infty)\nu\);
 the assumption that \(\abs{\nu}=1\);
}{
 that
 \begin{equation}\llabel{recession-dimension}
  \dim\Span(\rec(u^{-1}(\{0\})))=1\le n-2\dott
 \end{equation}
}
\argument{
 \lref{kernel-gradient-bound};
 \lref{recession-dimension};
 \cref{geo:subcritical} (applied for every \(e\in\ker(A)\) with
 \(z\curvearrowleft0\), \(\beta\curvearrowleft1-\delta/2\),
 \(\mathfrak C\curvearrowleft(8\mathfrak C+\mathfrak L/4)\abs{e}\),
 \((R_j)_{j\in\mathbb N}\curvearrowleft(j)_{j\in\mathbb N}\)
 in the notation of \cref{geo:subcritical});
}{
 that for all \(e\in\ker(A)\) there exists \(s_e\in\{-1,1\}\)
 which satisfies for all \(x\in\R^n\) that
 \begin{equation}\llabel{kernel-sign}
  s_e\ip{\grad{u}(x),e}\ge0\dott
 \end{equation}
}
\startnewargseq
\argument{
 \lref{global-gradient};
 \lref{kernel-sign};
 the fundamental theorem of calculus;
}{
 that for all \(e\in\ker(A)\), \(z\in u^{-1}(\{0\})\),
 \(t\in[0,\infty)\) it holds that
 \begin{equation}\llabel{contact-translations}
  0\le u(z-s_e te)
  =-s_e t\int_0^1\ip{\grad{u}(z-s_e tr e),e}\,\mathrm{d}r
  \le0\dott
 \end{equation}
}
\argument{
 \lref{contact-translations};
 the assumption that \(\rec(u^{-1}(\{0\}))=[0,\infty)\nu\);
}{
 that for all \(e\in\ker(A)\) it holds that
 \begin{equation}\llabel{kernel-recession}
  -s_e e\in\rec(u^{-1}(\{0\}))=[0,\infty)\nu\dott
 \end{equation}
}
\argument{
 \lref{kernel-recession};
 the fact that for all \(e\in\ker(A)\) it holds that \(s_e\in\{-1,1\}\);
}{
 that
 \begin{equation}\llabel{kernel-inclusion}
  \ker(A)\subseteq\R\nu\dott
 \end{equation}
}
\argument{
 \lref{line-inclusion};
 \lref{kernel-inclusion};
}{
 \lref{kernel} in the case $n>2$\dott
}
\end{aproof}

\section{Proofs of the main results}
\label{sec:completion}

In this section we prove the main results of this work, \cref{thm:structure} and
\cref{cor:sections} above (see \cref{thm:structure-restated} and
\cref{cor:sections-restated} below).

\subsection{Compact contact sets}\label{comp:sub-compact}

In \cref{prop:compact-limit} below we treat global solutions with nonempty compact
contact sets. As in \cref{cl:selection}, we apply \cref{cl:approximate-Liouville} above, now to the solution itself, which solves the
equation outside the compact contact set, and we use the sign criterion of
\cref{geo:derivative-section}, now with a recession cone equal to $\{0\}$, to show that
the Hessian of the blow-down is positive definite.
For the sake of completeness, we mention the following alternative approach: in dimensions
$n\geq2$, the conclusion of \cref{prop:compact-limit} below (even with $\delta=1$) can be
derived from \cite[Theorem~1.16]{LZ}, applied outside a ball which contains the contact set,
together with the quadratic growth in \cref{cv:global-bound} and the convexity in
\cref{thm:convexity} above.

\begin{athm}{proposition}{prop:compact-limit}
Let \(n\in\mathbb N\), \(\lambda,\Lambda\in(0,\infty)\).
Then there exists \(\delta\in(0,1]\) such that for every convex
\(F\in C^1(\Sn{n},\R)\) and every \(u\in C(\R^n,\R)\)
with \(F(0)=0\) and \(u^{-1}(\{0\})\ne\emptyset\),
with the property that \(F\) is \unifell{\lambda}{\Lambda},
with the property that \(u\) is a \viscsol{} of
\(\max\{-u,F(\Hess{u})-1\}=0\) in \(\R^n\), and with the
property that \(u^{-1}(\{0\})\) is compact we have that there exists
\(A\in\Sn{n}\) with \(A\matgt0\) and \(F(A)=1\) such that for all
\(z\in u^{-1}(\{0\})\) there exists \(\mathfrak C\in(0,\infty)\)
such that for all \(R\in[1,\infty)\) it holds that
\begin{equation}\llabel{rate}
 \sup_{x\in\ball{R}{z}}
 \abs{u(x)-\tfrac12(x-z)^{\top}A(x-z)}
 \le\mathfrak C R^{2-\delta}\ifnocf.
\end{equation}
\cfout[.]
\end{athm}

\begin{aproof}
In our proof of \lref{rate} we distinguish between the case
\(\lambda>\Lambda\), the case \(\lambda\le\Lambda\) and \(n=1\),
and the case \(\lambda\le\Lambda\) and \(n>1\).
We first prove \lref{rate} in the case
\begin{equation}\llabel{case-reversed}
 \lambda>\Lambda\ifnocf.
\end{equation}
\cfload[.]
\argument{
 \lref{case-reversed};
}{
 that there exists no \(F\colon\Sn{n}\to\R\) such that
 \(F\) is \unifell{\lambda}{\Lambda}\dott
}
This proves \lref{rate} in the case
\(\lambda>\Lambda\).
We now prove \lref{rate} in the case
\begin{equation}\llabel{case-one}
 \lambda\le\Lambda\qquad\text{and}\qquad n=1\ifnocf.
\end{equation}
\cfload[.]
In the following let \(\delta\in(0,1]\) satisfy \(\delta=1\).
\startnewargseq
To prove \lref{rate}, let
\(F\in C^1(\Sn{1},\R)\) be convex and \unifell{\lambda}{\Lambda},
let \(u\in C(\R,\R)\) be a \viscsol{} of
\(\max\{-u,F(\Hess{u})-1\}=0\) in \(\R\), assume \(F(0)=0\),
and assume that \(u^{-1}(\{0\})\) is nonempty and compact \cfload.
\startnewargseq
\argument{
 the assumption that \(F\) is \unifell{\lambda}{\Lambda};
}{
 that for all \(s,t\in\R\) with \(s<t\) it holds that
 \begin{equation}\llabel{one-scalar-ellipticity}
  \lambda(t-s)\le F(t\mathbb I_1)-F(s\mathbb I_1)
  \le\Lambda(t-s)\dott
 \end{equation}
}
\argument{
 \lref{one-scalar-ellipticity};
 the fact that for all \(\phi\in C^2(\R,\R)\), \(x\in\R\) it holds that
 \(\Hess{\phi}(x)=\phi''(x)\mathbb I_1\);
 \cref{prop:dimension-one} (applied with
 \(F\curvearrowleft(\R\ni t\mapsto F(t\mathbb I_1)\in\R)\)
 in the notation of \cref{prop:dimension-one});
}{
 that there exists \(a\in(0,\infty)\) which satisfies that
 \begin{equation}\llabel{one-normalization}
  F(a\mathbb I_1)=1,
 \end{equation}
 and which satisfies for all \(x\in\R\) that
 \begin{equation}\llabel{one-profile}
  u(x)=\frac a2\inf_{y\in u^{-1}(\{0\})}\abs{x-y}^2\dott
 \end{equation}
}
\startnewargseq
In the following let \(A\in\Sn{1}\) satisfy
\begin{equation}\llabel{one-matrix-definition}
 A=a\mathbb I_1\ifnocf.
\end{equation}
\cfload[.]
\startnewargseq
\argument{
 \lref{one-normalization};
 \lref{one-matrix-definition};
}{
 that
 \begin{equation}\llabel{one-matrix}
  A\matgt0\qquad\text{and}\qquad F(A)=1\dott
 \end{equation}
}
\argument{
 the assumption that \(u^{-1}(\{0\})\) is nonempty and compact;
}{
 that for every \(z\in u^{-1}(\{0\})\) there exists
 \(\rho_z\in[0,\infty)\) which satisfies that
 \begin{equation}\llabel{one-contact-radius}
  \rho_z=\sup_{y\in u^{-1}(\{0\})}\abs{y-z}\dott
 \end{equation}
}
\startnewargseq
\argument{
 \lref{one-contact-radius};
}{
 that for all \(z,y\in u^{-1}(\{0\})\), \(x\in\R\) it holds that
 \begin{equation}\llabel{one-distance-difference}
  \abs{x-z}^2-\abs{x-y}^2
  =2(x-z)(y-z)-\abs{y-z}^2
  \le2\rho_z\abs{x-z}\dott
 \end{equation}
}
\argument{
 \lref{one-distance-difference};
}{
 that for all \(z\in u^{-1}(\{0\})\), \(x\in\R\) it holds that
 \begin{equation}\llabel{one-distance-bound}
  0\le\abs{x-z}^2-\inf_{y\in u^{-1}(\{0\})}\abs{x-y}^2
  \le2\rho_z\abs{x-z}\dott
 \end{equation}
}
\argument{
 \lref{one-profile};
 \lref{one-matrix-definition};
 \lref{one-distance-bound};
}{
 that for all \(z\in u^{-1}(\{0\})\), \(x\in\R\) it holds that
 \begin{equation}\llabel{one-pointwise-error}
  0\le\tfrac12(x-z)^{\top}A(x-z)-u(x)
  \le a\rho_z\abs{x-z}\dott
 \end{equation}
}
In the following for every \(z\in u^{-1}(\{0\})\) let
\(\mathfrak C_z\in(0,\infty)\) satisfy
\(\mathfrak C_z=a(1+\rho_z)\) \cfload.
\startnewargseq
\argument{
 \lref{one-pointwise-error};
 the fact that for all \(z\in u^{-1}(\{0\})\) it holds that
 \(\mathfrak C_z=a(1+\rho_z)\);
 the fact that \(\delta=1\);
}{
 that for all \(z\in u^{-1}(\{0\})\), \(R\in[1,\infty)\) it holds that
 \begin{equation}\llabel{one-rate}
  \sup_{x\in\ball[1]{R}{z}}
  \abs{u(x)-\tfrac12(x-z)^{\top}A(x-z)}
  \le a\rho_z R\le\mathfrak C_zR^{2-\delta}\dott
 \end{equation}
}
\argument{
 \lref{one-matrix};
 \lref{one-rate};
}{
 \lref{rate} in the case \(\lambda\le\Lambda\) and \(n=1\)\dott
}

We now prove \lref{rate} in the case
\begin{equation}\llabel{case-higher}
 \lambda\le\Lambda\qquad\text{and}\qquad n>1\ifnocf.
\end{equation}
\cfload[.]
\startnewargseq
\argument{
 \lref{case-higher};
 \cref{cl:approximate-Liouville} (applied with
 \(\delta\curvearrowleft1/2\)
 in the notation of \cref{cl:approximate-Liouville});
}{
 that there exists \(\delta\in(0,1)\) which satisfies that for every
 convex \(G\colon\Sn{n}\to\R\), every convex
 \(f\in C^1(\R^n,\R)\), and every
 \(\Gamma\in(0,\infty)\)
 with \(G(0)=f(0)=0\) and \(\grad{f}(0)=0\),
 with the property that \(G\) is \unifell{\lambda}{\Lambda},
 with the property that for all \(x,y\in\R^n\) it holds that
 \(\abs{\grad{f}(x)-\grad{f}(y)}\le\Gamma\abs{x-y}\), and with the
 property that for Lebesgue-almost all \(y\in\R^n\) it holds that
 \(\grad{f}\) is differentiable at \(y\) and that
 \(\abs{G(\Hess{f}(y))-1}\le\Gamma(1+\abs{y})^{-1/2}\)
 we have that there exist \(A\in\Sn{n}\), \(\mathfrak C\in(0,\infty)\)
 such that for all \(R\in[1,\infty)\) it holds that
 \begin{equation}\llabel{approximation}
  A\matge0,\qquad G(A)=1,\qquad\text{and}\qquad
  \sup_{x\in\ball{R}{0}}\abs{f(x)-\tfrac12x^{\top}Ax}
  \le\mathfrak C R^{2-\delta}\dott
 \end{equation}
}
\startnewargseq
To prove \lref{rate}, let
\(F\in C^1(\Sn{n},\R)\) be convex and \unifell{\lambda}{\Lambda},
let \(u\in C(\R^n,\R)\) be a \viscsol{} of
\(\max\{-u,F(\Hess{u})-1\}=0\) in \(\R^n\), assume \(F(0)=0\),
assume that \(u^{-1}(\{0\})\) is nonempty and compact, and let
\(z\in u^{-1}(\{0\})\) \cfload.
\startnewargseq
\argument{
 \cref{cv:global-bound};
}{
 that there exists \(\mathfrak L\in(0,\infty)\) which satisfies
 for all \(x,y\in\R^n\) that
 \begin{equation}\llabel{regularity}
  u\in C^1(\R^n,\R),\quad \grad{u}(z)=0,\quad u(x)\ge0,
  \quad\text{and}\quad
  \abs{\grad{u}(x)-\grad{u}(y)}\le\mathfrak L\abs{x-y}\dott
 \end{equation}
}
\startnewargseq
\argument{
 \cref{thm:convexity};
}{
 that \(u\) is convex\dott
}
\argument{
 the assumption that \(u^{-1}(\{0\})\) is compact;
}{
 that there exists \(\rho\in[1,\infty)\) which satisfies that
 \begin{equation}\llabel{contact-boundedness}
  \sup_{x\in u^{-1}(\{0\})}\abs{x-z}\le\rho\dott
 \end{equation}
}
\startnewargseq
\argument{
 \cref{cv:strong-equation};
}{
 that for Lebesgue-almost all \(x\in\R^n\) it holds that \(\grad{u}\) is
 differentiable at \(x\) and that
 \begin{equation}\llabel{strong-equation}
  F(\Hess{u}(x))=\one_{u^{-1}((0,\infty))}(x)\dott
 \end{equation}
}
\startnewargseq
In the following let \(f\colon\R^n\to\R\) satisfy for all \(x\in\R^n\) that
\begin{equation}\llabel{translation}
 f(x)=u(z+x)\ifnocf.
\end{equation}
\cfload[.]
\startnewargseq
\argument{
 \lref{regularity};
 \lref{translation};
 the fact that \(u\) is convex;
}{
 that \(f\in C^1(\R^n,\R)\), that \(f\) is convex, and that
 \begin{equation}\llabel{translated-normalization}
  f(0)=0\qquad\text{and}\qquad\grad{f}(0)=0\dott
 \end{equation}
}
\argument{
 \lref{regularity};
 \lref{translation};
}{
 that for all \(x,y\in\R^n\) it holds that
 \begin{equation}\llabel{translated-gradient}
  \abs{\grad{f}(x)-\grad{f}(y)}\le\mathfrak L\abs{x-y}\dott
 \end{equation}
}
\argument{
 \lref{regularity};
 \lref{strong-equation};
 \lref{translation};
}{
 that for Lebesgue-almost all \(x\in\R^n\) it holds that \(\grad{f}\)
 is differentiable at \(x\) and that
 \begin{equation}\llabel{translated-equation}
  \abs{F(\Hess{f}(x))-1}
  =\abs{F(\Hess{u}(z+x))-1}
  =\one_{u^{-1}(\{0\})}(z+x)\dott
 \end{equation}
}
\argument{
 \lref{contact-boundedness};
 \lref{translated-equation};
}{
 that for Lebesgue-almost all \(x\in\R^n\) it holds that
 \begin{equation}\llabel{decaying-error}
  \abs{F(\Hess{f}(x))-1}
  \le(1+\rho)^{1/2}(1+\abs{x})^{-1/2}\dott
 \end{equation}
}
\argument{
 \lref{approximation} (applied with
 \(\Gamma\curvearrowleft\max\{\mathfrak L,(1+\rho)^{1/2}\}\)
 in the notation of \lref{approximation});
 \lref{translated-gradient};
 \lref{decaying-error};
}{
 that there exist \(A\in\Sn{n}\), \(\mathfrak C\in(0,\infty)\)
 which satisfy for all \(R\in[1,\infty)\) that
 \begin{equation}\llabel{base-approximation}
  A\matge0,\qquad F(A)=1,\qquad\text{and}\qquad
  \sup_{x\in\ball{R}{0}}\abs{u(z+x)-\tfrac12x^{\top}Ax}
  \le\mathfrak C R^{2-\delta}\dott
 \end{equation}
}
\startnewargseq
\argument{
 \lref{regularity};
 the fundamental theorem of calculus;
}{
 that for all \(x,e\in\R^n\), \(t\in(0,\infty)\) with \(\abs{e}=1\)
 it holds that
 \begin{equation}\llabel{centered-remainder}
  \abs{u(x+te)-u(x-te)-2t\ip{\grad{u}(x),e}}
  \le\mathfrak L t^2\dott
 \end{equation}
}
\argument{
 \lref{base-approximation};
 the fact that for all \(x,e\in\R^n\), \(t\in\R\) with \(Ae=0\)
 it holds that
 \((x-z+te)^{\top}A(x-z+te)=(x-z-te)^{\top}A(x-z-te)\);
 the fact that for all \(R\in[1,\infty)\), \(x\in\ball{R}{z}\),
 \(e\in\R^n\), \(t\in(0,R]\) with \(\abs{e}=1\) it holds that
 \(x+te,x-te\in\ball{2R}{z}\);
}{
 that for all \(R\in[1,\infty)\), \(x\in\ball{R}{z}\),
 \(e\in\R^n\), \(t\in(0,R]\) with \(\abs{e}=1\) and \(Ae=0\)
 it holds that
 \begin{equation}\llabel{centered-difference}
  \abs{u(x+te)-u(x-te)}\le2\mathfrak C(2R)^{2-\delta}\dott
 \end{equation}
}
\argument{
 \lref{centered-remainder};
 \lref{centered-difference};
}{
 that for all \(R\in[1,\infty)\), \(x\in\ball{R}{z}\),
 \(e\in\R^n\), \(t\in(0,R]\) with \(\abs{e}=1\) and \(Ae=0\)
 it holds that
 \begin{equation}\llabel{kernel-interpolation}
  \abs{\ip{\grad{u}(x),e}}
  \le\frac{\mathfrak C(2R)^{2-\delta}}t+\frac{\mathfrak L t}{2}\dott
 \end{equation}
}
\argument{
 \lref{kernel-interpolation};
 the fact that for all \(R\in[1,\infty)\) it holds that
 \(R^{1-\delta/2}/2\in(0,R]\);
 the fact that for all \(e\in\R^n\backslash\{0\}\) with \(Ae=0\)
 it holds that \(\abs{e/\abs{e}}=1\) and \(A(e/\abs{e})=0\);
}{
 that for all
 \(R\in[1,\infty)\), \(e\in\R^n\) with \(Ae=0\) that
 \begin{equation}\llabel{kernel-growth}
  \sup_{x\in\ball{R}{z}}\abs{\ip{\grad{u}(x),e}}
  \le\biggl(8\mathfrak C+\frac{\mathfrak L}{4}\biggr)\abs{e}R^{1-\delta/2}\dott
 \end{equation}
}
\argument{
 \lref{contact-boundedness};
 the assumption that \(u(z)=0\);
}{
 that for all \(v\in\rec(u^{-1}(\{0\}))\), \(t\in[0,\infty)\)
 it holds that
 \begin{equation}\llabel{recession-bound}
  t\abs{v}=\abs{z+tv-z}\le\rho\dott
 \end{equation}
}
\argument{
 \lref{recession-bound};
 the fact that \(n>1\);
}{
 that
 \begin{equation}\llabel{zero-recession}
  \rec(u^{-1}(\{0\}))=\{0\}
  \qquad\text{and}\qquad
  \dim\Span(\rec(u^{-1}(\{0\})))=0\le n-2\dott
 \end{equation}
}
\argument{
 \lref{kernel-growth};
 \lref{zero-recession};
 \cref{geo:subcritical} (applied for every \(e\in\R^n\) with \(Ae=0\),
 with \(\beta\curvearrowleft1-\delta/2\),
 \(\mathfrak C\curvearrowleft(8\mathfrak C+\mathfrak L/4)\abs{e}\),
 \((R_j)_{j\in\mathbb N}\curvearrowleft(j)_{j\in\mathbb N}\)
 in the notation of \cref{geo:subcritical});
}{
 that for every \(e\in\R^n\) with \(Ae=0\) there exists
 \(s_e\in\{-1,1\}\) which satisfies for all \(x\in\R^n\) that
 \begin{equation}\llabel{kernel-sign}
  s_e\ip{\grad{u}(x),e}\ge0\dott
 \end{equation}
}
\startnewargseq
\argument{
 \lref{regularity};
 \lref{kernel-sign};
 the assumption that \(u(z)=0\);
}{
 that for all \(e\in\R^n\), \(t\in[0,\infty)\) with \(Ae=0\)
 it holds that
 \begin{equation}\llabel{kernel-zero-ray}
  0\le u(z-ts_e e)
  =-t\int_0^1s_e\ip{\grad{u}(z-trs_e e),e}\,\mathrm{d}r\le0\dott
 \end{equation}
}
\argument{
 \lref{contact-boundedness};
 \lref{kernel-zero-ray};
}{
 that for all \(e\in\R^n\) with \(Ae=0\) it holds that
 \begin{equation}\llabel{zero-kernel}
  0\le\abs{e}
  =\lim_{t\to\infty}\frac{\abs{z-ts_e e-z}}t
  \le\lim_{t\to\infty}\frac\rho t=0\dott
 \end{equation}
}
\argument{
 \lref{base-approximation};
 \lref{zero-kernel};
}{
 that \(A\matgt0\)\dott
}
\argument{
 \lref{regularity};
 the fundamental theorem of calculus;
}{
 that for all \(w\in u^{-1}(\{0\})\), \(x\in\R^n\) it holds that
 \begin{equation}\llabel{center-transfer}
  \abs{u(w+x)-u(z+x)}\le\mathfrak L\abs{w-z}\abs{x}\dott
 \end{equation}
}
\argument{
 \lref{contact-boundedness};
 \lref{base-approximation};
 \lref{center-transfer};
}{
 that for all \(w\in u^{-1}(\{0\})\), \(R\in[1,\infty)\) it holds that
 \begin{equation}\llabel{all-centers}
  \sup_{x\in\ball{R}{0}}\abs{u(w+x)-\tfrac12x^{\top}Ax}
  \le(\mathfrak C+\mathfrak L\rho)R^{2-\delta}\dott
 \end{equation}
}
\argument{
 \lref{all-centers};
 \lref{base-approximation};
 the fact that \(A\matgt0\);
 the fact that \(F\), \(u\), and \(z\) were arbitrary;
}{
 \lref{rate} in the case \(\lambda\le\Lambda\) and \(n>1\)\dott
}
\end{aproof}

\subsection{Structure of global solutions}\label{comp:sub-proofs}

In this subsection we restate and prove \cref{thm:structure} and \cref{cor:sections} above
and give a more detailed version of \cref{thm:structure} (see \cref{thm:structure-full} below).

\begin{athm}{theorem}{thm:structure-restated}
  Let $n\in\N$,
  $\lambda\in(0,\infty)$, $\Lambda\in[\lambda,\infty)$\dott \cfload[.]
  Then there exists $\delta\in(0,1)$ such that for all convex
  $F\in C^1(\Sn{n},\R)$, all $u\in C(\R^n,\R)\backslash\{0\}$,
  all $K\subseteq\R^n$, all $\cC\subseteq\R^n$, all $L\subseteq\R^n$,
  and all $\mathcal H\subseteq\R^n\times\R^n$
  with $F(0)=0$, $K=u^{-1}(\{0\})\ne\emptyset$,
  $\cC=\rec(K)$, $L=\cC\cap(-\cC)$, and
  \(\mathcal H=\{(\eta,z)\in\R^n\times\R^n\colon
  (\forall\,x\in\R^n\colon
  u(x)=(\max\{\ip{x-z,\eta},0\})^2)\}\),
  with the property that $F$ is \unifell{\lambda}{\Lambda},
  and with the property that $u$ is a \viscsol{} of
  $\max\{-u,F(\Hess{u})-1\}=0$ in $\R^n$
 the following statements hold \cfload:
  \begin{enumerate}[label=(\roman*),leftmargin=2.4em]
    \item \llabel{item1} It holds that $u$ is convex,
    that $u\in C^1(\R^n,\R)$,
    that $\nabla u$ is locally Lipschitz continuous,
    and that $\cC=\{v\in\R^n\colon
      (\forall\,x\in\R^n\colon\ip{\grad{u}(x),v}\le0)\}$ \cfout.
    \item \llabel{item2} It holds for all $m\in\N$ and all linear isometries
    $J\colon\R^m\to\R^n$ with $J(\R^m)=L^\perp$
    that
    $u\circ J$ is a \viscsol{} of
    $\max\{-(u\circ J),F(J\Hess{(u\circ J)}J^{\top})-1\}=0$ in $\R^m$ \cfout.
    \item \llabel{item4} Exactly one of the following statements holds:
    \begin{enumerate}[label=(\alph*),ref=\roman{enumi}(\alph*),leftmargin=2.4em]
      \item \llabel{item4a} It holds that \(\mathcal H\ne\emptyset\) \cfout.
      \item \llabel{item4b} There exists $A\in F^{-1}(\{1\})$ with
    $A\matge0$ and $\ker(A)=\{v-w\colon v,w\in\cC\}$
    such that for all $z\in K$ it holds that
    \(\sup_{x\in\R^n}((1+\abs{x})^{\delta-2}
    \abs{u(z+x)-\tfrac12x^{\top}Ax})<\infty\) \cfout.
    \end{enumerate}
    \item \llabel{item3} Exactly one of the following statements holds:
    \begin{enumerate}[label=(\alph*),ref=\roman{enumi}(\alph*),leftmargin=2.4em]
      \item \llabel{item3a} It holds that \(\mathcal H\ne\emptyset\) \cfout.
      \item \llabel{item3b} It holds that $K\cap(L^\perp)$ is compact
      and that $\cC=L$ \cfout.
      \item \llabel{item3c} It holds that $n>1+\dim(\Span(L))$,
      that $u^{-1}((0,\infty))$ is connected, and that there exists $\nu\in L^\perp$
      such that $\abs{\nu}=1$, \(\cC=L\oplus[0,\infty)\nu\), and
      \(\forall\,x\in u^{-1}((0,\infty))\colon
      \ip{\grad{u}(x),\nu}<0\) \cfout.
    \end{enumerate}
  \end{enumerate}
\end{athm}

\begin{aproof}
\argument{
 \cref{prop:compact-limit} (applied for every \(m\in\{1,\dots,n\}\),
 with \(n\curvearrowleft m\), \(F\curvearrowleft G\),
 \(u\curvearrowleft f\), \(z\curvearrowleft0\)
 in the notation of \cref{prop:compact-limit});
}{
 that there exists \(\alpha\in(0,1]\) which satisfies that for every
 \(m\in\{1,\dots,n\}\), every convex \(G\in C^1(\Sn{m},\R)\),
 and every \(f\in C(\R^m,\R)\) with \(G(0)=f(0)=0\),
 with the property that \(G\) is \unifell{\lambda}{\Lambda},
 with the property that \(f\) is a \viscsol{} of
 \(\max\{-f,G(\Hess{f})-1\}=0\) in \(\R^m\), and with the
 property that \(f^{-1}(\{0\})\) is compact we have that there exist
 \(B\in\Sn{m}\), \(\mathfrak B\in(0,\infty)\) such that for all
 \(R\in[1,\infty)\) it holds that \(B\matgt0\), \(G(B)=1\), and
 \begin{equation}\llabel{compact-quotient-rate}
  \sup_{x\in\ball[m]{R}{0}}\abs{f(x)-\tfrac12x^{\top}Bx}
  \le\mathfrak B R^{2-\alpha}\dott
 \end{equation}
}
\startnewargseq
\argument{
 \cref{cl:ray-rate} (applied for every
 \(m\in\{1,\dots,n\}\backslash\{1\}\), with
 \(n\curvearrowleft m\), \(F\curvearrowleft G\),
 \(u\curvearrowleft f\), \(\nu\curvearrowleft\xi\)
 in the notation of \cref{cl:ray-rate});
}{
 that there exists \(\beta\in(0,1)\) which satisfies that for every
 \(m\in\{1,\dots,n\}\backslash\{1\}\), every convex
 \(G\in C^1(\Sn{m},\R)\), every \(f\in C(\R^m,\R)\), and every
 \(\xi\in\R^m\) with \(G(0)=f(0)=0\), \(\abs{\xi}=1\), and
 \(\rec(f^{-1}(\{0\}))=[0,\infty)\xi\),
 with the property that \(G\) is \unifell{\lambda}{\Lambda}, and with
 the property that \(f\) is a \viscsol{} of
 \(\max\{-f,G(\Hess{f})-1\}=0\) in \(\R^m\) we have that there exist
 \(B\in\Sn{m}\), \(\mathfrak B\in(0,\infty)\) such that for all
 \(R\in[1,\infty)\) it holds that \(B\matge0\), \(G(B)=1\),
 \(B\xi=0\), and
 \begin{equation}\llabel{ray-quotient-rate}
  \sup_{x\in\ball[m]{R}{0}}\abs{f(x)-\tfrac12x^{\top}Bx}
  \le\mathfrak B R^{2-\beta}\dott
 \end{equation}
}
\startnewargseq
\argument{
 \lref{ray-quotient-rate};
 \cref{cl:kernel-line} (applied with \(n\curvearrowleft m\),
 \(F\curvearrowleft G\), \(u\curvearrowleft f\),
 \(\nu\curvearrowleft\xi\), \(A\curvearrowleft B\),
 \(\delta\curvearrowleft\beta\), \(\mathfrak C\curvearrowleft\mathfrak B\)
 in the notation of \cref{cl:kernel-line});
}{
 that for every \(m\in\{1,\dots,n\}\backslash\{1\}\), every convex
 \(G\in C^1(\Sn{m},\R)\), every \(f\in C(\R^m,\R)\), and every
 \(\xi\in\R^m\) with \(G(0)=f(0)=0\), \(\abs{\xi}=1\), and
 \(\rec(f^{-1}(\{0\}))=[0,\infty)\xi\),
 with the property that \(G\) is \unifell{\lambda}{\Lambda}, and with
 the property that \(f\) is a \viscsol{} of
 \(\max\{-f,G(\Hess{f})-1\}=0\) in \(\R^m\) we have that there exist
 \(B\in\Sn{m}\), \(\mathfrak B\in(0,\infty)\) such that for all
 \(R\in[1,\infty)\) it holds that \(B\matge0\), \(G(B)=1\),
 \(\ker(B)=\R\xi\), and
 \begin{equation}\llabel{ray-quotient-kernel}
  \sup_{x\in\ball[m]{R}{0}}\abs{f(x)-\tfrac12x^{\top}Bx}
  \le\mathfrak B R^{2-\beta}\dott
 \end{equation}
}
In the following let \(\delta\in(0,1)\) satisfy
\begin{equation}\llabel{common-exponent}
 \delta=\min\{\alpha,\beta,1/2\}\ifnocf.
\end{equation}
\cfload[.]
\startnewargseq
To prove items~\labelcref{\loc.item1}, \labelcref{\loc.item2},
 \labelcref{\loc.item4}, and~\labelcref{\loc.item3}, let
\(F\in C^1(\Sn{n},\R)\) be convex and \unifell{\lambda}{\Lambda},
let \(u\in C(\R^n,\R)\backslash\{0\}\) satisfy that \(u\) is a \viscsol{} of
\(\max\{-u,F(\Hess{u})-1\}=0\) in \(\R^n\), assume \(F(0)=0\),
let \(K\subseteq\R^n\), \(\cC\subseteq\R^n\), \(L\subseteq\R^n\) satisfy
\(K=u^{-1}(\{0\})\ne\emptyset\), \(\cC=\rec(K)\), and
\(L=\cC\cap(-\cC)\), and let
\(\mathcal H\subseteq\R^n\times\R^n\) satisfy
\begin{equation}\llabel{halfspace-parameters}
 \mathcal H=\{(\eta,z)\in\R^n\times\R^n\colon
 (\forall\,x\in\R^n\colon
 u(x)=(\max\{\ip{x-z,\eta},0\})^2)\}\ifnocf.
\end{equation}
\cfload[.]
\startnewargseq
\argument{
 \lref{halfspace-parameters};
 the assumption that \(K=u^{-1}(\{0\})\);
 the assumption that \(\cC=\rec(K)\);
 the assumption that \(u\ne0\);
}{
 that for all \((\eta,a)\in\mathcal H\) it holds that
 \begin{equation}\llabel{halfspace-recession}
  \eta\ne0,\qquad
  \cC=\{v\in\R^n\colon\ip{v,\eta}\le0\},
  \qquad\text{and}\qquad
  \{v-w\colon v,w\in\cC\}=\R^n\dott
 \end{equation}
}
\argument{
 \lref{halfspace-recession};
 the assumption that \(F(0)=0\);
 the fact that for all \(A\in\Sn{n}\) with \(\ker(A)=\R^n\)
 it holds that \(A=0\);
}{
 that if \(\mathcal H\ne\emptyset\), then
 \begin{equation}\llabel{halfspace-exclusion}
  \{A\in F^{-1}(\{1\})\colon
  \ker(A)=\{v-w\colon v,w\in\cC\}\}=\emptyset\dott
 \end{equation}
}
\startnewargseq
We first prove items~\labelcref{\loc.item1}, \labelcref{\loc.item2},
 \labelcref{\loc.item4}, and~\labelcref{\loc.item3} in the case
\begin{equation}\llabel{case-one}
 n=1\ifnocf.
\end{equation}
\cfload[.]
\startnewargseq
\argument{
 \lref{case-one};
 the assumption that \(F\) is \unifell{\lambda}{\Lambda};
}{
 that for all \(s,t\in\R\) with \(s<t\) it holds that
 \begin{equation}\llabel{scalar-ellipticity}
  \lambda(t-s)\le F(t\mathbb I_1)-F(s\mathbb I_1)
  \le\Lambda(t-s)\dott
 \end{equation}
}
\argument{
 \lref{scalar-ellipticity};
 \cref{prop:dimension-one} (applied with
 \(F\curvearrowleft(\R\ni t\mapsto F(t\mathbb I_1)\in\R)\)
 in the notation of \cref{prop:dimension-one});
}{
 that \(u^{-1}(\{0\})\) is a nonempty proper closed interval and that there exists
 \(a\in(0,\infty)\) which satisfies for all \(x\in\R\) that
 \begin{equation}\llabel{one-profile}
  F(a\mathbb I_1)=1
  \qquad\text{and}\qquad
  u(x)=\frac a2\inf_{y\in u^{-1}(\{0\})}\abs{x-y}^2\dott
 \end{equation}
}
\argument{
 \lref{one-profile};
}{
 that \(u\) is convex, that \(u\in C^1(\R,\R)\), and that for all
 \(x,y\in\R\) it holds that
 \begin{equation}\llabel{one-regularity}
  \abs{u'(x)-u'(y)}\le a\abs{x-y}\dott
 \end{equation}
}
\argument{
 \lref{one-profile};
 \lref{one-regularity};
 \cref{geo:monotonicity} (applied with
 \(n\curvearrowleft1\), \(K\curvearrowleft u^{-1}(\{0\})\),
 \(\mathfrak C\curvearrowleft a/2\)
 in the notation of \cref{geo:monotonicity});
}{
 \lref{item1}\dott
}
\startnewargseq
\argument{
 \lref{one-profile};
}{
 that \llabel{arg1} \(L=\{0\}\)\dott
}
\argument{
 \lref{scalar-ellipticity};
 \lref{one-profile};
\lref{arg1};
 \cref{prop:dimension-one.item-realization} in \cref{prop:dimension-one}
 (applied with \(F\curvearrowleft(\R\ni t\mapsto F(t\mathbb I_1)\in\R)\)
 in the notation of \cref{prop:dimension-one});
 the fact that the linear isometries from \(\R\) to \(\R\) are
 \((\R\ni x\mapsto x\in\R)\) and \((\R\ni x\mapsto-x\in\R)\);
}{
 \lref{item2}\dott
}
\startnewargseq
\argument{
 \lref{halfspace-parameters};
 \lref{one-profile};
}{\lref{item3}\dott
}
\startnewargseq
\argument{
 \lref{one-profile};
 the fact that for every nonempty compact interval \(I\subseteq\R\)
 and every \(z\in I\), \(x\in\R\) it holds that
 \begin{equation}
  \textstyle 0\le\abs{x}^2-\inf_{y\in I}\abs{z+x-y}^2
 \le2\sup_{v,w\in I}\abs{v-w}\abs{x}
 \end{equation}
}{
 that if \(u^{-1}(\{0\})\) is compact, then there exists \(A\in\Sn{n}\)
 which satisfies \(A=a\mathbb I_1\), \(F(A)=1\), \(A\matgt0\), and
 \(\ker(A)=\cC=L=\{0\}\), and which satisfies for all \(z\in u^{-1}(\{0\})\),
 \(x\in\R\) that
 \begin{equation}\llabel{one-rate}
  \abs{u(z+x)-\tfrac12x^{\top}Ax}
  \le a\sup_{v,w\in u^{-1}(\{0\})}\abs{v-w}\abs{x}\dott
 \end{equation}
}
\startnewargseq
\argument{
 \lref{halfspace-parameters};
 \lref{halfspace-exclusion};
 \lref{case-one};
 \lref{one-profile};
 \lref{one-rate};
 \lref{item3};
 the fact that \(L=\{0\}\);
 the fact that \(\delta\in(0,1)\);
}{
 \lref{item4}\dott
}
This and the fact that \(F\), \(u\), \(K\), \(\cC\), \(L\), and \(\mathcal H\) were arbitrary
complete our proof of items~\labelcref{\loc.item1}, \labelcref{\loc.item2},
\labelcref{\loc.item4}, and~\labelcref{\loc.item3} in the case \(n=1\)\dott

We now prove items~\labelcref{\loc.item1}, \labelcref{\loc.item2},
 \labelcref{\loc.item4}, and~\labelcref{\loc.item3} in the case
\begin{equation}\llabel{case-higher}
 n>1\ifnocf.
\end{equation}
\cfload[.]
\startnewargseq
\argument{
 \lref{case-higher};
 \cref{cv:global-bound};
}{
 that \(u\in C^1(\R^n,\R)\) and that \(\grad{u}\) is locally
 Lipschitz continuous\dott
}
\argument{
 \cref{thm:convexity};
}{
 that \(u\) is convex\dott
}
\argument{
 \lref{case-higher};
 \cref{cv:sharp};
}{
 that \(u^{-1}(\{0\})\) is closed and convex and that for all
 \(x\in\R^n\) it holds that
 \begin{equation}\llabel{contact-growth}
  0\le u(x)\le\frac{\inf_{z\in u^{-1}(\{0\})}\abs{x-z}^2}{2\lambda}\dott
 \end{equation}
}
\argument{
 \lref{contact-growth};
 the fact that \(u\in C^1(\R^n,\R)\);
 the fact that \(u\) is convex;
 \cref{geo:monotonicity} (applied with
 \(K\curvearrowleft u^{-1}(\{0\})\),
 \(\mathfrak C\curvearrowleft(2\lambda)^{-1}\)
 in the notation of \cref{geo:monotonicity});
}{
 that \(\cC\) is a closed convex cone, that \(L\) is a linear subspace
 of \(\R^n\), that \(\cC=\{v\in\R^n\colon
 (\forall x\in\R^n\colon\ip{\grad{u}(x),v}\le0)\}\), and that
 \begin{equation}\llabel{monotonicity-identities}
  L=\{v\in\R^n\colon
   (\forall x\in\R^n\colon\ip{\grad{u}(x),v}=0)\}
   =\{v\in\R^n\colon
   (\forall x\in\R^n,\,t\in\R\colon u(x+tv)=u(x))\}\dott
 \end{equation}
}
\argument{
 \lref{monotonicity-identities};
 the fact that \(u\in C^1(\R^n,\R)\);
 the fact that \(u\) is convex;
 the fact that \(\grad{u}\) is locally Lipschitz continuous;
}{
 \lref{item1}\dott
}
\startnewargseq

To prove \lref{item2}, let \(\mathbf{m}\in\mathbb N\) and
\(\mathbf{J}\in\R^{n\times \mathbf{m}}\) satisfy
\begin{equation}\llabel{item2-isometry}
 \mathbf{J}^{\top}\mathbf{J}=\mathbb I_{\mathbf{m}}
 \qquad\text{and}\qquad \mathbf{J}(\R^{\mathbf{m}})=L^\perp\ifnocf.
\end{equation}
\cfload[.]
\startnewargseq
In the following let \(\mathfrak{z}\in u^{-1}(\{0\})\) and let
\(\mathfrak{u}\colon\R^{\mathbf{m}}\to\R\) and
\(\mathfrak{F}\colon\Sn{\mathbf{m}}\to\R\) satisfy for all
\(\xi\in\R^{\mathbf{m}}\), \(M\in\Sn{\mathbf{m}}\) that
\begin{equation}\llabel{item2-definitions}
 \mathfrak{u}(\xi)=u(\mathfrak{z}+\mathbf{J}\xi)
 \qquad\text{and}\qquad \mathfrak{F}(M)=F(\mathbf{J}M\mathbf{J}^{\top})\ifnocf.
\end{equation}
\cfload[.]
\startnewargseq
\argument{
 \lref{item2-isometry};
 the fact that \(L\) is a linear subspace of \(\R^n\);
}{
 that
 \begin{equation}\llabel{item2-dimension}
  \mathbf{m}=\dim(L^\perp)=n-\dim L\dott
 \end{equation}
}
\argument{
 \lref{item2-isometry};
 \lref{item2-definitions};
 \lref{item2-dimension};
 \cref{geo:splitting} (applied with
 \(d\curvearrowleft\mathbf{m}\), \(J\curvearrowleft\mathbf{J}\),
 \(K\curvearrowleft u^{-1}(\{0\})\),
 \(z\curvearrowleft\mathfrak{z}\), \(A\curvearrowleft0\),
 \(q\curvearrowleft(\R^n\ni x\mapsto0\in\R)\),
 \(\mathbf u\curvearrowleft\mathfrak{u}\),
 \(\mathbf F\curvearrowleft\mathfrak{F}\)
 in the notation of \cref{geo:splitting});
}{
 that \(\mathfrak{u}\in C(\R^{\mathbf{m}},\R)\) and that \(\mathfrak{u}\) is a
 \viscsol{} of
 \begin{equation}\llabel{item2-equation}
  \max\{-\mathfrak{u},\mathfrak{F}(\Hess{\mathfrak{u}})-1\}=0
 \end{equation}
 in \(\R^{\mathbf{m}}\)\dott
}
\argument{
 \lref{monotonicity-identities};
 \lref{item2-isometry};
 \lref{item2-definitions};
 \lref{item2-equation};
 the fact that for all \(\xi\in\R^{\mathbf{m}}\) it holds that
 \(u(\mathbf{J}\xi)=\mathfrak{u}(\xi-\mathbf{J}^{\top}\mathfrak{z})\);
 \cref{cv:visc-transform} (applied with
 \(n\curvearrowleft \mathbf{m}\), \(a\curvearrowleft1\), \(b\curvearrowleft1\),
 \(z\curvearrowleft-\mathbf{J}^{\top}\mathfrak{z}\),
 \(U\curvearrowleft\R^{\mathbf{m}}\), \(V\curvearrowleft\R^{\mathbf{m}}\),
 \(u\curvearrowleft\mathfrak{u}\), \(v\curvearrowleft u\circ \mathbf{J}\),
 \(F\curvearrowleft(\R^{\mathbf{m}}\times\R\times\Sn{\mathbf{m}}
 \ni(x,s,M)\mapsto\max\{-s,F(\mathbf{J}M\mathbf{J}^{\top})-1\}\in\R)\),
 \(\mathbf F\curvearrowleft(\R^{\mathbf{m}}\times\R\times\Sn{\mathbf{m}}
 \ni(x,s,M)\mapsto\max\{-s,F(\mathbf{J}M\mathbf{J}^{\top})-1\}\in\R)\)
 in the notation of \cref{cv:visc-transform});
}{
 that \(u\circ \mathbf{J}\) is a \viscsol{} of
 \(\max\{-(u\circ \mathbf{J}),F(\mathbf{J}\Hess{(u\circ \mathbf{J})}\mathbf{J}^{\top})-1\}=0\)
 in \(\R^{\mathbf{m}}\)\dott
}
This and the fact that \(\mathbf{m}\) and \(\mathbf{J}\) were arbitrary complete our proof
of \lref{item2}\dott

\startnewargseq
\argument{
 \lref{monotonicity-identities};
 the fact that \(u^{-1}(\{0\})\notin\{\emptyset,\R^n\}\);
}{
 that \(L\ne\R^n\)\dott
}
In the following let \(m\in\{1,2,\dots,n\}\),
\(\mathbf{z}\in u^{-1}(\{0\})\), \(J\in\R^{n\times m}\) satisfy
\begin{equation}\llabel{quotient-isometry}
 m=n-\dim L,\qquad J^{\top}J=\mathbb I_m,
 \qquad\text{and}\qquad J(\R^m)=L^\perp,
\end{equation}
let \(\mathbf u\colon\R^m\to\R\) and
\(\mathbf F\colon\Sn{m}\to\R\) satisfy for all
\(\xi\in\R^m\), \(M\in\Sn{m}\) that
\begin{equation}\llabel{quotient-definitions}
 \mathbf u(\xi)=u(\mathbf{z}+J\xi)
 \qquad\text{and}\qquad \mathbf F(M)=F(JMJ^{\top}),
\end{equation}
and let \(\mathbf K\subseteq\R^m\) and \(\mathbf C\subseteq\R^m\) satisfy
\(\mathbf K=\mathbf u^{-1}(\{0\})\) and
\(\mathbf C=\rec(\mathbf K)\) \cfload.
\startnewargseq
\argument{
 \lref{quotient-isometry};
 \lref{quotient-definitions};
 \cref{geo:splitting} (applied with
 \(d\curvearrowleft m\), \(K\curvearrowleft u^{-1}(\{0\})\),
 \(z\curvearrowleft \mathbf{z}\), \(A\curvearrowleft0\),
 \(q\curvearrowleft(\R^n\ni x\mapsto0\in\R)\)
 in the notation of \cref{geo:splitting});
}{
 that \(\mathbf F\in C^1(\Sn{m},\R)\) is convex and
 \unifell{\lambda}{\Lambda}, that \(\mathbf F(0)=\mathbf u(0)=0\),
 that \(\mathbf u\in C(\R^m,\R)\), and that \(\mathbf u\) is a
 \viscsol{} of
 \begin{equation}\llabel{quotient-equation}
  \max\{-\mathbf u,\mathbf F(\Hess{\mathbf u})-1\}=0
 \end{equation}
 in \(\R^m\)\dott
}
\argument{
 \lref{item1};
 \lref{monotonicity-identities};
 \lref{quotient-isometry};
 \lref{quotient-definitions};
 the chain rule;
}{
 that for all \(x\in\R^n\) it holds that
 \begin{equation}\llabel{reconstruction}
  u(x)=\mathbf u(J^{\top}(x-\mathbf{z}))
  \qquad\text{and}\qquad
  \grad{u}(x)=J\grad{\mathbf u}(J^{\top}(x-\mathbf{z}))\dott
 \end{equation}
}
\argument{
 \lref{contact-growth};
 \lref{monotonicity-identities};
 \lref{quotient-isometry};
 \lref{quotient-definitions};
 \lref{reconstruction};
}{
 that \(\mathbf K\) is closed and convex, that \(\mathbf C\) is a
 closed convex cone, that \(0\in\mathbf K\ne\R^m\), and that
 \begin{equation}\llabel{quotient-geometry}
  \begin{gathered}
   u^{-1}(\{0\})\cap(L^\perp)=\{JJ^{\top}\mathbf{z}+J\xi\colon\xi\in\mathbf K\},\\
   \cC=\{J\xi+\ell\colon\xi\in\mathbf C,\ \ell\in L\},
   \qquad\text{and}\qquad \mathbf C\cap(-\mathbf C)=\{0\}\dott
  \end{gathered}
 \end{equation}
}
In our proof of items~\labelcref{\loc.item4} and~\labelcref{\loc.item3}
we distinguish between the case \(m=1\) and \(\mathbf C\ne\{0\}\),
the case \(\mathbf C=\{0\}\), and the case \(m>1\) and
\(\mathbf C\ne\{0\}\).
We first prove items~\labelcref{\loc.item4} and~\labelcref{\loc.item3} in the case
\begin{equation}\llabel{case-quotient-one}
 m=1\qquad\text{and}\qquad\mathbf C\ne\{0\}\ifnocf.
\end{equation}
\cfload[.]
\startnewargseq
\argument{
 \lref{quotient-isometry};
 \lref{quotient-equation};
 \lref{reconstruction};
 \lref{quotient-geometry};
 \lref{case-quotient-one};
 \cref{prop:dimension-one} (applied with
 \(F\curvearrowleft(\R\ni t\mapsto\mathbf F(t\mathbb I_1)\in\R)\),
 \(u\curvearrowleft\mathbf u\)
 in the notation of \cref{prop:dimension-one});
}{
 that there exist \(\eta,z\in\R^n\) such that for all \(x\in\R^n\)
 it holds that
 \begin{equation}\llabel{one-case-profile}
  F(2\eta\eta^{\top})=1
  \qquad\text{and}\qquad
  u(x)=(\max\{\ip{x-z,\eta},0\})^2\dott
 \end{equation}
}
\argument{
 \lref{halfspace-parameters};
 \lref{quotient-isometry};
 \lref{quotient-geometry};
 \lref{case-quotient-one};
 \lref{one-case-profile};
}{
 \lref{item3}\dott
}
\startnewargseq
\argument{
 \lref{halfspace-parameters};
 \lref{halfspace-exclusion};
 \lref{one-case-profile};
}{
 \lref{item4}\dott
}
This completes our proof of items~\labelcref{\loc.item4} and~\labelcref{\loc.item3} in the case
\(m=1\) and \(\mathbf C\ne\{0\}\)\dott

We next prove items~\labelcref{\loc.item4} and~\labelcref{\loc.item3} in the case
\begin{equation}\llabel{case-quotient-compact}
 \mathbf C=\{0\}\ifnocf.
\end{equation}
\cfload[.]
\startnewargseq
\argument{
 \lref{quotient-definitions};
 \lref{quotient-geometry};
 \lref{case-quotient-compact};
 \cref{geo:recession.item-bounded} in \cref{geo:recession}
 (applied with \(n\curvearrowleft m\), \(K\curvearrowleft\mathbf K\),
 \(z\curvearrowleft0\),
 \((\mathbf K_R)_{R\in[1,\infty)}
 \curvearrowleft(\{R^{-1}\xi\colon\xi\in\mathbf K\})_{R\in[1,\infty)}\)
 in the notation of \cref{geo:recession});
}{
 that \llabel{compact-case-compactness}\(\mathbf K\) is compact\dott
}
\argument{
 \lref{quotient-geometry};
 \lref{compact-case-compactness};
}{
 that \(u^{-1}(\{0\})\cap(L^\perp)\) is compact\dott
}
\argument{
 \lref{quotient-geometry};
 \lref{case-quotient-compact};
}{
 that \llabel{compact-case-lineality}\(\cC=L\)\dott
}
\argument{
 \lref{halfspace-parameters};
 \lref{monotonicity-identities};
 the fact that \(u^{-1}(\{0\})\cap(L^\perp)\) is compact;
 \lref{compact-case-lineality};
 the fact that for all \(z\in\R^n\), \(\eta\in\R^n\backslash\{0\}\)
 it holds that
 \(\rec(\{x\in\R^n\colon\ip{x-z,\eta}\le0\})
 =\{v\in\R^n\colon\ip{v,\eta}\le0\}\)
 and \(\ip{-\eta,\eta}<0<\ip{\eta,\eta}\);
}{
 \lref{item3}\dott
}
\startnewargseq
\argument{
 \lref{compact-quotient-rate};
 \lref{common-exponent};
 \lref{quotient-isometry};
 \lref{quotient-equation};
 \lref{case-quotient-compact};
 the fact that \(\mathbf K\) is compact;
}{
 that there exist \(B\in\Sn{m}\), \(\mathfrak B\in(0,\infty)\)
 which satisfy \(B\matgt0\), \(\mathbf F(B)=1\),
 \(\ker(B)=\{0\}=\{v-w\colon v,w\in\mathbf C\}\) and which satisfy
 for all \(R\in[1,\infty)\) that
 \begin{equation}\llabel{compact-case-rate}
  \sup_{\xi\in\ball[m]{R}{0}}\abs{\mathbf u(\xi)-\tfrac12\xi^{\top}B\xi}
  \le\mathfrak B R^{2-\delta}\dott
 \end{equation}
}
In the following let \(A\in\Sn{n}\) satisfy
\begin{equation}\llabel{compact-case-lifted-matrix}
 A=JBJ^{\top}\ifnocf.
\end{equation}
\cfload[.]
\startnewargseq
\argument{
 \lref{quotient-isometry};
 \lref{reconstruction};
 \lref{compact-case-rate};
 \lref{compact-case-lifted-matrix};
}{
 that for all \(x\in\R^n\) it holds that
 \begin{equation}\llabel{compact-case-base-rate}
  \abs{u(\mathbf{z}+x)-\tfrac12x^{\top}Ax}
  \le\mathfrak B(1+\abs{x})^{2-\delta}\dott
 \end{equation}
}
\argument{
 \lref{compact-case-base-rate};
 the triangle inequality;
}{
 that for all \(z\in u^{-1}(\{0\})\), \(x\in\R^n\) it holds that
 \begin{equation}\llabel{compact-case-center-transfer}
  \begin{split}
   \abs{u(z+x)-\tfrac12x^{\top}Ax}
   \le\mathfrak B(1+\abs{x}+\abs{z-\mathbf{z}})^{2-\delta}+\opnorm{A}\abs{z-\mathbf{z}}\abs{x}
   +\tfrac12\opnorm{A}\abs{z-\mathbf{z}}^2\dott
  \end{split}
 \end{equation}
}
\argument{
 \lref{quotient-isometry};
 \lref{quotient-definitions};
 \lref{quotient-geometry};
 \lref{compact-case-rate};
 \lref{compact-case-lifted-matrix};
}{
 that
 \begin{equation}\llabel{compact-case-matrix-properties}
  A\matge0,\qquad F(A)=1,
  \qquad\text{and}\qquad
  \ker(A)=L\oplus J(\ker(B))=\{v-w\colon v,w\in\cC\}\dott
 \end{equation}
}
\argument{
 \lref{halfspace-exclusion};
 \lref{compact-case-center-transfer};
 \lref{compact-case-matrix-properties};
 the fact that \(\delta\in(0,1)\);
 the fact that for all \(r,s\in[0,\infty)\) it holds that
 \(1+r+s\le(1+r)(1+s)\);
}{
 \lref{item4}\dott
}
This completes our proof of items~\labelcref{\loc.item4} and~\labelcref{\loc.item3} in the case
\(\mathbf C=\{0\}\)\dott

We now prove items~\labelcref{\loc.item4} and~\labelcref{\loc.item3} in the case
\begin{equation}\llabel{case-quotient-ray}
 m>1\qquad\text{and}\qquad\mathbf C\ne\{0\}\ifnocf.
\end{equation}
\cfload[.]
\startnewargseq
\argument{
 \lref{quotient-equation};
 \lref{quotient-geometry};
 \lref{case-quotient-ray};
 \cref{geo:halfspace} (applied with
 \(n\curvearrowleft m\), \(F\curvearrowleft\mathbf F\),
 \(u\curvearrowleft\mathbf u\), \(K\curvearrowleft\mathbf K\),
 \(\cC\curvearrowleft\mathbf C\)
 in the notation of \cref{geo:halfspace});
}{
 that
 \begin{equation}\llabel{ray-case-cone-dimension}
  \dim\Span(\mathbf C)\le m-1\dott
 \end{equation}
}
\argument{
 \lref{quotient-equation};
 \lref{quotient-geometry};
 \lref{case-quotient-ray};
 \lref{ray-case-cone-dimension};
 \cref{cl:ray-cone} (applied with
 \(n\curvearrowleft m\), \(F\curvearrowleft\mathbf F\),
 \(u\curvearrowleft\mathbf u\), \(\cC\curvearrowleft\mathbf C\),
 \(\nu\curvearrowleft\mu\)
 in the notation of \cref{cl:ray-cone});
}{
 that there exists \(\mu\in\R^m\) which satisfies that
 \begin{equation}\llabel{ray-case-direction}
  \abs{\mu}=1\qquad\text{and}\qquad
  \mathbf C=[0,\infty)\mu\dott
 \end{equation}
}
\startnewargseq
\argument{
 \lref{quotient-equation};
 \lref{quotient-geometry};
 \lref{case-quotient-ray};
 \lref{ray-case-direction};
 \cref{cl:connected} (applied with \(n\curvearrowleft m\),
 \(F\curvearrowleft\mathbf F\), \(u\curvearrowleft\mathbf u\),
 \(K\curvearrowleft\mathbf K\), \(\cC\curvearrowleft\mathbf C\),
 \(v\curvearrowleft\mu\), \(\delta\curvearrowleft1/2\)
 in the notation of \cref{cl:connected});
}{
 that \(\mathbf u^{-1}((0,\infty))\) is connected and that for all
 \(\xi\in\mathbf u^{-1}((0,\infty))\) it holds that
 \begin{equation}\llabel{ray-case-strict-monotonicity}
  \ip{\grad{\mathbf u}(\xi),\mu}<0\dott
 \end{equation}
}
\argument{
 \lref{quotient-isometry};
 \lref{reconstruction};
 \lref{quotient-geometry};
 \lref{ray-case-direction};
 \lref{ray-case-strict-monotonicity};
}{
 that \(u^{-1}((0,\infty))\) is connected and that there exists
 \(\nu\in L^\perp\) which satisfies \(\nu=J\mu\) and which
 satisfies for all \(x\in u^{-1}((0,\infty))\) that
 \begin{equation}\llabel{ray-case-lifted-ray}
  \abs{\nu}=1,\qquad
  \cC=L\oplus[0,\infty)\nu,
  \qquad\text{and}\qquad\ip{\grad{u}(x),\nu}<0\dott
 \end{equation}
}
\argument{
 \lref{halfspace-parameters};
 \lref{quotient-isometry};
 \lref{case-quotient-ray};
 \lref{ray-case-lifted-ray};
}{
 \lref{item3}\dott
}
\startnewargseq
\argument{
 \lref{ray-quotient-kernel};
 \lref{common-exponent};
 \lref{quotient-isometry};
 \lref{quotient-equation};
 \lref{case-quotient-ray};
 \lref{ray-case-direction};
 the fact that for all \(\xi\in\R^m\) it holds that
 \(\{v-w\colon v,w\in[0,\infty)\xi\}=\R\xi\);
}{
 that there exist \(B\in\Sn{m}\), \(\mathfrak B\in(0,\infty)\)
 which satisfy \(B\matge0\), \(\mathbf F(B)=1\),
 \(\ker(B)=\{v-w\colon v,w\in\mathbf C\}\), and which satisfy
 for all \(R\in[1,\infty)\) that
 \begin{equation}\llabel{ray-case-rate}
  \sup_{\xi\in\ball[m]{R}{0}}\abs{\mathbf u(\xi)-\tfrac12\xi^{\top}B\xi}
  \le\mathfrak B R^{2-\delta}\dott
 \end{equation}
}
In the following let \(A\in\Sn{n}\) satisfy
\begin{equation}\llabel{ray-case-lifted-matrix}
 A=JBJ^{\top}\ifnocf.
\end{equation}
\cfload[.]
\startnewargseq
\argument{
 \lref{quotient-isometry};
 \lref{reconstruction};
 \lref{ray-case-rate};
 \lref{ray-case-lifted-matrix};
}{
 that for all \(x\in\R^n\) it holds that
 \begin{equation}\llabel{ray-case-base-rate}
  \abs{u(\mathbf{z}+x)-\tfrac12x^{\top}Ax}
  \le\mathfrak B(1+\abs{x})^{2-\delta}\dott
 \end{equation}
}
\argument{
 \lref{ray-case-base-rate};
 the triangle inequality;
}{
 that for all \(z\in u^{-1}(\{0\})\), \(x\in\R^n\) it holds that
 \begin{equation}\llabel{ray-case-center-transfer}
  \begin{split}
   \abs{u(z+x)-\tfrac12x^{\top}Ax}
   \le\mathfrak B(1+\abs{x}+\abs{z-\mathbf{z}})^{2-\delta}+\opnorm{A}\abs{z-\mathbf{z}}\abs{x}
   +\tfrac12\opnorm{A}\abs{z-\mathbf{z}}^2\dott
  \end{split}
 \end{equation}
}
\argument{
 \lref{quotient-isometry};
 \lref{quotient-definitions};
 \lref{quotient-geometry};
 \lref{ray-case-rate};
 \lref{ray-case-lifted-matrix};
}{
 that
 \begin{equation}\llabel{ray-case-matrix-properties}
  A\matge0,\qquad F(A)=1,
  \qquad\text{and}\qquad
  \ker(A)=L\oplus J(\ker(B))=\{v-w\colon v,w\in\cC\}\dott
 \end{equation}
}
\argument{
 \lref{halfspace-exclusion};
 \lref{ray-case-center-transfer};
 \lref{ray-case-matrix-properties};
 the fact that \(\delta\in(0,1)\);
 the fact that for all \(r,s\in[0,\infty)\) it holds that
 \(1+r+s\le(1+r)(1+s)\);
}{
 \lref{item4}\dott
}
This completes our proof of items~\labelcref{\loc.item4} and~\labelcref{\loc.item3} in the case
\(m>1\) and \(\mathbf C\ne\{0\}\)\dott

The fact that \(F\), \(u\), \(K\), \(\cC\), \(L\), and \(\mathcal H\) were arbitrary
completes our proof of
items~\labelcref{\loc.item1}, \labelcref{\loc.item2},
\labelcref{\loc.item4}, and~\labelcref{\loc.item3} in the case \(n>1\)\dott
\end{aproof}

\begin{athm}{corollary}{cor:sections-restated}
  Let $n\in\N$,
  $\lambda\in(0,\infty)$, $\Lambda\in[\lambda,\infty)$,
  let $F\in C^1(\Sn{n},\R)$ be convex and \unifell{\lambda}{\Lambda},
  assume $F(0)=0$, let $u\in C(\R^n,\R)$,
  let
  $K=u^{-1}(\{0\})$, assume that $K$ is not compact,
  assume that $u$ is a \viscsol{} of
  $\max\{-u,F(\Hess{u})-1\}=0$ in $\R^n$,
  and assume
  \begin{eqn}[d]
    \llabel{ass1}
    (\midcap_{x\in\R^n,\,t\in\R}
    \{v\in\R^n\colon u(x+tv)=u(x)\})
    =\{0\}\dott
  \end{eqn}
  \cfload[.]
  Then there exist $\nu\in\R^n$, $z\in K$ such that
  \begin{enumerate}[label=(\roman*),leftmargin=2.4em]
    \item \llabel{item1} it holds that $\rec(K)=[0,\infty)\nu$,
    \item \llabel{item2} it holds that
    $\ip{z,\nu}=\min_{x\in K}\ip{x,\nu}$,
    \item \llabel{item3} it holds for all $t\in\R$ that
    $\{x\in K\colon\ip{x,\nu}\le t\}$ and
    $\{y\in\nu^\perp\colon z+y+t\nu\in K\}$ are compact,
    \item \llabel{item4} it holds that
    $
      [0,\infty)\nu\subseteq(K-z)
      \subseteq\{x\in\R^n\colon\ip{x,\nu}\ge0\}$, and
    \item \llabel{item5} it holds for all $t\in(0,\infty)$ that there exist
    $y\in\nu^\perp$,
    $\varepsilon\in(0,\infty)$ such that
    $\{z+w+t\nu\colon w\in\nu^\perp,\ \abs{w-y}<\varepsilon\}
      \subseteq K$\dott
  \end{enumerate}
  \cfout[.]
\end{athm}

\begin{aproof}
  \argument{
 \lref{ass1};
 the assumption that \(K\) is not compact;
}{
 that \(K\notin\{\emptyset,\R^n\}\)\dott
}
In our proof of items~\labelcref{\loc.item1}, \labelcref{\loc.item2},
 \labelcref{\loc.item3}, \labelcref{\loc.item4}, and~\labelcref{\loc.item5}
we distinguish between the case \(n=1\) and the case \(n>1\).
\startnewargseq
We first prove items~\labelcref{\loc.item1}, \labelcref{\loc.item2},
 \labelcref{\loc.item3}, \labelcref{\loc.item4}, and~\labelcref{\loc.item5}
in the case
\begin{equation}\llabel{case-one}
 n=1\ifnocf.
\end{equation}
\cfload[.]
\startnewargseq
\argument{
 \lref{case-one};
 the assumption that \(F\) is \unifell{\lambda}{\Lambda};
}{
 that for all \(s,t\in\R\) with \(s<t\) it holds that
 \begin{equation}\llabel{scalar-ellipticity}
  \lambda(t-s)\le F(t\mathbb I_1)-F(s\mathbb I_1)
  \le\Lambda(t-s)\dott
 \end{equation}
}
\argument{
 \lref{scalar-ellipticity};
 item~\labelcref{prop:dimension-one.item-interval} in \cref{prop:dimension-one}
 (applied with
 \(F\curvearrowleft(\R\ni t\mapsto F(t\mathbb I_1)\in\R)\)
 in the notation of \cref{prop:dimension-one});
 the fact that \(K\notin\{\emptyset,\R\}\);
 the assumption that \(K\) is not compact;
}{
 that there exist \(\nu\in\{-1,1\}\), \(z\in K\) which satisfy that
 \begin{equation}\llabel{one-contact}
  K=z+[0,\infty)\nu\dott
 \end{equation}
}
\startnewargseq
\argument{
 \lref{one-contact};
 the fact that \(\nu^\perp=\{0\}\);
}{
 items~\labelcref{\loc.item1}, \labelcref{\loc.item2},
 \labelcref{\loc.item3}, and~\labelcref{\loc.item4}\dott
}
\argument{
 \lref{one-contact};
 the fact that \(\nu^\perp=\{0\}\);
}{
 that for all \(t\in(0,\infty)\) it holds that
 \(\{z+w+t\nu\colon w\in\nu^\perp,\ \abs{w}<1\}
 =\{z+t\nu\}\subseteq K\)\dott
}
This and the fact that \(F\), \(u\), and \(K\) were arbitrary
complete our proof of items~\labelcref{\loc.item1}, \labelcref{\loc.item2},
 \labelcref{\loc.item3}, \labelcref{\loc.item4}, and~\labelcref{\loc.item5}
in the case \(n=1\)\dott
We now prove items~\labelcref{\loc.item1}, \labelcref{\loc.item2},
 \labelcref{\loc.item3}, \labelcref{\loc.item4}, and~\labelcref{\loc.item5}
in the case
\begin{equation}\llabel{case-higher}
 n>1\ifnocf.
\end{equation}
\cfload[.]
\startnewargseq
\argument{
 the fact that \(K\notin\{\emptyset,\R^n\}\);
 \cref{thm:structure-restated.item1}
 in \cref{thm:structure-restated} (applied with
 \(\cC\curvearrowleft\rec(K)\),
 \(L\curvearrowleft\rec(K)\cap(-\rec(K))\)
 in the notation of \cref{thm:structure-restated});
 the fundamental theorem of calculus;
 \lref{ass1};
}{
 that
 \begin{equation}\llabel{pointed}
  \rec(K)\cap(-\rec(K))=\{0\}\dott
 \end{equation}
}
\argument{
 \lref{case-higher};
 the fact that for all \(\eta\in\R^n\) there exists
 \(v\in\R^n\backslash\{0\}\) such that \(\ip{v,\eta}=0\);
}{
 that \llabel{profile-orthogonality}for all \(\eta\in\R^n\) there exists
 \(v\in\R^n\backslash\{0\}\) such that \(\ip{v,\eta}=0\)\dott
}
\argument{
 \lref{profile-orthogonality};
}{
 that for all \(\eta,z\in\R^n\)
 with the property that for all
 \(x\in\R^n\) it holds that
 \(u(x)=(\max\{\ip{x-z,\eta},0\})^2\) we have that
 there exists \(v\in\R^n\backslash\{0\}\) such that for all
 \(x\in\R^n\), \(t\in\R\) it holds that
 \begin{equation}\llabel{profile-invariance}
  u(x+tv)=u(x)\dott
 \end{equation}
}
\argument{
 \cref{cv:obstacle-pucci.item-nonneg} in \cref{cv:obstacle-pucci}
 (applied with \(U\curvearrowleft\R^n\)
 in the notation of \cref{cv:obstacle-pucci});
}{
 that \llabel{nonnegativity}for all \(x\in\R^n\) it holds that
 \(u(x)\ge0\)\dott
}
\argument{
 \lref{nonnegativity};
 the fact that \(K\ne\R^n\);
}{
 that
 \begin{equation}\llabel{positive-set-nonempty}
  u^{-1}((0,\infty))\ne\emptyset\dott
 \end{equation}
}
\argument{
 \lref{ass1};
 \lref{profile-invariance};
}{
 that \llabel{no-halfspace}for all \(\eta,z\in\R^n\) there exists
 \(x\in\R^n\) such that
 \(u(x)\neq(\max\{\ip{x-z,\eta},0\})^2\)\dott
}
\argument{
 \lref{no-halfspace};
 \lref{pointed};
 \lref{positive-set-nonempty};
 the assumption that \(K\) is not compact;
 \cref{thm:structure-restated.item3} in \cref{thm:structure-restated}
 (applied with \(\cC\curvearrowleft\rec(K)\), \(L\curvearrowleft\{0\}\),
 \(\mathcal H\curvearrowleft\emptyset\)
 in the notation of \cref{thm:structure-restated});
}{
 that there exists \(\nu\in\{x\in\R^n\colon\abs{x}=1\}\)
 which satisfies that
 \begin{equation}\llabel{ray}
  \rec(K)=[0,\infty)\nu\dott
 \end{equation}
}
\startnewargseq
\argument{
 \lref{case-higher};
 \cref{cv:sharp.item-closed-convex} in \cref{cv:sharp};
}{
 that \(K\) is closed and convex\dott
}
In the following let \(a\in K\) \cfload.
\startnewargseq

In the following we prove that for all \(t\in\R\) it holds that
\begin{equation}\llabel{sublevel-bounded}
 \sup_{x\in K,\,\ip{x,\nu}\le t}\abs{x}<\infty\ifnocf.
\end{equation}
\cfload[.]
We prove \lref{sublevel-bounded} by contradiction.
In the following we thus assume that there exists \(t\in\R\)
which satisfies that
\begin{equation}\llabel{unbounded-sublevel}
 \sup_{x\in K,\,\ip{x,\nu}\le t}\abs{x}=\infty\ifnocf.
\end{equation}
\cfload[.]
\startnewargseq
\argument{
 \lref{unbounded-sublevel};
 the fact that \(\{v\in\R^n\colon\abs{v}=1\}\) is compact;
}{
 that there exist \((x_j)_{j\in\mathbb N}\in(K\backslash\{a\})^{\mathbb N}\),
 \(v\in\R^n\) which satisfy for all \(i\in\mathbb N\) that
 \begin{equation}\llabel{escaping}
  \abs{x_i-a}\ge i,\qquad \ip{x_i,\nu}\le t,\qquad
  \abs{v}=1,\qquad\text{and}\qquad
  \limsup_{j\to\infty}
  \biggl|\frac{x_j-a}{\abs{x_j-a}}-v\biggr|=0\dott
 \end{equation}
}
\startnewargseq
\argument{
 the fact that \(K\) is closed and convex;
 \lref{ray};
 \lref{escaping};
 \cref{geo:recession.item-escaping} in \cref{geo:recession}
 (applied with \(z\curvearrowleft a\),
 \((\mathbf K_R)_{R\in[1,\infty)}
 \curvearrowleft(\{R^{-1}(x-a)\colon x\in K\})_{R\in[1,\infty)}\)
 in the notation of \cref{geo:recession});
}{
 that
 \begin{equation}\llabel{escaping-contradiction}
  v=\nu\qquad\text{and}\qquad 1=\ip{v,\nu}
  =\lim_{j\to\infty}\frac{\ip{x_j-a,\nu}}{\abs{x_j-a}}
  \le\lim_{j\to\infty}\frac{t-\ip{a,\nu}}{\abs{x_j-a}}=0\dott
 \end{equation}
}
This contradiction proves \lref{sublevel-bounded}.

\startnewargseq
\argument{
 \lref{sublevel-bounded};
 the fact that \(K\) is closed;
}{
 that \llabel{compact-sublevels}for all \(t\in\R\) it holds that
 \(\{x\in K\colon\ip{x,\nu}\le t\}\) is compact\dott
}
\argument{
 \lref{compact-sublevels};
 the fact that \(a\in K\);
 the extreme value theorem;
}{
 that there exists \(z\in K\) which satisfies for all \(x\in K\) that
 \begin{equation}\llabel{minimum}
  \ip{z,\nu}\le\ip{x,\nu}\dott
 \end{equation}
}
\startnewargseq
\argument{
 \lref{ray};\lref{minimum};
 the fact that \(z\in K\);
}{
 items~\labelcref{\loc.item2} and~\labelcref{\loc.item4}\dott
}
\startnewargseq
\argument{
 \lref{sublevel-bounded};
 the fact that \(K\) is closed;
 the fact that for all \(t\in\R\), \(y\in\nu^\perp\) it holds that
 \(\ip{z+y+t\nu,\nu}=\ip{z,\nu}+t\);
}{
 \lref{item3}\dott
}

To prove \lref{item5}, let \(t\in(0,\infty)\) \cfload.
\startnewargseq
\argument{
 \lref{ray};
 the fact that \(\abs{\nu}=1\);
 the fact that the recession cone of every nonempty affine subspace is a linear subspace;
}{
 that \llabel{not-affine}\(K\) is not an affine subspace\dott
}
\argument{
 \lref{case-higher};
 \lref{not-affine};
 the fact that \(z\in K\);
 \cref{cor:null-contact};
}{
 that there exist \(x\in K\), \(r\in(0,\infty)\) which satisfy
 \(\ball{r}{x}\subseteq K\)\dott
}
In the following let \(s\in(0,1)\),
\(y\in\nu^\perp\), \(\varepsilon\in(0,\infty)\) satisfy
\begin{equation}\llabel{section-objects}
 s=\frac{t}{1+t+\abs{x-z}},\qquad
 y=s(x-z-\ip{x-z,\nu}\nu),
 \qquad\text{and}\qquad\varepsilon=sr\ifnocf.
\end{equation}
\cfload[.]
\startnewargseq
\argument{
 \lref{minimum};
 \lref{section-objects};
 the Cauchy--Schwarz inequality;
}{
 that
 \begin{equation}\llabel{section-height}
  0\le s\ip{x-z,\nu}\le s\abs{x-z}<t\dott
 \end{equation}
}
\argument{
 \lref{section-objects};
 \lref{section-height};
 \lref{ray};
 the fact that \(K\) is convex;
 the fact that \(z\in K\);
 the fact that \(\ball{r}{x}\subseteq K\);
}{
 that
 \begin{equation}\llabel{section-ball}
  \ball{\varepsilon}{z+y+t\nu}
  =(1-s)z+s\ball{r}{x}+(t-s\ip{x-z,\nu})\nu\subseteq K\dott
 \end{equation}
}
\argument{
 \lref{section-ball};
 the fact that \(y\in\nu^\perp\) and \(\varepsilon>0\);
 the fact that \(t\) was arbitrary;
}{
 \lref{item5}\dott
}
This completes our proof of items~\labelcref{\loc.item1}, \labelcref{\loc.item2},
 \labelcref{\loc.item3}, \labelcref{\loc.item4}, and~\labelcref{\loc.item5}
in the case \(n>1\)\dott
\end{aproof}

\begin{athm}{theorem}{thm:structure-full}
Let \(n\in\mathbb N\), \(\lambda\in(0,\infty)\),
\(\Lambda\in[\lambda,\infty)\)\dott
\cfload[.]
Then there exists \(\delta\in(0,1)\) such that for every convex
\(F\in C^1(\Sn{n},\R)\) and all \(u\in C(\R^n,\R)\),
\(K\subseteq\R^n\), \(\cC\subseteq\R^n\), \(L\subseteq\R^n\),
\(\mathcal H\subseteq\R^n\times\R^n\)
with \(F(0)=0\), \(K=u^{-1}(\{0\})\),
\(K\notin\{\emptyset,\R^n\}\),
\(\cC=(\midcap_{s\in[0,\infty)}
\{v\in\R^n\colon K+sv\subseteq K\})\), \(L=\cC\cap(-\cC)\), and
\(\mathcal H=\{(\eta,z)\in\R^n\times\R^n\colon
(\forall\,x\in\R^n\colon
u(x)=(\max\{\ip{x-z,\eta},0\})^2)\}\),
with the property that for all \(M,N\in\Sn{n}\) it holds that
\begin{equation}\llabel{ellipticity}
 \lambda\tr(N^2)\le F(M+N^2)-F(M)\le\Lambda\tr(N^2),
\end{equation}
and with the property that \(u\) is a \viscsol{} of
\(\max\{-u,F(\Hess{u})-1\}=0\) in \(\R^n\)
the following statements hold \cfload:
\begin{enumerate}[label=(\roman*),leftmargin=2.4em]
 \item\llabel{item-regularity} It holds that \(u\) is convex,
 that \(u\in C^1(\R^n,\R)\), that \(\grad{u}\) is locally Lipschitz
 continuous, and that
 \((\midcap_{\ell\in L}\{x\in\R^n\colon u(x+\ell)=u(x)\})
 =\R^n\ne L\) \cfout.
 \item\llabel{item-linearity} It holds that \(L\) is a linear subspace
 of \(\R^n\) \cfout.
 \item\llabel{item-gradient-cones} It holds that
 \(\cC=\{v\in\R^n\colon
 (\forall\,x\in\R^n\colon\ip{\grad{u}(x),v}\le0)\}\)
 and that
 \(L=\{v\in\R^n\colon
 (\forall\,x\in\R^n\colon\ip{\grad{u}(x),v}=0)\}\) \cfout.
 \item\llabel{item-quotient} It holds for all \(m\in\mathbb N\) and every
 linear isometry \(J\colon\R^m\to\R^n\) with
 \(J(\R^m)=L^\perp\) that \(u\circ J\) is a \viscsol{} of
 \(\max\{-(u\circ J),F(J\Hess{(u\circ J)}J^{\top})-1\}=0\)
 in \(\R^m\) \cfout.
 \item\llabel{item-blowdown} If \(\mathcal H=\emptyset\), then there
 exists a unique \(A\in\Sn{n}\) such that the following statements hold \cfload:
 \begin{enumerate}[label=(\alph*),ref=\roman{enumi}(\alph*),leftmargin=2.4em]
  \item\llabel{item-matrix} It holds that \(A\matge0\) and \(F(A)=1\) \cfout.
  \item\llabel{item-rate} It holds for all \(z\in K\) that
  \begin{equation}\llabel{blowdown-rate}
   \textstyle\sup_{x\in\R^n}((1+\abs{x})^{\delta-2}
   \abs{u(z+x)-\tfrac12x^{\top}Ax})<\infty\ifnocf.
  \end{equation}
  \cfout[.]
  \item\llabel{item-kernel} It holds that
  \(\ker(A)=\{v-w\colon v,w\in\cC\}\) \cfout.
  \item\llabel{item-transverse} If \(K\cap(L^\perp)\) is compact and
  \(\cC=L\), then for all \(x\in L^\perp\backslash\{0\}\) it holds that
  \(x^{\top}Ax>0\) \cfout.
  \item\llabel{item-kernel-sign} For all \(e\in\ker(A)\) there exists
  \(s\in\{-1,1\}\) such that for all \(x\in\R^n\) it holds that
  \begin{equation}\llabel{kernel-sign}
   s\ip{\grad{u}(x),e}\ge0\ifnocf.
  \end{equation}
  \cfout[.]
 \end{enumerate}
 \item\llabel{item-alternatives} Exactly one of the following statements
 holds:
 \begin{enumerate}[label=(\alph*),ref=\roman{enumi}(\alph*),leftmargin=2.4em]
  \item\llabel{item-halfspace} It holds that \(\mathcal H\ne\emptyset\) \cfout.
  \item\llabel{item-compact} It holds that \(K\cap(L^\perp)\) is compact
  and that \(\cC=L\) \cfout.
  \item\llabel{item-ray} It holds that \(n-\dim L\ge2\), that
  \(u^{-1}((0,\infty))\) is connected, and that there exists
  \(\nu\in L^\perp\) with \(\abs{\nu}=1\) such that for all
  \(x\in u^{-1}((0,\infty))\) it holds that
  \begin{equation}\llabel{ray-geometry}
   \cC=L\oplus[0,\infty)\nu
   \qquad\text{and}\qquad
   \ip{\grad{u}(x),\nu}<0\ifnocf.
  \end{equation}
  \cfout[.]
 \end{enumerate}
\end{enumerate}
\end{athm}
\begin{aproof}
We claim that for all \(u\in C^1(\R^n,\R)\), \(K\subseteq\R^n\),
\(\cC\subseteq\R^n\), \(L\subseteq\R^n\) with
\(K=u^{-1}(\{0\})\), \(K\notin\{\emptyset,\R^n\}\),
\(\cC=\{v\in\R^n\colon
(\forall\,x\in\R^n\colon\ip{\grad{u}(x),v}\le0)\}\), and
\(L=\cC\cap(-\cC)\) it holds that \(L\) is a linear subspace of
\(\R^n\), that
\(L=\{v\in\R^n\colon
(\forall\,x\in\R^n\colon\ip{\grad{u}(x),v}=0)\}\ne\R^n\),
and that
\begin{equation}\llabel{lineality-claim}
 \forall\,x\in\R^n,\,\ell\in L\colon u(x+\ell)=u(x)\ifnocf.
\end{equation}
\cfload[.]
To prove \lref{lineality-claim}, let \(u\in C^1(\R^n,\R)\),
\(K\subseteq\R^n\), \(\cC\subseteq\R^n\), \(L\subseteq\R^n\)
satisfy \(K=u^{-1}(\{0\})\), \(K\notin\{\emptyset,\R^n\}\),
\(\cC=\{v\in\R^n\colon
(\forall\,x\in\R^n\colon\ip{\grad{u}(x),v}\le0)\}\), and
\(L=\cC\cap(-\cC)\)\dott
\cfload[.]
\argument{
 the assumption that \(\cC=\{v\in\R^n\colon
 (\forall\,x\in\R^n\colon\ip{\grad{u}(x),v}\le0)\}\);
 the assumption that \(L=\cC\cap(-\cC)\);
}{
 that \(L\) is a linear subspace of \(\R^n\) and that
 \begin{equation}\llabel{gradient-kernels}
  L=(\midcap_{x\in\R^n}
  \{v\in\R^n\colon\ip{\grad{u}(x),v}=0\})\dott
 \end{equation}
}
\argument{
 \lref{gradient-kernels};
 the assumption that \(u\in C^1(\R^n,\R)\);
 the fundamental theorem of calculus;
}{
 that for all \(x\in\R^n\), \(\ell\in L\) it holds that
 \begin{equation}\llabel{translation-invariance}
  u(x+\ell)-u(x)
  =\int_0^1\ip{\grad{u}(x+t\ell),\ell}\,\mathrm{d}t=0\dott
 \end{equation}
}
\argument{
 \lref{translation-invariance};
 the assumption that \(K=u^{-1}(\{0\})\);
 the assumption that \(K\notin\{\emptyset,\R^n\}\);
}{
 that
 \begin{equation}\llabel{proper-invariance}
  (\midcap_{\ell\in L}\{x\in\R^n\colon u(x+\ell)=u(x)\})
  =\R^n\ne L\dott
 \end{equation}
}
\argument{
 \lref{gradient-kernels};
 \lref{proper-invariance};
 the fact that \(u\), \(K\), \(\cC\), and \(L\) were arbitrary;
}[verbs=p]{
 \lref{lineality-claim}\dott
}

We claim that for every \(\delta\in(0,1)\), \(u\in C^1(\R^n,\R)\),
\(K\subseteq\R^n\), \(\cC\subseteq\R^n\), \(A\in\Sn{n}\)
and every linear subspace \(L\subseteq\R^n\) with
\(K\ne\emptyset\), \(A\matge0\),
\(\cC=\{v\in\R^n\colon
(\forall\,x\in\R^n\colon\ip{\grad{u}(x),v}\le0)\}\),
\(\ker(A)=\{v-w\colon v,w\in\cC\}=\cC\cup(-\cC)\),
and with the property that for all \(z\in K\) it holds that
\(\sup_{x\in\R^n}((1+\abs{x})^{\delta-2}
\abs{u(z+x)-\tfrac12x^{\top}Ax})<\infty\)
we have that the following statements hold \cfload:
\begin{enumerate}[label=(\Roman*),leftmargin=2.4em]
 \item\llabel{claim-item-uniqueness} It holds for all \(B\in\Sn{n}\)
 with the property that for all \(z\in K\) it holds that
 \(\sup_{x\in\R^n}((1+\abs{x})^{\delta-2}
 \abs{u(z+x)-\tfrac12x^{\top}Bx})<\infty\) that \(B=A\) \cfout.
 \item\llabel{claim-item-transverse} If \(\cC=L\), then for all
 \(x\in L^\perp\backslash\{0\}\) it holds that \(x^{\top}Ax>0\) \cfout.
 \item\llabel{claim-item-sign} For all \(e\in\ker(A)\) there exists
 \(s\in\{-1,1\}\) such that for all \(x\in\R^n\) it holds that
 \(s\ip{\grad{u}(x),e}\ge0\) \cfout.
\end{enumerate}
To prove items~\labelcref{\loc.claim-item-uniqueness},
\labelcref{\loc.claim-item-transverse}, and~\labelcref{\loc.claim-item-sign},
let \(\delta\in(0,1)\),
\(u\in C^1(\R^n,\R)\), \(K\subseteq\R^n\),
\(\cC\subseteq\R^n\), assume \(K\ne\emptyset\), assume
\(\cC=\{v\in\R^n\colon
(\forall\,x\in\R^n\colon\ip{\grad{u}(x),v}\le0)\}\), let
\(L\subseteq\R^n\) be a linear subspace, let \(A\in\Sn{n}\)
satisfy
\begin{equation}\llabel{matrix-properties}
 A\matge0\qquad\text{and}\qquad
 \ker(A)=\{v-w\colon v,w\in\cC\}=\cC\cup(-\cC),
\end{equation}
and assume for all \(z\in K\) that
\begin{equation}\llabel{matrix-rate}
 \textstyle\sup_{x\in\R^n}((1+\abs{x})^{\delta-2}
 \abs{u(z+x)-\tfrac12x^{\top}Ax})<\infty\ifnocf.
\end{equation}
\cfload[.]
\startnewargseq
\argument{
 \lref{matrix-rate};
 the assumption that \(\delta>0\);
}{
 that for all \(B\in\Sn{n}\), \(z\in K\), \(x\in\R^n\)
 with
 \(\sup_{y\in\R^n}((1+\abs{y})^{\delta-2}
 \abs{u(z+y)-\tfrac12y^{\top}By})<\infty\)
 it holds that
 \begin{equation}\llabel{quadratic-identification}
  \tfrac12x^{\top}Bx
  =\lim_{t\to\infty}\frac{u(z+tx)}{t^2}
  =\tfrac12x^{\top}Ax\dott
 \end{equation}
}
\argument{
 \lref{matrix-properties};
 the assumption that \(L\) is a linear subspace of \(\R^n\);
 the fact that for every symmetric positive semidefinite matrix
 \(B\in\Sn{n}\) and every \(x\in\R^n\) it holds that
 \(x^{\top}Bx=0\) if and only if \(x\in\ker(B)\);
}{
 that if \(\cC=L\), then for all \(x\in L^\perp\backslash\{0\}\)
 it holds that
 \begin{equation}\llabel{transverse-positivity}
  \ker(A)=L\qquad\text{and}\qquad x^{\top}Ax>0\dott
 \end{equation}
}
\argument{
 \lref{matrix-properties};
 the assumption that \(\cC=\{v\in\R^n\colon
 (\forall\,x\in\R^n\colon\ip{\grad{u}(x),v}\le0)\}\);
}{
 that for all \(e\in\ker(A)\) there exists
 \(s\in\{-1,1\}\) such that for all \(x\in\R^n\) it holds that
 \begin{equation}\llabel{directional-sign}
  s e\in-\cC
  \qquad\text{and}\qquad
  s\ip{\grad{u}(x),e}\ge0\dott
 \end{equation}
}
\argument{
 \lref{quadratic-identification};
 \lref{transverse-positivity};
 \lref{directional-sign};
 the assumption that \(K\ne\emptyset\);
 the fact that \(\delta\), \(u\), \(K\), \(\cC\), \(A\), and \(L\)
 were arbitrary;
}[verbs=p]{
 items~\labelcref{\loc.claim-item-uniqueness},
 \labelcref{\loc.claim-item-transverse}, and~\labelcref{\loc.claim-item-sign}\dott
}

\startnewargseq
\argument{
 \lref{lineality-claim};
 items~\labelcref{\loc.claim-item-uniqueness},
 \labelcref{\loc.claim-item-transverse}, and~\labelcref{\loc.claim-item-sign};
 \cref{thm:structure};
 the fact that for every linear subspace \(L\subseteq\R^n\) and every
 \(\cC\subseteq\R^n\), \(\nu\in\R^n\) with
 \(\cC\in\{L,L+[0,\infty)\nu\}\) it holds that
 \(\{v-w\colon v,w\in\cC\}=\cC\cup(-\cC)\);
}[verbs=p]{
 items~\labelcref{\loc.item-regularity},
 \labelcref{\loc.item-linearity}, \labelcref{\loc.item-gradient-cones},
 \labelcref{\loc.item-quotient}, \labelcref{\loc.item-blowdown},
 and~\labelcref{\loc.item-alternatives}\dott
}
\end{aproof}

\subsection{Global solutions whose contact sets are empty or have empty interior}\label{comp:sub-quadratic}

In this subsection we show that, in dimensions $n\geq2$, the global solutions whose contact
sets are empty or have empty interior are quadratic polynomials (see
\cref{cor:null-contact} and \cref{prop:positive} below).

\begin{athm}{corollary}{cor:null-contact}
Let \(n\in\mathbb N\backslash\{1\}\), \(\lambda,\Lambda\in(0,\infty)\),
let \(F\in C^1(\Sn{n},\R)\) be convex and \unifell{\lambda}{\Lambda},
assume \(F(0)=0\), let \(u\in C(\R^n,\R)\) be a \viscsol{} of
\(\max\{-u,F(\Hess{u})-1\}=0\) in \(\R^n\), and assume
\(u^{-1}(\{0\})\ne\emptyset\) and
\(\operatorname{int}(u^{-1}(\{0\}))=\emptyset\) \cfload.
Then there exist \(z\in u^{-1}(\{0\})\) and
\(A\in\Sn{n}\backslash\{0\}\) such that for all \(x\in\R^n\)
it holds that
\begin{equation}\llabel{quadratic}
 A\matge0,\qquad F(A)=1,\qquad
 u(x)=\frac12(x-z)^{\top}A(x-z)
 \qquad\text{and}\qquad u^{-1}(\{0\})=z+\ker(A)\ifnocf.
\end{equation}
\cfout[.]
\end{athm}

\begin{aproof}
Throughout this proof let \(z\in u^{-1}(\{0\})\) \cfload.
\startnewargseq
\argument{
 \cref{cv:global-bound};
}{
 that there exists \(\mathfrak L\in(0,\infty)\) which satisfies
 for all \(x,y\in\R^n\) that
 \begin{equation}\llabel{regularity}
  u\in C^1(\R^n,\R),\qquad\grad{u}(z)=0,
  \qquad\text{and}\qquad
  \abs{\grad{u}(x)-\grad{u}(y)}\le\mathfrak L\abs{x-y}\dott
 \end{equation}
}
\startnewargseq
\argument{
 \cref{cv:sharp};
}{
 that \(u^{-1}(\{0\})\) is closed and convex and that for all
 \(x\in\R^n\) it holds that
 \begin{equation}\llabel{contact-growth}
  0\le u(x)\le\frac{\inf_{a\in u^{-1}(\{0\})}\abs{x-a}^2}{2\lambda}
  \le\frac{\abs{x-z}^2}{2\lambda}\dott
 \end{equation}
}
\argument{
 \lref{contact-growth};
 the assumption that \(\operatorname{int}(u^{-1}(\{0\}))=\emptyset\);
 the fact that for every convex \(D\subseteq\R^n\) with
 \(\operatorname{int}(D)=\emptyset\) and every \(a\in D\) there exists
 \(e\in\R^n\backslash\{0\}\) such that
 \(D\subseteq\{x\in\R^n\colon\ip{x-a,e}=0\}\);
}{
 that there exists \(\xi\in\R^n\backslash\{0\}\) which satisfies that
 \begin{equation}\llabel{contact-hyperplane}
  u^{-1}(\{0\})\subseteq\{x\in\R^n\colon\ip{x-z,\xi}=0\}\dott
 \end{equation}
}
\startnewargseq
\argument{
 \lref{contact-hyperplane};
 the fact that \(\{x\in\R^n\colon\ip{x-z,\xi}=0\}\) has Lebesgue
 measure zero;
}{
 that \(u^{-1}(\{0\})\) is Lebesgue-measurable and that
 \begin{equation}\llabel{contact-null}
  \int_{u^{-1}(\{0\})}1\,\mathrm{d}x=0\dott
 \end{equation}
}
\argument{
 \cref{cv:strong-equation};
}{
 that there exists a Lebesgue-measurable \(\mathbf N\subseteq\R^n\)
 with Lebesgue measure zero which satisfies for all
 \(x\in\R^n\backslash\mathbf N\) that \(\grad{u}\) is differentiable at
 \(x\) and that
 \begin{equation}\llabel{strong-equation}
  F(\Hess{u}(x))=\one_{u^{-1}((0,\infty))}(x)\dott
 \end{equation}
}
\startnewargseq
In the following let \(N\subseteq\R^n\) satisfy
\begin{equation}\llabel{enlarged-set}
 N=\mathbf N\cup u^{-1}(\{0\})\ifnocf.
\end{equation}
\cfload[.]
\startnewargseq
\argument{
 \lref{contact-null};
 \lref{strong-equation};
 \lref{enlarged-set};
}{
 that \(N\) is Lebesgue-measurable and has Lebesgue measure zero\dott
}
\argument{
 \lref{contact-growth};
 \lref{strong-equation};
 \lref{enlarged-set};
}{
 that for all \(x\in\R^n\backslash N\) it holds that \(\grad{u}\)
 is differentiable at \(x\) and that
 \begin{equation}\llabel{full-strong-equation}
  u(x)>0\qquad\text{and}\qquad F(\Hess{u}(x))=1\dott
 \end{equation}
}
\argument{
 \lref{regularity};
 \lref{full-strong-equation};
 \cref{cv:strong-viscosity} (applied with
 \(U\curvearrowleft\R^n\), \(v\curvearrowleft u\),
 \(f\curvearrowleft(\R^n\ni x\mapsto1\in\R)\)
 in the notation of \cref{cv:strong-viscosity});
}{
 that \(u\) is a \viscsol{} of
 \begin{equation}\llabel{global-equation}
  F(\Hess{u})-1=0
 \end{equation}
 in \(\R^n\)\dott
}
In the following for every \(R\in[1,\infty)\) let
\(\mathbf u_R\colon\R^n\to\R\) satisfy for all \(x\in\R^n\) that
\begin{equation}\llabel{rescalings}
 \mathbf u_R(x)=R^{-2}u(z+Rx)\ifnocf.
\end{equation}
\cfload[.]
\startnewargseq
\argument{
 \lref{regularity};
 \lref{rescalings};
}{
 that for all \(R\in[1,\infty)\) it holds that
 \(\mathbf u_R\in C^1(\R^n,\R)\)\dott
}
\argument{
 \lref{global-equation};
 \lref{rescalings};
 \cref{cv:visc-transform} (applied for every \(R\in[1,\infty)\) with
 \(a\curvearrowleft R^{-2}\), \(b\curvearrowleft R\),
 \(U\curvearrowleft\R^n\), \(V\curvearrowleft\ball{1}{0}\),
 \(v\curvearrowleft\mathbf u_R|_{\ball{1}{0}}\),
 \(F\curvearrowleft(\R^n\times\R\times\Sn{n}
 \ni(x,s,M)\mapsto F(M)-1\in\R)\),
 \(\mathbf F\curvearrowleft(\ball{1}{0}\times\R\times\Sn{n}
 \ni(x,s,M)\mapsto F(M)-1\in\R)\)
 in the notation of \cref{cv:visc-transform});
}{
 that for all \(R\in[1,\infty)\) it holds that
 \(\mathbf u_R|_{\ball{1}{0}}\) is a \viscsol{} of
 \begin{equation}\llabel{rescaled-equation}
  F(\Hess{(\mathbf u_R|_{\ball{1}{0}})})-1=0
 \end{equation}
 in \(\ball{1}{0}\)\dott
}
\argument{
 \lref{contact-growth};
 \lref{rescalings};
}{
 that for all \(R\in[1,\infty)\), \(x\in\ball{1}{0}\) it holds that
 \begin{equation}\llabel{rescaled-bound}
  0\le\mathbf u_R(x)\le\frac{\abs{x}^2}{2\lambda}
  \le\frac1{2\lambda}\dott
 \end{equation}
}
\argument{
 \lref{rescaled-equation};
 \lref{rescaled-bound};
 \cref{cv:interior-EK} (applied for every \(R\in[1,\infty)\) with
 \(G\curvearrowleft(\Sn{n}\ni M\mapsto F(M)-1\in\R)\),
 \(u\curvearrowleft\mathbf u_R|_{\ball{1}{0}}\)
 in the notation of \cref{cv:interior-EK});
}{
 that there exist \(\alpha\in(0,1)\), \(\mathfrak C\in(0,\infty)\)
 which satisfy for all \(R\in[1,\infty)\), \(x,y\in\ball{1/2}{0}\)
 that \(\mathbf u_R|_{\ball{1/2}{0}}\in C^2(\ball{1/2}{0},\R)\) and 
 \begin{equation}\llabel{rescaled-holder}
  \opnorm{\Hess{\mathbf u_R}(x)-\Hess{\mathbf u_R}(y)}
  \le\mathfrak C\abs{x-y}^\alpha\dott
 \end{equation}
}
\startnewargseq
\argument{
 \lref{rescalings};
 \lref{rescaled-holder};
 the fact that \(\midcup_{R\in[1,\infty)}\ball{R/2}{z}=\R^n\);
}{
 that
 \begin{equation}\llabel{classical-regularity}
  u\in C^2(\R^n,\R)\dott
 \end{equation}
}
\argument{
 \lref{global-equation};
 \lref{classical-regularity};
 the fact that for all \(x\in\R^n\) it holds that \(u-u\) has a local
 maximum and a local minimum at \(x\);
}{
 that for all \(x\in\R^n\) it holds that
 \begin{equation}\llabel{classical-equation}
  F(\Hess{u}(x))=1\dott
 \end{equation}
}
\argument{
 \lref{rescalings};
 \lref{rescaled-holder};
 \lref{classical-regularity};
}{
 that for all \(R\in[1,\infty)\), \(x,y\in\ball{R/2}{z}\)
 it holds that
 \begin{equation}\llabel{expanding-holder}
  \opnorm{\Hess{u}(x)-\Hess{u}(y)}
  \le\mathfrak C R^{-\alpha}\abs{x-y}^\alpha\dott
 \end{equation}
}
\argument{
 \lref{expanding-holder};
 the fact that for all \(x,y\in\R^n\),
 \(R\in(2\max\{1,\abs{x-z},\abs{y-z}\},\infty)\) it holds that
 \(x,y\in\ball{R/2}{z}\);
 the fact that \(\alpha>0\);
}{
 that for all \(x,y\in\R^n\) it holds that
 \begin{equation}\llabel{constant-hessian}
  0\le\opnorm{\Hess{u}(x)-\Hess{u}(y)}
  \le\lim_{R\to\infty}\mathfrak C R^{-\alpha}\abs{x-y}^\alpha=0\dott
 \end{equation}
}
In the following let \(A\in\Sn{n}\) satisfy
\begin{equation}\llabel{matrix}
 A=\Hess{u}(z)\ifnocf.
\end{equation}
\cfload[.]
\startnewargseq
\argument{
 \lref{constant-hessian};
 \lref{matrix};
}{
 that for all \(x\in\R^n\) it holds that
 \begin{equation}\llabel{hessian-value}
  \Hess{u}(x)=A\dott
 \end{equation}
}
\argument{
 \lref{regularity};
 \lref{hessian-value};
 the fundamental theorem of calculus;
}{
 that for all \(x\in\R^n\) it holds that
 \begin{equation}\llabel{linear-gradient}
  \grad{u}(x)=A(x-z)\dott
 \end{equation}
}
\argument{
 \lref{linear-gradient};
 the assumption that \(u(z)=0\);
 the fundamental theorem of calculus;
}{
 that for all \(x\in\R^n\) it holds that
 \begin{equation}\llabel{quadratic-profile}
  u(x)=\int_0^1t(x-z)^{\top}A(x-z)\,\mathrm{d}t
  =\frac12(x-z)^{\top}A(x-z)\dott
 \end{equation}
}
\argument{
 \lref{contact-growth};
 \lref{quadratic-profile};
}{
 that for all \(y\in\R^n\) it holds that
 \begin{equation}\llabel{matrix-nonnegative}
  y^{\top}Ay=2u(z+y)\ge0\dott
 \end{equation}
}
\argument{
 \lref{quadratic-profile};
 \lref{matrix-nonnegative};
}{
 that \(A\matge0\) and 
 \begin{equation}\llabel{zero-set}
  u^{-1}(\{0\})=\{x\in\R^n\colon A(x-z)=0\}
  =z+\ker(A)\dott
 \end{equation}
}
\argument{
 \lref{classical-equation};
 \lref{matrix};
 the assumption that \(F(0)=0\);
}{
 that \llabel{matrix-normalization}\(F(A)=1>0=F(0)\) and that \(A\ne0\)\dott
}
\argument{
 \lref{quadratic-profile};
 \lref{matrix-nonnegative};
 \lref{zero-set};
 \lref{matrix-normalization};
}{
 \lref{quadratic}\dott
}
\end{aproof}

\begin{athm}{proposition}{prop:positive}
Let \(n\in\mathbb N\backslash\{1\}\), \(\lambda,\Lambda\in(0,\infty)\),
let \(F\colon\Sn{n}\to\R\) be convex and \unifell{\lambda}{\Lambda},
and assume \(F(0)=0\) \cfload.
Then
\begin{enumerate}[label=(\roman*),leftmargin=2.4em]
 \item\llabel{item-representation} for every
 \(u\in C(\R^n,(0,\infty))\) with the property that \(u\) is a
 \viscsol{} of \(\max\{-u,F(\Hess{u})-1\}=0\) in \(\R^n\)
 we have that there exist \(z\in\R^n\), \(c\in(0,\infty)\),
 \(A\in\Sn{n}\backslash\{0\}\) such that for all \(x\in\R^n\)
 it holds that
 \begin{equation}\llabel{quadratic}
  A\matge0,\qquad F(A)=1,\qquad\text{and}\qquad
  u(x)=\frac12(x-z)^{\top}A(x-z)+c
 \end{equation}
 and
 \item\llabel{item-realization} for all \(z\in\R^n\),
 \(c\in(0,\infty)\), \(A\in\Sn{n}\backslash\{0\}\) and every
 \(v\colon\R^n\to\R\) with \(A\matge0\) and \(F(A)=1\) and
 with the property that for all \(x\in\R^n\) it holds that
 \(v(x)=\tfrac12(x-z)^{\top}A(x-z)+c\) we have that
 \(v\in C(\R^n,(0,\infty))\) and that \(v\) is a \viscsol{} of
 \(\max\{-v,F(\Hess{v})-1\}=0\) in \(\R^n\).
\end{enumerate}
\cfout[.]
\end{athm}

\begin{aproof}
To prove \lref{item-representation}, let
\(u\in C(\R^n,(0,\infty))\) satisfy that \(u\) is a \viscsol{} of
\(\max\{-u,F(\Hess{u})-1\}=0\) in \(\R^n\) \cfload.
\startnewargseq
\argument{
 the assumption that \(u\in C(\R^n,(0,\infty))\);
 the assumption that \(u\) is a \viscsol{} of
 \(\max\{-u,F(\Hess{u})-1\}=0\) in \(\R^n\);
}{
 that \(u\) is a \viscsol{} of
 \begin{equation}\llabel{global-equation}
  F(\Hess{u})-1=0
 \end{equation}
 in \(\R^n\)\dott
}
In the following for every \(R\in[1,\infty)\) let
\(\mathbf u_R\colon\R^n\to\R\) satisfy for all \(x\in\R^n\) that
\begin{equation}\llabel{rescalings}
 \mathbf u_R(x)=R^{-2}u(Rx)\ifnocf.
\end{equation}
\cfload[.]
\startnewargseq
\argument{
 \lref{rescalings};
 the assumption that \(u\in C(\R^n,(0,\infty))\);
}{
 that \llabel{rescaled-continuity}for all \(R\in[1,\infty)\)
 it holds that \(\mathbf u_R\in C(\R^n,(0,\infty))\)\dott
}
\argument{
 \lref{global-equation};
 \lref{rescalings};
 \lref{rescaled-continuity};
 \cref{cv:visc-transform} (applied for every \(R\in[1,\infty)\) with
 \(a\curvearrowleft R^{-2}\), \(b\curvearrowleft R\),
 \(z\curvearrowleft0\), \(U\curvearrowleft\R^n\),
 \(V\curvearrowleft\R^n\), \(v\curvearrowleft\mathbf u_R\),
 \(F\curvearrowleft(\R^n\times\R\times\Sn{n}
 \ni(x,s,M)\mapsto F(M)-1\in\R)\),
 \(\mathbf F\curvearrowleft(\R^n\times\R\times\Sn{n}
 \ni(x,s,M)\mapsto F(M)-1\in\R)\)
 in the notation of \cref{cv:visc-transform});
}{
 that for all \(R\in[1,\infty)\) it holds that
 \(\mathbf u_R\) is a \viscsol{} of
 \begin{equation}\llabel{rescaled-equation}
  F(\Hess{\mathbf u_R})-1=0
 \end{equation}
 in \(\R^n\)\dott
}
\argument{
 \lref{rescalings};
 \lref{rescaled-equation};
 the assumption that \(u\in C(\R^n,(0,\infty))\);
 the assumption that \(F(0)=0\);
 \cref{cv:pucci-bounds.item-difference} in \cref{cv:pucci-bounds}
 (applied for every \(M\in\Sn{n}\) with \(N\curvearrowleft0\)
 in the notation of \cref{cv:pucci-bounds});
}{
 that \llabel{harnack-hypotheses}for all \(R\in[1,\infty)\) it holds that
 \(\mathbf u_R|_{(-\frac12,\frac12)^n}
 \in C((-\frac12,\frac12)^n,[0,\infty))\),
 that \(\mathbf u_R|_{(-\frac12,\frac12)^n}\) is a \viscsuper{} of
 \(\PucciM(\Hess{(\mathbf u_R|_{(-\frac12,\frac12)^n})})-1=0\)
 in \((-\frac12,\frac12)^n\), and that
 \(\mathbf u_R|_{(-\frac12,\frac12)^n}\) is a \viscsub{} of
 \(\PucciP(\Hess{(\mathbf u_R|_{(-\frac12,\frac12)^n})})+1=0\)
 in \((-\frac12,\frac12)^n\)\dott
}
\argument{
 \lref{harnack-hypotheses};
 \lref{rescalings};
 \cref{cv:harnack} (applied for every \(R\in[1,\infty)\) with
 \(v\curvearrowleft\mathbf u_{4R}|_{(-\frac12,\frac12)^n}\)
 in the notation of \cref{cv:harnack});
 the fact that \(\ball{1/4}{0}\subseteq(-\frac14,\frac14)^n\);
}{
 that there exists \(\mathfrak C\in(0,\infty)\) which satisfies for all
 \(R\in[1,\infty)\) that
 \begin{equation}\llabel{rescaled-bound}
  \sup_{x\in\ball{1}{0}}\abs{\mathbf u_R(x)}
  \le16\mathfrak C(1+\mathbf u_{4R}(0))
  \le\mathfrak C(16+u(0))\dott
 \end{equation}
}
\startnewargseq
\argument{
 \lref{rescaled-equation};
}{
 that \llabel{rescaled-restriction}for all \(R\in[1,\infty)\)
 it holds that \(\mathbf u_R|_{\ball{1}{0}}\) is a \viscsol{} of
 \(F(\Hess{(\mathbf u_R|_{\ball{1}{0}})})-1=0\)
 in \(\ball{1}{0}\)\dott
}
\argument{
 \lref{rescaled-bound};
 \lref{rescaled-restriction};
 \cref{cv:interior-EK} (applied for every \(R\in[1,\infty)\) with
 \(G\curvearrowleft(\Sn{n}\ni M\mapsto F(M)-1\in\R)\),
 \(u\curvearrowleft\mathbf u_R|_{\ball{1}{0}}\)
 in the notation of \cref{cv:interior-EK});
}{
 that there exist \(\alpha\in(0,1)\), \(\mathfrak D\in(0,\infty)\)
 which satisfy for all \(R\in[1,\infty)\), \(x,y\in\ball{1/2}{0}\)
 that \(\mathbf u_R|_{\ball{1/2}{0}}\in C^2(\ball{1/2}{0},\R)\) and 
 \begin{equation}\llabel{rescaled-holder}
  \opnorm{\Hess{(\mathbf u_R|_{\ball{1/2}{0}})}(x)
  -\Hess{(\mathbf u_R|_{\ball{1/2}{0}})}(y)}
  \le\mathfrak D\abs{x-y}^{\alpha}\dott
 \end{equation}
}
\startnewargseq
\argument{
 \lref{global-equation};
 \lref{rescalings};
 \lref{rescaled-holder};
 the fact that \(\midcup_{R\in[1,\infty)}\ball{R/2}{0}=\R^n\);
}{
 that for all \(x\in\R^n\) it holds that
 \begin{equation}\llabel{classical-equation}
  u\in C^2(\R^n,\R)\qquad\text{and}\qquad F(\Hess{u}(x))=1\dott
 \end{equation}
}
\argument{
 \lref{rescalings};
 \lref{rescaled-holder};
 \lref{classical-equation};
 the chain rule;
}{
 that for all \(R\in[1,\infty)\), \(x,y\in\ball{R/2}{0}\) it holds that
 \begin{equation}\llabel{expanding-holder}
  \opnorm{\Hess{u}(x)-\Hess{u}(y)}
  \le\mathfrak D R^{-\alpha}\abs{x-y}^{\alpha}\dott
 \end{equation}
}
\argument{
 \lref{expanding-holder};
 the fact that \(\alpha>0\);
}{
 that for all \(x,y\in\R^n\) it holds that
 \begin{equation}\llabel{constant-hessian}
  0\le\opnorm{\Hess{u}(x)-\Hess{u}(y)}
  \le\limsup_{R\to\infty}\mathfrak D R^{-\alpha}\abs{x-y}^{\alpha}=0\dott
 \end{equation}
}
In the following let \(A\in\Sn{n}\) satisfy
\begin{equation}\llabel{matrix}
 A=\Hess{u}(0)\ifnocf.
\end{equation}
\cfload[.]
\startnewargseq
\argument{
 \lref{constant-hessian};
 \lref{matrix};
 the fundamental theorem of calculus;
}{
 that for all \(x\in\R^n\) it holds that
 \begin{equation}\llabel{polynomial}
  u(x)=u(0)+\ip{\grad{u}(0),x}+\frac12x^{\top}Ax\dott
 \end{equation}
}
\argument{
 \lref{polynomial};
 the assumption that \(u\in C(\R^n,(0,\infty))\);
}{
 that for all \(e\in\R^n\) it holds that
 \begin{equation}\llabel{matrix-nonnegative}
  e^{\top}Ae=\lim_{t\to\infty}\frac{2u(te)}{t^2}\ge0\dott
 \end{equation}
}
\argument{
 \lref{polynomial};
 the assumption that \(u\in C(\R^n,(0,\infty))\);
}{
 that for all \(e\in\ker(A)\) it holds that
 \begin{equation}\llabel{kernel-orthogonality}
  \ip{\grad{u}(0),e}=0\dott
 \end{equation}
}
\argument{
 \lref{kernel-orthogonality};
 the spectral theorem for real symmetric matrices;
}{
 that there exists \(z\in\R^n\) which satisfies that
 \begin{equation}\llabel{center}
  Az=-\grad{u}(0)\dott
 \end{equation}
}
\startnewargseq
\argument{
 \lref{polynomial};
 \lref{center};
 the assumption that \(u\in C(\R^n,(0,\infty))\);
}{
 that there exists \(c\in(0,\infty)\) which satisfies for all
 \(x\in\R^n\) that
 \begin{equation}\llabel{centered-profile}
  c=u(z)\qquad\text{and}\qquad
  u(x)=\frac12(x-z)^{\top}A(x-z)+c\dott
 \end{equation}
}
\startnewargseq
\argument{
 \lref{classical-equation};
 \lref{matrix};
 \lref{matrix-nonnegative};
 the assumption that \(F(0)=0\);
}{
 that \llabel{matrix-properties}\(A\matge0\), \(F(A)=1\), and \(A\ne0\)\dott
}
\argument{
 \lref{centered-profile};
 \lref{matrix-properties};
}{
 \lref{quadratic}\dott
}
This and the fact that \(u\) was arbitrary complete our proof of
\lref{item-representation}\dott

To prove \lref{item-realization}, let \(z\in\R^n\), \(c\in(0,\infty)\),
\(A\in\Sn{n}\backslash\{0\}\) satisfy \(A\matge0\) and \(F(A)=1\)
and let \(v\colon\R^n\to\R\) satisfy for all \(x\in\R^n\) that
\begin{equation}\llabel{converse-profile}
 v(x)=\frac12(x-z)^{\top}A(x-z)+c\ifnocf.
\end{equation}
\cfload[.]
\startnewargseq
\argument{
 \lref{converse-profile};
 the assumption that \(A\matge0\);
}{
 that \(v\in C^2(\R^n,\R)\) and that for all \(x\in\R^n\) it holds that
 \begin{equation}\llabel{converse-bounds}
  v(x)\ge c>0\qquad\text{and}\qquad\Hess{v}(x)=A\dott
 \end{equation}
}
\argument{
 \lref{converse-bounds};
 the assumption that \(F(A)=1\);
 the assumption that \(F\) is \unifell{\lambda}{\Lambda};
}{
 that \llabel{converse-equation}\(v\) is a \viscsol{} of
 \(\max\{-v,F(\Hess{v})-1\}=0\) in \(\R^n\)\dott
}
\argument{
 \lref{converse-bounds};
 \lref{converse-equation};
 the fact that \(z\), \(c\), \(A\), and \(v\) were arbitrary;
}{
 \lref{item-realization}\dott
}
\end{aproof}
\subsubsection*{Acknowledgements}
This work has been partially supported by the National Natural Science Foundation of China (NSFC) under grant number W2531010.
 This work has also been supported by the Ministry of Culture and Science NRW as part of the Lamarr Fellow Network. We also gratefully acknowledge the Cluster of Excellence EXC 2044/2-390685587, Mathematics Münster: Dynamics-Geometry-Structure 
 funded by the Deutsche Forschungsgemeinschaft (DFG, German Research Foundation).
 \subsubsection*{Use of artificial intelligence models}
The authors gratefully acknowledge extensive assistance from OpenAI’s GPT-5.6 Sol and GPT-6 Astra/Sol in the development of this work. 
These AI models were used via ChatGPT/Codex as research collaborators for developing mathematical arguments, exploring proof strategies, identifying gaps and possible counterexamples, refining proofs and presentation, and reviewing the literature. 
In addition, also Anthropic's Claude Opus 5.5 has supported us to improve exposition and create the literature review of this work. All statements, claims, and proofs were independently checked by the authors and all of the sentences, statements, and arguments in this article are the sole responsibility of the authors.

\end{document}

%% file: commands.tex
\ExplSyntaxOn

\bool_new:N \g_debug_colors_bool
\bool_gset_false:N \g_debug_colors_bool
\bool_new:N \g_debug_logs_bool

\seq_new:N \g_cflist_loaded
\seq_new:N \g_cflist_pending
\NewDocumentCommand{\cfref}{m}{\cref{#1}}

\NewDocumentCommand{\cfadd} { m } {
  \seq_if_in:NnF \g_cflist_loaded { #1 } {
    \seq_if_in:NnF \g_cflist_pending { #1 } {
      \seq_gput_right:Nn \g_cflist_pending { #1 }
    }
  }
}

\NewDocumentCommand{\cfconsiderloaded} { m } {
  \seq_gput_right:Nn \g_cflist_loaded {#1}
}

\NewDocumentCommand{\cfremove} { m } {
  \seq_gremove_all:Nn \g_cflist_pending { #1 }
}

\NewDocumentCommand{\cfload} { o } {
  \seq_if_empty:NTF \g_cflist_pending {
    \IfValueTF{#1}{\ignorespaces}{\unskip}
  } {
    (cf.\ \cfref{\seq_use:Nn \g_cflist_pending {,}})\IfValueTF{#1}{#1~}{\unskip}
    \seq_gconcat:NNN \g_cflist_loaded \g_cflist_loaded \g_cflist_pending
    \seq_gclear:N \g_cflist_pending
    \IfValueT{#1}{\ignorespaces}
  }
}

\NewDocumentCommand{\cfclear} {} {
  \seq_gclear:N \g_cflist_loaded
  \seq_gclear:N \g_cflist_pending
}

\NewDocumentCommand{\cfout} { o } {
  \seq_if_empty:NTF \g_cflist_pending {\unskip\IfValueT{#1}{\ignorespaces}} {
    (cf.\ \cfref{\seq_use:Nn \g_cflist_pending {,}})\IfValueTF{#1}{#1~}{\unskip}
    \seq_gclear:N \g_cflist_pending
    \IfValueT{#1}{\ignorespaces}
  }
}

\NewDocumentCommand{\ifnocf} { m } {
  \seq_if_empty:NT \g_cflist_pending { #1 }
}

\ExplSyntaxOff

\ExplSyntaxOn

\bool_new:N \g_noteobserve

\NewDocumentCommand{\setnote}{}{
  \bool_gset_true:N \g_noteobserve
}

\NewDocumentCommand{\setobserve}{}{
  \bool_gset_false:N \g_noteobserve
}

\NewDocumentCommand{\nobs}{ o }{
  \IfValueT{#1}{
    \str_if_eq:noTF {note} {#1} {
      \bool_gset_true:N \g_noteobserve
    } {
      \str_if_eq:noTF {Note} {#1} {
        \bool_gset_true:N \g_noteobserve
      } {
        \bool_gset_false:N \g_noteobserve
      }
    }
  }
  \bool_if:nTF { \g_noteobserve } {
    \bool_gset_false:N \g_noteobserve
    note
  } {
    \bool_gset_true:N \g_noteobserve
    observe
  }
  \IfValueF{#1}{~}
}

\NewDocumentCommand{\Nobs}{ o }{
  \IfValueT{#1}{
    \str_if_eq:noTF {note} {#1} {
      \bool_gset_true:N \g_noteobserve
    } {
      \str_if_eq:noTF {Note} {#1} {
        \bool_gset_true:N \g_noteobserve
      } {
        \bool_gset_false:N \g_noteobserve
      }
    }
  }
  \bool_if:nTF { \g_noteobserve } {
    \bool_gset_false:N \g_noteobserve
    Note
  } {
    \bool_gset_true:N \g_noteobserve
    Observe
  }
  \IfValueF{#1}{~}
}

\ExplSyntaxOff

\ExplSyntaxOn

\bool_new:N \g_hencetherefore

\NewDocumentCommand{\hence}{ o }{
  \IfValueT{#1}{
    \str_if_eq:noTF {hence} {#1} {
      \bool_gset_true:N \g_hencetherefore
    } {
      \str_if_eq:noTF {Hence} {#1} {
        \bool_gset_true:N \g_hencetherefore
      } {
        \bool_gset_false:N \g_hencetherefore
      }
    }
  }
  \bool_if:nTF { \g_hencetherefore } {
    \bool_gset_false:N \g_hencetherefore
    hence
  } {
    \bool_gset_true:N \g_hencetherefore
    therefore
  }
  \IfValueF{#1}{~}
}

\NewDocumentCommand{\Hence}{ o }{
  \IfValueT{#1}{
    \str_if_eq:noTF {hence} {#1} {
      \bool_gset_true:N \g_hencetherefore
    } {
      \str_if_eq:noTF {Hence} {#1} {
        \bool_gset_true:N \g_hencetherefore
      } {
        \bool_gset_false:N \g_hencetherefore
      }
    }
  }
  \bool_if:nTF { \g_hencetherefore } {
    \bool_gset_false:N \g_hencetherefore
    Hence,~we~obtain
  } {
    \bool_gset_true:N \g_hencetherefore
    Therefore,~we~obtain
  }
  \IfValueF{#1}{~}
}

\ExplSyntaxOff

\ExplSyntaxOn

\int_new:N \g_furthermore

\NewDocumentCommand{\Moreover}{ o o }{
  \IfValueT{#1}{
    \str_case:nn {#1} {
      {Next} {\int_gset:Nn {\g_furthermore} {0}}
      {Furthermore} {\int_gset:Nn {\g_furthermore} {1}}
      {Moreover} {\int_gset:Nn {\g_furthermore} {2}}
      {In~addition} {\int_gset:Nn {\g_furthermore} {3}}
      {note} {\bool_gset_true:N \g_noteobserve}
      {observe} {\bool_gset_false:N \g_noteobserve}
    }
    \IfValueT{#2}{
      \str_case:nn {#2} {
        {Next} {\int_gset:Nn {\g_furthermore} {0}}
        {Furthermore} {\int_gset:Nn {\g_furthermore} {1}}
        {Moreover} {\int_gset:Nn {\g_furthermore} {2}}
        {In~addition} {\int_gset:Nn {\g_furthermore} {3}}
        {note} {\bool_gset_true:N \g_noteobserve}
        {observe} {\bool_gset_false:N \g_noteobserve}
      }
    }
  }
  \int_case:nn { \int_mod:nn {\g_furthermore} {4} } {
    { 0 } { Next~\nobs that}
    { 1 } { Furthermore,~\nobs that}
    { 2 } { Moreover,~\nobs that}
    { 3 } { In~addition,~\nobs that}
  }
  \int_incr:N \g_furthermore
  \peek_charcode:NTF , {  } { ~ }
}

\ExplSyntaxOff

\ExplSyntaxOn

\seq_const_from_clist:Nn \g_prove_mru {
  establish,
  demonstrate,
  prove,
  show,
  imply,
  ensure
}

\prop_new:N \l__verbs
\prop_put:Nnn \l__verbs {show} {shows}
\prop_put:Nnn \l__verbs {imply} {implies}
\prop_put:Nnn \l__verbs {demonstrate} {demonstrates}
\prop_put:Nnn \l__verbs {prove} {proves}
\prop_put:Nnn \l__verbs {establish} {establishes}
\prop_put:Nnn \l__verbs {ensure} {ensures}
\prop_put:Nnn \l__verbs {assure} {assures}

\tl_new:N \g_wordtmp
\seq_new:N \l_mytmps

\cs_generate_variant:Nn \str_if_in:nnTF { nVTF }
\cs_generate_variant:Nn \str_if_in:nnTF { xVTF }

\NewDocumentCommand{\prove}{ o }{
  \IfValueTF{#1}{
    \seq_clear:N \l_mytmps
    \seq_map_inline:Nn \g_prove_mru {
      \str_if_eq:nnTF {##1} {ensure} {
        \str_set:Nn \l_temps {n}
      } {
        \str_set:Nx \l_temps {\str_head_ignore_spaces:n {##1}}
      }
      \str_if_in:xVTF {#1} \l_temps {
        \seq_put_right:Nn \l_mytmps {##1}
      } { }
    }
    \seq_get_right:NN \l_mytmps \g_wordtmp
  } {
    \seq_get_right:NN \g_prove_mru \g_wordtmp
  }
  \tl_use:N \g_wordtmp
  \IfValueTF{#1}{}{~}
  \seq_gput_left:NV \g_prove_mru \g_wordtmp
  \seq_gremove_duplicates:N \g_prove_mru
}

\NewDocumentCommand{\proves}{ o }{
  \IfValueTF{#1}{
    \seq_clear:N \l_mytmps
    \seq_map_inline:Nn \g_prove_mru {
      \str_if_eq:nnTF {##1} {ensure} {
        \str_set:Nn \l_temps {n}
      } {
        \str_set:Nx \l_temps {\str_head_ignore_spaces:n {##1}}
      }
      \str_if_in:xVTF {#1} \l_temps {
        \seq_put_right:Nn \l_mytmps {##1}
      } { }
    }
    \seq_get_right:NN \l_mytmps \g_wordtmp
  } {
    \seq_get_right:NN \g_prove_mru \g_wordtmp
  }
  \str_set:NV \l_tmpa_str \g_wordtmp
  \prop_get:NVN \l__verbs \l_tmpa_str \l_tmpa_tl
  \tl_use:N \l_tmpa_tl
  \IfValueTF{#1}{}{~}
  \seq_gput_left:NV \g_prove_mru \g_wordtmp
  \seq_gremove_duplicates:N \g_prove_mru
}

\ExplSyntaxOff

\ExplSyntaxOn

\newcommand{\llabel}[1]{\savelabel{#1}\label{\loc.#1}\ignorespaces}

\clist_new:N \l_localreflist
\clist_new:N \l_reflist

\NewDocumentCommand{\lref} { m } {
  \clist_set:No \l_localreflist {#1}
  \clist_clear:N \l_reflist
  \clist_map_inline:Nn \l_localreflist { \clist_put_right:Nn \l_reflist {\loc.##1} }
  \cref{\l_reflist}
}

\NewDocumentCommand{\Lref} { m } {
  \clist_set:No \l_localreflist {#1}
  \clist_clear:N \l_reflist
  \clist_map_inline:Nn \l_localreflist { \clist_put_right:Nn \l_reflist {\loc.##1} }
  \Cref{\l_reflist}
}

\NewDocumentCommand{\itref}{ m m }{
  \clist_set:No \l_localreflist {#2}
  \clist_clear:N \l_reflist
  \clist_map_inline:Nn \l_localreflist { \clist_put_right:Nn \l_reflist {#1.##1} }
  \cref{\l_reflist}~in~\cref{#1}
}

\ExplSyntaxOff

\ExplSyntaxOn

\seq_new:N \l_enum_seq
\int_new:N \l_num_items

\bool_new:N \g_commaused_bool

\providecommand{\comma}{}

\cs_new:Nn \enum_it:nn {
  \int_case:nnF {\l_num_items - #1} {
    {0} {
      \renewcommand{\comma}{}
      #2\space
    }
    {1} {
      \bool_gset_false:N \g_commaused_bool
      \renewcommand{\comma}{,~\bool_gset_true:N \g_commaused_bool}
      #2
      \bool_if:NTF \g_commaused_bool {} {,~}
      and~
    }
  } {
    \bool_gset_false:N \g_commaused_bool
    \renewcommand{\comma}{,~\bool_gset_true:N \g_commaused_bool}
    #2
    \bool_if:NTF \g_commaused_bool {} {,~}
  }
}

\cs_new:Nn \enum_it_U:nn {
  \int_case:nnF {\l_num_items - #1} {
    {0} {
      \renewcommand{\comma}{}
      #2
      \space
    }
    {1} {
      \bool_gset_false:N \g_commaused_bool
      \renewcommand{\comma}{,~\bool_gset_true:N \g_commaused_bool}
      #2
      \bool_if:NTF \g_commaused_bool {} {,~}
      and~
    }
  } {
    \bool_gset_false:N \g_commaused_bool
    \renewcommand{\comma}{,~\bool_gset_true:N \g_commaused_bool}
    \int_compare:nTF {#1=1} {
      \text_titlecase_first:n {#2}
    } {
      #2
    }
    \bool_if:NTF \g_commaused_bool {} {,~}
  }
}

\cs_generate_variant:Nn \tl_if_eq:nnTF {onTF}

\cs_new:Nn \enum:nnnn {
  \seq_set_split:Nnn \l_enum_seq ; {#1}
  \seq_remove_all:Nn \l_enum_seq { }
  \seq_remove_all:Nn \l_enum_seq {#2}
  \bool_if:NT \g_debug_logs_bool { \seq_log:N \l_enum_seq }
  \int_set:Nn \l_num_items {\seq_count:N \l_enum_seq}
  \bool_if:NT \g_debug_logs_bool { \int_log:N \l_num_items }
  \int_case:nnF {\l_num_items} {
    { 0 } { 0 }
    { 1 } {
      \IfBooleanTF{#4} {
        \tl_set:Nn \l_text_case_exclude_arg_tl {\cref}
        \bool_set_false:N \l_text_titlecase_check_letter_bool
        \text_titlecase_first:n {\seq_use:Nn \l_enum_seq {}}
      } {
        \seq_use:Nn \l_enum_seq {}
      }
      \space
      \tl_if_eq:onTF{#3}{-}{}{
        \bool_if:NTF \l_plural_bool {
          \prove[#3]~
        } {
          \proves[#3]~
        }
      }
    }
    { 2 } {
      \IfBooleanTF{#4} {
        \tl_set:Nn \l_text_case_exclude_arg_tl {\cref}
        \bool_set_false:N \l_text_titlecase_check_letter_bool
        \text_titlecase_first:n {\seq_item:Nn \l_enum_seq {1}}
        {} ~and~
        \seq_item:Nn \l_enum_seq {2}
      } {
        \seq_use:Nn \l_enum_seq {~and~}
      }
      \space
      \tl_if_eq:onTF{#3}{-}{}{
        \prove[#3]~
      }
    }
  } {
    \IfBooleanTF{#4} {
      \tl_set:Nn \l_text_case_exclude_arg_tl {\cref}
      \seq_indexed_map_function:NN \l_enum_seq \enum_it_U:nn
    } {
      \seq_indexed_map_function:NN \l_enum_seq \enum_it:nn
    }
    \tl_if_eq:onTF{#3}{-}{}{
      \prove[#3]~
    }
  }
}

\cs_generate_variant:Nn \enum:nnnn {nxnn}
\cs_generate_variant:Nn \enum:nnnn {nxxn}

\NewDocumentCommand{\enum}{O{} m O{-} s}{
  \IfBooleanTF{#4}{
    \enum:nxnn {#2} {#1} {sindep} \BooleanFalse
  } {
    \enum:nxxn {#2} {#1} {#3} \BooleanFalse
  }
}

\ExplSyntaxOff

\ExplSyntaxOn

\NewDocumentCommand{\dott}{}{\ifnocf{.}\space}

\bool_new:N \g_arg_start_bool
\bool_gset_true:N \g_arg_start_bool

\NewDocumentCommand{\startnewargseq}{}{\bool_gset_true:N \g_arg_start_bool \tl_set:Nn \g_label_tl {}}

\cs_generate_variant:Nn \seq_if_in:NnTF {NxTF}
\cs_generate_variant:Nn \seq_remove_all:Nn {Nx}

\int_new:N \l_random_int

\cs_generate_variant:Nn \tl_if_head_eq_catcode:nNTF {oNTF}
\cs_generate_variant:Nn \tl_if_head_eq_catcode:nNTF {VNTF}

\cs_generate_variant:Nn \tl_if_head_eq_catcode:nNTF {eNTF}
\cs_generate_variant:Nn \tl_log:n {o}
\cs_generate_variant:Nn \tl_log:n {f}
\cs_generate_variant:Nn \tl_log:n {x}
\cs_generate_variant:Nn \tl_log:n {e}

\cs_generate_variant:Nn \tl_if_in:nnTF {onTF}
\cs_generate_variant:Nn \tl_if_in:nnTF {nVTF}
\cs_generate_variant:Nn \tl_if_in:NnTF {NeTF}

\cs_generate_variant:Nn \tl_if_head_eq_meaning:nNTF {VNTF}

\seq_const_from_clist:Nn \g_arg_mru_this {
  Ahpr,
  Tapr,
  Ctapr,
  H
}

\seq_const_from_clist:Nn \g_arg_mru_nothis {
  Ia,
  Nwc,
  N,
  Itns,
  Fm,
  Itnswc,
  Mo
}

\seq_new:N \l_arg_seq
\tl_new:N \l_cons_tl
\tl_new:N \l_dummy_tl
\tl_new:N \l_arg_this_tl

\bool_new:N \g_debug_bool
\bool_gset_false:N \g_debug_bool

\bool_new:N \l_insidearg_bool

\bool_new:N \g_firstargletter_bool

\sys_gset_rand_seed:n {0903}

\bool_new:N \l_plural_bool
\tl_new:N \l_arg_verbs_tl

\NewDocumentCommand{\argument}{mom}{
  \mode_leave_vertical:
  \group_begin:
  \bool_if:NT \g_debug_colors_bool {
    \color{blue}
    \hypersetup{allcolors=blue}
  }
  \bool_set_false:N \l_plural_bool
  \tl_set:Nn \l_arg_verbs_tl {sindep}
  \keys_define:nn { benno/argument } {
    plural .value_forbidden:n = true,
    plural .code:n = {\bool_set_true:N \l_plural_bool},
    verbs .value_required:n = false,
    verbs .tl_set:N = \l_arg_verbs_tl,
  }
  \IfValueT{#2}{
    \keys_set:nn { benno/argument } {#2}
  }
  \bool_if:NT \g_debug_logs_bool { \bool_log:N \l_plural_bool }
  \bool_gset_true:N \l_insidearg_bool
  \seq_set_split:Nnn \l_arg_seq ; {#1}
  \seq_remove_all:Nn \l_arg_seq { }
  \bool_if:NT \g_debug_logs_bool { \seq_log:N \l_arg_seq }
  \tl_set:Nn \l_cons_tl {#3}
  \tl_trim_spaces:N \l_cons_tl
  \tl_set_eq:NN \l_arg_this_tl \g_label_tl
  \tl_gclear:N \g_label_tl
  \seq_if_in:NxTF \l_arg_seq {\lref{\l_arg_this_tl}} {
    \seq_remove_all:Nx \l_arg_seq {\lref{\l_arg_this_tl}}
    \seq_get_left:NNTF \l_arg_seq \l_dummy_tl {
      \tl_trim_spaces:N \l_dummy_tl
      \bool_gset_false:N \g_firstargletter_bool
      \tl_if_head_eq_catcode:nNTF \l_dummy_tl a {
        \bool_gset_true:N \g_firstargletter_bool
      } {
        \tl_if_head_eq_meaning:VNTF \l_dummy_tl {\cref} {
          \tl_set:Nx \l_tmpa_tl {\tl_tail:N \l_dummy_tl}
          \tl_set:Nx \l_tmpb_tl {\tl_head:N \l_tmpa_tl}
          \bool_gset_true:N \g_firstargletter_bool
          \tl_if_in:NeTF \l_tmpb_tl {lem\c_colon_str} {} {
            \tl_if_in:NeTF \l_tmpb_tl {thm\c_colon_str} {} {
              \tl_if_in:NeTF \l_tmpb_tl {prop\c_colon_str} {} {
                \tl_if_in:NeTF \l_tmpb_tl {cor\c_colon_str} {} {
                  \bool_gset_false:N \g_firstargletter_bool
                }
              }
            }
          }
        } {
        }
      }
      \bool_if:NTF \g_firstargletter_bool {
        \seq_set_eq:NN \l_tmpa_seq \g_arg_mru_this
        \seq_remove_all:Nn \l_tmpa_seq {H}
        \seq_get_right:NN \l_tmpa_seq \l_tmpa_tl
        \int_case:nnF {\seq_count:N \l_arg_seq} {
          {1} {
            \str_case:VnF {\l_tmpa_tl} {
              {Ahpr} {
                \bool_if:NT \g_debug_bool {C1.1}
                \seq_gput_left:Nn \g_arg_mru_this {Ahpr}
                \seq_gremove_duplicates:N \g_arg_mru_this
                \enum:nxnn {#1} {\lref{\l_arg_this_tl}} {-} {\BooleanTrue}
                \hence~
                \bool_if:NTF \l_plural_bool {
                  \prove[\l_arg_verbs_tl]~\ignorespaces #3
                } {
                  \proves[\l_arg_verbs_tl]~\ignorespaces #3
                }
              }
              {Tapr} {
                \bool_if:NT \g_debug_bool {C1.2}
                \seq_gput_left:Nn \g_arg_mru_this {Tapr}
                \seq_gremove_duplicates:N \g_arg_mru_this
                \enum[\lref{\l_arg_this_tl}]{
                  This;
                  #1
                }[\l_arg_verbs_tl]\ignorespaces #3
              }
              {Ctapr} {
                \bool_if:NT \g_debug_bool {C1.3}
                \seq_gput_left:Nn \g_arg_mru_this {Ctapr}
                \seq_gremove_duplicates:N \g_arg_mru_this
                Combining~
                \enum[\lref{\l_arg_this_tl}]{
                  this;
                  #1
                } \proves[\l_arg_verbs_tl]~\ignorespaces #3
              }
            } {}
          }
        } {
          \str_case:VnF {\l_tmpa_tl} {
            {Ahpr} {
              \bool_if:NT \g_debug_bool {C2.1}
              \seq_gput_left:Nn \g_arg_mru_this {Ahpr}
              \seq_gremove_duplicates:N \g_arg_mru_this
              \enum:nxnn {#1} {\lref{\l_arg_this_tl}} {-} {\BooleanTrue}
              \hence~
              \prove[\l_arg_verbs_tl]~\ignorespaces #3
            }
            {Tapr} {
              \bool_if:NT \g_debug_bool {C2.2}
              \seq_gput_left:Nn \g_arg_mru_this {Tapr}
              \seq_gremove_duplicates:N \g_arg_mru_this
              \enum[\lref{\l_arg_this_tl}]{
                This;
                #1
              }[\l_arg_verbs_tl]\ignorespaces #3
            }
            {Ctapr} {
              \int_case:nn {\int_rand:nn {0} {1}} {
                {0} {
                  \bool_if:NT \g_debug_bool {C2.3}
                  \seq_gput_left:Nn \g_arg_mru_this {Ctapr}
                  \seq_gremove_duplicates:N \g_arg_mru_this
                  Combining~
                  \enum[\lref{\l_arg_this_tl}]{
                    this;
                    #1
                  } \proves[\l_arg_verbs_tl]~\ignorespaces #3
                }
                {1} {
                  \bool_if:NT \g_debug_bool {C2.4}
                  \seq_gput_left:Nn \g_arg_mru_this {Ctapr}
                  \seq_gremove_duplicates:N \g_arg_mru_this
                  Combining~
                  \enum:nxnn {#1} {\lref{\l_arg_this_tl}} {-} {\BooleanFalse}
                  \hence~
                  \proves[\l_arg_verbs_tl]~\ignorespaces #3
                }
              }
            }
          } {}
        }
      } {
        \seq_set_eq:NN \l_tmpa_seq \g_arg_mru_this
        \seq_remove_all:Nn \l_tmpa_seq {H}
        \seq_remove_all:Nn \l_tmpa_seq {Ahpr}
        \seq_get_right:NN \l_tmpa_seq \l_tmpa_tl
        \int_case:nnF {\seq_count:N \l_arg_seq} {
          {1} {
            \str_case:VnF {\l_tmpa_tl} {
              {Tapr} {
                \bool_if:NT \g_debug_bool {C3.1}
                \seq_gput_left:Nn \g_arg_mru_this {Tapr}
                \seq_gremove_duplicates:N \g_arg_mru_this
                \enum[\lref{\l_arg_this_tl}]{
                  This;
                  #1
                }[\l_arg_verbs_tl]\ignorespaces #3
              }
              {Ctapr} {
                \bool_if:NT \g_debug_bool {C3.2}
                \seq_gput_left:Nn \g_arg_mru_this {Ctapr}
                \seq_gremove_duplicates:N \g_arg_mru_this
                Combining~
                \enum[\lref{\l_arg_this_tl}]{
                  this;
                  #1
                } \proves[\l_arg_verbs_tl]~\ignorespaces #3
              }
            } {}
          }
        } {
          \str_case:VnF {\l_tmpa_tl} {
            {Tapr} {
              \bool_if:NT \g_debug_bool {C4.1}
              \seq_gput_left:Nn \g_arg_mru_this {Tapr}
              \seq_gremove_duplicates:N \g_arg_mru_this
              \enum[\lref{\l_arg_this_tl}]{
                This;
                #1
              }[\l_arg_verbs_tl]\ignorespaces #3
            }
            {Ctapr} {
              \int_case:nn {\int_rand:nn {0} {1}} {
                {0} {
                  \bool_if:NT \g_debug_bool {C4.2}
                  \seq_gput_left:Nn \g_arg_mru_this {Ctapr}
                  \seq_gremove_duplicates:N \g_arg_mru_this
                  Combining~
                  \enum[\lref{\l_arg_this_tl}]{
                    this;
                    #1
                  } \proves[\l_arg_verbs_tl]~\ignorespaces #3
                }
                {1} {
                  \bool_if:NT \g_debug_bool {C4.3}
                  \seq_gput_left:Nn \g_arg_mru_this {Ctapr}
                  \seq_gremove_duplicates:N \g_arg_mru_this
                  Combining~
                  \enum:nxnn {#1} {\lref{\l_arg_this_tl}} {-} {\BooleanFalse}
                  \hence~
                  \proves[\l_arg_verbs_tl]~\ignorespaces #3
                }
              }
            }
          } {}
        }
      }
    } {
      \tl_if_head_eq_catcode:oNTF \l_cons_tl a {
        \seq_set_eq:NN \l_tmpa_seq \g_arg_mru_this
        \seq_remove_all:Nn \l_tmpa_seq {Ctapr}
        \seq_remove_all:Nn \l_tmpa_seq {Ahpr}
        \seq_get_right:NN \l_tmpa_seq \l_tmpa_tl
        \str_case:VnF {\l_tmpa_tl} {
          {H} {
            \bool_if:NT \g_debug_bool {C5.1}
            \seq_gput_left:Nn \g_arg_mru_this {H}
            \seq_gremove_duplicates:N \g_arg_mru_this
            Hence,~we~obtain~\ignorespaces #3
          }
          {Tapr} {
            \bool_if:NT \g_debug_bool {C5.2}
            \seq_gput_left:Nn \g_arg_mru_this {Tapr}
            \seq_gremove_duplicates:N \g_arg_mru_this
            This~\proves[\l_arg_verbs_tl]~\ignorespaces #3
          }
        } {}
      } {
        \bool_if:NT \g_debug_bool {C6.1}
        \seq_gput_left:Nn \g_arg_mru_this {Tapr}
        \seq_gremove_duplicates:N \g_arg_mru_this
        This~\proves[\l_arg_verbs_tl]~\ignorespaces #3
      }
    }
  } {
    \int_compare:nNnTF {\seq_count:N \l_arg_seq} = {0} {
      \bool_if:NTF \g_arg_start_bool {
        \bool_if:NT \g_debug_bool {C7.1}
        \Nobs\unskip
        #3
      } {
        \bool_if:NT \g_debug_bool {C7.2}
        \Moreover~
        #3
      }
    } {
      \bool_if:NTF \g_arg_start_bool {
        \bool_if:NT \g_debug_bool {C8.1}
        \bool_if:NT \g_debug_logs_bool { \tl_log:N \l_arg_verbs_tl }
        \Nobs~that~
        \enum{
          #1
        }[\l_arg_verbs_tl]\ignorespaces #3
      } {
        \int_compare:nNnTF {\seq_count:N \l_arg_seq} = {1} {
          \seq_set_eq:NN \l_tmpa_seq \g_arg_mru_nothis
          \seq_remove_all:Nn \l_tmpa_seq {Nwc}
          \seq_remove_all:Nn \l_tmpa_seq {Itnswc}
          \seq_get_right:NN \l_tmpa_seq \l_tmpa_tl
        } {
          \seq_get_right:NN \g_arg_mru_nothis \l_tmpa_tl
        }
        \str_case:VnF {\l_tmpa_tl} {
          {Mo} {
            \bool_if:NT \g_debug_bool {C9.1}
            \seq_gput_left:Nn \g_arg_mru_nothis {Mo}
            \seq_gremove_duplicates:N \g_arg_mru_nothis
            Moreover,~\nobs~that~
            \enum{
              #1
            }[\l_arg_verbs_tl]\ignorespaces #3
          }
          {Fm} {
            \bool_if:NT \g_debug_bool {C9.2}
            \seq_gput_left:Nn \g_arg_mru_nothis {Fm}
            \seq_gremove_duplicates:N \g_arg_mru_nothis
            Furthermore,~\nobs~that~
            \enum{
              #1
            }[\l_arg_verbs_tl]\ignorespaces #3
          }
          {Ia} {
            \bool_if:NT \g_debug_bool {C9.3}
            \seq_gput_left:Nn \g_arg_mru_nothis {Ia}
            \seq_gremove_duplicates:N \g_arg_mru_nothis
            In~addition,~\nobs~that~
            \enum{
              #1
            }[\l_arg_verbs_tl]\ignorespaces #3
          }
          {N} {
            \bool_if:NT \g_debug_bool {C9.4}
            \seq_gput_left:Nn \g_arg_mru_nothis {N}
            \seq_gremove_duplicates:N \g_arg_mru_nothis
            Next,~\nobs~that~
            \enum{
              #1
            }[\l_arg_verbs_tl]\ignorespaces #3
          }
          {Itns} {
            \bool_if:NT \g_debug_bool {C9.5}
            \seq_gput_left:Nn \g_arg_mru_nothis {Itnswc}
            \seq_gput_left:Nn \g_arg_mru_nothis {Itns}
            \seq_gremove_duplicates:N \g_arg_mru_nothis
            In~the~next~step~we~\nobs~that~
            \enum{
              #1
            }[\l_arg_verbs_tl]\ignorespaces #3
          }
          {Nwc} {
            \bool_if:NT \g_debug_bool {C9.6}
            \seq_gput_left:Nn \g_arg_mru_nothis {Nwc}
            \seq_gremove_duplicates:N \g_arg_mru_nothis
            Next~we~combine~
            \enum{
              #1
            }to~obtain~\ignorespaces #3
          }
          {Itnswc} {
            \bool_if:NT \g_debug_bool {C9.7}
            \seq_gput_left:Nn \g_arg_mru_nothis {Itns}
            \seq_gput_left:Nn \g_arg_mru_nothis {Itnswc}
            \seq_gremove_duplicates:N \g_arg_mru_nothis
            In~the~next~step~we~combine~
            \enum{
              #1
            }to~obtain~\ignorespaces #3
          }
        } {}
      }
    }
  }
  \bool_gset_false:N \g_arg_start_bool
  \bool_gset_false:N \l_insidearg_bool
  \cfload[.]
  \peek_remove_spaces:n {
    \peek_meaning_remove:NTF \par { \par \group_end: } { \group_end: }
  }
}

\tl_new:N \g_label_tl
\tl_gset:Nn \g_label_tl { }

\NewDocumentCommand{\savelabel}{m}{
  \bool_if:NTF \l_insidearg_bool {
    \tl_gset:Nn \g_label_tl {#1}
  } {
    \tl_gset:Nn \g_label_tl { }
  }
}

\ExplSyntaxOff

\ExplSyntaxOn

\NewDocumentEnvironment {athm} {m m o} {
\str_if_eq:noTF {example} {#1} {
  \bool_gset_true:N \g_example_bool
} {
  \bool_gset_false:N \g_example_bool
}
\cfclear
\IfNoValueTF{#3}{
\begin{#1}\label{#2}\global\def\loc{#2}
}{
\begin{#1}[#3]\label{#2}\global\def\loc{#2}
}
}{
\end{#1}
}

\NewDocumentEnvironment {adef} {m} {
\begin{definition}\label{#1}\global\def\loc{#1}
}{
\end{definition}
}

\NewDocumentEnvironment{aproof} {} {
\bool_if:NTF \g_example_bool {
  \bool_gset_true:N \g_arg_start_bool
  \begin{proof}[Proof~for~\cref{\loc}]
} {
  \bool_gset_true:N \g_arg_start_bool
  \begin{proof}[Proof~of~\cref{\loc}]
}
\bool_gset_false:N \g_finishproof_bool
}{
\bool_if:NTF \g_finishproof_bool {}
{\finishproofthus}
\end{proof}
}

\NewDocumentCommand{\finishproofthus} {} {
  \bool_gset_true:N \g_finishproof_bool
  \bool_if:NTF \g_example_bool {
    The~proof~for~\cref{\loc}~is~thus~complete.
  } {
    The~proof~of~\cref{\loc}~is~thus~complete.
  }
}
\NewDocumentCommand{\finishproofthis} {} {
  \bool_gset_true:N \g_finishproof_bool
  \bool_if:NTF \g_example_bool {
    This~completes~the~proof~for~\cref{\loc}.
  } {
    This~completes~the~proof~of~\cref{\loc}.
  }
}

\ExplSyntaxOff

\usepackage{mleftright}

\ExplSyntaxOn

\cs_generate_variant:Nn \seq_set_split:Nnn { NnV }

\tl_new:N \l_content_tl
\tl_new:N \l_last_tl

\tl_new:N \l_eqn_type

\NewDocumentEnvironment{eqn}{ob}{
  \tl_set:Nn \l_tmpa_tl {#2}
  \tl_trim_spaces:N \l_tmpa_tl
  \tl_set:Nx \l_last_tl  { \tl_range:Nnn { \l_tmpa_tl } { -1 } { -1 } }
  \tl_if_in:nVTF {.,} \l_last_tl {
    \tl_set:Nx \l_content_tl  { \tl_range:Nnn { \l_tmpa_tl } { 1 }  { -2 } }
  } {
    \tl_set:NV \l_content_tl  { \l_tmpa_tl }
    \tl_set:Nn \l_last_tl {}
  }
  \tl_set:Nn \l_eqn_type {d}
  \keys_define:nn { benno/argument } {
    inline .value_forbidden:n = true,
    inline .code:n = {\tl_set:Nn \l_eqn_type {i}},
    i .value_forbidden:n = true,
    i .code:n = {\tl_set:Nn \l_eqn_type {i}},
    align .value_forbidden:n = true,
    align .code:n = {\tl_set:Nn \l_eqn_type {a}},
    a .value_forbidden:n = true,
    a .code:n = {\tl_set:Nn \l_eqn_type {a}},
    display .value_forbidden:n = true,
    display .code:n = {\tl_set:Nn \l_eqn_type {d}},
    d .value_forbidden:n = true,
    d .code:n = {\tl_set:Nn \l_eqn_type {d}},
    oneline .value_forbidden:n = true,
    oneline .code:n = {\tl_remove_all:Nn \l_content_tl {&}
                        \tl_remove_all:Nn \l_content_tl {\\}},
    autosize .value_forbidden:n = true,
    autosize .code:n = {
                        \tl_replace_all:Nnn \l_content_tl {\lvert}{\mleft\lvert}
                        \tl_replace_all:Nnn \l_content_tl {\rvert}{\mright\rvert}
                        \tl_replace_all:Nnn \l_content_tl {\lVert}{\mleft\lVert}
                        \tl_replace_all:Nnn \l_content_tl {\rVert}{\mright\rVert}
                        \tl_replace_all:Nnn \l_content_tl {\langle}{\mleft\langle}
                        \tl_replace_all:Nnn \l_content_tl {\rangle}{\mright\rangle}
                        \tl_replace_all:Nnn \l_content_tl {(|}{\mleft\lvert}
                        \tl_replace_all:Nnn \l_content_tl {|)}{\mright\rvert}
                        \tl_replace_all:Nnn \l_content_tl {(||}{\mleft\lVert}
                        \tl_replace_all:Nnn \l_content_tl {||)}{\mright\rVert}
                        \tl_replace_all:Nnn \l_content_tl {(<}{\mleft\langle}
                        \tl_replace_all:Nnn \l_content_tl {>)}{\mright\rangle}
                        \tl_replace_all:Nnn \l_content_tl {(}{\mleft(}
                        \tl_replace_all:Nnn \l_content_tl {)}{\mright)}
                        \tl_replace_all:Nnn \l_content_tl {[}{\mleft[}
                        \tl_replace_all:Nnn \l_content_tl {]}{\mright]}
                        \tl_replace_all:Nnn \l_content_tl {\{}{\mleft\{}
                        \tl_replace_all:Nnn \l_content_tl {\}}{\mright\}}
                        \tl_replace_all:Nnn \l_content_tl {\lceil}{\mleft\lceil}
                        \tl_replace_all:Nnn \l_content_tl {\rceil}{\mright\rceil}
                        \tl_replace_all:Nnn \l_content_tl {\lfloor}{\mleft\lfloor}
                        \tl_replace_all:Nnn \l_content_tl {\rfloor}{\mright\rfloor}
                        },
  }
  \IfValueT{#1}{
    \keys_set:nn { benno/argument } {#1}
  }
  \bool_if:NT \g_debug_logs_bool { \tl_log:N \l_content_tl }
  \str_case:Vn \l_eqn_type {
    {i} {
      \math
      \l_content_tl
    }
    {a} {
      \equation
      \aligned
      \l_content_tl
    }
    {d} {
      \equation
      \l_content_tl
    }
  }
} {
  \str_case:Vn \l_eqn_type {
    {i} {
      \tl_if_eq:NnTF \l_last_tl {.} {
        \endmath \ifnocf{.}
      } {
        \l_last_tl\endmath
      }
    }
    {a} {
      \endaligned
      \endequation
    }
    {d} {
      \tl_if_eq:NnTF \l_last_tl {.} {
        \ifnocf{.}\endequation
      } {
        \l_last_tl\endequation
      }
    }
  }
}

\ExplSyntaxOff

\makeatletter
\ExplSyntaxOn
\seq_new:N \g_abbrs
\prop_new:N \g_abbr_counts
\tl_new:N \l_abbr_count_tl

\ExplSyntaxOn

\bool_new:N \g_forexample

\NewDocumentCommand{\eg}{ o }{
	\IfValueT{#1}{
		\str_if_eq:noTF {fe} {#1} {
			\bool_gset_true:N \g_forexample
		} {\bool_gset_false:N \g_forexample}
	}
	\bool_if:nTF { \g_forexample } {
		\bool_gset_false:N \g_forexample
		for~example
	}{
		\bool_gset_true:N \g_forexample
		for~instance
	}
}

\NewDocumentCommand{\abbr}{m m O{#1} m m O{#4} m}{
	\expandafter\newcommand\csname#3\endcsname[1][]{
		\seq_if_in:NnTF \g_abbrs {#1} {
			\prop_get:NnN \g_abbr_counts {#1} \l_abbr_count_tl
			\prop_gput:Nnx \g_abbr_counts {#1} {\int_eval:n {\l_abbr_count_tl + 1}}
			\hyperref[#1]{#7}
		} {
			\seq_gput_left:Nn \g_abbrs {#1}
			\prop_gput:Nnn \g_abbr_counts {#1} {1}
			\expandafter\gdef\csname#1@def\endcsname{#2}
			\phantomsection\label{#1}
			\str_if_eq:nnTF{##1}{}{\emph{#2}}{##1}~(\hyperref[#1]{#7})
		}
	}
	\expandafter\newcommand\csname#6\endcsname[1][]{
		\seq_if_in:NnTF \g_abbrs {#1} {
			\prop_get:NnN \g_abbr_counts {#1} \l_abbr_count_tl
			\prop_gput:Nnx \g_abbr_counts {#1} {\int_eval:n {\l_abbr_count_tl + 1}}
			\hyperref[#1]{#4}
		} {
			\expandafter\gdef\csname#1@def\endcsname{#5}
			\seq_gput_left:Nn \g_abbrs {#1}
			\prop_gput:Nnn \g_abbr_counts {#1} {1}
			\phantomsection\label{#1}
			\str_if_eq:nnTF{##1}{}{\emph{#5}}{##1}~(\hyperref[#1]{#4})
		}
	}
}

\ExplSyntaxOff